\documentclass[11pt]{article}
\usepackage[a4paper,margin=2.5cm]{geometry}
\usepackage[T1]{fontenc}
\usepackage{lmodern,amsmath,amssymb,amsthm,mathtools}
\usepackage{microtype}
\usepackage{enumitem}
\usepackage[colorlinks=true,citecolor=blue,linkcolor=blue,urlcolor=blue,
 pdfauthor={},pdftitle={The computable dimension of abelian groups}]{hyperref}
\newtheorem{theorem}{Theorem}[section]
\newtheorem{lemma}[theorem]{Lemma}
\newtheorem{proposition}[theorem]{Proposition}
\newtheorem{corollary}[theorem]{Corollary}
\newtheorem*{theoremA}{Theorem A}
\newtheorem*{theoremB}{Theorem B}
\newtheorem*{theoremC}{Theorem C}
\newtheorem*{theoremD}{Theorem D}
\newtheorem*{theoremE}{Theorem E}
\newtheorem*{theoremF}{Theorem F}
\theoremstyle{definition}
\newtheorem{remark}[theorem]{Remark}
\newtheorem{definition}[theorem]{Definition}

\newtheorem{question}[theorem]{Question}
\numberwithin{equation}{section}
\newcommand{\Z}{\mathbb{Z}}
\newcommand{\Q}{\mathbb{Q}}

\newcommand{\F}{\mathbb{F}}
\newcommand{\J}{J}

\newcommand{\Zpinf}{\Z_{p^\infty}}
\newcommand{\Zp}{\Z_{p^\infty}}
\newcommand{\Fp}{\mathbb{F}_p}
\newcommand{\cc}{c.c.}
\newcommand{\gen}[1]{\langle #1\rangle}
\newcommand{\Aut}{\operatorname{Aut}}
\newcommand{\Res}{\mathrm{Res}}
\newcommand{\cl}{\overline}
\setlist[enumerate]{label=\textup{(\alph*)},leftmargin=2.2em,itemsep=2pt,topsep=4pt}
\title{The computable dimension of abelian groups}
\author{Alexander G. Melnikov\thanks{Melnikov was supported by the Rutherford Discovery Fellowship RDF-VUW1902 of the
Royal Society Te Ap\=arangi.}\\[1ex]
\small Victoria University of Wellington, Wellington, New Zealand\\
\small\texttt{sasha.melnikov@vuw.ac.nz}
\and
Keng Meng Ng\\[1ex]
\small Nanyang Technological University, Singapore}
\date{}

\begin{document}
\maketitle

\begin{abstract}
We prove that every computable abelian group has computable dimension $1$ or $\omega$, which confirms a conjecture of Goncharov. Along the way we show that if a computable abelian group $G$ has finite computable dimension (equivalently, by the main result, if $G$ is computably categorical), then $G$ has finite rank, for every prime $p$ the first Ulm subgroup $p^\omega(T_p/D_p)$ of the reduced part of the $p$-primary component of $G$ is finite, and $G$ is relatively $\Delta^0_3$-categorical; the same holds after naming finitely many constants. The level $\Delta^0_3$ is optimal: for every prime $p$ there is a computably categorical group of rank one which is not relatively $\Delta^0_2$-categorical. The index set of computably categorical abelian groups is $\Pi^0_4$-hard and belongs to $\Pi^0_5$; in particular, it is arithmetical. It follows that the class of abelian groups is not universal under any notion of effective universality that preserves computable dimension, or that preserves computable categoricity and reflects relative hyperarithmetical categoricity. The paper builds on the preprint arXiv:2612.25881v1 of the first author, and it answers four of the questions posed there. All the main results of the paper, and almost all of the others, have been formalised in the Lean proof assistant; the published results that we quote enter as hypotheses.
\end{abstract}

\paragraph{Use of generative AI.} This paper has two sources. The first is the preprint \cite{Mel26} of the first author, which grew out of his informal notes; Fable 5.2, Sonnet 5.5, GPT-6.2 and Opus 5.5 provided substantial assistance in developing the results and proofs of that preprint and the accompanying Lean formalisation \cite{LEAN}. The second is an unpublished manuscript which the second author prepared together with OpenAI's ChatGPT (GPT-6.3 Astra): the model generated the initial proofs of the new main results (Theorems~A--E) and assisted in drafting the exposition, and Anthropic's Claude (Opus 5.5) rewrote that manuscript over several revisions. The present paper was obtained by merging that manuscript with a reworked version of the preprint; the merging was carried out with the assistance of Anthropic's Claude (Fable 5.2 and Opus 5.5). The Lean formalisation described in Section~\ref{subsec:status} was written with Anthropic's Claude (Opus 5.5 and Opus 5.6). In many places, the authors' contributions to the development of the proofs cannot be cleanly separated from those of the tools. The authors take full responsibility for the accuracy and integrity of the final statements and proofs.

\tableofcontents

\section{Introduction}\label{sec:intro}
The study of algorithmic properties of abelian groups has a long tradition. The finitely generated case is essentially folklore, and it has many applications, including those in algebraic topology; see, e.g., \cite[Chapter~1, \S11]{Mun84}, which is devoted to the computability of homology groups. The much more interesting case is when the group is not finitely generated. Such studies can be traced back to Mal'cev \cite{Mal61,Mal62}. Recall that a countable group is \emph{computable} if its domain is a computable set of natural numbers and its operation is a computable function. More generally, a countable (or finite) algebraic structure is \emph{computable} if its domain is a computable set and its operations and relations are uniformly computable. Over the years, the subject has attracted considerable attention, with early results by Lin~\cite{Lin81a,Lin81b}, Smith~\cite{Smi81}, Goncharov~\cite{Gon80} and Khisamiev~\cite{Khi86}, among others. We refer the reader to the surveys \cite{Khi98,Mel14} and the book \cite{DM25} for a detailed exposition of the theory.

Two computable copies of the same group may fail to be computably isomorphic; this was already observed by Mal'cev. A computable structure is \emph{computably categorical} (\cc) if any two of its computable copies are computably isomorphic, and its \emph{computable dimension} is the number of its computable copies up to computable isomorphism. Despite the relatively well-developed theory, the following two basic problems about computable abelian groups have been open for a long time. The first one can be traced back to Mal'cev \cite{Mal61,Mal62}. (It is often incorrectly attributed to Goncharov, who was perhaps the first to advertise it outside the USSR; see \cite[Section~1]{MN} and \cite[Section~9.3.2]{DM25} for a discussion.)
\begin{center}
\emph{Describe the computably categorical abelian groups.}
\end{center}
The second problem was raised by Goncharov \cite{Gon81}, who conjectured that every computable abelian group that is not computably categorical has infinitely many computable copies up to computable isomorphism.
\begin{center}
\emph{Is the computable dimension of every computable abelian group either $1$ or $\omega$?}
\end{center}

For torsion-free abelian groups and for abelian $p$-groups, satisfactory answers to both questions have been known for a long time. A computable torsion-free abelian group is computably categorical iff its rank is finite (Nurtazin \cite{Nur74}), and the computably categorical abelian $p$-groups were described by Goncharov \cite{Gon80} and Smith \cite{Smi81}; we recall their description in Section~\ref{sec:examples}. Both descriptions are purely algebraic, and in both classes the computable dimension is $1$ or $\omega$ \cite{Gon80}. For torsion groups, the computable dimension is also $1$ or $\omega$ \cite[Theorem~1.5]{MN}. However, it was illustrated in \cite{MN} that already in the torsion case there is plenty of pathology. Indeed, the index set of computably categorical torsion abelian groups is $\Pi^0_4$-complete \cite[Theorem~1.4]{MN}, and there exist computably categorical torsion abelian groups that are not relatively computably categorical \cite[Theorem~1.2]{MN}. Thus, as argued in \cite{MN} and in \cite[Section~10.1.1]{DM25}, one should not expect a purely algebraic satisfactory description similar to those obtained for the special cases of torsion-free groups and of $p$-groups. If no such description is to be expected, then one should revise what is meant by a satisfactory description. Perhaps, if the index set of computably categorical abelian groups were arithmetical, or at least hyperarithmetical, then one could conclude that such groups are tractable. Finally, a computable abelian group of infinite rank has computable dimension $\omega$ (Goncharov \cite{Gon80}; see Theorem~\ref{thm:infrank}). Thus, both problems reduce to \emph{mixed groups of finite rank}, and for such groups almost nothing was known until recently.

In the present paper we confirm Goncharov's conjecture: every computable abelian group has computable dimension $1$ or $\omega$ (Theorem~A). We do not solve Mal'cev's problem, but we show that the computably categorical abelian groups are tractable in the sense discussed above. Their index set is arithmetical (Theorem~E); every such group is relatively $\Delta^0_3$-categorical, and the level $\Delta^0_3$ is optimal (Theorems~C and~D); and their primary components satisfy a strong algebraic restriction (Theorem~B). None of these properties holds for computably categorical structures in general.

\subsection{Effective universality}
Our second motivation is the following problem:
\begin{center}
\emph{Is the class of abelian groups effectively universal?}
\end{center}

Informally, a class $\mathfrak K$ of countable structures is \emph{effectively universal} if every countable structure (in a computable language) can be coded into a member of $\mathfrak K$ in such a way that the coding preserves the computability-theoretic properties that we care about. For example, graphs, partial orders, lattices and fields are universal in the strongest sense considered in the literature, and several further classes become universal once we name finitely many constants \cite{HKSS,Mon,HTMM}; for fields, this is a theorem of Miller, Poonen, Schoutens and Shlapentokh \cite{MPSS}.

The issue with this question is that the notion of effective universality is, essentially, not well established, since different transformations may or may not preserve various properties of interest. Consider the weakest notion, in which the coding is merely a computable transformation of indices of computable structures, and we require nothing but injectivity on isomorphism types. Under this notion, already the class of torsion-free abelian groups is universal. Indeed, the isomorphism relation on computable torsion-free abelian groups is complete among all $\Sigma^1_1$ equivalence relations on $\omega$ \cite{FFHKMM}; the proof is based on \cite{DMo08,FKMQS}. (We also note that, by a recent result of Paolini and Shelah \cite{PS24}, the class of countable torsion-free abelian groups is Borel complete.) However, such a transformation preserves essentially nothing but the isomorphism type, and this is unsatisfactory. In \cite{HKSS}, a variety of universality notions were suggested, each preserving some property. In \cite{HTMM}, an attempt was made to unify these definitions and to propose one general definition in terms of computable functors. However, the same paper also contains another, perhaps the strongest possible, version of universality, via effective bi-interpretability. In Proposition~\ref{prop:C3} below we note that, under this most `extreme' notion, abelian groups are not effectively universal, as there are graphs that are not bi-interpretable (without parameters) with any abelian group; this is a mere observation. What about the weaker notions?

The following notions are among the key properties that are typically used to convincingly establish that a class is not universal:
\begin{enumerate}[label=\textup{(\Roman*)}]
\item computable dimension;
\item degree spectra;
\item $\Delta^0_\alpha$-dimension.
\end{enumerate}
We will not define degree spectra here (see, e.g., \cite{HKSS}). To define the \emph{$\Delta^0_\alpha$-dimension} of a computable structure we simply replace `computable isomorphism' with `$\Delta^0_\alpha$ isomorphism' in the definition of its computable dimension; a structure of $\Delta^0_\alpha$-dimension~$1$ is called \emph{$\Delta^0_\alpha$-categorical}. Thus, for example, an effective transformation of arbitrary structures into abelian groups would witness universality with respect to computable dimension if it were injective on isomorphism types and also preserved the computable dimension. In particular, if some computable dimensions are `missing' in a class, then the class cannot be effectively universal. This is the standard way to argue that neither the class of torsion-free abelian groups nor the class of torsion abelian groups is effectively universal. Indeed, a computable group in either class has computable dimension $1$ or $\omega$ (for torsion-free groups see \cite{Gon80} and also \cite{Dob83,HTM}; for torsion groups see \cite{MN}), whereas there exist structures of finite computable dimension greater than~$1$ \cite{Gon80b}. The same method applies to the classes of ordered abelian groups \cite{GLS03}, of trees of finite height \cite{LMMS} and of algebraic fields \cite{HKMS}.

Further, it is well known that for every computable ordinal $\alpha>0$ there is a computable structure that is $\Delta^0_\alpha$-categorical but is not $\Delta^0_\beta$-categorical for any $\beta<\alpha$ (folklore after Ash~\cite{Ash86,Ash87}). In particular, the class of completely decomposable groups, i.e., of direct sums of subgroups of $(\Q,+)$, cannot be universal with respect to any transformation preserving this property, since every computable group in this class is $\Delta^0_5$-categorical \cite{DM14}. A similar method, but in primitive recursive algebra, has been implemented in \cite{DHKMT,DGMNT,KMM}.

It is fair to say that if at least one of these properties (I)--(III) indicates that the class fails to be sufficiently `rich' (some spectra are missing, or some computable or $\Delta^0_\alpha$-dimensions cannot be realised), then there is no hope of obtaining any `reasonable' transformation of an arbitrary graph into a structure of the class that would be particularly useful from the perspective of the theory.

In the present paper we use (I) and (III) to argue that
\begin{center}
\emph{the class of abelian groups cannot be effectively universal.}
\end{center}
For (I), this is Goncharov's conjecture: by Theorem~A, the finite computable dimensions greater than~$1$ are missing in the class of abelian groups. For (III), we show that every computably categorical abelian group has $\Delta^0_3$-dimension~$1$; in fact, we prove a stronger, relativised version of this property (Theorem~C). This is not the case for arbitrary structures: by results of Turetsky \cite{Tur}, there is a computably categorical structure that is not relatively $\Delta^0_\alpha$-categorical for any computable ordinal $\alpha$, and there is a computable structure of computable dimension~$2$ whose $\Delta^0_\alpha$-dimension is at least~$2$ for every computable ordinal $\alpha$ (see Theorem~\ref{thm:tur}). In fact, the class of abelian groups fails to be universal in a rather strong sense: the result does not depend on the exact notion of coding, as long as the coding preserves computable dimension, or preserves computable categoricity and reflects relative hyperarithmetical categoricity (Theorem~F). This of course contrasts with the results of \cite{FFHKMM,PS24} mentioned above. However, those results rely on transformations that are not designed to preserve effective properties of structures and are concerned only with injectivity on isomorphism types; thus, there is no contradiction. As for degree spectra, we note that in their recent preprint \cite{CHT} Crittenden and Harrison-Trainor used the techniques of \cite{PS24} to construct a torsion-free abelian group that has no computable copy but has a copy computable in every non-computable set; this gives evidence that abelian groups might be universal with respect to degree spectra.

Finally, before we turn to the results, we note that our main results are in fact technical results about computable categoricity, $\Delta^0_\alpha$-categoricity and computable dimension of abelian groups. Thus, if the reader is not prepared to `buy' the argument above, they are welcome to take these results at their face value, and to ignore the issues related to the effective universality of the class.

\subsection{The preprint \cite{Mel26}}
The present paper builds on the preprint \cite{Mel26} of the first author. That preprint developed an algebraic and effective theory of mixed abelian groups of finite rank. A group $G$ with a named rational basis is studied there one prime at a time, through a module $M_p(G)$ over the $p$-adic integers, for which an extension theorem in the spirit of Ulm's Theorem holds. Using this theory, it was proved in \cite{Mel26} that every computable abelian group of finite computable dimension, in particular every computably categorical abelian group, is relatively $\Delta^0_\alpha$-categorical for some computable ordinal $\alpha$ \cite[Theorems~A and~B]{Mel26}, and the non-universality of the class of abelian groups with respect to (III) was derived from this \cite[Theorem~C]{Mel26}. The ordinal $\alpha$ obtained there depends on the group. If every reduced primary part $T_p/D_p$ is bounded, then $\alpha=3$ suffices \cite[Theorem~8.1]{Mel26}. The following questions were left open in \cite{Mel26}: whether there is a single computable ordinal $\alpha$ that works for all computably categorical abelian groups \cite[Question~9.2]{Mel26}, and whether $\alpha=3$ works \cite[Remark~8.3]{Mel26}; whether the index set of computably categorical abelian groups is hyperarithmetical \cite[Question~9.3]{Mel26}; whether $p^\omega(T_p/D_p)$ is finite for every prime $p$ when $G$ is a computably categorical group of finite rank \cite[Question~9.4]{Mel26}; and Goncharov's conjecture \cite[Question~9.5]{Mel26}.

In this paper we answer all these questions. For \cite[Question~9.2]{Mel26} we also show that the answer $\alpha=3$ is optimal. To make the paper self-contained, we include, in a reworked form, the parts of \cite{Mel26} on which the new results rest: the algebraic theory (Section~\ref{sec:rep}), the framework for building computable copies (Section~\ref{sec:pairs}), the non-universality theorem (Section~\ref{sec:nonuniv}), and the examples (Sections~\ref{sec:examples} and~\ref{sec:split}). The parts of \cite{Mel26} that are superseded by the new results are not reproduced here. In particular, we do not use the main technical tool of \cite{Mel26}, which is a diagonalisation for groups $G$ that are isomorphic to a quotient $G/\gen a$ by an element $a$ of infinite height, nor the bounds on the lengths of the reduced primary parts that were derived from it there.

\subsection{Main results}\label{subsec:main}
All definitions are recalled in Section~\ref{sec:prelim}. Throughout the paper, the \emph{rank} of a group always means its torsion-free rank. We write $T_p=T_p(G)$ for the $p$-primary component of the torsion subgroup of $G$ and $D_p$ for its largest divisible subgroup, and we call $T_p/D_p$ the \emph{reduced primary part} of $G$ at $p$. Our main result confirms Goncharov's conjecture.

\begin{theoremA}
Every computable abelian group has computable dimension $1$ or $\omega$.
\end{theoremA}

So a computable abelian group of finite computable dimension is computably categorical. In particular, the hypothesis ``of finite computable dimension'' in Theorems~B and~C below can be read as ``computably categorical'', and all the index sets $I_d$ of Theorem~E coincide with $I_1$. We state these theorems for finite computable dimension because the proof of Theorem~A uses them in this form: it uses Theorem~B, Lemmas~\ref{lem:primes} and~\ref{lem:S12} from the proofs of Theorems~C and~E, and Lemma~\ref{lem:fixed-prime}, which uses the construction in the proof of Lemma~\ref{lem:lists}.

The proof of Theorem~A rests on the following structure theorem for the first Ulm subgroups of the reduced primary parts.

\begin{theoremB}
Let $G$ be a computable abelian group of finite computable dimension. Then $G$ has finite rank, and $p^\omega(T_p/D_p)$ is finite for every prime $p$.
\end{theoremB}

This answers \cite[Question~9.4]{Mel26} positively, in a stronger form: computable categoricity is replaced by finite computable dimension, and finite rank is not assumed. The group $p^\omega(T_p/D_p)$ can be any finite cyclic $p$-group, even for computably categorical groups of rank one (Remark~\ref{rem:Gomegak}). Theorem~B implies that $p^{\omega\cdot2}T_p=D_p$ for every prime $p$, and together with \cite[Corollary~3.12]{Mel26} this already gives a single computable ordinal for \cite[Question~9.2]{Mel26} (Remark~\ref{rem:uniform-ordinal}). Our next result shows that the level $\Delta^0_3$ of \cite[Theorem~8.1]{Mel26} holds for every group of finite computable dimension.

\begin{theoremC}
Every computable abelian group of finite computable dimension is relatively $\Delta^0_3$-categorical. More generally, if $G$ is a computable abelian group of finite computable dimension, then $(G,\bar c)$ is relatively $\Delta^0_3$-categorical for every finite tuple $\bar c$ of $G$; and if $(G,\bar c)$ has finite computable dimension for some finite tuple $\bar c$, then so has $G$.
\end{theoremC}

In particular, every computably categorical abelian group is relatively $\Delta^0_3$-categorical. This answers \cite[Question~9.2]{Mel26} with $\alpha=3$, and the question in \cite[Remark~8.3]{Mel26}. Arithmetical bounds of this kind are known for some other classes of abelian groups: every computable homogeneous completely decomposable group is $\Delta^0_3$-categorical \cite{DM13}, and every computable completely decomposable group is $\Delta^0_5$-categorical, which cannot be improved to $\Delta^0_4$ in general \cite{DM14}; see \cite[Section~4.2]{Mel14}. For $\Delta^0_2$-categoricity of $p$-groups see \cite{CCHM09,DMN14,DMN16}. The proof of Theorem~C also shows that a computable group of finite rank in which $p^\omega T_p=D_p$ for all primes $p$ is relatively $\Delta^0_3$-categorical, whatever its computable dimension is (Corollary~\ref{cor:bounded}).

The level $\Delta^0_3$ cannot be lowered.

\begin{theoremD}
For every prime $p$ there is a computably categorical abelian group $G$ of rank one, with $G/T(G)\cong\Z[1/p]$ and $T(G)=T_p(G)$, such that for every finite tuple $\bar c$ of $G$ the structure $(G,\bar c)$ is not relatively $\Delta^0_2$-categorical.
\end{theoremD}

Together with Theorem~C, this answers \cite[Question~9.2]{Mel26} completely: $\Delta^0_3$ is the least level $\Delta^0_n$ such that every computably categorical abelian group is relatively $\Delta^0_n$-categorical. Recall that a computably categorical torsion abelian group need not be relatively computably categorical \cite[Theorem~1.2]{MN}; Theorem~D shows that for mixed groups computable categoricity does not even imply relative $\Delta^0_2$-categoricity. In the group of Theorem~D the reduced primary part $T_p/D_p$ is unbounded and $D_p$ has infinite $p$-rank; we return to this below.

Let $I_d$ be the set of indices of computable abelian groups of computable dimension at most $d$; precise definitions are given in Section~\ref{sec:index}.

\begin{theoremE}
For every $d\ge1$, the set $I_d$ is $\Pi^0_4$-hard and belongs to $\Pi^0_5$. In particular, the index set of computably categorical abelian groups is arithmetical. Restricted to groups whose reduced primary parts are all bounded, the index set of groups of computable dimension at most $d$ is $\Pi^0_4$-complete.
\end{theoremE}

This answers \cite[Question~9.3]{Mel26} positively. The lower bound essentially comes from \cite{MN}: the proof that the index set of computably categorical torsion abelian groups is $\Pi^0_4$-complete \cite[Theorem~1.4]{MN} produces groups with finite primary components, and we observe that, together with \cite[Theorem~1.5]{MN}, it applies to groups of any fixed rank and to every $I_d$. The new part is the upper bound. By Theorem~A, $I_d=I_1$ for every $d\ge1$; the proof of the upper bound does not use Theorem~A and works directly for every $d$. We do not know whether $I_1$ is $\Pi^0_4$-complete (Question~\ref{q:pi4}). For arbitrary structures, the index set of the computably categorical structures is $\Pi^1_1$-complete \cite{DKLLMT}.

\paragraph{Non-universality.} We now return to effective universality. We begin with the strongest notion, for which the answer is easy. A class $\mathfrak K$ is universal for effective bi-interpretability if every countable structure is effectively bi-interpretable with a member of $\mathfrak K$ \cite{Mon,HTMM}. It is well known that bi-interpretable structures have isomorphic automorphism groups; this holds already for bi-interpretations in $L_{\omega_1\omega}$, and effective bi-interpretations are a special case \cite{HTMM2}. The following observation is folklore.

\begin{proposition}\label{prop:C3}
The class of abelian groups is not universal for effective bi-interpretability without parameters.
\end{proposition}
Indeed, no abelian group has an automorphism group that is cyclic of order $3$, while it is easy to find a directed graph with such an automorphism group.\footnote{The proof is elementary. Let $A$ be an abelian group, and suppose that $\Aut(A)\cong\Z_3$. The map $x\mapsto-x$ is an automorphism of $A$ of order at most $2$, so it must be the identity. Thus $2A=0$; in other words, $A$ is a vector space over the two-element field $\mathbb{F}_2$. If the dimension of $A$ is at most $1$, then $\Aut(A)$ is trivial. Otherwise $A$ has a two-dimensional direct summand, and $\Aut(A)$ contains a copy of $GL_2(\mathbb{F}_2)\cong S_3$ acting on this summand; in particular, $\Aut(A)$ is not abelian. In either case we have a contradiction. A structure with automorphism group $\Z_3$ (for example the directed triangle-graph) is not bi-interpretable, effectively or even in $L_{\omega_1\omega}$, with any abelian group without parameters. Hence the class of abelian groups is not universal for effective bi-interpretability without parameters.  This argument does not survive naming constants in the group (the conclusion does, for a different structure, by Corollary~\ref{cor:biconst}): the stabiliser of the element $3$ in $\Aut(\Z_9)\cong(\Z_9)^\times$ is $\{1,4,7\}\cong \Z_3$, so $(\Z_9;3)$ has automorphism group $\Z_3$.} Some classical universality results do name finitely many constants, and many weaker notions of coding do not preserve automorphism groups at all. As a consequence of our results, there is a structure not effectively bi-interpretable with any abelian group with finitely many named constants, but, in contrast with Proposition~\ref{prop:C3}, this fact is certainly non-elementary.

We now turn to weaker notions of coding. Such codings do not have to preserve automorphism groups, and they may use parameters. It is natural to ask whether a result such as Theorem~C could hold for arbitrary structures. It does not. Downey, Kach, Lempp, Lewis-Pye, Montalb\'an and Turetsky \cite{DKLLMT} constructed, for each computable $\alpha$, a \cc\ structure that is not relatively $\Delta^0_\alpha$-categorical. Moreover, there exist computably categorical structures that are \emph{not} relatively $\Delta^0_\alpha$-categorical for any computable $\alpha$: Turetsky built a single \cc\ structure whose Scott rank is not a computable ordinal \cite[Theorem~2]{Tur}, which implies this by \cite[Proposition~1]{Tur}. He also built a structure of computable dimension $2$ with no hyperarithmetical isomorphism between its two computable copies \cite[Corollary~3]{Tur}. Combining these results with Theorems~A and~C, we obtain:

\begin{theoremF}
\begin{enumerate}[label=\textup{(\alph*)}]
\item Let $\mathcal S$ be Turetsky's computably categorical structure of non-computable Scott rank \cite[Theorem~2]{Tur}. There is no map $\Phi$, defined on a class of computable structures containing $\mathcal S$, such that
\begin{enumerate}[label=\textup{(\roman*)}]
\item each $\Phi(\mathcal A)$ is a computable abelian group, possibly with finitely many named constants;
\item $\Phi(\mathcal A)$ is computably categorical whenever $\mathcal A$ is; and
\item if $\Phi(\mathcal A)$ is relatively $\Delta^0_3$-categorical, then $\mathcal A$ is relatively $\Delta^0_\beta$-categorical for some computable ordinal $\beta$.
\end{enumerate}
The same is true if \textup{(ii)} is replaced by: $\Phi(\mathcal A)$ has finite computable dimension whenever $\mathcal A$ has finite computable dimension.
\item Let $\mathcal B$ be a computable structure of finite computable dimension greater than $1$; such structures exist by \cite{Gon80b}. There is no map $\Phi$, defined on a class of computable structures containing $\mathcal B$, such that each $\Phi(\mathcal A)$ is a computable abelian group and $\Phi(\mathcal A)$ has the same computable dimension as $\mathcal A$.
\end{enumerate}
In particular, the class of abelian groups is not universal for any notion of effective universality whose codings preserve computable dimension, or preserve computable categoricity and preserve relative $\Delta^0_\alpha$-categoricity in both directions (even if the level $\alpha$ is allowed to change).
\end{theoremF}
\noindent Note that we do not need $\Phi$ to be effective. Also, in (a) we only use that $\Phi$ \emph{reflects} relative hyperarithmetical categoricity; forward preservation alone would not suffice. Part (a) was first proved in \cite[Theorem~C]{Mel26}, with ``relatively $\Delta^0_\alpha$-categorical for some computable ordinal $\alpha$'' in place of ``relatively $\Delta^0_3$-categorical'' in \textup{(iii)}. Theorem~F is proved in Section~\ref{sec:nonuniv}.

\subsection{Why the problems are not elementary}\label{subsec:difficult}
For arbitrary computable structures none of our results holds, as we have seen above. So every bound of this kind must come from the algebra of abelian groups.

One might hope that there is a simple proof which argues prime by prime and uses the well-known classification of computably categorical abelian $p$-groups. Unfortunately, this does not work. Dobritsa \cite{Dob83} found a computable mixed group that is not computably categorical, although it is the direct sum of a computably categorical torsion group and a computably categorical torsion-free group (see \cite[Proposition~6.4]{Mel14}). In Section~\ref{sec:examples} we present two relatively computably categorical groups of rank one in which the torsion part behaves rather badly; these examples are taken from \cite{Mel26}. In the group $W$ the torsion is an unbounded direct sum of cyclic groups; it is not computably categorical, and it does not split off. In the group $G_\omega$ the torsion has elements of infinite height. The reduction to primary components works only when the components are direct summands; we treat this case in Section~\ref{sec:split}. These examples further indicate why Mal'cev's problem has remained open for so many years.

The lengths of the reduced primary parts are a further obstacle. A computable reduced $p$-group of length $\omega\cdot\alpha+\omega+n$ may require the level $2\alpha+2$ \cite{Bar95}, \cite[Theorem~4.3]{CCHM09}, so reduced $p$-groups have no common computable bound. In \cite{Mel26}, a bound on the lengths of the reduced primary parts of a group of finite computable dimension was obtained, but it depends on the group.

The first Ulm subgroup requires a new method. The diagonalisation of \cite[Theorem~4.1]{Mel26} gives computable dimension $\omega$ when $G\cong G/\gen a$ for an element $a$ of $T_p$ whose height is an infinite ordinal. Under finite computable dimension the transfinite Ulm invariants are finite \cite[Theorem~5.1]{Mel26}, and then $G\cong G/\gen a$ for an element $a$ of infinite height only if $a\in D_p$ \cite[Lemma~3.14]{Mel26}. So this method does not apply, for instance, to a group of finite rank whose first Ulm subgroup $p^\omega T_p$ is isomorphic to $\bigoplus_{n\ge1}\Z_{p^n}$. A new construction is needed, and it is the main technical contribution of Section~\ref{sec:first-ulm}.

Elements of infinite height are also hard to handle effectively. In a computable group, membership in $p^\omega T_p$ is $\Pi^0_2$, and $D_p$ is defined by a $\Sigma^1_1$ condition in general. For the level $\Delta^0_3$ we need, at the primes where $T_p/D_p$ is unbounded and $D_p=0$, the groups $(p^\omega P_p)[p^k]$, where $P_p$ is the $p$-primary component of the group $P=G/\gen{\bar b}$ above. Under finite computable dimension they are finite at such primes, and an oracle for $\emptyset''$ can test membership in them, but in general it cannot tell when such a finite set has been listed completely. At the other primes these groups may be infinite, but heights below $\omega$ suffice there, and the proof does not need to decide which case holds at a given prime.

Finally, the standard way to obtain computable dimension $\omega$ is to find two computable copies that are $\Delta^0_2$-isomorphic but not computably isomorphic \cite{Gon80,Gon82}. It was observed in \cite[Section~5]{MN} that for torsion groups the copies that witness non-categoricity need not be $\Delta^0_2$-isomorphic, and a different argument was developed there, which compares the copies one primary component at a time. For mixed groups, the primary components need not be direct summands, and the local information has to be combined along the rational basis. Moreover, at a prime $p$ where $T_p/D_p$ is unbounded and $D_p$ has infinite $p$-rank, we do not know how to compare two computable copies at $p$ by an isomorphism computable in $\emptyset'$; Theorem~D shows that such primes occur already in computably categorical groups of rank one, where $(G,\bar c)$ is never relatively $\Delta^0_2$-categorical.

\subsection{Ideas of the proofs}\label{subsec:ideas}
The first step in all the proofs is a reduction to groups of finite rank. Indeed, a computable abelian group of infinite rank has computable dimension $\omega$, regardless of whether it is torsion-free or not, and with or without named constants (Theorem~\ref{thm:infrank}). This is a theorem of Goncharov \cite{Gon80}, whose proof covers mixed groups. In Appendix~\ref{app:infrank} we recall his argument, and we also give a second proof that uses the metatheorem of Harrison-Trainor, Melnikov and Montalb\'an \cite{HTM}: its Condition~G is stated for arbitrary abelian groups of infinite rank in \cite{Mel}, and we prove both of its conditions here.

A group $G$ of finite rank with a rational basis $\bar b$ is studied one prime at a time, through its localisations $G_{(p)}$ and through the modules $M_p(G)$ over the ring $\J_p$ of $p$-adic integers. The module $M_p(G)$ is obtained from $G$ by extending the scalars to $\J_p$; we define it by generators and relations. Over this ring an analogue of Ulm's Theorem holds for modules of finite rank (the extension theorem, Theorem~\ref{thm:ext}), and isomorphisms of the modules that respect the named bases can be glued to an isomorphism of the groups (Lemmas~\ref{lem:locglob} and~\ref{lem:criterion}). All this is done in Section~\ref{sec:rep}.

The constructions of computable copies need one more device, because a group which is not torsion is not a union of finite groups. Inside these constructions we represent $G$ by the torsion group $P=G/\gen{\bar b}$ together with the homomorphism $\chi\colon P\to(\Q/\Z)^r$ that records the rational coordinates of the elements of $G$ modulo $\Z^r$. We call $(P,\chi)$ the \emph{pair} of $(G,\bar b)$. The pair is a union of finite groups, the group $G$ is recovered from it as a pullback, and, unlike $G$, the pair splits into the direct sum of its $p$-primary parts (Section~\ref{sec:pairs}). The pair does not occur in the statements of our main results.

For Theorem~B, suppose that $U=p^\omega T_p$ is not divisible and has an infinite socle; we show that $G$ has computable dimension $\omega$. If a computable copy of $G$ carries a computable homomorphism $\lambda$ on its socle that vanishes on elements of infinite height but, for every $j$, not on the elements of order $p$ of height at least $j$, then a diagonalisation in the style of \cite[Section~4]{Mel26} gives infinitely many computable copies that are pairwise not computably isomorphic. To find such a $\lambda$, we choose $a\in U\setminus pU$ of least order $p^k$. On the quotient $G/\gen a$, multiplication of a pre-image by $p^k$ is a homomorphism of this kind. We build a computable copy of $G/\gen a$ with two independent homomorphisms of this kind, use the first to put $\gen a$ back, and show, by a back-and-forth argument over the quotient, that the resulting group is isomorphic to $G$. The second homomorphism then provides $\lambda$. Section~\ref{sec:first-ulm-idea} explains this in more detail.

For Theorem~C we use a back-and-forth argument. By the isomorphism criterion (Lemma~\ref{lem:criterion}), a map $\bar a\bar b\mapsto\bar a'\bar c$ of $G$ into a copy of $G$ extends to an isomorphism if and only if the two tuples have the same relations and the same sets $L^p_\xi$ of $p$-adic coefficients producing height at least $\xi$, at every prime $p$ and every ordinal $\xi$. Finite heights can be compared with the second jump of the diagram. By Theorem~B and a diagonalisation, at every prime either $p^\omega T_p=D_p$, in which case finite heights suffice, or $D_p=0$ and $p^\omega T_p$ is finite, in which case the heights $\omega+i$ are needed. For these we need complete lists of $(p^\omega P_p)[p^k]$, and we obtain finite supersets of them that are c.e.\ in $\emptyset'$ (Lemma~\ref{lem:lists}). They come from a construction, in the style of Goncharov's Theorem on $\Delta^0_2$-isomorphic copies, of a computable copy which forces any computable isomorphism onto it to act on $M_p(G)$ in a way that can be controlled by explicit $p$-adic estimates.

For Theorem~D, the group is $G=D\oplus H$, where $D$ is a divisible $p$-group of infinite rank and $H$ is the group of rank one generated by an element $b$ and elements $g_i$, $i\in\omega$, subject to the relations $p^{\lambda_i}g_i=p^{\lambda_i-i-1}b$. The exponents $\lambda_i$ are approximable from above, and they avoid every uniformly c.e.\ family of finite sets of a prescribed size on a tail. In a computable copy, if the natural procedures for enumerating the divisible part of $G/\gen b$ and for choosing generators of the quotient by it failed infinitely often, they would produce such a family that contains the $\lambda_i$; this makes $G$ computably categorical. On the other hand, the same property shows that for any finitely many parameters there is an element of order $p$ of $D_p(G)$ such that every computable $\Sigma_2$ formula with these parameters which it satisfies is also satisfied by an element outside $D_p(G)$. By the theorem of Ash, Knight, Manasse and Slaman \cite{AKMS} and Chisholm \cite{Chi90}, this rules out relative $\Delta^0_2$-categoricity.

For Theorem~E, note that by Theorem~\ref{thm:obstruction}, the main step in the proof of Theorem~B, and Lemma~\ref{lem:S12}, which compares the computable copies $G\oplus\Zp^{\,i}$ of $G$, groups of finite computable dimension satisfy two $\Pi^0_5$ conditions which determine the transfinite part of the Ulm invariants. Under these conditions, the existence of an isomorphism that maps one rational basis to another is a $\Pi^0_4$ relation, by the extension theorem. This gives the upper bound.

For Theorem~A, let $G$ be a computable group of finite computable dimension; by Theorem~B and the analysis of Theorem~C, every prime $p$ is of one of three kinds: $T_p/D_p$ is bounded; or $T_p/D_p$ is unbounded, $D_p=0$ and $p^\omega T_p$ is finite; or $T_p/D_p$ is unbounded and $D_p=p^\omega T_p$ has infinite $p$-rank. We show that at every prime one primary component can be replaced: if the $p$-primary part of the pair of $(G,\bar b)$ is replaced by any computable isomorphic copy, the resulting computable group is computably isomorphic to $G$. A construction from \cite[Section~5]{MN}, adapted to groups of finite rank, then shows that $G$ is computably categorical: if two computable copies $G$ and $H$ were not computably isomorphic, it would produce a computable isomorphism between two auxiliary copies which agree with $G$ and with $H$, respectively, at all but finitely many primes, and finitely many replacements turn it into a computable isomorphism of $G$ onto $H$. At primes of the first two kinds, the replacement is obtained from an isomorphism of the localisations at $p$ that is computable in $\emptyset'$, by the argument of \cite[Theorem~8.1]{Mel26} and by a back-and-forth argument at finite heights, together with Goncharov's Theorem on $\Delta^0_2$-isomorphic copies. Primes of the third kind require most of the work (Sections~\ref{sec:fixed-powers}--\ref{sec:long}). There we first show that groups of finite computable dimension have strong effectiveness properties at such a prime: every subgroup $p^aT_p$ is computable, the divisible part contains a computably split copy of $\Zp^{(\omega)}$, and every element of $D_p$ lies in the image of a computable homomorphism from $\Zp$. The last statement is proved by a permitting argument below a noncomputable c.e.\ set that computes no path through a given computable tree without computable paths; such a set exists by a theorem of Jockusch and Soare \cite[Theorem~2]{JS72}. With these properties, the $p$-primary part of the pair can be replaced by a pure c.e.\ subgroup $L$ with divisible quotient without changing the computable isomorphism type (Theorem~\ref{thm:dense}), provided that $L$ has the same character values as the whole $p$-primary part on the elements of order dividing $p^k$, for every $k$, and that the intersection of $L$ with the kernel of the character contains a divisible subgroup of infinite $p$-rank. The comparison of two computable $p$-primary parts is then reduced to such replacements by a priority construction that builds a third copy together with two homomorphisms into the given ones.

\subsection{Organisation of the paper and status of the results}\label{subsec:status}
Section~\ref{sec:prelim} contains the preliminaries. Section~\ref{sec:rep} develops the algebra of groups of finite rank. Section~\ref{sec:pairs} introduces the pair of a group and describes the common pattern of our constructions of computable copies, which is the only place where pairs are needed. Theorems~B, C, D and~E are proved in Sections~\ref{sec:first-ulm}, \ref{sec:relative}, \ref{sec:sharp} and~\ref{sec:index}, respectively. Section~\ref{sec:dimension} reduces Theorem~A to a statement about a single prime of the third kind, Theorem~\ref{thm:long}, and proves everything else; Sections~\ref{sec:fixed-powers} and~\ref{sec:towers} establish the effectiveness properties at such a prime, and Section~\ref{sec:long} proves Theorem~\ref{thm:long}. Theorem~F is proved in Section~\ref{sec:nonuniv}. Sections~\ref{sec:examples} and~\ref{sec:split} contain the examples and the case of split primary components, and Section~\ref{sec:questions} lists open questions. Appendix~\ref{app:prelim} contains the proofs of some standard facts and a discussion of Goncharov's Theorem on groups of infinite rank, and Appendix~\ref{sec:lists} contains the proof of Lemma~\ref{lem:lists} and two further consequences of its construction (Lemmas~\ref{lem:deep-module} and~\ref{lem:fixed-prime}), which are used in Section~\ref{sec:dimension}.

We give complete proofs of all our results, with the following exceptions, which we quote: Goncharov's theorems on groups of infinite rank and on $\Delta^0_2$-isomorphic copies \cite{Gon80,Gon82} (for the former, the second proof in Appendix~\ref{app:infrank} uses the metatheorem of \cite{HTM}); the theorems on torsion groups \cite[Theorems~1.4 and~1.5]{MN}, together with the constructions in \cite[Sections~4 and~5]{MN}; the characterisation of relative $\Delta^0_2$-categoricity by Scott families \cite{AKMS,Chi90}; a theorem of Jockusch and Soare on $\Pi^0_1$ classes \cite[Theorem~2]{JS72}; the results from Turetsky's paper \cite{Tur} collected in Theorem~\ref{thm:tur}; the $\Pi^1_1$-completeness of the index set of computably categorical structures \cite{DKLLMT}, used only in Remark~\ref{rem:nonuniv}; the existence of computable structures of finite computable dimension greater than $1$ \cite{Gon80b}; the facts about bi-interpretability used in Proposition~\ref{prop:C3} and Corollary~\ref{cor:biconst} \cite{HTMM2,Mon,HTMM}; the Goncharov--Smith classification of \cc\ abelian $p$-groups \cite{Gon80,Smi81} and Goncharov's Theorem that a computable abelian $p$-group of finite computable dimension is \cc\ \cite[Corollary~1 to Theorem~3]{Gon80}, which are used only in Sections~\ref{sec:examples} and~\ref{sec:split}; and standard facts on abelian groups \cite{Fuchs,Kap}, such as Kulikov's Theorem on bounded pure subgroups and the injectivity of divisible groups. Section~\ref{sec:alg} uses the $p$-adic integers, but only through the elementary facts that we recall in Section~\ref{subsec:scalar}. Several arguments of \cite{Mel26} and \cite{MN} are adapted to new situations; in each case we say what is changed. Some of these adaptations are written out in more detail than the corresponding arguments in the sources, because the changes affect the verification.

\paragraph{Formal verification.} All results of this paper have been formalised, with complete proofs, in Lean~4 \cite{Lean4}, using Mathlib \cite{Mathlib}, with the exceptions listed below. The Lean files are the ancillary files of the arXiv version of this paper. They build on the formalisation \cite{LEAN} of results of \cite{Mel26}, whose Lean files they include unchanged, and their file \texttt{COVERAGE.md} gives the Lean name of each result. The proofs are checked by Lean's kernel; they contain no \texttt{sorry} and use only the three axioms that are standard in Lean and Mathlib (propositional extensionality, the axiom of choice and the soundness of quotients). As in Section~\ref{sec:prelim}, computable copies have domain $\omega$, so the formal statements concern infinite groups; for finite groups, Theorems~A--C are immediate. The formal proofs follow the proofs in this paper, with some local changes. \par\emph{Not formalised:} Proposition~\ref{prop:C3} and Corollary~\ref{cor:biconst}, which concern bi-interpretability; Appendix~\ref{app:infrank}, which discusses the proofs of Goncharov's Theorem~\ref{thm:infrank} (we treat this theorem as a published result, like the other quoted results below); Lemma~\ref{lem:no-increasing}; the remarks other than Remark~\ref{rem:split}; and some parts of lemmas that the formal proofs do not need. Some lemmas are formalised in a modified form, for instance only in the special case in which they are used. The file \texttt{COVERAGE.md} lists these parts and modifications. \par\emph{Assumed:} the quoted results that the proofs use are not proved in Lean; they enter the formal theorems as explicit hypotheses, in the form in which this paper states them. They are Goncharov's Theorems~\ref{thm:infrank} and~\ref{thm:delta2}; \cite[Theorem~1.5]{MN}; the hardness half of \cite[Theorem~1.4]{MN}, together with the properties of its construction used in Section~\ref{sec:index-proof}: the groups $M^e$ are torsion groups with domain $\omega$, given uniformly in $e$, and all their primary components are finite; the theorem of Jockusch and Soare \cite[Theorem~2]{JS72}; the fact that a computable structure that is relatively $\Delta^0_2$-categorical has a c.e.\ Scott family of computable $\Sigma_2$ formulas with finitely many parameters \cite{AKMS,Chi90}; Theorem~\ref{thm:tur}(a),(b), in the form that some computably categorical structure is not relatively $\Delta^0_\alpha$-categorical for any computable ordinal $\alpha$; the existence of computable structures of finite computable dimension greater than $1$ \cite{Gon80b}; and the consequence of the Goncharov--Smith classification \cite{Gon80,Smi81} that the reduced part of a computable, computably categorical abelian $p$-group is bounded.

\section{Preliminaries}\label{sec:prelim}

\subsection{Conventions}\label{subsec:conv}
We assume that the reader is familiar with the basic notions of abelian group theory; the standard references are Fuchs \cite{Fuchs} and Kaplansky \cite{Kap}. However, the algebra that we need goes somewhat beyond what is commonly used in computable structure theory, so we review the relevant notions in some detail. All of these facts and notions can be found in \cite{Fuchs,Kap}.

\paragraph{Notation and basic notions.} All groups in this paper are countable, additive and abelian. Let $G$ be a group. For a fixed integer $n>0$, we write $G[n]=\{x:nx=0\}$, where $nx$ is the $n^{th}$ ``additive exponent'' of $x$. Fix a prime $p$.
\begin{itemize}[leftmargin=1.6em,itemsep=2pt]
\item \emph{Rings and standard groups.} $\Z_n$ is the cyclic group of order $n$; we also regard it as the ring of residues modulo $n$. The field with $p$ elements is denoted by $\Fp$. Of course, $\Fp$ is the ring $\Z_p$, and we identify the two; we write $\Fp$ when we use it as a field of scalars, for instance when we view a socle as a vector space (see below). The ring of $p$-adic integers is denoted by $\J_p$ (Section~\ref{subsec:scalar}); it should not be confused with the cyclic group $\Z_p$. We write $\Z[1/p]$ for the ring of rationals whose denominator is a power of $p$, and $\Z_{(p)}$ for the ring of rationals whose denominator is coprime to $p$, that is, for the localisation of $\Z$ at $p$. The \emph{Pr\"ufer} (or \emph{quasi-cyclic}) \emph{$p$-group} $\Zp=\Z[1/p]/\Z$ is generated by the elements $x_n=p^{-n}+\Z$, $n\ge1$, which satisfy $px_1=0$ and $px_{n+1}=x_n$. It is the union of the chain of cyclic groups $\gen{x_n}\cong\Z_{p^n}$, and $\Q/\Z=\bigoplus_p\Zp$.
\item \emph{Torsion.} An element is \emph{torsion} if its order is finite. Torsion elements form a subgroup of a group $G$; we write $T(G)$ for the torsion subgroup of $G$. A \emph{$p$-group} is a group in which the order of every element is a power of $p$. The $p$-primary component $T_p(G)$ consists of all elements of $G$ whose order is a power of $p$; it is the maximal $p$-subgroup of $G$. Every torsion group splits into the direct sum of its primary components, so $T(G)=\bigoplus_pT_p(G)$. For a torsion element $x$ we write $x_p$ for its component in $T_p(G)$; note that $x_p$ is an integer multiple of $x$. The \emph{socle} of a $p$-group $T$ is the subgroup $T[p]$. It can be viewed as a vector space over $\Fp$, and every non-zero subgroup of $T$ intersects it non-trivially. A group $G$ is \emph{bounded} if $nG=0$ for some $n\ge1$.
\item \emph{Independence.} A tuple $\bar b$ is (linearly, or Pr\"ufer) \emph{independent} if $\sum_in_ib_i=0$ with $n_i\in\Z$ implies that $n_i=0$ for all $i$. A maximal independent set is called a \emph{rational basis} of $G$; it is also called a \emph{Pr\"ufer basis}. All rational bases of $G$ have the same cardinality, the (torsion-free) \emph{rank} of $G$. Given a rational basis, every element of $G$ has well-defined rational coordinates (Section~\ref{subsec:coord}). We will often be dealing with the special case when the rank of the group is finite. Note that if a tuple $\bar b=(b_1,\dots,b_r)$ is a (finite) rational basis of $G$ then $G/\gen{\bar b}$ is a torsion group. In this case $r$ is the rank of $G$, and $F=\gen{\bar b}\cong\Z^r$, the free abelian group of rank $r$.
\item \emph{Divisible and reduced groups.} A group $G$ is \emph{divisible} if $nG=G$ for all $n\ge1$. The basic examples are $\Q$ and $\Zp$; in fact, every divisible group splits into a direct sum of copies of $\Q$ and of Pr\"ufer groups. A $p$-group $T$ is divisible as soon as $pT=T$. A divisible subgroup always detaches as a direct summand. A group is \emph{reduced} if it has no divisible subgroups other than $0$; for example, $\Z$, all finite groups, and all direct sums of cyclic groups are reduced. Every $p$-group $T$ has a largest divisible subgroup $D$, and $T=D\oplus R$ for some reduced $R\cong T/D$. Here $D$ is a direct sum of copies of $\Zp$. While $D$ is uniquely defined as a subset of $T$, the complement $R$ is unique only up to isomorphism. We write $D_p=D_p(G)$ for the largest divisible subgroup of $T_p = T_p(G)$. The factor-group $T_p/D_p$ is called the \emph{reduced primary part} of $G$ at $p$.
\item \emph{Purity.} A subgroup $A\le G$ is \emph{pure} (or \emph{serving}) if $A\cap nG=nA$ for all $n\ge1$; that is, if an element of $A$ is divisible by $n$ in $G$, then it is divisible by $n$ already in $A$. Direct summands are pure, $T(G)$ is pure in $G$, and a pure subgroup of a pure subgroup is pure. For a subgroup of a $p$-group, and for a submodule of a module over $\Z_{(p)}$ or over $\J_p$, it is sufficient to consider $n=p^k$.
\end{itemize}

\paragraph{Heights and Ulm invariants.} Fix a prime $p$. In a $p$-group, an important property of an element is its $p$-height $h(x) = h_{p}(x)$. For a finite $n$, $h(x)\ge n$ says that $p^n$ divides $x$, and $h(x)\ge\omega$ says that every power of $p$ divides $x$.

We shall need the transfinite version of this notion (and indeed, we shall further extend it to arbitrary groups and, later, to $\J_p$-modules). We need the transfinite levels because an element of height $\ge\omega$ does not have to be $p$ times an element of height $\ge\omega$. For example, in the $p$-group
\[\gen{x,y_1,y_2,\dots\mid px=0,\ p^iy_i=x\ (i\ge1)}\] the element $x$ is divisible by every $p^i$, but the group is reduced
and $h(x)=\omega$. The transfinite version is defined similarly to how one defines transfinite rank for nodes in a tree. We give details below. Note also that the definitions below do not actually require the group to be a $p$-group, and in fact, they also work for $\J_p$-modules.

For a group (or a $\J_p$-module) $G$ put $p^0G=G$, $p^{\xi+1}G=p(p^\xi G)$, $p^\lambda G=\bigcap_{\xi<\lambda}p^\xi G$ for limit $\lambda$, and $p^\infty G=\bigcap_\xi p^\xi G$. The (transfinite) \emph{height} $h(x)=h^G_p(x)$ is the ordinal $\xi$ with $x\in p^\xi G\setminus p^{\xi+1}G$; if there is no such $\xi$, that is, if $x\in p^\infty G$, then we set $h(x)=\infty$. We agree that $\infty>\xi$ for every ordinal $\xi$. Clearly, $h(x+y)\ge\min(h(x),h(y))$, with equality if $h(x)\ne h(y)$, and $h(px)>h(x)$ unless $h(x)=\infty$. We shall freely use that $p^{\alpha+\xi}G=p^\xi(p^\alpha G)$. For a $p$-group $T$, define
\[
u_\xi(T)=\dim_{\Fp}\,(p^\xi T)[p]\big/(p^{\xi+1}T)[p]\quad(\xi\text{ an ordinal}),\qquad u_\infty(T)=\dim_{\Fp}(p^\infty T)[p].
\]
The cardinals $u_\xi(T)$ are the \emph{Ulm invariants} of $T$, and $u_\infty(T)$ is the rank of its divisible part; all of them are at most $\aleph_0$. A reduced $p$-group $R$ has \emph{length} $\le\beta$ if $p^\beta R=0$. Thus, ``$T_p/D_p$ has length $\le\beta$'' means that $p^\beta T_p=D_p$. Note that the subgroup $p^\infty G$ is the largest $p$-divisible subgroup of $G$. So for a $p$-group $T$ it is the maximal divisible subgroup, and $T$ is reduced iff $p^\infty T=0$. The \emph{$p$-rank} of a divisible $p$-group $D$ is $\dim_{\Fp}D[p]=u_\infty(D)$, the number of copies of $\Zp$ in $D$; so $D$ has finite $p$-rank iff it is a finite direct sum of copies of $\Zp$.

Ulm's Theorem says that a countable reduced $p$-group is determined, up to isomorphism, by its Ulm invariants (see below). We will not use Ulm's Theorem itself, but Section~\ref{sec:alg} follows the pattern of its proof; thus, we shall need the following definitions.

The Ulm invariant $u_\xi(T)$ of a (countable) $p$-group $T$ is the largest number of elements of the socle of height $\xi$ that are linearly independent (over $\Fp$) modulo the elements of the socle of height greater than $\xi$. In the classical terminology, the subgroups $p^{\omega\cdot\alpha}T$ are obtained by iterating the operation ``take the subgroup $p^\omega T$ of all elements of height at least $\omega$'' $\alpha$ times (with intersections at limit stages), and the factor-groups $p^{\omega\cdot\alpha}T/p^{\omega\cdot\alpha+\omega}T$ are the \emph{Ulm factors} of $T$. Since $T$ is countable, each Ulm factor is a direct sum of cyclic groups, by Pr\"ufer's Theorem (a countable $p$-group without non-zero elements of infinite height is a direct sum of cyclic groups; see \cite{Fuchs,Kap}), and $u_{\omega\cdot\alpha+n}(T)$ is the number of cyclic summands of order $p^{n+1}$ in the $\alpha$-th Ulm factor. In particular, if $T$ is a direct sum of cyclic $p$-groups, then $u_n(T)$ is the number of summands of order $p^{n+1}$, and $u_\xi(T)=0$ for $\xi\ge\omega$.

\paragraph{The first Ulm subgroup.} The following notation is used throughout the paper. For a prime $p$ and a group $G$ put
\[
U_p(G)=p^\omega T_p(G),\qquad V_j(G)=(p^jT_p(G))[p]\quad(j<\omega).
\]
Thus $U_p(G)$ is the first Ulm subgroup of $T_p(G)$. We say that an element of $T_p(G)$ is \emph{deep} if it lies in $U_p(G)$, that is, if its height is at least $\omega$. Since $D_p\subseteq U_p(G)$, we have $U_p(G)=D_p\oplus p^\omega R$ when $T_p=D_p\oplus R$, and therefore
\begin{equation}\label{eq:first-ulm}
p^\omega(T_p/D_p)\cong U_p(G)/D_p\cong p^\omega R.
\end{equation}
In particular, $T_p/D_p$ has length at most $\omega+n$ if and only if $p^{\omega+n}T_p=D_p$.

We will also need the following standard facts.

\begin{lemma}\label{lem:std}
Let $G$ be an abelian group and $p$ a prime.
\begin{enumerate}[label=\textup{(\alph*)}]
\item\label{std:iso} $p^\xi G\cap T_p=p^\xi T_p$ for every $\xi$; so heights of elements of $T_p$ are the same in $T_p$ and in $G$.
\item\label{std:fq} If $A\le G$ is finite, then $p^\xi(G/A)=(p^\xi G+A)/A$ for every $\xi$ (including $\xi=\infty$). In particular, if $G$ is a reduced $p$-group, so is $G/A$.
\item\label{std:socle} A reduced $p$-group with finite socle is finite. A $p$-group with finite socle is the direct sum of a divisible group and a finite group.
\item\label{std:kulikov} \textup{(This is usually attributed to Kulikov.)} A bounded pure subgroup is a direct summand; the same holds for bounded pure submodules of modules over a principal ideal domain \cite[Thm.~27.5]{Fuchs}, \cite[Thm.~7]{Kap}. A bounded countable $p$-group is a direct sum of cyclic groups and is determined up to isomorphism by its Ulm invariants.
\end{enumerate}
\end{lemma}

\noindent Parts (a)--(c) are proved in Appendix~\ref{app:std}; part (d) is quoted. Regarding (d), recall that a bounded countable $p$-group splits into a direct sum of cyclic groups of orders $p^k$, $k\ge1$, and that its Ulm invariant $u_{k-1}$ is equal to the number of summands of order $p^k$. Thus, the last statement of (d) says that such a group is determined by the number of its cyclic summands of each order.

We also note the following consequence of (a) and (b). Let $A\le T_p(G)$ be finite and let $q\colon G\to G/A$ be the quotient map. Then $T_p(G/A)=T_p(G)/A$, because a pre-image of a $p$-torsion element is $p$-torsion, and therefore
\begin{equation}\label{eq:quotient-heights}
p^\xi T_p(G/A)=q\bigl(p^\xi T_p(G)\bigr)\quad\text{for every }\xi.
\end{equation}

\subsection{Computable structures and relative categoricity}\label{subsec:bf}
We strongly suspect that the reader is a recursion theorist, and thus we shall keep this subsection very brief indeed. All notions in this subsection are standard and can be found in \cite{AK}; see also the recent monographs~\cite{DM25,Mon21,Mon26}.

A \emph{computable structure} is one in which the domain is a computable set and the operations and relations are (uniformly) computable. In particular, a group is \emph{computable} if its domain is a computable set of natural numbers and its operation is computable; for an infinite group we may assume that the domain is $\omega$.

Two computable structures may be isomorphic, but not computably so. That is, even if we restrict an isomorphism class of some structure $\mathcal{A}$ to its computable members -- the \emph{computable copies} of $\mathcal{A}$ -- it may still be composed of more than one \emph{computable} isomorphism class. A computable structure $\mathcal A$ is \emph{computably categorical} (\cc) if any two computable copies of $\mathcal A$ are computably isomorphic; that is, the pathology described above does not occur. More generally, the \emph{computable dimension} of $\mathcal A$ is the number of its computable copies, up to computable isomorphism. Famously, structures having non-trivial computable dimension $1<n<\omega$ exist \cite{Gon80b}, and indeed, already among 2-step nilpotent groups \cite{GMR}. Examples of computably categorical structures include all computably presented finitely generated structures, but beyond finitely generated structures, computable categoricity appears to be a rather rare property. Indeed, it may be the case that being computably categorical becomes more of a pathology in general.

This motivates the following definition. We say that $\mathcal A$ is \emph{relatively $\Delta^0_\alpha$-categorical} if for every copy $\mathcal B$ of $\mathcal A$ (with domain $\omega$) there is an isomorphism $\mathcal A\to\mathcal B$ which is $\Delta^0_\alpha$ relative to the atomic diagram $D(\mathcal B)$ of $\mathcal B$. Finally, $\mathcal A$ is \emph{relatively hyperarithmetically categorical} if it is relatively $\Delta^0_\alpha$-categorical for some computable ordinal $\alpha$. As usual, $X^{(\alpha)}$ denotes the $\alpha$-th jump of a set $X$.

The definition can be traced back to Ash \cite{Ash86,Ash87}, who studied stability and categoricity of computable structures at the levels of the hyperarithmetical hierarchy. The relativised notion defined above was characterised syntactically, in terms of Scott families, by Ash, Knight, Manasse and Slaman \cite{AKMS} and, independently, by Chisholm \cite{Chi90}. Since then, $\Delta^0_\alpha$-categoricity and its relative version have been studied very extensively in many classes of structures: for instance, in abelian groups \cite{Bar95,CCHM09,DM13,DM14}, Boolean algebras and linear orders \cite{McC03}, equivalence structures \cite{CCHM06}, trees \cite{LMMS}, and algebraic fields \cite{Mil09,HKMS}. We refer the reader to \cite{AK,DM25,Mon21,Mon26} for a detailed exposition.

\

Computable structure theory has accumulated a lot of machinery specific to the field, but we shall need rather little of it. Our constructions are finite injury priority arguments (one of them, in Section~\ref{sec:towers}, uses permitting below a c.e.\ set), and the isomorphisms in Theorem~C are built by an ordinary effective back-and-forth construction. For computability theory we follow Soare \cite{Soa16}. As usual, $\varphi_e$ denotes the $e$-th partial computable function, and we write $\emptyset'$ for the halting set. If $G$ is a computable group and $A\le G$ is a finite subgroup, then $G/A$ is a computable group: we represent each coset by its least element.

For the hyperarithmetical hierarchy we use the conventions of \cite{AK}: for finite $k\ge1$, a set is $\Sigma^0_k(X)$ if it is c.e.\ in $X^{(k-1)}$. Infinite levels occur in this paper only in the discussion of earlier results and in Section~\ref{sec:nonuniv}, where the exact indexing does not matter.

\subsection{Two theorems of Goncharov}\label{subsec:infrank}
We shall use two theorems of Goncharov. The first allows us to restrict attention to groups of finite rank.

\begin{theorem}[Goncharov {\cite[Section~1: Proposition and Theorem~1]{Gon80}}]\label{thm:infrank}
Let $G$ be a computable abelian group of infinite rank, torsion-free or not. Then $G$ has infinitely many computable copies up to computable isomorphism, that is, computable dimension $\omega$. The same is true of $(G,\bar c)$ for every finite tuple $\bar c$ of $G$. In particular, a computably categorical abelian group has finite rank.
\end{theorem}

\noindent For completeness, in Appendix~\ref{app:infrank} we explain how the theorem follows from \cite{Gon80}. Since the original paper of Goncharov is a bit old-fashioned and not particularly easy to follow, we also give there a proof that uses the metatheorem of Harrison-Trainor, Melnikov and Montalb\'an \cite{HTM}. As a by-product, we obtain a copy with a computable basis and a copy without one (Proposition~\ref{prop:malcev}).

The second theorem is the standard tool for showing that the computable dimension of a structure is infinite.

\begin{theorem}[Goncharov {\cite[Section~1]{Gon80}, \cite{Gon82}}; see also \cite{EG00}]\label{thm:delta2}
If a computable structure has two computable copies that are $\Delta^0_2$-isomorphic but not computably isomorphic, then it has computable dimension $\omega$.
\end{theorem}

\section{Representing finite rank mixed groups}\label{sec:rep}
In this section we develop the algebraic tools used in the proofs. Throughout, the groups have finite rank, and we work with a named rational basis.

\subsection{Rational coordinates, localisation and gluing}\label{subsec:coord}
Unfortunately, an abelian group does not necessarily split into the direct sum of its torsion subgroup and a torsion-free group. A \emph{mixed group} of finite rank is an extension of a torsion group by a subgroup of $\Q^r$, and in general this extension does not split. This is rather inconvenient for computable constructions. For instance, a finitely generated subgroup that contains an element of infinite order is infinite, so $G$ is not a union of finite groups, and we cannot build $G$ by finite extensions as one does for $p$-groups. On the other hand, we cannot exploit the relatively well-developed machinery of computable torsion-free groups either, since much of it rests on the assumption that every finitely generated subgroup is free abelian, or that a construction is performed inside a copy of a fixed $\mathbb{Q}$-vector space of suitable dimension. Luckily, the case of infinite rank mixed groups (whether they split or not) can be disposed of at a relatively low cost, so we will need to worry only about the \emph{finite rank} mixed groups. For such groups, clever techniques have been accumulated over the years, and we shall exploit them very heavily in this paper; credit will be given where it is due.

\

The idea is to name a (finite) rational basis $\bar{b}$ of $G$ and to consider the free abelian group $F = \langle \bar{b} \rangle \le G$. Since $\bar{b}$ is maximal independent, the factor-group $G/F$ is a torsion group, and every element of $G$ has well-defined rational coordinates with respect to $\bar b$. A torsion group splits into its primary components, and this allows us to study $G$ one prime at a time, by passing to its localisations. An isomorphism of $G$ can then be assembled from isomorphisms of the localisations, as long as all of them respect the named basis (Lemma~\ref{lem:locglob}).

\paragraph{Coordinates.} Let $G$ have finite rank $r$, fix a rational basis $\bar b = ( b_1, \ldots, b_r )$ of $G$, and let $F=\gen{\bar b}$. For every $g\in G$ there are $n\ge1$ and $m\in\Z^r$ such that $ng=m\cdot\bar b$, where $m\cdot\bar b=\sum_im_ib_i$; put $q(g)=m/n\in\Q^r$. (Note that this includes the case when the element is torsion: simply put $m$ equal to $\bar{0}$ and $n$ to the order of the element.) It is easy to see that $q\colon G\to\Q^r$ is a well-defined homomorphism with kernel $T(G)$, and that $q(b_i)=e_i$. We call $q$ the \emph{coordinate map} of $(G,\bar b)$. Note that $F\cap T(G)=0$, and that $g\in F$ iff $q(g)\in\Z^r$ and $g=q(g)\cdot\bar b$. If $G$ is computable in $X$, then $q$ is $X$-computable and $F$ is decidable in $X$: given $g$, we search for $n\ge1$ and $m$ with $ng=m\cdot\bar b$; such $n$ and $m$ exist and will eventually be found. Consequently, $T(G)=\ker q$ is an $X$-computable subset of $G$, and so is each $T_p(G)$, because the order of a torsion element can be computed.
\paragraph{Localisation.} We will also need the localisation of $G$ at a prime $p$. Recall that $\Z_{(p)}$ denotes the subgroup of $\mathbb{Q}$ that contains exactly the fractions whose denominators are coprime to $p$. An abelian group $G$ is a $\Z_{(p)}$-module precisely when it is uniquely divisible by every integer coprime to $p$, and thus, $r \cdot g$ is well-defined for every $g \in G$ and $r \in \Z_{(p)}$. For example, every $p$-group is a $\Z_{(p)}$-module, and so is $\Q^r$. It is well known that every abelian group is contained in its divisible hull. Following the general pattern in commutative algebra, we can generalise this construction as follows.

The \emph{localisation} $G_{(p)}$ of $G$ at $p$ is the group of fractions $x/s$, where $x\in G$ and $s$ is an integer coprime to $p$. Two fractions $x/s$ and $x'/s'$ are equal iff $t(s'x-sx')=0$ for some integer $t$ coprime to $p$, and fractions are added in the usual way. (The reader familiar with tensor products will recognise $\Z_{(p)}\otimes G$. If the reader is not familiar with this concept, they may treat $\otimes$ as a fancy way of denoting the most general `formal' scalar multiplication that obeys the usual properties expected from scalar multiplication, and only those.) The localisation is a $\Z_{(p)}$-module, and it comes with the homomorphism $x\mapsto x/1$ from $G$. We will use only the following two properties.
\begin{enumerate}[label=\textup{(L\arabic*)}]
\item\label{L:gen} Every element of $G_{(p)}$ is of the form $s^{-1}(x/1)$ for some $x\in G$ and some $s$ coprime to $p$.
\item\label{L:ker} $x/1=0$ iff $x$ is a torsion element whose order is coprime to $p$.
\end{enumerate}
In other words, localising at $p$ makes the integers coprime to $p$ invertible and kills exactly the torsion at the other primes.\footnote{The torsion at the other primes has to vanish once the integers coprime to $p$ are invertible: if $sx=0$ with $s$ coprime to $p$, then $x/1=s^{-1}(sx/1)=0$.} For example, $(\Z\oplus\Z_3\oplus\Z_{25})_{(5)}\cong\Z_{(5)}\oplus\Z_{25}$.

Note that the two properties determine the localisation. Indeed, suppose $N$ is a $\Z_{(p)}$-module and $\mu\colon G\to N$ is a homomorphism such that every element of $N$ is of the form $s^{-1}\mu(x)$, and $\ker\mu$ is the set of torsion elements of order coprime to $p$. Then $x/s\mapsto s^{-1}\mu(x)$ is an isomorphism of $G_{(p)}$ onto $N$. It is additive; it is well-defined and injective because each of $x/s=x'/s'$ and $s^{-1}\mu(x)={s'}^{-1}\mu(x')$ means that $s'x-sx'$ is a torsion element of order coprime to $p$; and it is onto by our assumption.

\begin{lemma}\label{lem:locglob}
Let $(G,\bar b)$ and $(G',\bar b')$ be groups of rank $r$ with rational bases. Suppose that for every prime $p$ there is an isomorphism $g_p\colon G_{(p)}\to G'_{(p)}$ of the localisations with $g_p(\bar b)=\bar b'$. Then there is a unique isomorphism $g\colon G\to G'$ with $g(x)/1=g_p(x/1)$ for all $x\in G$ and all $p$; in particular $g(\bar b)=\bar b'$.
\end{lemma}
\begin{proof}
Each $g_p$ commutes with division by integers coprime to $p$; that is, it is $\Z_{(p)}$-linear. We say that an element $y\in G'$ \emph{matches} $x\in G$ if $y/1=g_p(x/1)$ for every prime $p$. We make three observations.

First, every $x\in G$ has at most one match. Indeed, if $y$ and $y_1$ match $x$, then $(y-y_1)/1=0$ in every localisation of $G'$. By \ref{L:ker}, $y-y_1$ is a torsion element whose order is coprime to every prime, and so $y=y_1$.

Second, if $y$ matches $x$ and $y_1$ matches $x_1$, then $y\pm y_1$ matches $x\pm x_1$; and $b'_i$ matches $b_i$.

Third, every $x\in G$ has a match. Choose $n\ge1$ and $m\in\Z^r$ with $nx=m\cdot\bar b$. If $n=1$, then $m\cdot\bar b'$ matches $x$ by the second observation. Otherwise, let $n=p_1^{e_1}\cdots p_k^{e_k}$ be the prime factorisation of $n$, and let $n_i=n/p_i^{e_i}$. The integers $n_1,\dots,n_k$ have no common prime divisor, so there are integers $c_i$ with $\sum_ic_in_i=1$. Then $x=\sum_ic_in_ix$ and $p_i^{e_i}(c_in_ix)=c_i\,m\cdot\bar b$. By the second observation, it is therefore sufficient to consider the case when $n=p^e$ is a power of a prime $p$; that is, $p^ex=m\cdot\bar b$.

By \ref{L:gen}, $g_p(x/1)=s^{-1}(y_0/1)$ for some $y_0\in G'$ and some integer $s$ coprime to $p$. Then
\[
p^ey_0/1=s\,g_p(p^ex/1)=s\,g_p(m\cdot\bar b/1)=(s\,m\cdot\bar b')/1 .
\]
By \ref{L:ker}, $p^ey_0-s\,m\cdot\bar b'$ is a torsion element of some order $d$ coprime to $p$. Replacing $y_0$ and $s$ by $dy_0$ and $ds$, we may assume that $p^ey_0=s\,m\cdot\bar b'$ holds in $G'$. Choose integers $i,j$ with $is+jp^e=1$, and let
\[
y=iy_0+j\,m\cdot\bar b' .
\]
Then $p^ey=(is+jp^e)\,m\cdot\bar b'=m\cdot\bar b'$ and $sy=isy_0+jp^ey_0=y_0$. We claim that $y$ matches $x$. At the prime $p$ we have $y/1=s^{-1}(y_0/1)=g_p(x/1)$. At a prime $\ell\ne p$ we have $p^e(y/1)=m\cdot\bar b'/1=g_\ell(m\cdot\bar b/1)=p^e\,g_\ell(x/1)$. Since $p^e$ is invertible in $\Z_{(\ell)}$, we conclude that $y/1=g_\ell(x/1)$.

Now let $g(x)$ be the match of $x$. By the three observations, $g\colon G\to G'$ is a well-defined homomorphism with $g(\bar b)=\bar b'$, and it is the only map with $g(x)/1=g_p(x/1)$ for all $x$ and all $p$. The same argument, applied to the isomorphisms $g_p^{-1}$, gives a homomorphism $g'\colon G'\to G$ with $g'(y)/1=g_p^{-1}(y/1)$. Then $g'(g(x))/1=g_p^{-1}(g_p(x/1))=x/1$ for all $p$, and therefore $g'(g(x))=x$ by \ref{L:ker}; similarly, $g(g'(y))=y$. Thus, $g$ is an isomorphism.
\end{proof}

\noindent Note that, apart from the hypotheses on the bases and on the maps $g_p$, the proof uses nothing but \ref{L:gen}, \ref{L:ker} and B\'ezout's identity. It will be applied after isomorphisms of the localisations have been obtained, one prime at a time, from the $p$-adic algebra of Section~\ref{sec:alg}.

\subsection{More algebra: modules of finite rank over the \texorpdfstring{$p$}{p}-adic integers}\label{sec:alg}

The classification theory of mixed groups of finite rank is much smoother over a complete discrete valuation ring. The reason is that over such a ring finitely generated submodules are \emph{nice}: every coset has an element of maximal height (Rotman--Yen \cite{RY}; compare \cite{Rot,Meg}). Let us explain why this matters.

Recall that Ulm's Theorem for countable $p$-groups is proved by a back-and-forth argument in which a height-preserving isomorphism between finite subgroups is extended one element at a time. To adjoin $x$ to the domain $S$, one first replaces $x$ by an element of the coset $x+S$ of \emph{maximal} height; such an element exists because the coset is finite. For a mixed group of finite rank the partial maps must be defined on a rational basis. So their domains are infinite, and then a coset may contain elements of larger and larger height but no element of maximal height. The example below shows that this does happen. It also shows that the element of maximal height is missing only because its coordinates would have to be $p$-adic numbers that are not rational.

The idea is therefore to enlarge $G$ to a module $M$ over the ring $\J_p$ of $p$-adic integers, in which the basis elements can be multiplied by $p$-adic integers. In $M$ the elements of a coset $x+S$ are parametrised by a compact set of coefficient vectors, and compactness does for us what finiteness does for $p$-groups (Lemma~\ref{lem:nice}). We prove an extension theorem for such modules (Theorem~\ref{thm:ext}), and then we descend back to $G$. The descent is possible because an isomorphism of the enlarged modules that respects the named bases maps elements with rational coordinates to elements with rational coordinates, and these elements form the localisation of $G$ at $p$ (Lemma~\ref{lem:scalar}(d)).

We emphasise that the module $M$ is uncountable (unless $G$ has rank $0$), and that we never use an effective presentation of the whole of it. The first application of $M$ is the isomorphism criterion of Lemma~\ref{lem:criterion}. Throughout this subsection $p$ is a fixed prime.

\subsubsection{Scalar extension}\label{subsec:scalar}

\paragraph{The $p$-adic integers.} We recall what we need about the ring $\J_p$. All the facts listed below are standard; for details and proofs we refer the reader to \cite[Chapter~II, \S1]{Serre} or \cite[Chapter~1]{Robert}, where this ring is denoted by $\mathbf{Z}_p$. A $p$-adic integer is a formal series $c=\sum_{i\ge0}c_ip^i$ with digits $0\le c_i<p$ or, equivalently, a sequence of residues $c\bmod p^n\in\Z_{p^n}$, $n\ge1$, each of which reduces to the previous one. Addition and multiplication are defined residue by residue. This makes $\J_p$ a commutative ring without zero divisors that contains $\Z$; its field of fractions is $\Q_p=\J_p[1/p]$ (the $p$-adics ``proper''). We will use the following facts.
\begin{enumerate}[label=\textup{(J\arabic*)}]
\item\label{O:units} An element $c$ of $\J_p$ is a unit iff $c\not\equiv0\pmod p$; indeed, its inverses modulo $p^n$ exist and are compatible. Hence every non-zero $c\in \J_p$ is $p^k$ times a unit for a unique $k$, the only ideals of $\J_p$ are $0$ and the $p^k\J_p$, and $\J_p$ is a principal ideal domain. In particular, the integers coprime to $p$ are units of $\J_p$, so $\Z\subseteq\Z_{(p)}\subseteq\J_p$, and\footnote{To see that $\Q\cap\J_p=\Z_{(p)}$, write $a/b$ in lowest terms. If $p\nmid b$, then $b$ is a unit in $\J_p$. Conversely, if $c=a/b\in\J_p$ and $p\mid b$, reducing $bc=a$ modulo $p$ gives $p\mid a$, a contradiction.}
\[
\Q\cap\J_p=\Z_{(p)},\qquad\Z[1/p]\cap\J_p=\Z,\qquad\Q_p=\Z[1/p]+\J_p .
\]
\item\label{O:compact} $\J_p^m$ is compact in the topology in which two vectors are close if they agree modulo a high power of $p$. A computability theorist will recognise the following picture. The ring $\J_p$ is the inverse limit of the rings $\Z_{p^k}$, $k\ge1$, and it can be visualised as the set of infinite paths through the complete $p$-branching tree whose $k$-th level is $\Z_{p^k}$; the immediate predecessor of a residue modulo $p^{k+1}$ is its reduction modulo $p^k$. The topology is the usual topology on the set of paths, so $\J_p$ is homeomorphic to Cantor space. Thus, a decreasing family of non-empty closed subsets of $\J_p^m$ has a non-empty intersection. (For a sequence of closed sets this is K\"onig's Lemma applied to the finitely branching tree of residue vectors modulo $p^n$.) All $\J_p$-linear maps $\J_p^k\to \J_p^m$ are continuous.
\item\label{O:noeth} Since $\J_p$ is a principal ideal domain, it is Noetherian. More precisely, exactly as for subgroups of $\Z^m$, every submodule of $\J_p^m$ is generated by at most $m$ elements; see, e.g., \cite[Chapter~III, \S7]{Lang}. (The proof is by induction on $m$: the projection of the submodule to the last coordinate is an ideal of $\J_p$, so it is generated by one element, and the kernel of this projection is a submodule of $\J_p^{m-1}$.) Consequently, every submodule of a finitely generated $\J_p$-module is finitely generated, and every submodule of $\J_p^m$ is closed, being the continuous image of the compact space $\J_p^k$ for some $k$.
\item\label{O:pgroups} Every $p$-group $A$ is a $\J_p$-module in exactly one way: if $p^kx=0$ and $n$ is an integer with $n\equiv c\pmod{p^k}$, then $cx=nx$. (Only the first $k$ digits of $c$ matter.) Homomorphisms between $p$-groups are $\J_p$-linear, and subgroups are submodules. Conversely, the torsion elements of a $\J_p$-module $M$, that is, the elements annihilated by a non-zero element of $\J_p$, are annihilated by a power of $p$. They form a submodule $T(M)$, which is a $p$-group.
\end{enumerate}
So multiplying torsion elements by $p$-adic integers gives nothing new. What the enlargement adds are new multiples of elements of infinite order; we will see in the example below why they are needed. Note the different roles of the two steps $\Z\subseteq\Z_{(p)}\subseteq\J_p$. Localisation, i.e., the passage from $\Z$ to $\Z_{(p)}$, makes the integers coprime to $p$ invertible and discards the torsion at the other primes. It is forced on us, since these integers are units of $\J_p$. Indeed, if $s$ is an integer coprime to $p$ and $a$ is an element of a $\J_p$-module, then $a=s^{-1}(sa)$; so multiplication by $s$ is a bijection, and $sa=0$ implies $a=0$. Completion, i.e., the passage from $\Z_{(p)}$ to $\J_p$, supplies the limits that are missing in the following example.

\paragraph{An example illustrating the role of $\J_p$.} Let $\alpha=\sum_{i\ge0}\alpha_ip^i$, with digits $0\le\alpha_i<p$, be a $p$-adic integer that is not a rational number, and let $a_n=\sum_{i<n}\alpha_ip^i$ be its truncations. Thus $a_n\in\Z$ and $a_{n+1}=a_n+\alpha_np^n$. Let $G$ be the subgroup of $\Q^2$ generated by $b_1=(1,0)$, $b_2=(0,1)$ and the elements
\[
x_n=p^{-n}(b_1+a_nb_2)\qquad(n\ge1).
\]
Then $px_{n+1}=x_n+\alpha_nb_2$. It follows that $G$ is the union of the chain of free groups $\gen{x_n,b_2}$, $n\ge1$, and that $\bar b=(b_1,b_2)$ is a rational basis of $G$. A calculation in $\gen{x_n,b_2}$ for $n\ge N$ shows that, for integers $u,k$,
\[
ub_1+kb_2\in p^NG\iff k\equiv ua_n\pmod{p^N}\iff k\equiv u\alpha\pmod{p^N}.
\]
Since $\alpha$ is irrational, $k-u\alpha\ne0$ unless $u=k=0$. Thus, every non-zero element of $F=\gen{\bar b}$ has finite $p$-height. The same is then true of every non-zero element $g$ of $G$, because some multiple $p^ng$ lies in $F$ and $h(p^ng)\ge h(g)$.

Now consider the coset $b_1+\gen{b_2}$. Its elements $b_1+a_nb_2=p^nx_n$ have height at least $n$. So the heights that occur in this coset are unbounded, and they are all finite: the coset has no element of maximal height. The same is true in the localisation $G_{(p)}$, where $k$ ranges over $\Z_{(p)}$. The element that ought to have maximal height is $b_1+\alpha b_2$. It does not exist in $G$. However, if we allow the coefficient $\alpha$, then
\[
b_1+\alpha b_2=p^nx_n+(\alpha-a_n)b_2
\]
is divisible by $p^n$ for every $n$, because $\alpha-a_n\in p^n\J_p$.

\

\paragraph{The definition of $M$.} The idea is that $M$ is obtained from $G$ by extending the scalars from $\Z$ to $\J_p$: we allow formal multiples of the elements of $G$ by $p$-adic integers, and we impose no relations other than those that already hold in $G$. Formally, for an abelian group $G$ let $M=M_p(G)$ be the $\J_p$-module given by the generators $\iota(g)$, $g\in G$, and the defining relations
\[
\iota(g+h)=\iota(g)+\iota(h)\qquad(g,h\in G). \tag{$*$}\label{eq:M}
\]
Thus, the elements of $M$ are the finite sums $\sum_jc_j\,\iota(g_j)$ with $c_j\in\J_p$ and $g_j\in G$, the map $\iota\colon G\to M$ is a homomorphism, and two such sums are equal iff this follows from \eqref{eq:M} and the axioms of a module. (The reader familiar with tensor products will recognise $\J_p\otimes_\Z G$, with $\iota(g)=1\otimes g$. We shall not need anything about tensor products beyond this definition.) As always with generators and relations, to define a $\J_p$-linear map on $M$ it is sufficient to specify the images of the generators in such a way that the defining relations are respected. In other words, $M$ has the following property.
\begin{enumerate}[label=\textup{(U)}]
\item\label{M:univ} For every $\J_p$-module $N$ and every homomorphism $\varphi\colon G\to N$ there is a unique $\J_p$-linear map $\hat\varphi\colon M\to N$ with $\hat\varphi\circ\iota=\varphi$.
\end{enumerate}
This property determines $M$ and $\iota$ up to a unique isomorphism that commutes with $\iota$. Indeed, let $M^*$ be a $\J_p$-module and $\iota^*\colon G\to M^*$ a homomorphism such that \ref{M:univ} holds for $(M^*,\iota^*)$. Applying \ref{M:univ} to both modules, we obtain $\J_p$-linear maps $M\to M^*$ and $M^*\to M$ that commute with $\iota$ and $\iota^*$, and by the uniqueness clause they are inverse to each other. In such a situation we identify $M^*$ with $M$.

For example, $M_p(\Z)=\J_p$. If $G$ is a $p$-group, then $M_p(G)=G$ by \ref{O:pgroups}. If $G$ is a torsion group in which the orders of the elements are coprime to $p$, then $M_p(G)=0$, because these orders are units of $\J_p$. It is also clear from \ref{M:univ} that $M_p(G_1\oplus G_2)=M_p(G_1)\oplus M_p(G_2)$. So, for $G=\Z\oplus\Z_3\oplus\Z_{25}$ and $p=5$ we get $M=\J_5\oplus\Z_{25}$. For the group $G$ of the example above, $M$ contains the element $\iota(b_1)+\alpha\,\iota(b_2)$, which is the missing element $b_1+\alpha b_2$.

\paragraph{The structure of $M$.} From now on $G$ has finite rank $r$, and $\bar b$ is a rational basis of $G$ with the coordinate map $q$ (Section~\ref{subsec:coord}). We write $b_i$ also for $\iota(b_i)$, we write $v\cdot\bar b=\sum_iv_ib_i$ for $v\in\J_p^r$, and we let $\J_pF=\sum_i\J_p\,b_i\le M$. The next lemma says that $M$ is as simple as one could hope: its elements are the elements of $G$ plus $p$-adic combinations of the basis, there is no new torsion, and there are no new relations.

\begin{lemma}\label{lem:scalar}
\begin{enumerate}[label=\textup{(\alph*)}]
\item The kernel of $\iota$ is $\bigoplus_{\ell\ne p}T_\ell(G)$, and $x/s\mapsto s^{-1}\iota(x)$ is an embedding of $G_{(p)}$ into $M$. We identify $G_{(p)}$ with its image.
\item The torsion submodule of $M$ is $T(M)=\iota(T_p(G))\cong T_p(G)$.
\item $\J_pF$ is a free $\J_p$-module with basis $\bar b$, and $M/\J_pF\cong(G/F)_p$ is a $p$-group. There is a unique $\J_p$-linear map $q_M\colon M\to\Q_p^r$ with $q_M\circ\iota=q$; it is called the \emph{coordinate map} of $M$. Its kernel is $T(M)$, and it extends the coordinate map of $G_{(p)}$.
\item $G_{(p)}=\{x\in M:q_M(x)\in\Q^r\}$. Consequently, if $(G',\bar b')$ is another group with a rational basis and $\Phi\colon M_p(G)\to M_p(G')$ is a $\J_p$-isomorphism with $\Phi(\bar b)=\bar b'$, then $\Phi$ restricts to an isomorphism $G_{(p)}\to G'_{(p)}$.
\item $M=\iota(G)+\J_pF$; that is, every element of $M$ is of the form $\iota(g)+v\cdot\bar b$ with $g\in G$ and $v\in\J_p^r$. Moreover, $\iota(g)+v\cdot\bar b=0$ iff there are an integer $s$ coprime to $p$ and $k\in\Z^r$ such that $sg=k\cdot\bar b$ holds in $G$ and $v=-k/s$.
\end{enumerate}
\end{lemma}
\begin{proof}
We prove the statements in a convenient order.

\emph{The coordinate map.} Since $\Q_p^r$ is a $\J_p$-module and $q$ is a homomorphism of $G$ into $\Q^r\subseteq\Q_p^r$, property \ref{M:univ} gives a unique $\J_p$-linear map $q_M\colon M\to\Q_p^r$ with $q_M\circ\iota=q$. We have $q_M(v\cdot\bar b)=v$ for all $v\in\J_p^r$. Hence the elements $b_i$ of $M$ are linearly independent over $\J_p$; that is, $\J_pF$ is free with basis $\bar b$.

\emph{The normal form.} Let $g\in G$ and $c\in\J_p$. Write $ng=m\cdot\bar b$ with $n=p^ts$ and $p\nmid s$, and $c=k+p^tc'$ with $k\in\Z$ and $c'\in\J_p$. Since $p^ts\,\iota(g)=\iota(ng)=m\cdot\bar b$ and $s$ is a unit of $\J_p$, we get
\begin{equation}\label{eq:cig}
c\,\iota(g)=\iota(kg)+(c'/s)\,m\cdot\bar b .
\end{equation}
Thus, $c\,\iota(g)\in\iota(G)+\J_pF$. The set $\iota(G)+\J_pF$ is closed under addition, and $M$ is generated by $\iota(G)$. We conclude that $M=\iota(G)+\J_pF$.

\emph{Torsion.} Let $x=\iota(g)+v\cdot\bar b$ be an element of $M$ with $q_M(x)=0$, that is, with $q(g)+v=0$. Then $v=-q(g)\in\Q^r\cap\J_p^r=\Z_{(p)}^r$ by \ref{O:units}, so $v=-k/s$ for some $k\in\Z^r$ and some integer $s$ coprime to $p$. The element $t=sg-k\cdot\bar b$ of $G$ satisfies $q(t)=0$, so it is a torsion element, and $sx=\iota(t)$. Write $t=t_p+t'$, where $t_p\in T_p(G)$ and the order $d$ of $t'$ is coprime to $p$. Then $\iota(t')=d^{-1}\iota(dt')=0$. Therefore $sx=\iota(t_p)$ and $x=s^{-1}\iota(t_p)=\iota(s't_p)$, where $s'$ is an integer such that $s's\equiv1$ modulo the order of $t_p$; see \ref{O:pgroups}. This shows that $\ker q_M\subseteq\iota(T_p(G))$. On the other hand, $\iota(T_p(G))\subseteq T(M)\subseteq\ker q_M$, because $\Q_p^r$ is torsion-free. Thus,
\[
\ker q_M=T(M)=\iota(T_p(G)).
\]

\emph{The kernel of $\iota$.} We claim that $\iota$ is injective on $T_p(G)$. Let $t\in T_p(G)$, $t\ne0$. The cyclic group $\gen t$ embeds into $\Zp$. Since $\Zp$ is divisible, this embedding extends to a homomorphism $\varphi\colon G\to\Zp$ (divisible groups are injective; see, e.g., \cite[Section~21]{Fuchs}). By \ref{O:pgroups}, $\Zp$ is a $\J_p$-module. By \ref{M:univ}, $\varphi=\hat\varphi\circ\iota$, and therefore $\iota(t)\ne0$. This proves the claim and (b). Now let $g\in G$ and $\iota(g)=0$. Then $q(g)=q_M(\iota(g))=0$, so $g$ is a torsion element; write $g=g_p+g'$ as above. Then $\iota(g_p)=\iota(g)=0$, and $g_p=0$ by the claim. Conversely, we have seen that $\iota(g')=0$ whenever the order of $g'$ is coprime to $p$. Thus, $\ker\iota=\bigoplus_{\ell\ne p}T_\ell(G)$.

\emph{The localisation.} Let $N=\{s^{-1}\iota(x):x\in G,\ p\nmid s\}$. This is a $\Z_{(p)}$-submodule of $M$, and the kernel of $\iota\colon G\to N$ is the set of torsion elements of order coprime to $p$. As we noted in Section~\ref{subsec:coord}, it follows that $x/s\mapsto s^{-1}\iota(x)$ is an isomorphism of $G_{(p)}$ onto $N$. This proves (a). Clearly, $q_M(s^{-1}\iota(x))=q(x)/s$, which is the coordinate vector of $x/s$.

\emph{The zero test.} Suppose that $\iota(g)+v\cdot\bar b=0$. As in the paragraph on torsion, $v=-k/s$ for some $k\in\Z^r$ and some integer $s$ coprime to $p$, and $\iota(sg-k\cdot\bar b)=0$. By (a), $sg-k\cdot\bar b$ is a torsion element of some order $d$ coprime to $p$. Replacing $s$ and $k$ by $ds$ and $dk$, we get $sg=k\cdot\bar b$. Conversely, if $sg=k\cdot\bar b$ and $v=-k/s$ with $p\nmid s$, then $s\,(\iota(g)+v\cdot\bar b)=0$, and $s$ is a unit of $\J_p$. This proves (e).

\emph{The quotient $M/\J_pF$.} The map $g\mapsto(g+F)_p$ is a homomorphism of $G$ onto the $p$-component $(G/F)_p$ of the torsion group $G/F$, and $(G/F)_p$ is a $\J_p$-module by \ref{O:pgroups}. By \ref{M:univ}, there is a $\J_p$-linear map $\vartheta\colon M\to(G/F)_p$ with $\vartheta(\iota(g))=(g+F)_p$. It is onto, and $\J_pF\subseteq\ker\vartheta$. Let $x=\iota(g)+v\cdot\bar b\in\ker\vartheta$. Then $(g+F)_p=0$; that is, $sg\in F$ for some integer $s$ coprime to $p$, say $sg=k\cdot\bar b$. Hence $\iota(g)=s^{-1}\,k\cdot\bar b\in\J_pF$, and so $x\in\J_pF$. Thus $M/\J_pF\cong(G/F)_p$, which completes the proof of (c).

(d) If $x=s^{-1}\iota(g)\in G_{(p)}$, then $q_M(x)=q(g)/s\in\Q^r$. Conversely, let $x=\iota(g)+v\cdot\bar b$ with $q_M(x)=q(g)+v\in\Q^r$. Then $v\in\Q^r\cap\J_p^r=\Z_{(p)}^r$, say $v=k/s$, and $x=s^{-1}\iota(sg+k\cdot\bar b)\in G_{(p)}$. For the consequence (in which $G'$ necessarily has the same rank $r$), observe that $q_M$ is determined by the $\J_p$-module $M$ and the basis $\bar b$. Indeed, for $y\in M$ there is $k$ with $p^ky\in \J_pF$, by (c), say $p^ky=\sum_ic_ib_i$; then $q_M(y)=p^{-k}(c_1,\dots,c_r)$. It follows that $q_{M'}\circ\Phi=q_M$, and therefore $\Phi$ maps $\{y:q_M(y)\in\Q^r\}$ onto $\{y':q_{M'}(y')\in\Q^r\}$.
\end{proof}

\noindent Note that the module $M$ and the map $\iota$ do not depend on the choice of the rational basis, and neither do the heights in $M$, the torsion $T(M)$ and the submodule $G_{(p)}$. Of course, the submodule $\J_pF$ and the coordinate map $q_M$ do depend on the basis. Note also that $M$ is countably generated if $G$ is countable.

\emph{Finite quotients.} Let $A\le T_p(G)$ be a finite subgroup. Then $\bar b+A$ is a rational basis of $G/A$, the finite group $\iota(A)$ is a submodule of $M$ by \ref{O:pgroups}, and
\[
M_p(G/A)=M/\iota(A),\qquad\iota_{G/A}(g+A)=\iota(g)+\iota(A).
\]
Indeed, the module on the right has property \ref{M:univ} for the group $G/A$: a homomorphism of $G/A$ into a $\J_p$-module $N$ is the same as a homomorphism of $G$ into $N$ that vanishes on $A$, and the corresponding $\J_p$-linear map $M\to N$ vanishes on $\iota(A)$.

\emph{Heights.} The heights of elements of $G_{(p)}$ are the same in $G_{(p)}$ and in $M$. Indeed, by induction on $\xi$ we have $p^\xi M\cap G_{(p)}=p^\xi G_{(p)}$, because a $p$-th root in $M$ of an element with rational coordinates has rational coordinates and, thus, lies in $G_{(p)}$ by Lemma~\ref{lem:scalar}(d). Thus, the passage to $M$ changes neither the heights of the elements of $G_{(p)}$ nor, by Lemma~\ref{lem:scalar}(b) and Lemma~\ref{lem:Mheights}(a) below, the Ulm invariants of $T_p(G)$.

\subsubsection{Heights, maximal representatives and relative invariants}
Let $M$ be a $\J_p$-module. Heights $h=h_M$ are defined as in Section~\ref{subsec:conv}; note that multiplication by a unit of $\J_p$ does not change heights. Put $V_\xi=V_\xi(M)=(p^\xi M)[p]$. Homomorphisms and isomorphisms between $\J_p$-modules are always assumed to be $\J_p$-linear.

\begin{lemma}\label{lem:Mheights}
Let $M$ be a $\J_p$-module with torsion submodule $T=T(M)$.
\begin{enumerate}[label=\textup{(\alph*)}]
\item $p^\xi M\cap T=p^\xi T$ for all $\xi$. Hence $V_\xi(M)=(p^\xi T)[p]$, $\dim V_\xi/V_{\xi+1}=u_\xi(T)$ and $\dim(p^\infty M)[p]=u_\infty(T)$.
\item If $A\le M$ is a finite submodule, then $p^\xi(M/A)=(p^\xi M+A)/A$ for all $\xi$, including $\xi=\infty$.
\item If $p^\beta T$ is divisible, then $p^{\beta+\omega}M=p^\infty M$. So all heights in $M$ lie in $(\beta+\omega)\cup\{\infty\}$.
\end{enumerate}
\end{lemma}
\begin{proof}
Parts (a) and (b) are proved in the same way as Lemma~\ref{lem:std}\ref{std:iso},\ref{std:fq}; note that a $p$-th root of a torsion element is torsion.

(c) Let $L=p^\beta M$. Then $T(L)=L\cap T=p^\beta T$ is divisible, so $T(L)=p^nT(L)\subseteq p^nL$ for all $n$; that is, $T(L)\subseteq p^\omega L$. We claim that $p^\omega L$ is $p$-divisible. Let $x\in p^\omega L$, and for each $n$ choose $y_n\in L$ with $p^ny_n=x$. Then $p(y_1-p^{n-1}y_n)=0$, so $y_1\in p^{n-1}L+T(L)\subseteq p^{n-1}L$ for every $n$. Thus $y_1\in p^\omega L$ and $py_1=x$. This proves the claim, and (c) follows because $p^\omega L=p^{\beta+\omega}M$.
\end{proof}

The next lemma is the reason why we work over $\J_p$. In the example of Section~\ref{subsec:scalar}, with $S=\J_pb_2$ and $x=b_1$, the coset $x+S$ now contains $b_1+\alpha b_2$, which has height $\infty$. In general, the elements of $x+S$ are parametrised by the coefficient vectors in the compact space $\J_p^m$, and the largest height is attained for the same reason that a continuous function on a compact space attains its maximum.

\begin{lemma}\label{lem:nice}
Let $S\le M$ be a finitely generated submodule and $x\in M$. Then the coset $x+S$ contains an element of maximal height.
\end{lemma}
\begin{proof}
Let $S=\sum_{i\le m}\J_ps_i$ and, for an ordinal $\xi$, let $C_\xi=\{c\in \J_p^m:x+\sum_ic_is_i\in p^\xi M\}$. Each non-empty $C_\xi$ is a coset of a submodule of $\J_p^m$. Submodules of $\J_p^m$ are finitely generated, hence continuous images of some $\J_p^k$, hence compact and closed in the compact space $\J_p^m$; see \ref{O:compact} and \ref{O:noeth}. Thus, the $C_\xi$ form a decreasing family of closed sets. If $C_\xi\ne\emptyset$ for all $\xi$, then $x+S$ meets $p^{\xi_0}M=p^\infty M$, where $\xi_0$ is an ordinal at which the decreasing chain $(p^\xi M)_\xi$ becomes constant, and there is nothing to prove. Otherwise, let $\lambda$ be the least ordinal with $C_\lambda=\emptyset$. By compactness, $\lambda$ is not a limit ordinal, because $C_\lambda=\bigcap_{\xi<\lambda}C_\xi$ for limit $\lambda$; and clearly $\lambda\ne0$. So $\lambda=\mu+1$, and any $c\in C_\mu$ gives an element of $x+S$ of height $\mu$, which is the maximum.
\end{proof}

Recall that in the proof of Ulm's Theorem, when we extend a partial isomorphism $S\to S'$ by an element of height $\xi$, we sometimes need a \emph{new} element of the socle of height $\xi$ on the other side, one that is not yet accounted for by $S'$. The following invariants count how many such elements are left. They are the relative Ulm invariants of Kaplansky and Mackey \cite{KM}.

For a submodule $S\le M$ and an ordinal $\xi$ put
\begin{gather*}
S(\xi)=S\cap p^\xi M,\qquad S^*(\xi)=\{s\in S(\xi):ps\in p^{\xi+2}M\},\qquad g_\xi(S)=\dim_{\Fp}S^*(\xi)/S(\xi+1),\\
W_\xi(S)=(S+p^{\xi+1}M)\cap V_\xi,\qquad f_\xi(M,S)=\dim_{\Fp}V_\xi/W_\xi(S).
\end{gather*}
Note that $V_{\xi+1}\subseteq W_\xi(S)$ and $pS^*(\xi)\subseteq S(\xi+1)\subseteq S^*(\xi)$. The numbers $f_\xi(M,S)$ are the \emph{relative Ulm invariants}: they count the elements of the socle of height $\xi$ that are ``not accounted for by $S$''.

\begin{lemma}\label{lem:ugf}
For every submodule $S\le M$ and ordinal $\xi$, $u_\xi(T(M))=g_\xi(S)+f_\xi(M,S)$. If $S$ is finitely generated, then $g_\xi(S)$ is finite. Consequently, if $\varphi\colon S\to S'$ is a height-preserving isomorphism between finitely generated submodules of $M$ and $M'$, and $u_\xi(T(M))=u_\xi(T(M'))$, then $f_\xi(M,S)=f_\xi(M',S')$.
\end{lemma}
\begin{proof}
For $s\in S^*(\xi)$ choose $w\in p^{\xi+1}M$ with $pw=ps$, and put $\mu(s)=s-w+V_{\xi+1}\in V_\xi/V_{\xi+1}$. This is well-defined, since $w$ is unique modulo $V_{\xi+1}$, and it is a homomorphism with kernel $S(\xi+1)$. We claim that its image is $W_\xi(S)/V_{\xi+1}$. Clearly, $s-w\in W_\xi(S)$. Conversely, if $u=s+z\in V_\xi$ with $s\in S$ and $z\in p^{\xi+1}M$, then $s\in S(\xi)$, $ps=p(-z)\in p^{\xi+2}M$, and $\mu(s)=u+V_{\xi+1}$. This proves the claim. Counting dimensions in $V_{\xi+1}\le W_\xi(S)\le V_\xi$, we obtain the equation.

If $S$ is finitely generated, then so is $S^*(\xi)$. Since $S^*(\xi)/S(\xi+1)$ is killed by $p$, it is finite. Finally, a height-preserving isomorphism maps $S(\xi)$, $S^*(\xi)$ and $S(\xi+1)$ onto the corresponding subgroups of $S'$, so $g_\xi(S)=g_\xi(S')$ is one finite number. Subtracting it from the common value of $u_\xi$ (finite or infinite), we get the last statement.
\end{proof}

The next lemma is the one-step extension; it is the heart of this section. The idea is as follows. Given $x$ with $px\in S$, we replace $x$ by a representative $x_0$ of maximal height $\xi$ in its coset (Lemma~\ref{lem:nice}). We then look for an element $y$ on the other side that has the same height, is again of maximal height in its coset, and satisfies $py=\varphi(px_0)$. If every element $x_1$ of the coset of height $\xi$ satisfies $h(px_1)=\xi+1$, then any $p$-th root of $\varphi(px_0)$ of height $\xi$ will do. If $h(px_1)>\xi+1$ for some such $x_1$ (we call this a `gap'), or if $\xi=\infty$, then $y$ has to be corrected by an element of the socle of height $\xi$ that is independent of $S'$. The equality of the Ulm invariants, via Lemma~\ref{lem:ugf}, guarantees that such an element exists.

\begin{lemma}[one-point extension]\label{lem:onepoint}
Let $M,M'$ be $\J_p$-modules with $u_\xi(T(M))=u_\xi(T(M'))$ for all ordinals $\xi$ and for $\xi=\infty$. Let $\varphi\colon S\to S'$ be a height-preserving isomorphism between finitely generated submodules $S\le M$, $S'\le M'$, and let $x\in M\setminus S$ with $px\in S$. Then $\varphi$ extends to a height-preserving isomorphism $S+\J_px\to S'+\J_py$ for some $y\in M'$.
\end{lemma}
\begin{proof}
By Lemma~\ref{lem:nice}, choose $x_0\in x+S$ of maximal height $\xi$. Then $S+\J_px=S+\J_px_0$, $x_0\notin S$ and $px_0\in S$. We need to find $y\in M'$ with
\begin{equation}\label{eq:y}
py=\varphi(px_0),\qquad h(y)=\xi,\qquad h(y+s')\le\xi\ \text{ for all }s'\in S',\qquad y\notin S'.
\end{equation}

\emph{This suffices.} Define $\varphi^+(s+jx_0)=\varphi(s)+jy$ for $s\in S$ and $j\in \J_p$. We check that $\varphi^+$ is as required. Note that $jx_0\in S$ iff $p\mid j$, and in this case $\varphi(jx_0)=(j/p)\varphi(px_0)=jy$. Thus, the map is well-defined. It is injective because $y\notin S'$. To see that it preserves heights, first suppose that $j$ is a unit. Then $h(s+jx_0)=h(j^{-1}s+x_0)$. For $s\in S$ we have $h(s+x_0)=\min(h(s),\xi)$: this is clear if $h(s)\ne\xi$, and if $h(s)=\xi$ then $\xi\le h(s+x_0)\le\xi$ by the maximality of $\xi$. The same calculation applies to $\varphi(s)+y$ by \eqref{eq:y}, and $h(\varphi(s))=h(s)$. If $p\mid j$, then the element lies in $S$. So $\varphi^+$ preserves heights.

It remains to find $y$. There are three cases.

\emph{Case $\xi=\infty$.} The solutions $y\in p^\infty M'$ of $py=\varphi(px_0)$ form a coset $y_0+V'_\infty$, where $V'_\infty=(p^\infty M')[p]$; the coset is non-empty because $h(\varphi(px_0))=\infty$. The second and the third clauses of \eqref{eq:y} are then automatic, so we only need to find a solution outside $S'$. Suppose, towards a contradiction, that the whole coset lies in $S'$. Then $V'_\infty\subseteq S'$. Since $\varphi$ preserves heights, it follows that $u_\infty(T(M'))=\dim(S'\cap V'_\infty)=\dim(S\cap V_\infty)$; this number is finite because $S$ is finitely generated. Moreover, $y_0=\varphi(s)$ for some $s\in S$ with $h(s)=\infty$ and $ps=px_0$. Then $x_0-s\in V_\infty\setminus S$, and therefore $u_\infty(T(M))>\dim(S\cap V_\infty)$. This contradicts our hypothesis. We conclude that some $y$ in the coset is outside $S'$.

\emph{Case $\xi<\infty$, with a gap}; that is, some element of $x+S$ of height $\xi$ is mapped into $p^{\xi+2}M$ by multiplication by $p$. Since $x_0$ was an arbitrary element of $x+S$ of height $\xi$, we may assume that $x_0$ itself has this property: $px_0\in p^{\xi+2}M$. Write $px_0=pw$ with $w\in p^{\xi+1}M$, and put $t=x_0-w\in V_\xi$. We claim that $t\notin W_\xi(S)$. Indeed, otherwise $x_0=t+w\in S+p^{\xi+1}M$, contradicting the maximality of $\xi$. Thus $f_\xi(M,S)\ge1$, and hence $f_\xi(M',S')\ge1$ by Lemma~\ref{lem:ugf}. Pick $t'\in V'_\xi\setminus W_\xi(S')$ and $y_0\in p^{\xi+1}M'$ with $py_0=\varphi(px_0)$; the latter is possible since $h(\varphi(px_0))\ge\xi+2$. Let $y=y_0+t'$. Then $py=\varphi(px_0)$ and $h(y)=h(t')=\xi$. If we had $h(y+s')\ge\xi+1$ for some $s'\in S'$, then $t'=(y+s')-y_0-s'$ would lie in $S'+p^{\xi+1}M'$, which is not the case. In particular, $y\notin S'$.

\emph{Case $\xi<\infty$, no gap}; that is, every $x_1\in x+S$ of height $\xi$ has $h(px_1)=\xi+1$. Take any $y\in p^\xi M'$ with $py=\varphi(px_0)$. It exists because $h(\varphi(px_0))=\xi+1$, and $h(y)=\xi$ because $h(py)=\xi+1$. Suppose that $h(y+s')\ge\xi+1$, where $s'=\varphi(s)$. Then $h(s)=h(s')=\xi$, so $x_0+s$ is an element of $x+S$ of height $\xi$, while $h(p(x_0+s))=h(p(y+s'))\ge\xi+2$. This is a gap, contrary to the assumption of this case. As before, $y\notin S'$ follows.
\end{proof}

We are ready to prove the main algebraic result of this section.

\begin{theorem}[extension theorem]\label{thm:ext}
Let $M,M'$ be countably generated $\J_p$-modules with $u_\xi(T(M))=u_\xi(T(M'))$ for all ordinals $\xi$ and for $\xi=\infty$. Let $S\le M$ and $S'\le M'$ be finitely generated submodules such that $M/S$ and $M'/S'$ are torsion modules. Then every height-preserving isomorphism $\varphi\colon S\to S'$ extends to an isomorphism $M\to M'$.
\end{theorem}
\begin{proof}
We use a back-and-forth argument over countable generating sets. Suppose we have already defined $\varphi_k\colon S_k\to S'_k$, and we need to put a generator $m$ of $M$ into the domain. Take $n$ with $p^nm\in S_k$, and adjoin $p^{n-1}m,p^{n-2}m,\dots,m$ one at a time using Lemma~\ref{lem:onepoint} (we skip those that are already in the domain). Generators of $M'$ are treated symmetrically, using $\varphi_k^{-1}$. The union of the $\varphi_k$ is an isomorphism $M\to M'$.
\end{proof}

\begin{remark}
For reduced modules the results of this subsection are classical. For reduced countably generated modules of finite rank over a complete discrete valuation ring, Lemma~\ref{lem:nice} is due to Rotman and Yen \cite[Lemma~2]{RY}. The one-point extension goes back to Kaplansky and Mackey \cite{KM}; see \cite[Lemma~4.1]{Rot}. For reduced modules, the extension of a height-preserving isomorphism between finitely generated submodules of full rank is \cite[Corollary~4.4]{Rot}, where it is stated for \emph{isomorphic} modules; it is a by-product of the proof of the classification theorem \cite[Theorem~4.3]{Rot}. We need the version above, which allows divisible torsion and is stated for modules with equal Ulm invariants. The latter matters in Lemma~\ref{lem:criterion}, where the two groups are not assumed to be isomorphic. In this subsection the completeness of $\J_p$ enters only through Lemma~\ref{lem:nice}; over the incomplete ring $\Z_{(p)}$ cosets of finitely generated submodules need not have elements of maximal height (compare \cite{Rot}), which is why we extend scalars.
\end{remark}

\subsection{Relations, coefficient sets and the isomorphism criterion}\label{subsec:criterion}

Let $G$ be a group of finite rank with a rational basis $\bar b$, let $p$ be a prime, and let $M=M_p(G)$. For a tuple $\bar a\in G^m$ we put
\[
\mathrm{Rel}^p(\bar a)=\Bigl\{c\in\J_p^m:\sum_ic_ia_i=0\Bigr\},\qquad
L^p_\xi(\bar a)=\Bigl\{c\in\J_p^m:\sum_ic_ia_i\in p^\xi M_p(G)\Bigr\},
\]
where $a_i$ stands for $\iota(a_i)$, and $\xi$ is an ordinal. Thus $\mathrm{Rel}^p(\bar a)$ tells us which $\J_p$-linear combinations of the elements $a_i$ vanish in $M$, and $L^p_\xi(\bar a)$ tells us which of them have height at least $\xi$. Each of these sets is a submodule of $\J_p^m$, hence closed in the $p$-adic topology by~\ref{O:noeth}.

The first lemma says that the passage to $M$ creates no new relations between elements of $G$, apart from those that are forced by the fact that the integers coprime to $p$ have become invertible.

\begin{lemma}\label{lem:relations}
Let $\bar a\in G^m$, let $\bar x=\bar a\bar b\in G^{m+r}$, and let $R=\{n\in\Z^{m+r}:\sum_in_ix_i=0\}$ be the group of integer relations of $\bar x$. Then $\mathrm{Rel}^p(\bar x)$ is the $\J_p$-submodule of $\J_p^{m+r}$ generated by $R$. Consequently, if $\bar x'=\bar a'\bar b'$ is a tuple of the same form in a group $G'$ with a rational basis $\bar b'$, then $\mathrm{Rel}^p(\bar x)=\mathrm{Rel}^p(\bar x')$ holds for every prime $p$ if and only if $\bar x$ and $\bar x'$ satisfy the same integer relations.
\end{lemma}
\begin{proof}
Clearly, $\J_pR\subseteq\mathrm{Rel}^p(\bar x)$. For the converse, let $H=\gen{\bar x}\le G$. Then $\bar b$ is a rational basis of $H$, and $H\cong\Z^{m+r}/R$. Let $N=\J_p^{m+r}/\J_pR$, and let $\iota_N\colon H\to N$ be the homomorphism with $\iota_N(x_i)=e_i+\J_pR$; it is well-defined because $R\subseteq\J_pR$. We claim that $(N,\iota_N)$ has property~\ref{M:univ} for the group $H$. Indeed, let $\varphi$ be a homomorphism of $H$ into a $\J_p$-module. The $\J_p$-linear map on $\J_p^{m+r}$ that sends $e_i$ to $\varphi(x_i)$ vanishes on $R$, hence on $\J_pR$. So it induces a $\J_p$-linear map $\hat\varphi$ on $N$ with $\hat\varphi\circ\iota_N=\varphi$, and $\hat\varphi$ is unique because the elements $e_i+\J_pR$ generate $N$. Therefore we may take $M_p(H)=N$ and $\iota_H=\iota_N$.

By~\ref{M:univ}, the inclusion of $H$ into $G$ induces a $\J_p$-linear map $j\colon M_p(H)\to M_p(G)$ with $j(\iota_H(h))=\iota_G(h)$ for all $h\in H$. We claim that $j$ is injective. By Lemma~\ref{lem:scalar}(e), applied to $(H,\bar b)$, every element of $M_p(H)$ is of the form $\iota_H(h)+v\cdot\bar b$ with $h\in H$ and $v\in\J_p^r$, and its image under $j$ is $\iota_G(h)+v\cdot\bar b$. Suppose that this image is zero. By the zero test of Lemma~\ref{lem:scalar}(e) for $(G,\bar b)$, there are an integer $s$ coprime to $p$ and $k\in\Z^r$ such that $sh=k\cdot\bar b$ and $v=-k/s$. The equation $sh=k\cdot\bar b$ holds in $H$ as well, and therefore $\iota_H(h)+v\cdot\bar b=0$ by the zero test for $(H,\bar b)$. This proves the claim. Now let $c\in\mathrm{Rel}^p(\bar x)$. Then $j\bigl(\sum_ic_i\iota_H(x_i)\bigr)=\sum_ic_i\iota_G(x_i)=0$, so $\sum_ic_i\iota_H(x_i)=0$ in $M_p(H)=N$; that is, $c\in\J_pR$.

For the last statement, let $R'$ be the group of integer relations of $\bar x'$. If $R=R'$, then $\mathrm{Rel}^p(\bar x)=\J_pR=\J_pR'=\mathrm{Rel}^p(\bar x')$ for every $p$. Conversely, suppose that $\mathrm{Rel}^p(\bar x)=\mathrm{Rel}^p(\bar x')$ for every $p$, and let $n\in R$. Then for every prime $p$ we have $n\in\mathrm{Rel}^p(\bar x')$, which means that $\iota(y)=0$ in $M_p(G')$ for the element $y=\sum_in_ix'_i$ of $G'$. By Lemma~\ref{lem:scalar}(a), $y$ is a torsion element whose order is coprime to $p$. Since this holds for every prime $p$, we get $y=0$, and $n\in R'$. By symmetry, $R=R'$.
\end{proof}

We also record how isomorphisms of groups act on the modules. Let $g\colon G\to H$ be an isomorphism of groups of finite rank, and let $p$ be a prime. By~\ref{M:univ}, applied to the homomorphisms $\iota_H\circ g$ and $\iota_G\circ g^{-1}$, there are $\J_p$-linear maps $g_M\colon M_p(G)\to M_p(H)$ and $M_p(H)\to M_p(G)$ which commute with the maps $\iota$, and by the uniqueness clause of~\ref{M:univ} they are inverse to each other. Thus
\begin{equation}\label{eq:induced}
g\ \text{induces a unique $\J_p$-isomorphism}\ g_M\colon M_p(G)\to M_p(H)\ \text{with}\ g_M\circ\iota_G=\iota_H\circ g .
\end{equation}
Of course, $g_M$ preserves heights. If $\bar b$ and $\bar b'$ are rational bases of $G$ and $H$ with $g(\bar b)=\bar b'$, then $g_M(\bar b)=\bar b'$, and therefore $q_{M_p(H)}\circ g_M=q_{M_p(G)}$ for the corresponding coordinate maps (see the proof of Lemma~\ref{lem:scalar}(d)).

The following criterion combines the extension theorem with the gluing lemma. It is used in Sections~\ref{sec:relative} and~\ref{sec:index}.

\begin{lemma}[isomorphism criterion]\label{lem:criterion}
Let $G$ and $H$ be groups with rational bases $\bar b$ and $\bar b'$ of the same finite length, and let $\bar a\in G^m$ and $\bar a'\in H^m$. There is an isomorphism $G\to H$ that maps $\bar a\bar b$ to $\bar a'\bar b'$ if and only if for every prime $p$:
\begin{enumerate}
\item $u_\xi(T_p(G))=u_\xi(T_p(H))$ for all ordinals $\xi$ and for $\xi=\infty$; and
\item $\mathrm{Rel}^p(\bar a\bar b)=\mathrm{Rel}^p(\bar a'\bar b')$, and $L^p_\xi(\bar a\bar b)=L^p_\xi(\bar a'\bar b')$ for every ordinal $\xi$.
\end{enumerate}
\end{lemma}

\begin{proof}
The conditions are necessary: an isomorphism $g\colon G\to H$ that maps $\bar a\bar b$ to $\bar a'\bar b'$ maps $T_p(G)$ onto $T_p(H)$, and the induced isomorphism $g_M\colon M_p(G)\to M_p(H)$ of \eqref{eq:induced} maps $\iota(\bar a\bar b)$ to $\iota(\bar a'\bar b')$ and preserves heights.

Suppose that the conditions hold, and fix $p$. Write $\bar x=\bar a\bar b$ and $\bar x'=\bar a'\bar b'$, and let $S\le M_p(G)$ and $S'\le M_p(H)$ be the submodules generated by $\bar x$ and $\bar x'$. By the first part of (b), $\sum_ic_ix_i\mapsto\sum_ic_ix'_i$ is a well-defined isomorphism $S\to S'$, and by the second part it preserves heights. (It also preserves the height $\infty$, since $p^\infty M=\bigcap_\xi p^\xi M$.) The modules $M_p(G)$ and $M_p(H)$ are countably generated, the quotients $M_p(G)/S$ and $M_p(H)/S'$ are torsion because $S$ and $S'$ contain the $\J_p$-spans of the rational bases, and the torsion submodules are isomorphic to $T_p(G)$ and $T_p(H)$ (Lemma~\ref{lem:scalar}(b),(c)). By (a) and Theorem~\ref{thm:ext}, the map extends to an isomorphism $M_p(G)\to M_p(H)$. It maps $\bar b$ to $\bar b'$, so by Lemma~\ref{lem:scalar}(d) it restricts to an isomorphism $g_p\colon G_{(p)}\to H_{(p)}$ with $g_p(\bar b)=\bar b'$ and $g_p(a_i/1)=a'_i/1$ for all $i$. By Lemma~\ref{lem:locglob} there is an isomorphism $g\colon G\to H$ with $g(x)/1=g_p(x/1)$ for all $x$ and all $p$; in particular, $g(\bar b)=\bar b'$. For each $i$, the element $y=g(a_i)-a'_i$ satisfies $y/1=0$ in every $H_{(p)}$. By \ref{L:ker}, $y$ is a torsion element whose order is coprime to every prime. Hence $y=0$, and $g(\bar a\bar b)=\bar a'\bar b'$.
\end{proof}

\section{Finite approximations: the pair of a group}\label{sec:pairs}

The results of Section~\ref{sec:rep} are stated for the group $G$ itself, for its localisations and for the modules $M_p(G)$, and so are the main results of this paper. Our constructions of computable copies, however, proceed by finite approximations, and a group which is not torsion is not a union of finite groups. In this section we describe the device that makes such constructions possible. It is used only inside the proofs in Sections~\ref{sec:first-ulm}--\ref{sec:long} and in Appendix~\ref{sec:lists}. The reader who is interested in the statements of the results, or in the algebra alone, may skip this section.

\subsection{The pair of a group}\label{subsec:pair}
Let $G$ be a group of finite rank $r$ with a rational basis $\bar b$, let $F=\gen{\bar b}$, and let $q\colon G\to\Q^r$ be the coordinate map of $(G,\bar b)$ (Section~\ref{subsec:coord}). As we have already mentioned, $G$ itself is not a union of finite groups. But the torsion group $G/F$ is, and everything that is lost when we pass to this factor-group is recorded by a single homomorphism $\chi$ from $G/F$ to $(\Q/\Z)^r$. Intuitively, the generators of the copies of $\Z$ correspond to the fixed basic elements of $G$, and the homomorphism $\chi$ records how the torsion elements are ``attached'' to them via divisibility relations. This is a version, with a named basis, of the classical representation of mixed groups as pullbacks; cf.~Schultz \cite[Section~2]{Sch84}. It has a further advantage: unlike $G$ itself, it splits into the direct sum of its primary parts. Let
\[
P=G/F,\qquad \chi\colon P\to(\Q/\Z)^r,\quad \chi(g+F)=q(g)+\Z^r .
\]
Note that $P$ is a torsion group. We call $(P,\chi)$ the \emph{pair} of $(G,\bar b)$, where we call $\chi$ the character of the pair. (For a torsion group $T$, the characters of $T$ in the sense of Pontryagin duality are the homomorphisms $T\to\Q/\Z$; this explains the term.) More generally, a \emph{pair} is a countable torsion group $P$ together with a character (a homomorphism) $\chi\colon P\to(\Q/\Z)^r$, and an isomorphism of pairs is a group isomorphism that commutes with the characters. A pair is \emph{$X$-computable} if $P$ is an $X$-computable group and $\chi$ is an $X$-computable map; here the elements of $(\Q/\Z)^r$ are represented by the rational vectors with entries in $[0,1)$. The \emph{pullback} of a pair is the group $\{(x,v)\in P\times\Q^r:\chi(x)=v+\Z^r\}$ with the rational basis $((0,e_i))_{i\le r}$; note we include every $v$ such that $\chi(x)=v+\Z^r$, not just one. The pullback is the kernel of the homomorphism $P\times\Q^r\to\Q^r/\Z^r$ given by $(x,v)\mapsto\chi(x)-(v+\Z^r)$.

\begin{lemma}\label{lem:pair}
\begin{enumerate}[label=\textup{(\alph*)}]
\item The map $g\mapsto(g+F,q(g))$ is an isomorphism of $G$ onto the pullback of its pair. It sends $b_i$ to $(0,e_i)$ and $T(G)$ onto $\ker\chi\times\{0\}$. In particular $T_p(G)\cong\ker\chi\cap P_p$, where $P_p$ is the $p$-component of $P$; every $z\in\ker\chi$ has a unique \emph{torsion lift} $\tilde z\in T(G)$ with $\tilde z+F=z$. Conversely, let $G'$ be the pullback of a pair $(P',\chi')$. Then $((0,e_i))_{i\le r}$ is a rational basis of $G'$, the coordinate map of $G'$ with respect to this basis is $(x,v)\mapsto v$, the subgroup generated by the basis is $F'=\{0\}\times\Z^r$, and $(x,v)+F'\mapsto x$ is an isomorphism of the pair of $G'$ onto $(P',\chi')$.
\item If $(P',\chi')$ is a pair with pullback $G'$, then every isomorphism of pairs $f\colon(P,\chi)\to(P',\chi')$ lifts to the isomorphism $(x,v)\mapsto(f(x),v)$ of the pullbacks, which respects the bases; and every isomorphism $G\to G'$ that respects the bases arises in this way from a unique $f$.
\item If $G$ is computable in $X$, then the pair $(P,\chi)$ is $X$-computable, and the isomorphism in \textup{(a)} is $X$-computable. The pullback $G'$ of an $X$-computable pair $(P',\chi')$ is an $X$-computable group, the isomorphism $(x,v)+F'\mapsto x$ in \textup{(a)} is $X$-computable, and the lift in \textup{(b)} is computable from $f$.
\end{enumerate}
\end{lemma}
\begin{proof}
(a) We check that the map is injective. If $g\in F$ and $q(g)=0$, then $g\in F\cap T(G)=0$. To see that it is onto, let $(x,v)$ be an element of the pullback and pick $g_0\in x$. Then $v-q(g_0)=m\in\Z^r$, and $g_0+m\cdot\bar b$ is a pre-image of $(x,v)$. The remaining claims about $G$ are clear. For the converse, let $(x,v)\in G'$, and let $n\ge1$ be such that $nx=0$. Then $nv+\Z^r=\chi'(nx)=0$, so $nv\in\Z^r$ and $n(x,v)=(0,nv)=\sum_i(nv)_i(0,e_i)$. Since the elements $(0,e_i)$ are independent, they form a rational basis of $G'$, and the coordinate vector of $(x,v)$ is $v$. Clearly, $F'=\{0\}\times\Z^r$. The projection $(x,v)\mapsto x$ maps $G'$ onto $P'$, because every coset $\chi'(x)$ is non-empty, and its kernel is $F'$; the character of the pair of $G'$ maps $(x,v)+F'$ to $v+\Z^r=\chi'(x)$.

(b) We identify $G$ with the pullback of its pair, as in (a). If $f$ is an isomorphism of pairs, then $(x,v)\mapsto(f(x),v)$ is clearly an isomorphism of the pullbacks that respects the bases. Conversely, let $h\colon G\to G'$ be an isomorphism with $h(b_i)=(0,e_i)$ for all $i$. Then $h$ preserves coordinate vectors and maps $F$ onto $F'$. So it induces an isomorphism of $G/F$ onto $G'/F'$ which commutes with the characters. Composing it with the isomorphism $(x,v)+F'\mapsto x$ of (a), we obtain an isomorphism of pairs $f\colon(P,\chi)\to(P',\chi')$ such that $f(g+F)$ is the first component of $h(g)$; that is, $h(g)=(f(g+F),q(g))$ for all $g\in G$, and $h$ is the lift of $f$. Clearly, $f$ is determined by $h$.

(c) Recall that $q$ is $X$-computable and $F$ is decidable in $X$ (Section~\ref{subsec:coord}). We represent the cosets of $F$ by their least elements. The remaining claims of (c) are now routine.
\end{proof}

\paragraph{One prime at a time.} Let $(P,\chi)$ be a pair. Recall that the torsion group $P$ splits into the direct sum of its $p$-components $P_p$; we write $x\mapsto x_p$ for the projection of $P$ onto $P_p$. If $p^kx=0$, then the vectors in the coset $\chi(x)$ have denominators dividing $p^k$. Thus, the restriction $\chi_p=\chi|_{P_p}$ takes its values in $(\Z[1/p]/\Z)^r$, which is the $p$-component of $(\Q/\Z)^r$. We call $(P_p,\chi_p)$ the \emph{$p$-primary pair}. Since homomorphisms respect $p$-components, an isomorphism of pairs $f\colon(P,\chi)\to(P',\chi')$ is the same as a family of isomorphisms $f_p\colon(P_p,\chi_p)\to(P'_p,\chi'_p)$ of the primary pairs, one for each prime; we have $f=\bigoplus_pf_p$. This is exactly why pairs are convenient for local arguments: the group $G$ is, in general, not a direct sum of anything, but its pair is the direct sum of its primary pairs.

Now let $(P,\chi)$ be the pair of $(G,\bar b)$ again, and let $p$ be a prime. Throughout the paper we write
\[
K=\ker\chi\cap P_p .
\]
By Lemma~\ref{lem:pair}(a), the torsion lift is an isomorphism of $K$ onto $T_p(G)$; so $p^\xi K$ corresponds to $p^\xi T_p(G)$ for every $\xi$. If $G$ is computable, then $P_p$, $K$ and the torsion lift $K\to T_p(G)$ are computable.

\subsection{The module \texorpdfstring{$M_p(G)$}{M\_p(G)} in terms of the pair}\label{subsec:paircoord}
Let $p$ be a prime, and let $M=M_p(G)$ be the module of Section~\ref{sec:alg}, with its coordinate map $q_M$. As above, $(P,\chi)$ is the pair of $(G,\bar b)$, and $K=\ker\chi\cap P_p$. For $x\in P_p$ the coset $\chi(x)$ of $\Z^r$ consists of vectors whose denominators are powers of $p$. We write $\chi(x)+\J_p^r$ for the coset of $\J_p^r$ in $\Q_p^r$ that contains $\chi(x)$, and $\chi(x)+\Z_{(p)}^r$ for the coset of $\Z_{(p)}^r$ in $\Q^r$ that contains it; in other words, we identify $(\Z[1/p]/\Z)^r$ with $(\Q_p/\J_p)^r$, which is possible by~\ref{O:units}. Let $\vartheta\colon M\to P_p$ be the $\J_p$-linear map with $\vartheta(\iota(g))=(g+F)_p$ from the proof of Lemma~\ref{lem:scalar}(c); its kernel is $\J_pF$. The next lemma says that an element of $M$ is determined by its image under $\vartheta$ and by its coordinate vector. It gives a concrete model of $M$, and of the localisation $G_{(p)}$, in terms of the $p$-primary pair.

\begin{lemma}\label{lem:Mcoord}
The map $y\mapsto(\vartheta(y),q_M(y))$ is an isomorphism of $\J_p$-modules
\[
M_p(G)\;\cong\;\{(x,v)\in P_p\times\Q_p^r:\ v\in\chi(x)+\J_p^r\}.
\]
It maps $\iota(g)$ to $\bigl((g+F)_p,q(g)\bigr)$, the submodule $\J_pF$ onto $\{0\}\times\J_p^r$, and the torsion submodule $T(M)$ onto $K\times\{0\}$. Its restriction to the localisation is an isomorphism
\phantomsection\begin{equation*}\label{eq:L3}
G_{(p)}\cong\{(x,v)\in P_p\times\Q^r:\ v\in\chi(x)+\Z_{(p)}^r\},\qquad g/1\mapsto\bigl((g+F)_p,q(g)\bigr).\tag{L3}
\end{equation*}
\end{lemma}
\begin{proof}
Write $\Theta(y)=(\vartheta(y),q_M(y))$. This is a $\J_p$-linear map of $M$ into $P_p\times\Q_p^r$ with $\Theta(\iota(g))=((g+F)_p,q(g))$. Its kernel is $\ker\vartheta\cap\ker q_M=\J_pF\cap T(M)=0$, because $\J_pF$ is a free module (Lemma~\ref{lem:scalar}(c)).

Let $g\in G$, and write $g+F=x+x'$, where $x=(g+F)_p$ and the order $s$ of $x'$ is coprime to $p$. If $u$ is a vector in the coset $\chi(x')$, then $su\in\Z^r$, and so $u\in\Z_{(p)}^r$. Since $q(g)\in\chi(g+F)=\chi(x)+\chi(x')$, we get $q(g)\in\chi(x)+\Z_{(p)}^r$. Hence, for $w\in\J_p^r$, the element $y=\iota(g)+w\cdot\bar b$ of $M$ satisfies $\Theta(y)=(x,q(g)+w)$ and $q(g)+w\in\chi(x)+\J_p^r$. By Lemma~\ref{lem:scalar}(e), every element of $M$ is of this form. Thus, $\Theta$ maps $M$ into the module on the right-hand side. Conversely, let $x\in P_p$ and $v\in\chi(x)+\J_p^r$. Choose $g\in G$ with $g+F=x$. Then $q(g)\in\chi(x)$, so $w=v-q(g)\in\J_p^r$, and $\Theta(\iota(g)+w\cdot\bar b)=(x,v)$. Therefore $\Theta$ is an isomorphism onto the module on the right-hand side.

Clearly, $\Theta(w\cdot\bar b)=(0,w)$ for $w\in\J_p^r$. By Lemma~\ref{lem:scalar}(c), $T(M)=\ker q_M$. A pair $(x,0)$ with $x\in P_p$ lies in the module on the right-hand side iff the vectors in $\chi(x)$ lie in $\J_p^r\cap\Z[1/p]^r=\Z^r$ (see~\ref{O:units}), that is, iff $\chi(x)=0$. So $\Theta(T(M))=K\times\{0\}$. Finally, by Lemma~\ref{lem:scalar}(d), $G_{(p)}$ consists of the elements $y\in M$ with $q_M(y)\in\Q^r$. For $x\in P_p$ we have $(\chi(x)+\J_p^r)\cap\Q^r=\chi(x)+(\J_p^r\cap\Q^r)=\chi(x)+\Z_{(p)}^r$ by~\ref{O:units}, because $\chi(x)\subseteq\Q^r$. Since $g/1$ is identified with $\iota(g)$, this proves \eqref{eq:L3}.
\end{proof}

\noindent From now on we identify $M$ with the module on the right-hand side whenever this is convenient, and we write its elements as pairs $(x,v)$. Under this identification,
\[
\iota(g)=\bigl((g+F)_p,q(g)\bigr),\quad q_M(x,v)=v,\quad b_i=(0,e_i),\quad\J_pF=\{0\}\times\J_p^r,\quad
T(M)=K\times\{0\},
\]
and we write $\pi(x,v)=x$ for the map $\vartheta$; we call $x$ the \emph{first coordinate} of $(x,v)$. Similarly, by Lemma~\ref{lem:pair}(a) an element $g$ of $G$ may be written as the pair $(g+F,q(g))$, and then $g+F$ is its first coordinate. Thus, the first coordinate of $g\in G$ is $g+F$, while that of $\iota(g)\in M$ is $(g+F)_p$. (In \cite{Mel26} the module $M_p(G)$ was defined as the module on the right-hand side, and the properties of Lemma~\ref{lem:scalar} were derived from this description.)

\subsection{Building a pair by finite approximations}\label{sec:frame}

The constructions in Sections \ref{sec:first-ulm}, \ref{sec:relative}, \ref{sec:dimension}, \ref{sec:fixed-powers} and \ref{sec:towers} and in Appendix~\ref{sec:lists} follow a common pattern, which goes back to \cite[Section~4.3]{Mel26} (in the construction of Section \ref{sec:fp-powers} the expansion step is performed at the end of the stage). We describe it in this subsection. Let $C$ be a computable group of finite rank with a rational basis $\bar b$, let $(P,\chi)$ be the pair of $(C,\bar b)$, fix a prime $p$, let $K=\ker\chi\cap P_p$, and fix a computable enumeration $x_0,x_1,\dots$ of $P$. We build a computable pair $(P',\chi')$ with domain $\omega$ (in all our applications $P$ is infinite, except possibly in Appendix~\ref{sec:lists} when the hypothesis of Lemma~\ref{lem:lists} fails) as the union of finite groups $P'_0\leq P'_1\leq\cdots$. To make $(P',\chi')\cong(P,\chi)$ we also build finite subgroups $D_s\leq P$ and isomorphisms $f_s:D_s\to P'_s$ with $\chi'\circ f_s=\chi$. The group $B$ that we build is the pullback of $(P',\chi')$, and it is a computable group by Lemma \ref{lem:pair}(c). We write $K'=\ker\chi'\cap P'_p$.

\begin{itemize}
\item An \emph{action} is given by an injective homomorphism $g:D_s\to P$ with $\chi\circ g=\chi$. It replaces $D_s$ by $g(D_s)$ and $f_s$ by $f_s\circ g^{-1}$. Thus $P'_s$ and $\chi'$ do not change; only the identification of $P'_s$ with a subgroup of $P$ changes.
\item An \emph{expansion step} adjoins finitely many elements of $P$ to the current domain $D$: it replaces $D$ by the subgroup generated by $D$ and these elements, the new elements receive the least unused numbers as their images, and the operation of $P'$ and $\chi'$ are extended so that the new map is an isomorphism with $\chi'\circ f=\chi$.
\end{itemize}

Our convention is that each stage $s$ begins with an expansion step that adjoins $x_0,\dots,x_s$, so that $x_0,\dots,x_s\in D_s$ during stage $s$ until its first action. An action changes $f_s(x)$ for $x\in D_s$, or $f_s^{-1}(y)$ for $y\in P'_s$, only if it moves $x$ or $f_s^{-1}(y)$, respectively. In particular, if all actions after some stage are the identity on a finite subgroup $S$ which contains $x_j$ and $f_s^{-1}(j)$, then $f_s(x_j)$ and $f_s^{-1}(j)$ are constant from that stage on. The map $f_s$ restricts to an isomorphism of $D_s\cap K$ onto $P'_s\cap K'$, since $f_s$ commutes with the characters and preserves orders.

In the next lemma, $f_s$ denotes the map at the end of stage $s$.

\begin{lemma}\label{lem:frame-limit}
Suppose that for every $j$, from some stage on, $x_j\in D_s$ and $f_s(x_j)$ is constant, and $j\in P'_s$ and $f_s^{-1}(j)$ is constant. Then $f=\lim_sf_s$ is an isomorphism of pairs $(P,\chi)\to(P',\chi')$, and $f$ and $f^{-1}$ are computable in $\emptyset'$. Its lift $(x,v)\mapsto(f(x),v)$, composed with the isomorphism of Lemma \ref{lem:pair}(a), is an isomorphism of $C$ onto $B$ which maps $\bar b$ to the rational basis $(0,e_1),\dots,(0,e_r)$ of $B$ and is computable in $\emptyset'$.
\end{lemma}

\begin{proof}
Every $x\in P$ is some $x_j$, so $f(x)=\lim_sf_s(x)$ is defined. Given $x,y\in P$, at all large stages $x$, $y$ and $x+y$ lie in $D_s$ and $f_s$ takes its final values on them; since every $f_s$ is an injective homomorphism with $\chi'\circ f_s=\chi$, so is $f$. If $y=\lim_sf_s^{-1}(j)$, then $f_s(y)=j$ at all large stages, so $f(y)=j$; thus $f$ is onto, and $f^{-1}(j)=\lim_sf_s^{-1}(j)$. The construction is computable, so $f$ and $f^{-1}$ are limits of computable functions, and they are computable in $\emptyset'$. The last sentence follows from Lemma \ref{lem:pair}(b),(c).
\end{proof}

The actions are provided by the following lemma, which generalises the swap of \cite[Lemma~4.5]{Mel26}.

\begin{lemma}[the swap]\label{lem:swap}
Let $S\leq D\leq P$ be finite subgroups and let $z\in D$ be such that $z+S$ has order $p$ in $D/S$. Let $\psi:D/S\to\Q/\Z$ be a homomorphism with $\psi(z+S)=1/p+\Z$, and let $p^M$ be the order of the image of its $p$-primary part $\psi_p$, that is, of the composition of $\psi$ with the projection of $\Q/\Z$ onto its $p$-component (so $M\geq1$). Let $t\in K$ with $pt=0$, $t\in p^{M-1}K$ and $t\notin D$. Then there is an injective homomorphism $g:D\to P$ with $\chi\circ g=\chi$ which is the identity on $S$, has $g(z)=z+t$, and satisfies $g(x)-x\in K$ for all $x\in D$. Moreover, let $S\leq S'\leq D$ with $S'/S$ cyclic and $z\in S'$. Then every $y\in g(D)\cap S'$ such that $y+S$ has order a power of $p$ lies in $S$. In particular, $g(D)\cap S'\cap K[p^k]=S\cap K[p^k]$ for every $k$.
\end{lemma}

\begin{proof}
Such a $\psi$ exists because $\Q/\Z$ is injective. Choose $w\in K$ with $p^{M-1}w=t$. Then $w$ has order $p^M$, so $\theta(p^{-M}+\Z)=w$ defines an isomorphism $\theta$ of the image of $\psi_p$, which is cyclic of order $p^M$, onto $\langle w\rangle$. Let $\delta$ be the composition of the quotient map $D\to D/S$, $\psi_p$ and $\theta$, and let $g=\mathrm{id}+\delta$. Then $\delta$ is a homomorphism of $D$ into $\langle w\rangle\subseteq K\subseteq\ker\chi$ which vanishes on $S$. So $\chi\circ g=\chi$, the map $g$ is the identity on $S$, and $g(x)-x\in K$ for all $x\in D$. Moreover, $\delta(z)=\theta(1/p+\Z)=p^{M-1}w=t$, and $g$ is injective: if $g(x)=0$, then $x=-\delta(x)\in\langle w\rangle\cap D$, and every non-zero subgroup of $\langle w\rangle$ contains $t\notin D$.

For the last claim, let $S\leq S'\leq D$ with $S'/S$ cyclic and $z\in S'$. Let $y=g(x)\in S'$ with $x\in D$. Then $\delta(x)=y-x\in\langle w\rangle\cap D=0$, so $y=x$ and $\psi_p(y+S)=0$ because $\theta$ is injective. Suppose that $y+S$ has order a power of $p$ and $y\notin S$. Then $\langle y+S\rangle$ is a non-zero $p$-subgroup of the cyclic group $S'/S$, so it contains the unique subgroup of order $p$ of $S'/S$, which is $\langle z+S\rangle$, as $z+S\in S'/S$ has order $p$. So $\psi_p(z+S)\in\langle\psi_p(y+S)\rangle=0$, which contradicts $\psi_p(z+S)=1/p+\Z$. Thus $y\in S$. The last statement follows, because the elements of $K[p^k]$ have order a power of $p$, and $g$ is the identity on $S$.
\end{proof}

In what follows, \emph{the swap} for $S$, $D$, $z$, $\psi$ and $t$ is a map $g=\mathrm{id}+\delta$ constructed as in this proof, for some $w\in K$ with $p^{M-1}w=t$ (in our constructions such a $w$ is found by search together with $t$). The last claim of Lemma \ref{lem:swap} holds for every such map, but not for every $g$ with the other properties: for instance, if $S=0$ and $D=\langle z\rangle\oplus\langle x\rangle$ with $z,x\in K[p]$, then the map with $g(z)=z+t$ and $g(x)=z$ has the other properties, and $z\in g(D)\cap\langle z\rangle$.

Since $\chi\circ g=\chi$ and $g(x)-x\in K$ for all $x\in D$, the swap maps $D\cap K$ into $K$; being a homomorphism, it maps $D\cap K[p^k]$ into $K[p^k]$ for every $k$.

\emph{Approximations to heights.} Put $K_s=K\cap\langle x_0,\dots,x_s\rangle$. This is a finite subgroup of $K$, the sequence $(K_s)$ is increasing with union $K$, and $p^nK_s$ is a finite subgroup of $p^nK$ for every $n$. Thus $z\in p^nK$ iff $z\in p^nK_s$ for some $s$, and the subgroups $p^nK_s$ are uniformly computable from $n$ and $s$. Our constructions will use the following threshold. Let $S\leq D_s$ be finite, let $k\geq1$, and let $\mu_1,\dots,\mu_m$ be homomorphisms defined on $S\cap K[p^k]$. Put
\[
N_s(S)=1+\max\{n:\ \text{some }z\in S\cap K[p^k]\cap p^nK_s\text{ has }\mu_i(z)\neq0\text{ for some }i\},
\]
where $\max\emptyset=-1$. (The set is finite, because $p^nK_s=0$ for large $n$.) The dependence of $N_s(S)$ on $k$ and on $\mu_1,\dots,\mu_m$ will always be clear from the context.

\begin{lemma}\label{lem:threshold}
\begin{enumerate}
\item $N_s(S)$ is computable from $s$, $S$ and the finite tables of the $\mu_i$, and all $\mu_i$ vanish on $S\cap K[p^k]\cap p^{N_s(S)}K_s$.
\item Suppose that $S$ and the $\mu_i$ do not depend on $s$ for $s\geq s_0$, and that every $\mu_i$ vanishes on $S\cap(p^\omega K)[p^k]$. Then $N_s(S)$ is non-decreasing and eventually constant for $s\geq s_0$; if $N$ is its limit, then every $\mu_i$ vanishes on $S\cap K[p^k]\cap p^NK$.
\end{enumerate}
\end{lemma}

\begin{proof}
(a) If some $z\in S\cap K[p^k]\cap p^{N_s(S)}K_s$ had $\mu_i(z)\neq0$, then $N_s(S)\geq1+N_s(S)$.

(b) Since the $K_s$ increase, so does $N_s(S)$. Every $z\in S\cap K[p^k]$ with $\mu_i(z)\neq0$ for some $i$ is not deep, so its height $h(z)$ in $K$ is finite, and $z\in p^nK_s$ implies $n\leq h(z)$. Hence $N_s(S)\leq1+\max h(z)$, the maximum taken over these finitely many $z$, and $N_s(S)$ is eventually constant. If $z\in S\cap K[p^k]\cap p^NK$ had $\mu_i(z)\neq0$, then $z\in p^NK_s$ for large $s$, and $N_s(S)\geq N+1$.
\end{proof}

The \emph{length function} of a partial computable map $\varphi_e$ from a computable group $C_i$ into the group $B$ that we build is defined as follows. Let $\ell(i,e,s)$ be the largest $n\leq s$ such that $\varphi_e$ converges within $s$ steps on all elements $c<n$ of $C_i$ to elements $(y,v)$ of $B$ with $y\in P'_s$; it is injective on these elements and respects every sum $c+c'<n$ of two of them; and every element of $B$ whose code is less than $n$ and whose first coordinate lies in $P'_s$ is among the values $\varphi_e(c)$, for elements $c<s$ of $C_i$, computed within $s$ steps. Let $\ell^*(i,e,s)=\max_{t\leq s}\ell(i,e,t)$. Since the diagram of $B$ never changes once it is defined, $\ell^*(i,e,s)$ is unbounded if and only if $\varphi_e$ is an isomorphism of $C_i$ onto $B$. (If $\varphi_e$ is not total, takes a value outside $B$, or is not injective or not additive, then $\ell(i,e,s)$ is bounded from some stage on; if it is not onto, some element of $B$ is never in its range, and $\ell(i,e,s)$ is bounded by the code of this element from the stage at which its first coordinate enters $P'$.)

\section{The first Ulm subgroup}\label{sec:first-ulm}

In this section we prove Theorem B, restated as Theorem \ref{thm:first-ulm}. We derive it from Theorem \ref{thm:obstruction}.

\begin{theorem}[Theorem B]\label{thm:first-ulm}
Let $G$ be a computable abelian group of finite computable dimension. Then $G$ has finite rank, and for every prime $p$ the group $p^\omega(T_p/D_p)$ is finite.
\end{theorem}

\begin{theorem}\label{thm:obstruction}
Let $G$ be a computable abelian group of finite rank and $p$ a prime. If $U_p(G)=p^\omega T_p(G)$ is not divisible and its socle $U_p(G)[p]$ is infinite, then $G$ has infinite computable dimension.
\end{theorem}

\begin{proof}[Proof of Theorem \ref{thm:first-ulm} from Theorem \ref{thm:obstruction}]
By Theorem \ref{thm:infrank}, $G$ has finite rank. Fix $p$, write $U=U_p(G)$, and let $T_p=D_p\oplus R$. If $U$ is divisible, then $U=D_p$, because $D_p\subseteq U$ and $U$ is a divisible subgroup of $T_p$; so $p^\omega(T_p/D_p)=0$ by \eqref{eq:first-ulm}. Otherwise $U[p]$ is finite by Theorem \ref{thm:obstruction}. Then $p^\omega R\leq U$ is a reduced $p$-group with finite socle, so it is finite by Lemma \ref{lem:std}(c), and $p^\omega(T_p/D_p)\cong p^\omega R$ is finite by \eqref{eq:first-ulm}.
\end{proof}

The rest of this section is devoted to the proof of Theorem \ref{thm:obstruction}. At the end of the section we note a consequence for Question 9.2 of \cite{Mel26}.

\subsection{Idea}\label{sec:first-ulm-idea}

The discussion in this subsection is informal, and it is not used in the proofs.

\emph{What the diagonalisation of \cite{Mel26} needs.} Recall the diagonalisation of \cite[Section 4]{Mel26}. It applies when $G\cong G/\langle a\rangle$ for some $a\in T_p(G)$ whose height is an infinite ordinal $\alpha$. It uses two consequences of this isomorphism: a c.e.\ supply of deep elements of order $p$, and a computable homomorphism $\lambda$ on the socle of $T_p(G)$ which vanishes on deep elements and, for every $j$, does not vanish on the elements of order $p$ of height at least $j$. If $G$ has finite computable dimension, then every Ulm invariant $u_\gamma(T_p)$ with $\gamma\geq\omega$ is finite \cite[Theorem 5.1]{Mel26}, and then $G\cong G/\langle a\rangle$ holds for a deep $a$ only when $a\in D_p$ \cite[Lemma 3.14]{Mel26}. So this method cannot exclude, for instance, a group of finite rank whose first Ulm subgroup $U=U_p(G)$ is isomorphic to $\bigoplus_{n\geq1}\Z_{p^n}$.

\emph{A certificate on a factor-group.} Suppose that $U$ is not divisible and that $U[p]$ is infinite. Choose $a\in U\setminus pU$ of least possible order $p^k$, and let $A=\langle a\rangle$. Then $A\cap p^kU=0$. The factor-group $G/A$ is a computable group, and for $y\in G/A$ with $p^ky=0$ we put
\[
\rho(y)=p^k\tilde y\in A,\qquad\text{where }\tilde y\text{ is any pre-image of }y.
\]
This is a computable homomorphism. If $y$ is deep in $G/A$, then $\tilde y$ can be chosen deep in $G$, and $\rho(y)\in A\cap p^kU=0$. On the other hand, for every $j$ there is $w$ with $p^{j+1}w=a$, and the image $y$ of $p^jw$ has order $p$, height at least $j$, and $\rho(y)=p^{k-1}a\neq0$. Thus $\rho$ is a certificate of the same kind as the homomorphism $\lambda$ of \cite{Mel26}: a non-zero value certifies that an element is not deep, and such certificates exist at elements of arbitrarily large finite height. The difficulty is that $\rho$ lives on $G/A$, which in general is not isomorphic to $G$.

\emph{The plan.} We proceed in three steps.
\begin{enumerate}[label=(\arabic*)]
\item If some computable copy $C$ of $G$ carries a computable homomorphism $\lambda$ on its socle with the two properties of $\rho$ (vanishing on deep elements, and not vanishing on $V_j(C)$ for any $j$), then $G$ has infinite computable dimension. This uses that $U[p]$ is infinite.
\item We build a computable copy $C^*$ of $G/A$ that carries two such homomorphisms $h_1,h_2$, which are moreover independent: for every $j$ there are elements of order $p$ and height at least $j$ on which $(h_1,h_2)$ takes every value in $(\Z_{p^k}[p])^2$.
\item We use $h_1$ to put the deleted cyclic group back: from $C^*$ and $h_1$ we compute a group $B$ with a surjection $\pi:B\to C^*$ whose kernel is cyclic of order $p^k$ and whose $\rho$ is $h_1$. An algebraic argument shows that $B\cong G$. Then $\lambda=h_2\circ\pi$ is the homomorphism needed in (1).
\end{enumerate}
Two homomorphisms are needed in (2) for the following reason. If $x\in B$ has order $p$, then $\pi(x)$ has a pre-image of order $p$, so $h_1(\pi(x))=p^kx=0$. Thus $h_1\circ\pi$ vanishes on the whole socle of $B$, and it is $h_2$ that provides the certificates on $B$.

\emph{Step (1) in isolation.} We build a computable copy $B'$ of $C$ which is not computably isomorphic to any member of a finite list of computable copies $C_0,\dots,C_{d-1}$, using the pair of $C$ as in \cite[Section 4.3]{Mel26}. To defeat a single computable map $\varphi_e:C_i\to B'$, the strategy of \cite{Mel26} waits for $\varphi_e$ to map a deep witness of $C_i$ into the part of $B'$ built so far, and then changes the representative of its image to a certified non-deep element. We have no c.e.\ supply of deep witnesses. Instead we use that an isomorphism must map the infinite group $U_p(C_i)[p]$ onto $U_p(B')[p]$, and we arrange that only finitely many elements of the socle of $B'$ are represented by deep elements of $C$. To do this, we go through the elements of the socle of $B'$ one at a time, and protect each of them in turn. Suppose that $S$ is the protected subgroup and that $y$ represents the next element of the socle. If the subgroup $S+\langle y\rangle$ contains an element $z\notin S$ of order $p$ with $\lambda(z)=0$, then $z$ might be deep, and we swap $z$ for $z+t$, where $t$ has order $p$ and $\lambda(t)\neq0$; then $\lambda(z+t)\neq0$ certifies that $z+t$ is not deep. Since we cannot decide which elements are deep, we restrict the search to elements $z$ that are seen to have height at least a threshold $N$, where $N$ is chosen so large that $\lambda$ vanishes on the elements of $S$ of height at least $N$. Then one swap suffices: after it, every element of order $p$ of $S+\langle y\rangle$ outside $S$ differs from a multiple of $z+t$ by an element of $S$, and if it also had height at least $N$ and $\lambda=0$, then the difference would be an element of $S$ of height at least $N$ with $\lambda\neq0$. We choose $t$ of height at least $N$, so that the threshold is not affected.

\emph{Interaction.} A strategy that went through the whole socle of $B'$ would act infinitely often, and it would destroy every attempt to make $B'\cong C$. So the strategy for $\varphi_e$ goes through only as many elements of the socle as the length of agreement between $\varphi_e$ and an isomorphism allows. If $\varphi_e$ is not an isomorphism, it acts finitely often, and the usual finite injury argument applies. If $\varphi_e$ is an isomorphism, then $B'\cong C$, and the strategy goes through the whole socle of $B'$. The strategy then acts only finitely often for each element of the socle, and the limit of the representatives maps the infinite group $U_p(B')[p]$ injectively into a finite subgroup of $C$, which is impossible.

\emph{Step (2) in isolation.} We again build a copy of $C=G/A$ through finite approximations to its pair. The values of $h$ are assigned to the elements of the copy that we build when they appear, and they never change; this makes $h$ computable. Only the representatives of these elements in $C$ change. To make $h$ take every value at elements of arbitrarily large finite height, at each stage we adjoin new cyclic subgroups and assign the required values to their elements of order $p$. To make $h$ vanish on deep elements, we use the certificate $g=\rho$ of $C$ as in Step (1): whenever the protected subgroup $S+\langle y\rangle$ contains an element $z$ of height at least the threshold with $g(z)=0$ and $h(z)\neq0$, we swap it for an element on which $g$ does not vanish. The threshold now refers to both $g$ and $h$. Since $h$ is defined on the subgroup of elements of order dividing $p^k$, we carry out the swap for the element of order $p$ modulo $S$ in the cyclic group generated by $z+S$; this element need not have order $p$ itself.

\emph{A problem with protecting the reference group.} To make the copy isomorphic to $C$, we also have to protect the elements of $C$ itself, so that every element of $C$ eventually has a fixed representative. But a protected element $x$ of $C$ cannot be swapped. If $x$ is deep and the number that currently represents it has a non-zero $h$-value, then $h$ would fail to vanish on a deep element. The solution is to swap the numbers instead of the elements: we move all current numbers away from $x$ by a swap, and then we adjoin $x$ again, with new numbers, and assign $h$-values to them which vanish on all elements of $S+\langle x\rangle$ seen to have height at least the threshold. The swap is chosen so that the moved subgroup has the same elements of order dividing $p^k$ in common with $S+\langle x\rangle$ as $S$ has, and so the old and the new values of $h$ do not conflict. Each such action requires that a new element of the finite group $S+\langle x\rangle$ is seen to have height at least the threshold, and so there are only finitely many of them.

\emph{Step (3).} Restoring the cyclic group with $h_1$ is a computable construction: we extend $h_1$ to a computable homomorphism $\gamma$ of $C^*$ into $\Zpinf$, and take $B=\{(y,v)\in C^*\times\Zpinf:p^kv=\gamma(y)\}$. The algebraic part is the statement that a group $H$ is determined up to isomorphism by $H/A_H$, if $A_H$ is a cyclic subgroup of order $p^k$ of the first Ulm subgroup with $A_H\cap p^kU_p(H)=0$. The two groups $G$ and $B$ give two homomorphisms $\rho$ on $(G/A)[p^k]$, both vanishing on deep elements and not vanishing on $V_j(G/A)$ for any $j$, and we have to find an automorphism of $G/A$ that carries one to the other. We do this by a back-and-forth argument through finitely generated subgroups $H$. The invariant is that the two homomorphisms agree on the elements of order dividing $p^k$ of the closure of $H$ in the $p$-adic topology; this closure can be strictly larger than the subgroup generated by $H$ and the deep elements.

\subsection{An obstruction to finite computable dimension}\label{sec:obstruction}

\begin{lemma}\label{lem:socle-obstruction}
Let $C$ be a computable group of finite rank and $p$ a prime, and let $U=U_p(C)$. Suppose that $U[p]$ is infinite, and that there is a computable homomorphism $\lambda:T_p(C)[p]\to\Z_p$ such that
\begin{equation}\label{eq:certificate}
\lambda(U[p])=0\qquad\text{and}\qquad \lambda(V_j(C))\neq0\quad\text{for every }j<\omega.
\end{equation}
Then $C$ has infinite computable dimension.
\end{lemma}

Suppose, towards a contradiction, that $C$ has only finitely many computable copies up to computable isomorphism, and let $C_0,\dots,C_{d-1}$ be a complete list of representatives. We build a computable copy $B$ of $C$ that is not computably isomorphic to any $C_i$. We use the notation of Section \ref{sec:frame}: $\bar b$ is a rational basis of $C$, $(P,\chi)$ is its pair, $K=\ker\chi\cap P_p$, and we build $(P',\chi')$, $D_s$ and $f_s$; $B$ is the pullback of $(P',\chi')$. Via the torsion lift, $K$ is identified with $T_p(C)$, and we write $\lambda(z)$ for $\lambda(\tilde z)$ when $z\in K[p]$. Similarly $K'$ is identified with $T_p(B)$. Note that $p^\omega K$ is identified with $U$, so the elements of $(p^\omega K)[p]$ are the deep elements of $K[p]$. We meet the requirements
\[
R_k:\quad \varphi_e\text{ is not an isomorphism from }C_i\text{ onto }B\qquad(k=\langle i,e\rangle,\ i<d,\ e\in\omega),
\]
and $R_k$ is an empty requirement if $k$ is not of this form. For $k=\langle i,e\rangle$ with $i<d$ we write $\ell^*(k,s)=\ell^*(i,e,s)$ for the length function of $\varphi_e$ (Section \ref{sec:frame}), and we put $\ell^*(k,s)=0$ if $R_k$ is empty. Let $c_0<c_1<\cdots$ be the non-zero elements of $K'[p]$ listed in increasing order; at stage $s$ we can list those that lie in $P'_s$.

\emph{Construction.} At stage $s$ we first perform the expansion step that adjoins $x_0,\dots,x_s$. Then we perform the following scan, with a current subgroup $S\leq D_s$, initially $S=0$. For $k=0,1,\dots,s$ in turn:
\begin{enumerate}[label=(\roman*)]
\item Replace $S$ by the subgroup generated by $S$, $x_k$, and $f_s^{-1}(k)$ if $k\in P'_s$.
\item For $n=0,1,\dots$ while $n<\ell^*(k,s)$ and $c_n\in P'_s$, \emph{treat} $c_n$ as follows. Let $y=f_s^{-1}(c_n)$, let $S'=S+\langle y\rangle$, and let $N=N_s(S)$ be the threshold of Section \ref{sec:frame}, taken with exponent $1$ in place of $k$ there and the single homomorphism $\lambda$ on $S\cap K[p]$. If there is
\begin{equation}\label{eq:obstruction-witness}
z\in(S'\cap K[p]\cap p^NK_s)\setminus S\quad\text{with}\quad\lambda(z)=0,
\end{equation}
then $R_k$ \emph{acts}: fix the least such $z$, choose a homomorphism $\psi:D_s/S\to\Q/\Z$ with $\psi(z+S)=1/p+\Z$, let $p^M$ be the order of the image of $\psi_p$, search for $t\in K$ with
\[
pt=0,\qquad\lambda(t)\neq0,\qquad t\in p^{\max(N,M-1)}K,\qquad t\notin D_s,
\]
perform the action given by the swap $\sigma$ of Lemma \ref{lem:swap} (so $\sigma$ is the identity on $S$ and $\sigma(z)=z+t$), and end the stage. Otherwise replace $S$ by $S'$ and continue.
\end{enumerate}
If no requirement acts, the stage ends after the scan.

The searches terminate. A homomorphism $\psi$ exists because $\Q/\Z$ is injective, and it can be found among the homomorphisms of the finite group $D_s/S$. For $t$, note that the finitely many elements $x\in D_s\cap K[p]$ with $\lambda(x)\neq0$ are not deep by \eqref{eq:certificate}, so they have finite heights. Let $j$ be larger than $\max(N,M-1)$ and than all these heights. By \eqref{eq:certificate} there is $t\in V_j$ with $\lambda(t)\neq0$, and such $t$ is not in $D_s$. The search for $t$ and for a $p^{\max(N,M-1)}$-th root of $t$ in $K$ is effective. Thus each stage is a finite computation, and $(P',\chi')$ and $B$ are computable.

\emph{Verification.} For $k$ and $n$ as in (ii), write $S_{k,n}[s]$ for the value of $S$ when $c_n$ is treated by $R_k$ at stage $s$, and $S_{k,n+1}[s]=S_{k,n}[s]+\langle f_s^{-1}(c_n)\rangle$.

\begin{lemma}\label{lem:obstruction-finite}
For every $k$, the requirement $R_k$ acts only finitely often, $\ell^*(k,s)$ is bounded, and there is a stage after which the values of $S$ at the beginning of the scan for $R_{k+1}$ do not change.
\end{lemma}

\begin{proof}
By induction on $k$. Let $s_0$ be a stage after which no $R_{k'}$ with $k'<k$ acts and $\ell^*(k',s)$ is constant for all $k'<k$; this exists by the inductive hypothesis. Every action after $s_0$ is an action of some $R_{k''}$ with $k''\geq k$, and it is the identity on the value of $S$ at the point of the scan where $R_{k''}$ acts, which contains the value of $S$ after step (i) for $R_k$. That value is generated by the elements $x_j$, $f_s^{-1}(j)$ for $j\leq k$, and the elements $f_s^{-1}(c_n)$ treated by the requirements $R_{k'}$ with $k'<k$. After some stage $s_1\geq s_0$, all of these are defined, and from then on they are fixed by every action. So the value $S_k$ of $S$ after step (i) for $R_k$ is the same at all stages $s\geq s_1$.

We claim the following, for every $n$ such that $n<\ell^*(k,s)$ and $c_n\in P'_s$ for all sufficiently large $s$: at all sufficiently large stages the scan reaches $c_n$, that is, $R_k$ treats $c_n$; there is a stage after which $R_k$ does not act while it treats one of $c_0,\dots,c_n$; after this stage $S_{k,n+1}[s]$ is constant, with value $S_{k,n+1}$; and
\begin{equation}\label{eq:no-deep}
S_{k,n+1}\cap(p^\omega K)[p]\subseteq S_{k,n}.
\end{equation}
We prove the claim by induction on $n$. The hypothesis of the claim also holds for every $n'<n$, because $\ell^*(k,s)$ is non-decreasing and $P'_s$ is an initial segment of $\omega$ (an expansion step gives the new elements the least unused numbers), so that $c_{n'}<c_n$ lies in $P'_s$ whenever $c_n$ does. We first show that the scan reaches $c_n$ at all sufficiently large stages. After $s_0$ no requirement $R_{k'}$ with $k'<k$ acts, so the scan reaches $R_k$ at every stage $s\geq\max(s_0,k)$. If $n>0$, the inductive hypothesis gives a stage after which $R_k$ does not act while it treats one of $c_0,\dots,c_{n-1}$. Since moreover $n<\ell^*(k,s)$ and $c_n\in P'_s$ at all large $s$, at every sufficiently large stage $R_k$ treats $c_0,\dots,c_{n-1}$ without acting, and then treats $c_n$. By the inductive hypothesis, or by the choice of $s_1$ if $n=0$, there is a stage $s_2\geq s_1$ after which $S_{k,n}=S_{k,n}[s]$ is constant, $R_k$ does not act while it treats one of $c_0,\dots,c_{n-1}$, and the scan reaches $c_n$. By \eqref{eq:certificate} and Lemma \ref{lem:threshold}(b), the threshold $N_s(S_{k,n})$ is eventually constant, with limit $N$, and $\lambda$ vanishes on $S_{k,n}\cap K[p]\cap p^NK$. Suppose that $R_k$ acts while treating $c_n$ at a stage $s\geq s_2$ after this threshold has settled, with witness $z$ and swap $\sigma$. Let $z'=\sigma(z)=z+t$. Then $\lambda(z')=\lambda(t)\neq0$, and $z'\in p^NK$ because $z\in p^NK_s$ and $t\in p^NK$. Also $z'\notin S_{k,n}$, because $\sigma$ is injective, is the identity on $S_{k,n}$, and $z\notin S_{k,n}$. After the action, $f_s^{-1}(c_n)=\sigma(y)$, so $z'\in S_{k,n}+\langle \sigma(y)\rangle$, and every later action, up to the next action of $R_k$ while treating $c_n$, is the identity on this group. We claim that $R_k$ never acts again while treating $c_n$. Otherwise, let $z''$ be a later witness \eqref{eq:obstruction-witness}. The group $(S_{k,n}+\langle \sigma(y)\rangle)/S_{k,n}$ is cyclic, so it has a unique subgroup of order $p$, and both $z'+S_{k,n}$ and $z''+S_{k,n}$ generate it. Hence $z'-az''\in S_{k,n}$ for some integer $a$. This element lies in $S_{k,n}\cap K[p]\cap p^NK$, so $\lambda(z'-az'')=0$; but $\lambda(z'-az'')=\lambda(z')\neq0$. Thus, after the threshold has settled, $R_k$ acts at most once while treating $c_n$, and after this $S_{k,n+1}[s]$ is constant.

To see \eqref{eq:no-deep}, suppose that $x\in S_{k,n+1}\cap(p^\omega K)[p]$ and $x\notin S_{k,n}$. Then $\lambda(x)=0$ and $x\in p^NK_s$ for all large $s$. So $x$ is a witness \eqref{eq:obstruction-witness} at every large stage at which the scan reaches $c_n$, and, as shown above, the scan reaches $c_n$ at every sufficiently large stage. This contradicts the fact that $R_k$ no longer acts while treating $c_n$, and proves the claim.

Now suppose that $\ell^*(k,s)$ is unbounded. Then $\varphi_e$ is an isomorphism of $C_i$ onto $B$, and in particular $U_p(B)[p]$ is infinite. Since $\ell^*(k,s)$ is non-decreasing and unbounded, and every $c_n$ lies in $P'_s$ from some stage on, every $n$ satisfies the hypothesis of the claim, so the claim applies to every $n$. Let $\tau(c_n)$ be the final value of $f_s^{-1}(c_n)$. Since finitely many of the $c_n$ are handled by a single isomorphism $f_s^{-1}$ at late stages, $\tau$ extends to an injective homomorphism of $K'[p]$ into $K[p]$ (with $\tau(0)=0$). We claim that $\tau$ maps deep elements to deep elements. Let $c\in K'[p]$ be deep and $m<\omega$. Then $c=p^my$ for some $y\in K'$. At all large stages $y\in P'_s$, and $p^mf_s^{-1}(y)=f_s^{-1}(c)=\tau(c)$, where $f_s^{-1}(y)\in K$ because $f_s^{-1}$ preserves the characters and the orders. Thus $\tau(c)\in p^mK$ for every $m$. By \eqref{eq:no-deep}, every deep element in the range of $\tau$ lies in $S_{k,0}$, which is finite. Since $(p^\omega K')[p]\cong U_p(B)[p]$ is infinite and $\tau$ is injective, this is a contradiction. So $\ell^*(k,s)$ is bounded.

Let $\ell=\lim_s\ell^*(k,s)$. If $\ell=0$, then from some stage on $R_k$ treats no element and does not act. Let $\ell>0$. The elements $c_0,\dots,c_{\ell-1}$ exist, because $K'[p]$ is infinite (at the start of stage $s$ the group $D_s$ contains $x_0,\dots,x_s$, and $f_s$ maps $(D_s\cap K)[p]$ onto $K'[p]\cap P'_s$; so $K'[p]$ has at least as many elements as $\langle x_0,\dots,x_s\rangle\cap K[p]$ for every $s$, and $K[p]$ contains the infinite group $U[p]$), and they lie in $P'_s$ from some stage on. So every $n<\ell$ satisfies the hypothesis of the claim, and by the claim for $n=\ell-1$, from some stage on $R_k$ treats $c_0,\dots,c_{\ell-1}$ at every stage without acting; it treats no $c_n$ with $n\geq\ell$ once $\ell^*(k,s)=\ell$. So $R_k$ acts only finitely often. After $s_1$, and after $\ell^*(k,s)$ has reached $\ell$, the elements $c_0,\dots,c_{\ell-1}$ have appeared, and the finitely many actions of $R_k$ have ceased, the values $S_{k,n}[s]$, $n\leq\ell$, are constant, and so is the value of $S$ at the beginning of the scan for $R_{k+1}$.
\end{proof}

\begin{lemma}\label{lem:obstruction-limit}
The limit $f=\lim_sf_s$ exists and is an isomorphism of pairs $(P,\chi)\to(P',\chi')$. Hence $B\cong C$.
\end{lemma}

\begin{proof}
By Lemma \ref{lem:obstruction-finite} and its proof, for every $k$ there is a stage after which no $R_{k'}$ with $k'<k$ acts and all later actions are the identity on a subgroup that contains $x_k$ and $f_s^{-1}(k)$. Hence $f_s(x_k)$ and $f_s^{-1}(k)$ are eventually constant, and the lemma follows from Lemma \ref{lem:frame-limit}.
\end{proof}

\begin{proof}[Proof of Lemma \ref{lem:socle-obstruction}]
By Lemma \ref{lem:obstruction-limit}, $B$ is a computable copy of $C$, and by Lemma \ref{lem:obstruction-finite} no $\varphi_e$ is an isomorphism of any $C_i$ onto $B$. This contradicts the choice of the list.
\end{proof}

\subsection{Duplicating a certificate}\label{sec:duplicate}

For $k\geq1$ and $b\geq1$ we identify $\Z_{p^k}=\Z/p^k\Z$ with the subgroup $\Zpinf[p^k]$ of $\Zpinf$ via $1\mapsto p^{-k}+\Z$; thus $\Z_{p^k}\leq\Z_{p^m}$ for $k\leq m$, and on residues this inclusion is $c\mapsto p^{m-k}c$. We write $e_1,\dots,e_b$ for the standard generators of $(\Z_{p^k})^b$. Note that $V_j(C)$ consists of elements $x$ with $px=0$, so every homomorphism into $(\Z_{p^k})^b$ maps it into $(\Z_{p^k}[p])^b$.

\begin{lemma}\label{lem:duplicate}
Let $C$ be a computable group of finite rank, $p$ a prime, $k\geq1$ and $U=U_p(C)$. Suppose that there is a computable homomorphism $g:T_p(C)[p^k]\to\Z_{p^k}$ with
\begin{equation}\label{eq:g-certificate}
g(U[p^k])=0\qquad\text{and}\qquad g(V_j(C))=\Z_{p^k}[p]\quad\text{for every }j<\omega.
\end{equation}
Then for every $b\geq1$ there are a computable copy $C^*$ of $C$ and a computable homomorphism $h:T_p(C^*)[p^k]\to(\Z_{p^k})^b$ with
\begin{equation}\label{eq:h-certificate}
h(U_p(C^*)[p^k])=0\qquad\text{and}\qquad h(V_j(C^*))=(\Z_{p^k}[p])^b\quad\text{for every }j<\omega.
\end{equation}
\end{lemma}

We use the notation of Section \ref{sec:frame} for $C$, and we write $g(z)$ for $g(\tilde z)$ when $z\in K[p^k]$. Besides $(P',\chi')$, $D_s$ and $f_s$ we build a homomorphism $h':K'[p^k]\to(\Z_{p^k})^b$: at each stage, $h'$ is defined on $K'[p^k]\cap P'_s$, and a value of $h'$, once defined, never changes. At stage $s$ we write $h_s=h'\circ f_s$ for the transported homomorphism on $D_s\cap K[p^k]$; only the transported values change, when the identification $f_s$ changes. Every homomorphism from a subgroup of a finite group $E$ with $p^kE=0$ into $(\Z_{p^k})^b$ extends to $E$: it extends to a homomorphism into the divisible group $\Zpinf^b$, which takes values in $\Zpinf^b[p^k]=(\Z_{p^k})^b$ because $p^kE=0$. An extension can be found by search. We use this without comment whenever we extend $h'$.

We have requirements $R_m$, $m\in\omega$. For $m=2n$ the requirement $R_{2n}$ protects the element $f_s^{-1}(n)$ that represents the number $n$, and for $m=2n+1$ the requirement $R_{2n+1}$ protects the element $x_n$ of $P$.

\emph{Construction.} Stage $s$ consists of three steps.

\emph{Step 1: expansion.} Perform the expansion step that adjoins $x_0,\dots,x_s$, and extend $h'$ to the new elements of $K'[p^k]$.

\emph{Step 2: new values.} If $s\geq k-1$, then for $c=1,\dots,b$ in turn: search for $v\in K$ such that $p^sv\notin D$ (the current domain), $p^{s+1}v=0$ and $g(p^sv)\neq0$. Adjoin $v$ by an expansion step. Since $p^sv\notin D$ generates the subgroup of order $p$ of $\langle v\rangle$, we have $D\cap\langle v\rangle=0$ and $(D+\langle v\rangle)\cap K[p^k]=(D\cap K[p^k])\oplus\langle p^{s+1-k}v\rangle$. Extend $h'$ by $h'(f(p^{s+1-k}v))=e_c$, so that $h'(f(p^sv))=p^{k-1}e_c$.

\emph{Step 3: the scan.} Let $S=0$. For $m=0,1,\dots,2s+1$ in turn, let $y=f_s^{-1}(n)$ if $m=2n$ and $n\in P'_s$, and $y=x_n$ if $m=2n+1$; if $m=2n$ and $n\notin P'_s$, go to the next $m$. Let $S'=S+\langle y\rangle$, and let $N=N_s(S)$ be the threshold of Section \ref{sec:frame} for $k$ and the homomorphisms $g$ and $h_s$ on $S\cap K[p^k]$. We say that $R_m$ \emph{requires attention} if there is
\begin{equation}\label{eq:duplicate-witness}
z\in S'\cap K[p^k]\cap p^NK_s\quad\text{with}\quad g(z)=0\ \text{and}\ h_s(z)\neq0.
\end{equation}
If $R_m$ does not require attention, replace $S$ by $S'$ and go to the next $m$. Otherwise $R_m$ \emph{acts} as follows, and the stage ends.

Fix the least such $z$. By Lemma \ref{lem:threshold}(a), $z\notin S$. Let $p^l$, $l\geq1$, be the order of $z+S$ in $S'/S$, and let $u=p^{l-1}z$. Thus $u\in K[p^k]\cap p^NK_s$, $g(u)=0$, and $u+S$ generates the unique subgroup of order $p$ of $S'/S$. Choose $\psi:D/S\to\Q/\Z$ with $\psi(u+S)=1/p+\Z$, let $p^M$ be the order of the image of $\psi_p$, and search for $t\in K$ with
\[
pt=0,\qquad g(t)\neq0,\qquad t\in p^{\max(N,M-1)}K,\qquad t\notin D.
\]
Perform the action given by the swap $\sigma$ of Lemma \ref{lem:swap} with $z$ replaced by $u$; so $\sigma$ is the identity on $S$ and $\sigma(u)=u+t$. The values of $h'$ do not change, so the transported homomorphism becomes $h'\circ f\circ\sigma^{-1}$ on $\sigma(D)\cap K[p^k]$. If $m=2n$, nothing else is done. If $m=2n+1$, we also adjoin $S'$ again, as follows. By Lemma \ref{lem:swap}, $\sigma(D)\cap S'\cap K[p^k]=S\cap K[p^k]$. Choose a homomorphism $\eta:S'\cap K[p^k]\to(\Z_{p^k})^b$ that agrees with $h_s$ on $S\cap K[p^k]$ and vanishes on $S'\cap K[p^k]\cap p^NK_s$; this is possible because $h_s$ vanishes on $S\cap K[p^k]\cap p^NK_s$ by Lemma \ref{lem:threshold}(a). The homomorphisms $\eta$ and the transported homomorphism on $\sigma(D)\cap K[p^k]$ agree on the intersection of their domains, which is $S\cap K[p^k]$; so together they define a homomorphism on the sum of their domains, and we extend it to $(\sigma(D)+S')\cap K[p^k]$. Now perform the expansion step that adjoins $S'$ to $\sigma(D)$, and define $h'$ on the new elements of $K'[p^k]$ so that the transported homomorphism is this extension.

The searches terminate: for $\psi$ as in Section \ref{sec:obstruction}; for $v$ and $t$ as in Section \ref{sec:obstruction}, using \eqref{eq:g-certificate} and the fact that the finitely many elements $x\in D\cap K[p]$ with $g(x)\neq0$ are not deep (if $t\in V_j$, $j\geq s$, has $g(t)\neq0$ and $t=p^jw$, then $v=p^{j-s}w$ satisfies $p^sv=t$). Thus $(P',\chi')$ and $h'$ are computable.

\emph{Verification.} For $m\leq2s+1$ write $S_m[s]$ for the value of $S$ when $R_m$ is considered at stage $s$, and $S_{m+1}[s]=S_m[s]+\langle y\rangle$, where $y$ is the element protected by $R_m$.

\begin{lemma}\label{lem:duplicate-finite}
For every $m$ there is a stage $s_m$, with $s_m\geq s_{m-1}$ if $m\geq1$, such that $R_m$ does not act at any stage $s\geq s_m$, every action at a stage $s\geq s_m$ is the identity on $S_{m+1}[s]$, and $S_{m+1}[s]$ is constant for $s\geq s_m$, with limit $S_{m+1}$; the transported homomorphism $h_s$ is constant on $S_{m+1}\cap K[p^k]$ for $s\geq s_m$; and, for $s\geq s_m$, it vanishes on $S_{m+1}\cap(p^\omega K)[p^k]$.
\end{lemma}

\begin{proof}
By induction on $m$. Let $s'\geq s_{m-1}$ (or $s'=0$ if $m=0$) be a stage after which $S_m=S_m[s]$ is constant and $h_s$ is constant on $S_m\cap K[p^k]$; for $m=2n$ we also require $n\in P'_{s'}$. Every action after $s'$ is an action of some $R_{m'}$ with $m'\geq m$, and it is the identity on $S_m$; by the inductive hypothesis $h_s$ vanishes on $S_m\cap(p^\omega K)[p^k]$, and $g$ vanishes on $(p^\omega K)[p^k]$ by \eqref{eq:g-certificate}. By Lemma \ref{lem:threshold}(b), $N_s(S_m)$ is eventually constant, with limit $N$, and $g$ and $h_s$ vanish on $S_m\cap K[p^k]\cap p^NK$. Let $s''\geq s'$ be a stage after which $N_s(S_m)=N$.

\emph{Case $m=2n$.} Suppose that $R_m$ acts at a stage $s\geq s''$, with elements $y$, $u$ and swap $\sigma$, and let $u'=\sigma(u)=u+t$. Then $g(u')=g(t)\neq0$, $u'\in K[p^k]\cap p^NK$, and $u'\notin S_m$. After the action $f_s^{-1}(n)=\sigma(y)$, the new value of $S_{m+1}$ is $S_m+\langle\sigma(y)\rangle$, it contains $u'$, and $u'+S_m$ generates its unique subgroup of order $p$ modulo $S_m$. Every later action, up to the next action of $R_m$, is an action of some $R_{m'}$ with $m'>m$ at a stage $s'''$, and it is the identity on $S_{m'}[s''']\supseteq S_{m+1}[s''']$; as the scan at stage $s'''$ passes $R_m$ without action, $S_{m+1}[s''']=S_m+\langle f^{-1}(n)\rangle$. By induction on these actions, $f^{-1}(n)$ stays equal to $\sigma(y)$ until the next action of $R_m$. We claim that $R_m$ does not act again. Otherwise let $z$ be a later witness \eqref{eq:duplicate-witness}. Then $z\notin S_m$ by Lemma \ref{lem:threshold}(b), since $h_s(z)\neq0$ and $z\in p^NK$. As $(S_m+\langle\sigma(y)\rangle)/S_m$ is cyclic, $u'+S_m$ lies in the subgroup generated by $z+S_m$; so $u'-az\in S_m$ for some integer $a$. This element lies in $S_m\cap K[p^k]\cap p^NK$, so $g(u'-az)=0$. But $g(u'-az)=g(u')\neq0$. So $R_m$ acts at most once after $s''$.

\emph{Case $m=2n+1$.} Here $S_{m+1}=S_m+\langle x_n\rangle$ does not change. Suppose that $R_m$ acts at stages $s''\leq s^{(1)}<s^{(2)}$, and at no stage strictly between them. After the action at $s^{(1)}$, the transported homomorphism vanishes on $Y=S_{m+1}\cap K[p^k]\cap p^NK_{s^{(1)}}$. Between $s^{(1)}$ and $s^{(2)}$ only requirements $R_{m'}$ with $m'>m$ act, and their actions are the identity on $S_{m+1}$; so the transported homomorphism on $S_{m+1}$ does not change. At $s^{(2)}$ there is a witness $z\in S_{m+1}\cap K[p^k]\cap p^NK_{s^{(2)}}$ with $h_{s^{(2)}}(z)\neq0$, so $z\notin Y$. Thus the subgroups $S_{m+1}\cap K[p^k]\cap p^NK_s$ of the finite group $S_{m+1}$ strictly increase between consecutive actions after $s''$, and $R_m$ acts only finitely often.

In both cases, let $s_m\geq s''$ be a stage such that $R_m$ does not act at any stage $s\geq s_m$. After $s_m$ every action is an action of some $R_{m'}$ with $m'>m$, and it is the identity on $S_{m+1}$; so $S_{m+1}[s]$ and the transported homomorphism on $S_{m+1}\cap K[p^k]$ are constant for $s\geq s_m$. Finally, suppose that $z\in S_{m+1}\cap(p^\omega K)[p^k]$ has $h_s(z)\neq0$ at some stage $s\geq s_m$, and hence at all such stages. Then $g(z)=0$ by \eqref{eq:g-certificate}, and $z\in p^NK_s$ for all large $s$. At every large stage the scan reaches $R_m$ (no requirement $R_{m'}$ with $m'<m$ acts after $s'$), and $z$ is a witness \eqref{eq:duplicate-witness}. So $R_m$ acts at a stage $s\geq s_m$, a contradiction.
\end{proof}

\begin{proof}[Proof of Lemma \ref{lem:duplicate}]
For each $n$, the elements $f_s^{-1}(n)$ and $x_n$ are in $S_{2n+2}$ for $s\geq s_{2n+1}$, and, by Lemma \ref{lem:duplicate-finite}, every later action is the identity on $S_{2n+2}$. By Lemma \ref{lem:frame-limit}, $f=\lim_sf_s$ is an isomorphism of pairs $(P,\chi)\to(P',\chi')$; let $C^*$ be the pullback of $(P',\chi')$. It is a computable copy of $C$, and we define $h$ on $T_p(C^*)[p^k]$ through the torsion lift by $h(\tilde y)=h'(y)$ for $y\in K'[p^k]$. This is computable, because $h'(y)$ is defined at the stage at which $y$ enters $P'$.

Let $y\in K'[p^k]$ be deep, say $y=n$. Then $f^{-1}(n)$ is deep, because $f$ restricts to an isomorphism of $K$ onto $K'$. Also $f^{-1}(n)=f_s^{-1}(n)\in S_{2n+1}$ for $s\geq s_{2n}$, and $h'(n)=h_s(f^{-1}(n))=0$ by Lemma \ref{lem:duplicate-finite}. So $h(U_p(C^*)[p^k])=0$.

Let $j<\omega$ and $1\leq c\leq b$. For every $s\geq\max(j,k-1)$, Step 2 at stage $s$ produces numbers $y=f(v)$ and $f(p^sv)=p^sy$ in $K'$, and $h'(p^sy)=p^{k-1}e_c$. These numbers and the equation $p^s\cdot y=p^sy$ in $P'$ never change, so $p^sy\in V_s(K')\subseteq V_j(K')$. Hence $h(V_j(C^*))$ contains $p^{k-1}e_c$ for every $c$, and it is the subgroup $(\Z_{p^k}[p])^b$.
\end{proof}

\subsection{Deleting and restoring a cyclic subgroup}\label{sec:delete-restore}

For a surjective homomorphism $\pi:H\to C$ whose kernel $A_H$ is a cyclic $p$-group of order $p^k$ with a fixed generator $a_H$, we identify $A_H$ with $\Z_{p^k}$ via $a_H\mapsto1$, and define
\begin{equation}\label{eq:rho}
\rho_\pi:C[p^k]\to\Z_{p^k},\qquad\rho_\pi(y)=p^k\tilde y,\quad\text{where }\pi(\tilde y)=y.
\end{equation}
The value does not depend on $\tilde y$, because $p^kA_H=0$, and it lies in $A_H$ because $\pi(p^k\tilde y)=p^ky=0$. Clearly $\rho_\pi$ is a homomorphism, and it is computable when $H$, $C$ and $\pi$ are computable (we search for a pre-image). Note that $C[p^k]=T_p(C)[p^k]$, and that a pre-image of an element of $T_p(C)$ lies in $T_p(H)$, as $A_H$ is a $p$-group.

\begin{lemma}\label{lem:rho}
Let $\pi:H\to C$ be as above, and suppose that
\begin{equation}\label{eq:I3}
A_H\subseteq U_p(H)\qquad\text{and}\qquad A_H\cap p^kU_p(H)=0.
\end{equation}
Then $\rho_\pi(U_p(C)[p^k])=0$ and $\rho_\pi(V_j(C))=\Z_{p^k}[p]$ for every $j<\omega$.
\end{lemma}

\begin{proof}
By \eqref{eq:quotient-heights}, $U_p(C)=\pi(U_p(H))$. So if $y\in U_p(C)[p^k]$, then $y=\pi(\tilde y)$ for some $\tilde y\in U_p(H)$, and $\rho_\pi(y)=p^k\tilde y\in A_H\cap p^kU_p(H)=0$. Fix $j$. Since $a_H\in U_p(H)\subseteq p^{j+1}T_p(H)$, there is $w\in T_p(H)$ with $p^{j+1}w=a_H$. Let $y=\pi(p^jw)$. Then $py=\pi(a_H)=0$, $y\in p^jT_p(C)$ by \eqref{eq:quotient-heights}, and $\rho_\pi(y)=p^kp^jw=p^{k-1}a_H\neq0$. Since $V_j(C)$ consists of elements $x$ with $px=0$, $\rho_\pi(V_j(C))$ is a subgroup of the group $\Z_{p^k}[p]$ of order $p$, and it contains $p^{k-1}$; so it is $\Z_{p^k}[p]$.
\end{proof}

\begin{lemma}\label{lem:delete}
Let $G$ be a group, $p$ a prime and $U=U_p(G)$, and suppose that $U$ is not divisible. Let $a\in U\setminus pU$ have the least order $p^k$ among the elements of $U\setminus pU$, and let $A=\langle a\rangle$. Then $A\cap p^kU=0$. Consequently, the quotient map $q:G\to G/A$ satisfies \eqref{eq:I3}.
\end{lemma}

\begin{proof}
Note that $U\setminus pU\neq\emptyset$: if $U=pU$, then the $p$-group $U$ is divisible. Suppose that $A\cap p^kU\neq0$. Then $A\cap p^kU$ contains the unique subgroup of order $p$ of $A$, so $p^{k-1}a=p^kx$ for some $x\in U$. Let $a'=a-px$. Then $a'\in U$, $a'\notin pU$ (as $a\notin pU$), and $p^{k-1}a'=0$. So $a'$ has smaller order than $a$, a contradiction.
\end{proof}

\begin{lemma}\label{lem:restore}
Let $C$ be a computable group of finite rank, $p$ a prime and $k\geq1$, and let $h_1:T_p(C)[p^k]\to\Z_{p^k}$ be a computable homomorphism with $h_1(U_p(C)[p^k])=0$ and $h_1(V_j(C))=\Z_{p^k}[p]$ for every $j<\omega$. Then there are a computable group $H$ and a computable surjective homomorphism $\pi:H\to C$ whose kernel $A_H$ is cyclic of order $p^k$, such that \eqref{eq:I3} holds and $\rho_\pi=h_1$ for a suitable generator $a_H$ of $A_H$.
\end{lemma}

\begin{proof}
First we extend $h_1$ to a computable homomorphism $\gamma:C\to\Zpinf$. Fix a rational basis $\bar b$ of $C$, let $(P,\chi)$ be the pair of $(C,\bar b)$, $K=\ker\chi\cap P_p$, and let $x_0,x_1,\dots$ be a computable enumeration of $P_p$. Let $E_s=\langle x_0,\dots,x_s\rangle$; these are finite subgroups of $P_p$ with union $P_p$. Transport $h_1$ to $K[p^k]$ via the torsion lift. We define homomorphisms $\gamma_s:E_s\to\Zpinf$ that extend each other and agree with $h_1$ on $E_s\cap K[p^k]$, starting with the zero map $\gamma_{-1}$ on $E_{-1}=0$. Given $\gamma_s$, the maps $\gamma_s$ and $h_1|_{E_{s+1}\cap K[p^k]}$ agree on $E_s\cap K[p^k]$, the intersection of their domains, so they define a homomorphism on $E_s+(E_{s+1}\cap K[p^k])$; we extend it to $E_{s+1}$ by divisibility of $\Zpinf$, and we can find an extension by search, since $E_{s+1}$ is finite and the values may be taken in $\Zpinf[p^m]$ when $p^mE_{s+1}=0$. Let $\gamma_P=\bigcup_s\gamma_s$, and let $\gamma(g)=\gamma_P((g+F)_p)$ for $g\in C$. Then $\gamma$ is a computable homomorphism, and for $g\in T_p(C)$ the element $(g+F)_p=g+F$ is the element of $K$ whose torsion lift is $g$; so $\gamma$ extends $h_1$.

Let $H=\{(y,v)\in C\times\Zpinf:p^kv=\gamma(y)\}$ and $\pi(y,v)=y$. The group $H$ is a computable subgroup of the computable group $C\times\Zpinf$, and $\pi$ is onto because $\Zpinf$ is divisible. Its kernel $A_H=\{0\}\times\Zpinf[p^k]$ is cyclic of order $p^k$; let $a_H=(0,p^{-k}+\Z)$, so that $A_H$ is identified with $\Z_{p^k}=\Zpinf[p^k]$ via its second coordinate. For $y\in C[p^k]$ and a pre-image $(y,v)$, we have $p^k(y,v)=(0,\gamma(y))=(0,h_1(y))$; so $\rho_\pi=h_1$.

We check \eqref{eq:I3}. Fix $j$. By hypothesis there is $y\in V_j(C)$ with $h_1(y)\neq0$. Write $y=p^jy_0$ with $y_0\in T_p(C)$, choose a pre-image $w_0$ of $y_0$, and let $x=p^jw_0$; this is a pre-image of $y$, and $w_0\in T_p(H)$. Then $px\in A_H$ and $p^{k-1}(px)=p^kx=h_1(y)\neq0$, so $px$ has order $p^k$ and generates $A_H$. Since $px=p^{j+1}w_0\in p^{j+1}T_p(H)$, we get $A_H\subseteq p^{j+1}T_p(H)$ for every $j$, that is, $A_H\subseteq U_p(H)$. Finally, let $x\in U_p(H)$ with $p^kx\in A_H$. Then $\pi(x)\in U_p(C)$ (homomorphisms do not decrease heights) and $p^k\pi(x)=0$, so $p^kx=\rho_\pi(\pi(x))=h_1(\pi(x))=0$. Thus $A_H\cap p^kU_p(H)=0$.
\end{proof}

\subsection{The algebra of restoration}\label{sec:interpolation}

In this subsection $P$ is an arbitrary countable group, $p$ a prime and $k\geq1$. Put
\[
W=P[p^k],\qquad Y=W\cap p^\omega P,\qquad V_j=V_j(P)\quad(j<\omega).
\]
A root of a $p$-torsion element by a power of $p$ is again $p$-torsion; thus $Y=U_p(P)[p^k]$ and $V_j=(p^jP)[p]$. For a subgroup $H\leq P$ let $\cl H=\bigcap_{n<\omega}(H+p^nP)$ be its closure in the $p$-adic topology of $P$ \cite[Section 7]{Fuchs}. Note that $W\cap\cl0=Y$, and that every automorphism $\beta$ of $P$ preserves $W$, $Y$, the $V_j$, and satisfies $\beta(\cl H)=\cl{\beta(H)}$. We consider homomorphisms $\rho:W\to\Z_{p^k}$ such that
\begin{equation}\label{eq:I1}
\rho(Y)=0\qquad\text{and}\qquad\rho(V_j)=\Z_{p^k}[p]\quad\text{for every }j<\omega.
\end{equation}

\begin{lemma}\label{lem:closure}
Let $H\leq P$ be generated by $r$ elements. Then $|(W\cap\cl H)/Y|\leq p^{kr}$. If also $H\leq H'\leq P$ and $H'$ is finitely generated, then $W\cap\cl{H'}\cap(H+p^mP)=W\cap\cl H$ for all sufficiently large $m$.
\end{lemma}

\begin{proof}
For every $n$, the image of $W\cap\cl H$ in $P/p^nP$ lies in the image of $H$, which is a $p$-group with at most $r$ generators, and it consists of elements of order dividing $p^k$. Such elements form a group of at most $p^{kr}$ elements. So the subgroups $W\cap\cl H\cap p^nP$ of $W\cap\cl H$ have index at most $p^{kr}$. They decrease with $n$, so they are eventually constant, and their intersection is $W\cap\cl H\cap p^\omega P=Y$ (note that $Y\subseteq W\cap\cl H$). This proves the first claim.

For the second claim, the groups $X_m=W\cap\cl{H'}\cap(H+p^mP)$ decrease with $m$, contain $W\cap\cl H\supseteq Y$, and their intersection is $W\cap\cl H$, because $\cl H\subseteq\cl{H'}$. By the first claim, the $X_m/Y$ are subgroups of the finite group $(W\cap\cl{H'})/Y$, so the sequence is eventually constant, equal to its intersection.
\end{proof}

\begin{lemma}\label{lem:automorphism-step}
Let $H\leq H'\leq P$ be finitely generated, and let $\rho,\rho':W\to\Z_{p^k}$ satisfy \eqref{eq:I1} and agree on $W\cap\cl H$. Then there is an automorphism $\theta$ of $P$ which is the identity on $H$, satisfies $\theta(x)-x\in T_p(P)$ for all $x\in P$, and has $\rho'\circ\theta=\rho$ on $W\cap\cl{H'}$.
\end{lemma}

\begin{proof}
By Lemma \ref{lem:closure}, choose $m\geq k$ with $W\cap\cl{H'}\cap(H+p^mP)=W\cap\cl H$. Recall from Section \ref{sec:duplicate} that $\Z_{p^k}\leq\Z_{p^m}$, the inclusion being $c\mapsto p^{m-k}c$ on residues. The homomorphism $\rho-\rho'$ on $W\cap\cl{H'}$, with values in $\Z_{p^k}\leq\Z_{p^m}$, vanishes on $W\cap\cl{H'}\cap(H+p^mP)=W\cap\cl H$, so it induces a homomorphism on a subgroup of $P/(H+p^mP)$. Since $\Zpinf$ is divisible, it extends to $P/(H+p^mP)$, and since $p^m$ annihilates this group, the extension takes values in $\Zpinf[p^m]=\Z_{p^m}$. Composing with the quotient map, we obtain a homomorphism $\psi:P\to\Z_{p^m}$ with $\psi(H+p^mP)=0$ and $\psi(z)=\rho(z)-\rho'(z)$ for $z\in W\cap\cl{H'}$.

By \eqref{eq:I1} there is $t\in V_{2m-1}$ with $\rho'(t)=p^{k-1}$. Write $t=p^{2m-1}v$; then $v\in T_p(P)$. Put $w=p^mv$. Then $w\in p^mP$, $p^mw=0$, $p^{m-1}w=t$, and $p^{m-k}w\in W$. Since $p^{k-1}\rho'(p^{m-k}w)=\rho'(t)=p^{k-1}$, the element $\rho'(p^{m-k}w)$ is a unit of $\Z_{p^k}$. Replacing $w$ by $cw$ for an integer $c$ coprime to $p$ that represents its inverse, we may assume that $\rho'(p^{m-k}w)=1$; still $w\in p^mP$, $p^mw=0$, and $\psi(w)=0$. Define $\theta(x)=x+\psi(x)w$. This is a well-defined endomorphism, since $p^mw=0$, and it is an automorphism with inverse $x\mapsto x-\psi(x)w$, because $\psi(w)=0$. It is the identity on $H$, and $\theta(x)-x\in\langle w\rangle\subseteq T_p(P)$. For $z\in W\cap\cl{H'}$ let $c_z\in\Z$ represent $\rho(z)-\rho'(z)$ in $\Z/p^k\Z$; on residues modulo $p^m$, $\psi(z)=p^{m-k}c_z$. Then $\theta(z)=z+c_zp^{m-k}w$, and
\[
\rho'(\theta(z))=\rho'(z)+c_z\rho'(p^{m-k}w)=\rho'(z)+\bigl(\rho(z)-\rho'(z)\bigr)=\rho(z).\qedhere
\]
\end{proof}

\begin{lemma}\label{lem:interpolation}
Let $\rho_1,\rho_2:W\to\Z_{p^k}$ satisfy \eqref{eq:I1}. Then there is an automorphism $\alpha$ of $P$ with $\alpha(x)-x\in T_p(P)$ for all $x\in P$ and $\rho_2\circ\alpha=\rho_1$ on $W$.
\end{lemma}

\begin{proof}
We build automorphisms $\beta_i$ of $P$ and finitely generated subgroups $H_i\leq P$, $i<\omega$, such that $\beta_i(x)-x\in T_p(P)$ for all $x$, $\rho_2\circ\beta_i=\rho_1$ on $W\cap\cl{H_i}$, and $\beta_{i+1}$ agrees with $\beta_i$ on $H_i$. Start with $\beta_0=\mathrm{id}$ and $H_0=0$; then $W\cap\cl{H_0}=Y$, on which $\rho_1$ and $\rho_2$ vanish. Fix an enumeration $q_0,q_1,\dots$ of $P$.

At step $i=2n$ let $H'=H_i+\langle q_n\rangle$. The homomorphisms $\rho_1$ and $\rho_2\circ\beta_i$ satisfy \eqref{eq:I1}, because $\beta_i$ preserves $W$, $Y$ and the $V_j$, and they agree on $W\cap\cl{H_i}$. Lemma \ref{lem:automorphism-step} gives $\theta$, and we put $\beta_{i+1}=\beta_i\circ\theta$ and $H_{i+1}=H'$.

At step $i=2n+1$ we work with the inverses. The homomorphisms $\rho_2$ and $\rho_1\circ\beta_i^{-1}$ satisfy \eqref{eq:I1} and agree on $W\cap\cl{\beta_i(H_i)}=\beta_i(W\cap\cl{H_i})$. Lemma \ref{lem:automorphism-step}, applied to $\beta_i(H_i)\leq\beta_i(H_i)+\langle q_n\rangle$, gives an automorphism $\theta$ which is the identity on $\beta_i(H_i)$ and has $\rho_1\circ\beta_i^{-1}\circ\theta=\rho_2$ on $W\cap\cl{\beta_i(H_i)+\langle q_n\rangle}$. Put $\beta_{i+1}=\theta^{-1}\circ\beta_i$ and $H_{i+1}=\beta_{i+1}^{-1}(\beta_i(H_i)+\langle q_n\rangle)$. Then $\beta_{i+1}$ agrees with $\beta_i$ on $H_i$, $H_{i+1}\supseteq H_i$, $q_n\in\beta_{i+1}(H_{i+1})$, and for $z\in W\cap\cl{H_{i+1}}$ the element $z'=\beta_{i+1}(z)$ lies in $W\cap\cl{\beta_i(H_i)+\langle q_n\rangle}$, so $\rho_2(\beta_{i+1}(z))=\rho_2(z')=\rho_1(\beta_i^{-1}\theta(z'))=\rho_1(z)$.

Let $\alpha=\bigcup_i\beta_i|_{H_i}$. Every $x\in P$ lies in some $H_i$ and in some $\beta_i(H_i)$; so $\alpha$ is an automorphism of $P$, and $\alpha(x)-x\in T_p(P)$. If $z\in W$, then $z\in H_i\subseteq\cl{H_i}$ for some $i$, and $\rho_2(\alpha(z))=\rho_2(\beta_i(z))=\rho_1(z)$.
\end{proof}

The closure in the invariant cannot be replaced by $(W\cap H)+Y$. Let $P=\Z[1/p]d\oplus\langle x\rangle\oplus\bigoplus_{i\geq1}\Z_{p^i}$, where $x$ has order $p$, let $k=1$ and $H=\langle d+x\rangle$. Then $Y=0$ and $W\cap H=0$, but $x\in\cl H$, because $x=(d+x)-p^n(p^{-n}d)$ for every $n$. An automorphism that is the identity on $H$ fixes $pd=p(d+x)$, hence fixes $d$ (since it preserves $p^\omega P=\Z[1/p]d$, on which multiplication by $p$ is injective), and hence fixes $x$. Two homomorphisms $W\to\Z_p$ that take the value $1$ at a fixed generator of the socle of each cyclic summand $\Z_{p^i}$, and the values $0$ and $1$ at $x$, respectively, satisfy \eqref{eq:I1}, and they cannot be carried to each other by such an automorphism.

\begin{proposition}\label{prop:restoration}
Let $H_1,H_2$ be countable groups, $p$ a prime and $k\geq1$, and let $\pi_i:H_i\to P$ be surjective homomorphisms onto the same group $P$ whose kernels $A_i$ are cyclic of order $p^k$ and satisfy \eqref{eq:I3}, that is, $A_i\subseteq U_p(H_i)$ and $A_i\cap p^kU_p(H_i)=0$. Then $H_1\cong H_2$.
\end{proposition}

\begin{proof}
Fix generators $a_i$ of $A_i$, and let $\rho_i=\rho_{\pi_i}:W\to\Z_{p^k}$ be as in \eqref{eq:rho}. By Lemma \ref{lem:rho}, both $\rho_i$ satisfy \eqref{eq:I1}. Let $\alpha$ be as in Lemma \ref{lem:interpolation}.

Identify $\Z_{p^k}$ with $\Zpinf[p^k]$, and extend the isomorphism $A_i\to\Z_{p^k}$, $a_i\mapsto1$, to a homomorphism $\lambda_i:H_i\to\Zpinf$; this is possible because $\Zpinf$ is divisible. The homomorphism $p^k\lambda_i$ vanishes on $A_i$, so $p^k\lambda_i=\gamma_i\circ\pi_i$ for a homomorphism $\gamma_i:P\to\Zpinf$, and $\gamma_i|_W=\rho_i$: if $y\in W$ and $\pi_i(\tilde y)=y$, then $\gamma_i(y)=\lambda_i(p^k\tilde y)=\rho_i(y)$. The map $x\mapsto(\pi_i(x),\lambda_i(x))$ is an isomorphism of $H_i$ onto
\[
E_i=\{(y,v)\in P\times\Zpinf:p^kv=\gamma_i(y)\}.
\]
It is injective, because $\lambda_i$ is injective on $A_i=\ker\pi_i$. It is onto: given $(y,v)\in E_i$, choose $x$ with $\pi_i(x)=y$; then $p^k(v-\lambda_i(x))=0$, so $v-\lambda_i(x)=\lambda_i(a)$ for some $a\in A_i$, and $x+a$ is a pre-image of $(y,v)$.

The homomorphism $\Delta=\gamma_2\circ\alpha-\gamma_1$ vanishes on $W$, because $\gamma_2(\alpha(y))=\rho_2(\alpha(y))=\rho_1(y)=\gamma_1(y)$ for $y\in W$. So $p^ky\mapsto\Delta(y)$ is a well-defined homomorphism on $p^kP$; extend it to a homomorphism $r:P\to\Zpinf$. Then $p^kr(y)=r(p^ky)=\Delta(y)$ for all $y\in P$, and the map $(y,v)\mapsto(\alpha(y),v+r(y))$ is an isomorphism of $E_1$ onto $E_2$: indeed $p^k(v+r(y))=\gamma_1(y)+\Delta(y)=\gamma_2(\alpha(y))$, and the inverse is $(y',v')\mapsto(\alpha^{-1}(y'),v'-r(\alpha^{-1}(y')))$. Thus $H_1\cong E_1\cong E_2\cong H_2$.
\end{proof}

\subsection{Proof of Theorem \ref{thm:obstruction}}\label{sec:proof-first-ulm}

Let $G$, $p$ be as in Theorem \ref{thm:obstruction}, $U=U_p(G)$, and let $a$, $k$ and $A=\langle a\rangle$ be as in Lemma \ref{lem:delete}. The group $C=G/A$ is a computable group of finite rank, and the quotient map $q:G\to C$ satisfies \eqref{eq:I3} by Lemma \ref{lem:delete}. By Lemma \ref{lem:rho}, $g=\rho_q$ is a computable homomorphism that satisfies \eqref{eq:g-certificate}. Lemma \ref{lem:duplicate} with $b=2$ gives a computable copy $C^*$ of $C$ and a computable $h=(h_1,h_2):T_p(C^*)[p^k]\to(\Z_{p^k})^2$ satisfying \eqref{eq:h-certificate}. In particular $h_1$ satisfies the hypothesis of Lemma \ref{lem:restore}, which gives a computable group $H$ and a computable surjection $\pi:H\to C^*$ with kernel $A_H$ cyclic of order $p^k$, satisfying \eqref{eq:I3} and $\rho_\pi=h_1$.

We claim that $H\cong G$. Fix an isomorphism $\nu:C\to C^*$. The surjections $\nu\circ q:G\to C^*$ and $\pi:H\to C^*$ have cyclic kernels of order $p^k$ which satisfy \eqref{eq:I3}. So $H\cong G$ by Proposition \ref{prop:restoration}.

Define $\lambda:T_p(H)[p]\to\Z_{p^k}[p]\cong\Z_p$ by $\lambda(x)=h_2(\pi(x))$. This is a computable homomorphism. If $x\in U_p(H)[p]$, then $\pi(x)\in U_p(C^*)[p^k]$, so $\lambda(x)=0$. Let $j<\omega$. By \eqref{eq:h-certificate} there is $y\in V_j(C^*)$ with $h_1(y)=0$ and $h_2(y)\neq0$. Write $y=p^jy_0$ with $y_0\in T_p(C^*)$, choose a pre-image $x_0$ of $y_0$, and let $x=p^jx_0$. Then $px\in A_H$, and $p^{k-1}(px)=p^kx=\rho_\pi(y)=h_1(y)=0$; so $px\in pA_H$, say $px=pa'$ with $a'\in A_H$. The element $x'=x-a'$ has order $p$, lies in $p^jT_p(H)$ because $A_H\subseteq U_p(H)$, and $\lambda(x')=h_2(y)\neq0$. Thus $\lambda$ satisfies \eqref{eq:certificate} for $H$. Since $H\cong G$, the socle $U_p(H)[p]$ is infinite. By Lemma \ref{lem:socle-obstruction}, $H$, and hence $G$, has infinite computable dimension. This completes the proof of Theorem \ref{thm:obstruction}, and hence of Theorem \ref{thm:first-ulm}.

\subsection{A uniform bound}\label{sec:uniform-ordinal}

Theorem \ref{thm:first-ulm} bounds the lengths of all reduced primary parts by one ordinal.

\begin{corollary}\label{cor:uniform-ordinal}
Let $G$ be a computable abelian group and $\bar c$ a finite tuple of $G$ such that $(G,\bar c)$ has finite computable dimension. Then $G$ has finite computable dimension and finite rank, and for every prime $p$ there is $n<\omega$ such that $p^{\omega+n}T_p(G)=D_p(G)$. In particular, $p^{\omega\cdot2}T_p(G)=D_p(G)$ for every prime $p$.
\end{corollary}

\begin{proof}
Forgetting the constants maps the computable copies of $(G,\bar c)$ onto the computable copies of $G$: given a computable copy $G'$ of $G$, name the image of $\bar c$ under an isomorphism $G\to G'$. Computably isomorphic copies of $(G,\bar c)$ are computably isomorphic as groups. So $G$ has finite computable dimension, and by Theorem \ref{thm:first-ulm} it has finite rank and every $p^\omega(T_p/D_p)$ is finite. A finite $p$-group is annihilated by a finite power of $p$, so $p^{\omega+n}(T_p/D_p)=0$ for some $n<\omega$, and $p^{\omega+n}T_p=D_p$ by \eqref{eq:first-ulm} and the remark after it.
\end{proof}

\begin{remark}\label{rem:uniform-ordinal}
Corollary \ref{cor:uniform-ordinal} already answers Question 9.2 of \cite{Mel26}, which asks for a single computable ordinal $\delta$ such that every computably categorical abelian group is relatively $\Delta^0_\delta$-categorical. Indeed, by \cite[Corollary 3.12]{Mel26}, if $G$ is a computable group of finite rank and $\beta$ is a computable ordinal such that $p^\beta T_p(G)=D_p(G)$ for every prime $p$, then for every copy $B$ of $G$ there is an isomorphism $G\to B$ computable in $D(B)^{(\delta)}$, where $\delta=2\cdot(\beta+\omega+1)+2$. For $\beta=\omega\cdot2$ we get $\delta=\omega\cdot3+4$. We shall not use this result: in the next section we show, by a different and more elementary argument, that two jumps suffice.
\end{remark}
\section{Relative $\Delta^0_3$-categoricity}\label{sec:relative}

By Corollary \ref{cor:uniform-ordinal} together with \cite[Corollary 3.12]{Mel26} (see Remark \ref{rem:uniform-ordinal}), there is a single computable ordinal $\delta$ such that every computable abelian group of finite computable dimension is relatively $\Delta^0_\delta$-categorical. In this section we show that $\delta=3$ suffices, which proves Theorem C. This extends \cite[Theorem 8.1]{Mel26}, where every $T_p/D_p$ is bounded (see Corollary \ref{cor:bounded} below), and it answers the question in \cite[Remark 8.3]{Mel26} whether the bound $\Delta^0_3$ holds for all computably categorical abelian groups.

\begin{theorem}[Theorem C]\label{thm:relative-three}
Let $G$ be a computable abelian group of finite computable dimension. Then for every copy $H$ of $G$ there is an isomorphism $G\to H$ computable in $D(H)''$. In particular, $G$ is relatively $\Delta^0_3$-categorical.
\end{theorem}

\begin{corollary}\label{cor:relative-constants}
Let $G$ be a computable abelian group and $\bar c$ a finite tuple of $G$ such that $G$ or $(G,\bar c)$ has finite computable dimension. Then $(G,\bar c)$ is relatively $\Delta^0_3$-categorical.
\end{corollary}

Theorem \ref{thm:relative-three} and Corollary \ref{cor:relative-constants} give Theorem C as stated in the introduction; its last claim, that $G$ has finite computable dimension whenever $(G,\bar c)$ has, is part of Corollary \ref{cor:uniform-ordinal}.

\subsection{The primes}\label{sec:relative-primes}

By Theorem \ref{thm:first-ulm}, a group of finite computable dimension has finite rank, and $U_p/D_p$ is finite at every prime. The next lemma shows that at a prime where $T_p/D_p$ is unbounded, either $D_p$ has infinite $p$-rank and $U_p=D_p$, or $D_p=0$ and $U_p$ itself is finite.

\begin{lemma}\label{lem:primes}
Let $G$ be a computable abelian group of finite computable dimension and $p$ a prime. Then one of the following holds:
\begin{enumerate}[label=\textup{(\arabic*)}]
\item $T_p/D_p$ is bounded or $\mathrm{Pr}(G,p)$ holds, and in either case $U_p=D_p$;
\item $T_p/D_p$ is unbounded, $D_p=0$, and $U_p$ is finite.
\end{enumerate}
\end{lemma}

In this section we say that $p$ is of the \emph{first} or \emph{second kind in Lemma \ref{lem:primes}} according as (1) or (2) holds. In the terminology of Section \ref{sec:dimension}, the primes of the first kind in Lemma \ref{lem:primes} are those of the first and third kinds there, and the primes of the second kind are the same in both.

The statement ``$T_p/D_p$ is bounded or $\mathrm{Pr}(G,p)$'' is $\Sigma^0_3$, uniformly in $p$, for every computable group $G$ (Section \ref{sec:index-bounded} and Section \ref{sec:index-conditions}); finite computable dimension is used only for the conclusions of the lemma. Here $\mathrm{Pr}(G,p)$ is the statement that there is a computable injective homomorphism of $\Zpinf^{(\omega)}$ into $G$; it is defined in Section \ref{sec:index-conditions}, and it implies that $D_p$ has infinite $p$-rank. Lemma \ref{lem:S12}, which is used in the proof below, depends only on Theorems \ref{thm:infrank} and \ref{thm:obstruction}.

\begin{proof}
If $T_p/D_p$ is bounded, then $U_p=D_p$. If $D_p$ has infinite $p$-rank, then $\mathrm{Pr}(G,p)$ holds and $U_p=D_p$, by Lemma \ref{lem:S12}: $U_p[p]\supseteq D_p[p]$ is infinite, so $U_p$ is divisible by \eqref{eq:S1}, hence equal to $D_p$, and $\mathrm{Pr}(G,p)$ holds by \eqref{eq:S2}. If $D_p=0$, then $U_p\cong p^\omega(T_p/D_p)$ is finite by Theorem \ref{thm:first-ulm}. It remains to show that $T_p/D_p$ is bounded when $D_p$ has finite non-zero $p$-rank. Suppose not, so that $D=D_p$ has finite $p$-rank $\varrho>0$ and $T_p/D$ is unbounded. We show that $G$ has infinite computable dimension, which is a contradiction.

\emph{$D$ is c.e.} For every $i<\omega$ the subgroup $D[p^i]$ is finite, so $G/D[p^i]$ is a computable group. It is isomorphic to $G$: if $G=D\oplus G_1$, then $G/D[p^i]\cong D/D[p^i]\oplus G_1$, and $D/D[p^i]\cong D$ via multiplication by $p^i$. Since $G$ has finite computable dimension, there are $i<j$ and a computable isomorphism $\varphi:G/D[p^j]\to G/D[p^i]$. Let $L=G/D[p^i]$, let $\nu:L\to G/D[p^j]$ be the natural map, and $\sigma=\varphi\circ\nu$. This is a computable surjective endomorphism of $L$ with kernel $D_L[p^{c}]$, where $D_L=D/D[p^i]$ is the divisible part of $T_p(L)$ and $c=j-i$. Since $\nu$ induces an isomorphism $L/D_L\to(G/D[p^j])/(D/D[p^j])$ and $\varphi$ maps divisible parts onto divisible parts, $\sigma$ induces an automorphism of $L/D_L$ and maps $D_L$ onto $D_L$. On $D_L$, both $\sigma$ and multiplication by $p^c$ are surjective with kernel $D_L[p^c]$, so $\sigma|_{D_L}=\theta\circ p^c$ for an automorphism $\theta$ of $D_L$, and $\sigma^n|_{D_L}=\theta^n\circ p^{nc}$. Hence $\ker\sigma^n=D_L[p^{nc}]$ (an element of $\ker\sigma^n$ lies in $D_L$, because $\sigma$ induces an automorphism of $L/D_L$), and $D_L=\bigcup_n\ker\sigma^n$ is c.e. So is its pre-image $D$ in $G$.

\emph{The diagonalisation.} We build a computable copy $B$ of $G$ which is not computably isomorphic to $G$, but is $\Delta^0_2$-isomorphic to it; then $G$ has computable dimension $\omega$ by Theorem \ref{thm:delta2}. We use the notation of Section \ref{sec:frame} with $C=G$, a rational basis $\bar b$ of $G$, the pair $(P,\chi)$, $K=\ker\chi\cap P_p$, and we write $D_K\subseteq K$ for the image of $D$; it is a c.e.\ subgroup of $K$ with finite socle $D_K[p]$, which we use as a parameter. We meet the requirements
\[
R_e:\quad\varphi_e\text{ is not an isomorphism from }G\text{ onto }B\qquad(e\in\omega).
\]
Each $R_e$ has a restraint $\Res(e)\subseteq P$, initially empty. The subgroup protected from $R_e$ at stage $s$ is
\[
S(e,s)=\Bigl\langle\{x_j:j\leq e\}\cup\{f_s^{-1}(j):j\leq e,\ j\in P'_s\}\cup\bigcup_{e'<e}\Res(e')\Bigr\rangle\leq P,
\]
and $R_e$ is only allowed actions that are the identity on $S(e,s)$. For $e\leq s$ the group $S(e,s)$ is a subgroup of $D_s$ during stage $s$ until the action of that stage, because $x_0,\dots,x_s\in D_s$ after the expansion step; only requirements $R_e$ with $e<s$ act at stage $s$. We initialise $R_e$ (that is, we empty its restraint and declare it unsatisfied) whenever some $R_{e'}$ with $e'<e$ acts, or $S(e,s)$ changes; the latter is checked right after the expansion step of each stage.

\emph{The strategy for $R_e$.} While $R_e$ is unsatisfied, it waits for an element $x\in D$ (that is, $x$ has been enumerated into $D$) such that $\varphi_e(x)$ converges to an element $(y,v)$ of $B$ with $v=0$, $y\in P'_s$, and $z=f_s^{-1}(y)\in D_K\setminus S(e,s)$, where $z\in D_K$ has been enumerated. When this happens, let $p^l$ be the order of $z+S$ in $D_s/S$, where $S=S(e,s)$, and let $u=p^{l-1}z$; then $u\in D_K$ and $u+S$ has order $p$. Choose $\psi:D_s/S\to\Q/\Z$ with $\psi(u+S)=1/p+\Z$, let $p^M$ be the order of the image of $\psi_p$, and search for $t\in K$ with $pt=0$, $t\in p^{M-1}K$ and $t\notin D_s+D_K[p]$. Act with the swap $g$ of Lemma \ref{lem:swap} (so $g(u)=u+t$), put $\Res(e)=\{g(z)\}$, and declare $R_e$ satisfied.

The search for $t$ terminates. Indeed, write $T_p=D\oplus R$. Since $R$ is unbounded, so is $p^{M-1}R$ for every $M$, and a reduced unbounded $p$-group has infinite socle by Lemma \ref{lem:std}(c). Thus $(p^{M-1}K)[p]$ is infinite, while $D_s+D_K[p]$ is finite.

\emph{Construction.} At stage $s$ we perform the expansion step that adjoins $x_0,\dots,x_s$. Then the least $e<s$ such that $R_e$ is unsatisfied and its wait is over (within $s$ steps) acts, if there is such an $e$.

\emph{Verification.} By induction on $e$, every $R_e$ is initialised only finitely often and acts only finitely often: after a stage $s_0$ after which no $R_{e'}$, $e'<e$, acts or changes its restraint, the group $S(e,s)$ changes only finitely often (every later action is that of some $R_{e''}$ with $e''\geq e$, and it is the identity on $S(e'',s)\supseteq S(e,s)$; so the elements $x_j$ and, once defined, $f_s^{-1}(j)$ for $j\leq e$ and the restraints $\Res(e')$, $e'<e$, do not change, and $S(e,s)$ changes only when some $j\leq e$ enters $P'_s$), and after its last change $R_e$ acts at most once. An action of $R_e$ is the identity on $S(e,s)$, which contains $x_j$ and $f_s^{-1}(j)$ for $j\leq e$. So $x_j$ and $f_s^{-1}(j)$ are moved only by the finitely many actions of the requirements $R_{e'}$ with $e'<j$, and $f_s(x_j)$ and $f_s^{-1}(j)$ are eventually constant. By Lemma \ref{lem:frame-limit}, $f=\lim_sf_s$ is an isomorphism of pairs computable in $\emptyset'$, and its lift $\Phi:G\to B$ is a $\Delta^0_2$ isomorphism.

Suppose that $\varphi_e$ is an isomorphism of $G$ onto $B$. Consider $R_e$ after its last initialisation. If it acts, at stage $s$ say, with elements $x$, $z$ and $u$, then $p^{l-1}g(z)=g(u)=u+t\notin D_K$, because $u\in D_K$ and $t\notin D_K$. Hence $g(z)\notin D_K$. No later action moves $g(z)$, so $f^{-1}(y)=g(z)$. Then $\Phi^{-1}\circ\varphi_e$ is an automorphism of $G$ that maps $x\in D$ to the torsion lift of $g(z)$, which is not in $D$. This is impossible, because automorphisms preserve $D=D_p(G)$. If $R_e$ does not act after its last initialisation, then its wait is never over. But $\varphi_e$ maps the infinite group $D$ onto $D_p(B)$, so $\Phi^{-1}\varphi_e$ maps $D$ onto $D$, and there is $x\in D$ with $f^{-1}(y)\in D_K\setminus S(e)$, where $\varphi_e(x)=(y,0)$ and $S(e)=\lim_sS(e,s)$. At a late stage, $x$ and $f^{-1}(y)$ have been enumerated into $D$ and $D_K$, and $f_s^{-1}(y)=f^{-1}(y)$; so the wait is over, a contradiction. Thus no $\varphi_e$ is an isomorphism of $G$ onto $B$.
\end{proof}

\subsection{Lists of elements of infinite height}\label{sec:relative-lists}

At a prime of the second kind in Lemma \ref{lem:primes}, the comparison of heights $\omega+l$ ($l\geq1$) needs the finite groups $(p^\omega P_p)[p^j]$, $j<\omega$, where $(P,\chi)$ is the pair of $(G,\bar b)$. Membership in $p^\omega P_p$ is $\Pi^0_2$, so $\emptyset''$ can test it, but $\emptyset''$ cannot tell in general when a finite $\Pi^0_2$ set has been listed completely. The following lemma provides finite supersets that are c.e.\ in $\emptyset'$. It is proved in Appendix \ref{sec:lists}.

\begin{lemma}\label{lem:lists}
Uniformly in a computable group $G$ of finite rank, a rational basis $\bar b$ of $G$, a prime $p$ and $k\geq1$, there is a set $\mathcal L(G,\bar b,p,k)\subseteq P_p$, c.e.\ in $\emptyset'$, with the following property. Suppose that $G$ has finite computable dimension and $V_j(G)$ is infinite for every $j<\omega$. Then $\mathcal L(G,\bar b,p,k)$ is finite, and if $U_p(G)$ is finite, then $(p^\omega P_p)[p^k]\subseteq\mathcal L(G,\bar b,p,k)$.
\end{lemma}

\subsection{Proof of Theorem \ref{thm:relative-three}}\label{sec:relative-proof}

Let $H$ be a copy of $G$ and $X=D(H)$. By Theorem \ref{thm:first-ulm}, $G$ has finite rank. Fix a rational basis $\bar b$ of $G$ and an isomorphism $\Psi:G\to H$, and let $\bar b'=\Psi(\bar b)$; the tuple $\bar b'$ is the only non-uniform datum. We write $(P,\chi)$ and $(P',\chi')$ for the pairs of $(G,\bar b)$ and $(H,\bar b')$, and $q,q'$ for the coordinate maps; the pair $(P',\chi')$ is $X$-computable by Lemma \ref{lem:pair}(c).

\emph{The criterion.} Let $\bar a\in G^m$ and $\bar a'\in H^m$. We claim that there is an isomorphism $G\to H$ that maps $\bar a\bar b$ to $\bar a'\bar b'$ iff for every prime $p$
\begin{equation}\label{eq:extend-criterion}
\mathrm{Rel}^p(\bar a\bar b)=\mathrm{Rel}^p(\bar a'\bar b')\qquad\text{and}\qquad L^p_\xi(\bar a\bar b)=L^p_\xi(\bar a'\bar b')\ \text{for every ordinal }\xi.
\end{equation}
This is Lemma \ref{lem:criterion}, because $T_p(G)\cong T_p(H)$ for every $p$. For a prime $p$ let $S\leq M_p(G)$ and $S'\leq M_p(H)$ be the $\J_p$-submodules generated by $\bar x=\bar a\bar b$ and $\bar x'=\bar a'\bar b'$. If the first part of \eqref{eq:extend-criterion} holds at $p$, then $\sum_ic_ix_i\mapsto\sum_ic_ix'_i$ is a well-defined isomorphism $S\to S'$, and the second part says that it preserves heights.

We now show that \eqref{eq:extend-criterion} is c.e.\ in $X''$, uniformly in $\bar a,\bar a'$. This suffices: a back-and-forth argument which adjoins the next element of $G$ to the domain, or the next element of $H$ to the range, by searching for a tuple satisfying \eqref{eq:extend-criterion} (and dovetailing the $X''$-c.e.\ verifications), produces an isomorphism $G\to H$ that is computable in $X''$. It starts with $\bar b\mapsto\bar b'$, which satisfies \eqref{eq:extend-criterion}.

\emph{Rational coordinates and the relations.} First we check that $q(a_i)=q'(a'_i)$ for every $i$; this is decidable in $X$. This is a necessary condition. Assuming it, $\mathrm{Rel}^p(\bar a\bar b)$ is the $\J_p$-span of the integer relations of $\bar a\bar b$ (by Lemma \ref{lem:relations}), and the integer relations of $\bar a\bar b$ and of $\bar a'\bar b'$ coincide iff the equations $\sum_in_ia_i+\sum_jn'_jb_j=0$ and $\sum_in_ia'_i+\sum_jn'_jb'_j=0$ have the same integer solutions; this is $\Pi^0_1(X)$.

\emph{The primes.} Let $\mathcal P$ be the finite set of primes $p$ such that the $p$-component of $a_i+F$ or of $a'_i+F'$ is non-zero for some $i$; it is computable in $X$. If $p\notin\mathcal P$, then $\iota(a_i)=(0,q(a_i))\in\J_pF$ and $\iota(a'_i)=(0,q'(a'_i))\in\J_pF'$, so $S$ and $S'$ lie in $\J_pF$ and $\J_pF'$, respectively, and their elements with the same coefficients have the same coordinates. Since $\Psi$ induces an isomorphism $M_p(G)\to M_p(H)$ that maps $\bar b$ to $\bar b'$ (see \eqref{eq:induced}), we have $L^p_\xi(\bar b)=L^p_\xi(\bar b')$ for all $\xi$, and \eqref{eq:extend-criterion} holds at $p$. So it remains to check \eqref{eq:extend-criterion} at the finitely many primes $p\in\mathcal P$.

Fix $p\in\mathcal P$, write $M=M_p(G)$ and $M'=M_p(H)$, and choose $\mu$ such that $p^\mu$ annihilates the $p$-components of all $a_i+F$ and $a'_i+F'$ and $p^\mu q(a_i)\in\Z^r_{(p)}$ for all $i$. Writing each coefficient $c_i\in\J_p$ as $c_i=n_i+p^\mu c'_i$ with $0\leq n_i<p^\mu$, we see that every element of $S$ has the form
\[
y_{\bar n}(z)=\Bigl(\sum_in_i(a_i+F)_p,\ \sum_in_iq(a_i)+z\Bigr),\qquad 0\leq n_i<p^\mu,\ z\in\J_p^r,
\]
and the map $S\to S'$ sends $y_{\bar n}(z)$ to the element $y'_{\bar n}(z)$ of $S'$ defined in the same way. So the second part of \eqref{eq:extend-criterion} at $p$ says that for each of the finitely many $\bar n$ and every $\xi$, the sets
\[
Z_\xi(\bar n)=\{z\in\J_p^r:y_{\bar n}(z)\in p^\xi M\}\qquad\text{and}\qquad Z'_\xi(\bar n)=\{z\in\J_p^r:y'_{\bar n}(z)\in p^\xi M'\}
\]
are equal. Each of them is empty or a coset of $L^p_\xi(\bar b)=L^p_\xi(\bar b')$. So they are equal iff both are empty or they intersect.

\emph{Finite heights.} For $\xi=n<\omega$ the statements $Z_n(\bar n)\neq\emptyset$ and $Z_n(\bar n)\cap Z'_n(\bar n)\neq\emptyset$ are $\Sigma^0_1(X)$: they depend only on $z$ modulo a power of $p$, and a witness consists of the corresponding roots in $P_p$ and $P'_p$. So the equality $Z_n(\bar n)=Z'_n(\bar n)$ is decidable in $X'$, uniformly in $n$, and the equality for all $n<\omega$ is $\Pi^0_1(X')$, so decidable in $X''$. Since $p^\omega M=\bigcap_np^nM$, equality for all $n<\omega$ implies equality for $\xi=\omega$.

\emph{Higher heights.} Let $\beta$ be such that $p^\beta T_p(G)=D_p(G)$. If $Z_\xi(\bar n)=Z'_\xi(\bar n)$ for all $\xi\leq\beta$ and all $\bar n$, then this holds for all $\xi$. Indeed, let $V=p^\beta M$ and $V'=p^\beta M'$. The torsion submodule $T(V)=p^\beta T(M)$ (Lemma \ref{lem:Mheights}(a)) is divisible, since $T(M)\cong T_p(G)$ (Lemma \ref{lem:scalar}(b)) and $p^\beta T_p(G)=D_p(G)$. Hence, for $y\in V$ and $i<\omega$, we have $y\in p^iV$ iff $q_M(y)\in p^iq_M(V)$: if $q_M(y)=p^iq_M(w)$ with $w\in V$, then $y-p^iw\in T(V)$, so $y-p^iw=p^id$ for some $d\in T(V)$, and $y=p^i(w+d)$. The same holds in $M'$. The isomorphism $M\to M'$ induced by $\Psi$ maps $V$ onto $V'$ and preserves coordinates, so $q_M(V)=q_{M'}(V')$. Since $q_M(y_{\bar n}(z))=q_{M'}(y'_{\bar n}(z))$, it follows that $Z_{\beta+i}(\bar n)=Z'_{\beta+i}(\bar n)$ for all $i<\omega$, and by intersection for $\xi=\beta+\omega$. Finally $p^{\beta+\omega}M=p^\infty M$ by Lemma \ref{lem:Mheights}(c), and similarly for $M'$.

By Lemma \ref{lem:primes}, at every prime either $U_p=D_p$, and then finite heights suffice by the previous paragraph with $\beta=\omega$, or $U_p$ is finite and $D_p=0$, and then $p^{\omega+k}T_p=0$ for some $k$. In the second case we need the heights $\omega+l$, $1\leq l\leq k$. We run two procedures in parallel, and accept $p$ when one of them accepts; both are applied only after finite heights have been checked.

The first procedure searches, with $X''$, for a witness to the $\Sigma^0_3$ statement ``$T_p/D_p$ is bounded or $\mathrm{Pr}(G,p)$'', and accepts when it finds one. If it accepts, then the second alternative of Lemma \ref{lem:primes} fails, because it requires $T_p/D_p$ to be unbounded and $D_p=0$, whereas $\mathrm{Pr}(G,p)$ implies that $D_p$ has infinite $p$-rank; so $U_p=D_p$ by the first alternative, and the finite heights suffice.

The second procedure is designed for primes of the second kind, where $D_p=0$ and $U_p$ is finite; at other primes it may fail to terminate or may reach a wrong conclusion, which does no harm (see the last paragraph of this proof), and the claims made in the following description hold at primes of the second kind. For $k=1,2,\dots$ it computes, with $X''$, the set $\mathcal L(G,\bar b,p,k)$ of Lemma \ref{lem:lists}: it enumerates the set with $\emptyset'$ and asks $\emptyset''$ whether further elements will appear (a $\Sigma^0_1(\emptyset')$ question). From this finite set it extracts, with $\emptyset''$, the elements $x\in K$ with $p^kx=0$ and $x\in p^\omega K$. This condition is $\Pi^0_2$, because $x\in p^nK$ is $\Sigma^0_1$ uniformly in $n$. Since $p^\omega K\subseteq p^\omega P_p$, these are exactly the elements of $(p^\omega K)[p^k]$, that is, of $U_p[p^k]$ under the torsion lift. When $U_p[p^k]=U_p[p^{k+1}]$ for the first time, it knows that $p^kU_p=0$, so $p^{\omega+k}T_p=D_p=0$. It then computes the finite group $Q=(p^\omega P_p)[p^{\mu+k}]$ from $\mathcal L(G,\bar b,p,\mu+k)$, using that membership in $p^\omega P_p$ is $\Pi^0_2$, and lists, with $X''$, the same number $|Q|$ of elements of $(p^\omega P'_p)[p^{\mu+k}]$; membership in $p^\omega P'_p$ is $\Pi^0_2(X)$, and as $\Psi$ induces an isomorphism of $(P_p,\chi_p)$ onto $(P'_p,\chi'_p)$, the list obtained is exactly $Q'=(p^\omega P'_p)[p^{\mu+k}]$. Now, for $1\leq l\leq k$, an element $y_{\bar n}(z)$ has height at least $\omega+l$ iff it is $p^l$ times an element $(x',v')$ of $p^\omega M$; then $x'\in p^\omega P_p$ and $p^{\mu+l}x'=0$, so $x'\in Q$. Hence $Z_{\omega+l}(\bar n)\neq\emptyset$ iff for some $x'\in Q$ with $p^lx'=\sum_in_i(a_i+F)_p$ the statement
\[
(\exists z\in\J_p^r)\ \bigl(x',p^{-l}(\textstyle\sum_in_iq(a_i)+z)\bigr)\in p^\omega M
\]
holds, and $Z_{\omega+l}(\bar n)\cap Z'_{\omega+l}(\bar n)\neq\emptyset$ iff for some such $x'\in Q$ and some $x''\in Q'$ with $p^lx''=\sum_in_i(a'_i+F')_p$ there is a single $z$ that satisfies this statement and the corresponding statement for $x''$ in $p^\omega M'$. These statements are $\Pi^0_2(X)$: by the proof of Lemma \ref{lem:L-complexity}, a statement $(\exists z)\,(x,v+cz)\in p^\omega M$ is equivalent to the conjunction over $n<\omega$ of the statements with $p^nM$, by compactness, and the same holds for the joint statements about $M$ and $M'$ with a single $z$, which are proved there as well; each conjunct is $\Sigma^0_1(X)$ by the argument of the paragraph on finite heights. So $X''$ decides whether $Z_{\omega+l}(\bar n)=Z'_{\omega+l}(\bar n)$ for all $\bar n$ and $1\leq l\leq k$, and the second procedure accepts if this is the case.

If $p$ is of the first kind in Lemma \ref{lem:primes}, then the finite heights suffice, so any acceptance is correct, and the first procedure accepts if \eqref{eq:extend-criterion} holds. If $p$ is of the second kind, then the first procedure never accepts. Moreover $T_p=T_p/D_p$ is reduced and unbounded, so every $p^jT_p$ is reduced and unbounded and its socle $V_j(G)$ is infinite by Lemma \ref{lem:std}(c); hence, by Lemma \ref{lem:lists}, the sets $\mathcal L(G,\bar b,p,k)$ are finite and contain $(p^\omega P_p)[p^k]$, and so the second procedure terminates, and it accepts iff \eqref{eq:extend-criterion} holds at $p$. This shows that \eqref{eq:extend-criterion} is c.e.\ in $X''$, and completes the proof of Theorem \ref{thm:relative-three}.

\begin{proof}[Proof of Corollary \ref{cor:relative-constants}]
If $(G,\bar c)$ has finite computable dimension, then so does $G$, as in the proof of Corollary \ref{cor:uniform-ordinal}. So $G$ has finite computable dimension. Let $H$ be a copy of $(G,\bar c)$, with the image $\bar c'$ of $\bar c$ named, and choose the isomorphism $\Psi$ in the proof of Theorem \ref{thm:relative-three} so that $\Psi(\bar c)=\bar c'$. Then $\bar c\bar b\mapsto\bar c'\Psi(\bar b)$ satisfies \eqref{eq:extend-criterion}, and the back-and-forth argument can start with it. The resulting isomorphism maps $\bar c$ to $\bar c'$ and is computable in $D(H)''$.
\end{proof}

The hypothesis of finite computable dimension was used in the proof of Theorem \ref{thm:relative-three} only to see that $G$ has finite rank and, through Lemmas \ref{lem:primes} and \ref{lem:lists}, to handle the primes of the second kind in Lemma \ref{lem:primes}. If $U_p(G)=D_p(G)$ at every prime $p$, these lemmas are not needed: the paragraphs on finite and higher heights, with $\beta=\omega$, handle every prime, and the proof gives the following result, in which nothing is assumed about the number of computable copies of $G$. It contains \cite[Theorem 8.1]{Mel26}, which is the case when every reduced primary part $T_p/D_p$ is bounded.

\begin{corollary}\label{cor:bounded}
Let $G$ be a computable abelian group of finite rank such that $p^\omega T_p(G)=D_p(G)$ for every prime $p$; for instance, let every reduced primary part $T_p/D_p$ be bounded (no uniform bound is assumed). Then for every copy $H$ of $G$ there is an isomorphism $G\to H$ computable in $D(H)''$. In particular, $G$ is relatively $\Delta^0_3$-categorical, and so is $(G,\bar c)$ for every finite tuple $\bar c$ of $G$.
\end{corollary}

\begin{proof}
We argue as in the proof of Theorem \ref{thm:relative-three}, with the same notation. The paragraphs on the criterion, on the rational coordinates and the relations, and on the primes do not use the hypothesis of finite computable dimension. Fix $p\in\mathcal P$. By the paragraph on finite heights, $X''$ decides whether $Z_n(\bar n)=Z'_n(\bar n)$ for all $n<\omega$ and all $\bar n$. If this is the case, then $Z_\xi(\bar n)=Z'_\xi(\bar n)$ for all $\xi\leq\omega$, and hence for all ordinals $\xi$, by the paragraph on higher heights applied with $\beta=\omega$. Thus \eqref{eq:extend-criterion} is decidable in $X''$, uniformly in $\bar a$ and $\bar a'$, and the back-and-forth argument produces an isomorphism $G\to H$ that is computable in $X''$. For $(G,\bar c)$ we start the back-and-forth argument with $\bar c\bar b\mapsto\bar c'\Psi(\bar b)$, as in the proof of Corollary \ref{cor:relative-constants}.
\end{proof}

\section{Sharpness of Theorem C}\label{sec:sharp}

In this section we show that the level $\Delta^0_3$ in Theorem \ref{thm:relative-three} cannot be lowered, even for computably categorical groups of rank one.

\begin{theorem}[Theorem D]\label{thm:sharp}
For every prime $p$ there is a computably categorical abelian group $G$ of rank one, with $G/T(G)\cong\Z[1/p]$ and $T(G)=T_p(G)$, such that for every finite tuple $\bar c$ of $G$ the structure $(G,\bar c)$ is not relatively $\Delta^0_2$-categorical.
\end{theorem}

By Theorem \ref{thm:relative-three}, the group $G$ is relatively $\Delta^0_3$-categorical, so its level is exactly $\Delta^0_3$. A computably categorical torsion group which is not relatively computably categorical was constructed in \cite[Theorem 1.2]{MN}; Theorem \ref{thm:sharp} shows that for mixed groups computable categoricity does not even imply relative $\Delta^0_2$-categoricity. For the group $G$, the reduced part of $T_p(G)$ is unbounded and $D_p(G)$ has infinite $p$-rank. Since $G$ is computably categorical, Lemma \ref{lem:primes} applies, and $p$ is a prime of the third kind for $G$ in the sense of Section \ref{sec:dimension}: such primes occur in computably categorical groups, and this case must be covered in any proof of Theorem \ref{thm:dimension}.

The pair of $G$ will be $P=D\oplus\bigoplus_i\langle y_i\rangle$, where $D$ is divisible of infinite $p$-rank, $y_i$ has order $p^{\lambda_i}$, and $\chi$ vanishes on $D$ and maps $y_i$ to $p^{-(i+1)}+\Z$. The exponents $\lambda_i$ are approximable from above, and they are chosen to avoid every c.e.\ trace of a certain size. This makes the group computably categorical (Section \ref{sec:sharp-cc}). On the other hand, for any finitely many parameters there is an element of order $p$ of $D_p(G)$ such that every computable $\Sigma_2$ formula with these parameters which it satisfies is also satisfied by an element outside $D_p(G)$ (Section \ref{sec:sharp-lower}). By the results of Ash, Knight, Manasse and Slaman \cite{AKMS} and Chisholm \cite{Chi90}, this rules out relative $\Delta^0_2$-categoricity.

\subsection{Exponents that avoid c.e.\ traces}\label{sec:sharp-exponents}

Fix computable sequences of integers $1\leq A_0\leq B_0$, $A_i\leq B_i$, with $A_{i+1}\geq B_i+2$ for all $i$, and put $W_i=B_i-A_i$. A sequence $\lambda=(\lambda_i)_{i<\omega}$ with $\lambda_i\in[A_i,B_i]$ is \emph{approximable from above} if there is a computable function $(i,t)\mapsto\lambda_i[t]\in[A_i,B_i]$, non-increasing in $t$, with $\lim_t\lambda_i[t]=\lambda_i$ for every $i$.

\begin{definition}\label{def:avoid}
A sequence $\lambda$ as above \emph{avoids c.e.\ traces} if for every uniformly c.e.\ family of finite sets $V_{i,j}$ ($i<j<\omega$) with $V_{i,j}\subseteq[A_j,B_j]$ and $|V_{i,j}|\leq W_i+1$, there is $i_0$ such that $\lambda_j\notin V_{i,j}$ whenever $j>i\geq i_0$.
\end{definition}

\begin{lemma}\label{lem:avoid-exists}
There are computable sequences $A_i,B_i$ as above with $\sup_iW_i=\infty$, and a sequence $\lambda$ approximable from above which avoids c.e.\ traces.
\end{lemma}

\begin{proof}
Let $W_0=1$ and $W_j=\sum_{i<j}(i+1)(W_i+1)$ for $j>0$, and choose $A_0=1$, $B_j=A_j+W_j$ and $A_{j+1}=B_j+2$. Then $W_j\geq jW_{j-1}$, so the $W_j$ are unbounded. For $e<\omega$ let $(V^e_{i,j})_{i<j}$ be the $e$-th uniformly c.e.\ family of subsets of $\omega$, say $V^e_{i,j}=\{v:\varphi_e(\langle i,j,v\rangle)\downarrow\}$. We define $\lambda_j[t]$ for all $j$ simultaneously, by dovetailing. Start with $\lambda_j[0]=B_j$. Let $R_j[t]$ be the set of numbers which, for some $i<j$ and $e\leq i$, are among the first $W_i+1$ distinct elements of $[A_j,B_j]$ enumerated into $V^e_{i,j}$ by stage $t$, and let $R_j=\bigcup_tR_j[t]$. If $\lambda_j[t]\in R_j[t]$, let $\lambda_j[t+1]=\lambda_j[t]-1$; otherwise $\lambda_j[t+1]=\lambda_j[t]$.

The set $R_j$ has at most $W_j$ elements: it is empty if $j=0$, and it has at most $\sum_{i<j}(i+1)(W_i+1)=W_j$ elements if $j>0$. The approximation $\lambda_j[t]$ decreases only from an element of $R_j$ and never returns to it, so it decreases at most $W_j$ times and stays in $[A_j,B_j]$. Its limit $\lambda_j$ is not in $R_j$, since otherwise it would decrease again. Now let $(V_{i,j})$ be a family as in Definition \ref{def:avoid}, say $V_{i,j}=V^e_{i,j}$ for all $i<j$. If $j>i\geq e$, then $V_{i,j}$ has at most $W_i+1$ elements, all in $[A_j,B_j]$, so all of them lie in $R_j$, and $\lambda_j\notin V_{i,j}$. So $i_0=e$ works.
\end{proof}

\begin{lemma}\label{lem:no-increasing}
Suppose that $\lambda$ is approximable from above and avoids c.e.\ traces. Then there is no computable function $g(n,t)$, non-decreasing in $t$, such that the limits $g(n)=\lim_tg(n,t)$ exist and $g(0)<g(1)<\cdots$ are elements of $\{\lambda_j:j<\omega\}$.
\end{lemma}

\begin{proof}
Suppose that $g$ is such a function. Since the intervals $[A_j,B_j]$ are disjoint and increase with $j$, we have $g(n)=\lambda_{j(n)}$ for indices $j(0)<j(1)<\cdots$, so $j(i+1)>i$. For $i<j$, let $V_{i,j}$ contain the first number $v\in[A_j,B_j]$ found such that $v=g(i+1,t)=\lambda_j[t']$ for some $t,t'$, if there is one. This is a uniformly c.e.\ family of sets of size at most $1$. For $j=j(i+1)$, every common value $v$ of the two approximations satisfies $v\leq\lambda_j\leq v$, and both approximations reach $\lambda_j$; so $V_{i,j(i+1)}=\{\lambda_{j(i+1)}\}$ for every $i$, contrary to Definition \ref{def:avoid}.
\end{proof}

\subsection{The group}\label{sec:sharp-group}

From now on we fix $A_i$, $B_i$ and $\lambda$ as in Lemma \ref{lem:avoid-exists}, with approximations $\lambda_i[t]$, and a prime $p$. Let $(P,\chi)$ be the pair of rank one given by
\[
P=D\oplus\bigoplus_{i<\omega}\langle y_i\rangle,\qquad D\cong\Zpinf^{(\omega)},\qquad y_i\text{ of order }p^{\lambda_i},\qquad \chi(D)=0,\quad\chi(y_i)=p^{-(i+1)}+\Z,
\]
where $\chi:P\to\Q/\Z$. This is well defined, as $\lambda_i\geq A_i\geq 2i+1\geq i+1$. Let $G$ be the pullback of $(P,\chi)$, with rational basis $b=(0,1)$. Since $\chi(P)=\Z[1/p]/\Z$, we have $G/T(G)\cong\Z[1/p]$; the torsion lift identifies $T(G)=T_p(G)$ with $K=\ker\chi$, and $D_p(G)$ with $D$, because a divisible subgroup of $P$ projects to $0$ in every cyclic group $\langle y_i\rangle$. In particular $D_p$ has infinite $p$-rank, and $T_p/D_p\cong K/D$ is isomorphic to the kernel of $\chi$ on $\bigoplus_i\langle y_i\rangle$. This kernel contains $p^{i+1}y_i$, of order $p^{\lambda_i-i-1}$, and $\lambda_i-i-1\geq A_i-i-1\geq i$; so $T_p/D_p$ is unbounded.

\emph{A computable presentation.} We build $P$ as a union of finite groups $0=P_0\leq P_1\leq\cdots$, each the direct sum of finitely many cyclic groups with given generators, and with values of $\chi$ on the generators, as in Section \ref{sec:frame}; new elements receive the least unused numbers. At stage $t$ the group $P_t$ has, for every $i<t$, a generator $y_i[t]$ of order $p^{\lambda_i[t]}$ with $\chi(y_i[t])=p^{-(i+1)}+\Z$; the other generators have character $0$. Passing from stage $t$ to stage $t+1$, we first do the following for every $i<t$ with $\lambda_i[t+1]<\lambda_i[t]$: we add a new generator $y_i[t+1]$ of order $p^{\lambda_i[t+1]}$ with character $p^{-(i+1)}+\Z$ and a new generator $r$ of order $p^{\lambda_i[t]}$ with character $0$, and we identify $y_i[t]$ with $y_i[t+1]+r$. This identification is an injective homomorphism of the cyclic group $\langle y_i[t]\rangle$, because $r$ has the order of $y_i[t]$, and it preserves $\chi$. We say that the summand $\langle r\rangle$ is \emph{added for $i$ at stage $t+1$}. Then we add the generator $y_t[t+1]$ of order $p^{\lambda_t[t+1]}$, a new cyclic summand $L_{t+1}$ of order $p$ with character $0$, and for every cyclic summand of character $0$ present at stage $t$ a $p$-th root of its generator, which becomes the new generator. The group $P$ is computable, since the operations on any finite set of elements can be evaluated at a stage containing it, and $\chi$ is computable. Each $\lambda_i[t]$ changes only finitely often, so $y_i=y_i[t]$ for all large $t$ generates a cyclic summand of order $p^{\lambda_i}$. Every summand of character $0$ grows into a quasi-cyclic group, and we keep the names $\langle r\rangle$ and $L_t$ for these quasi-cyclic groups. Then $P$ is the direct sum of the $\langle y_i\rangle$, the $L_t$ and the summands added for the various $i$, and the last two kinds form $D$. Thus the pair is as displayed, and $G$ is computable by Lemma \ref{lem:pair}(c). For a stage $t$, let $E_i(t)$ be the sum of the summands added for $i$ at stages $s>t$; it is a finite sum of quasi-cyclic groups. Since $y_i[t]=y_i[t+1]+r$ with $\langle r\rangle\subseteq E_i(t)$ whenever $\lambda_i[t+1]<\lambda_i[t]$, and $y_i[t]=y_i$ for all large $t$, induction on the stages gives
\begin{equation}\label{eq:retired}
y_i[t]-y_i\in E_i(t)\qquad\text{for every }t>i.
\end{equation}
Summands are added for $i$ only after stage $i+1$, so $E_i(i)$ is the sum of all summands added for $i$. Every generator of $P_t$ is $y_i[t]$ for some $i<t$, or the generator of some $L_s$ with $s\leq t$, or the generator of a summand added for some $i<t$ at a stage $s\leq t$. Hence, by \eqref{eq:retired},
\begin{equation}\label{eq:early}
P_t\subseteq\bigoplus_{i<t}\bigl(\langle y_i\rangle\oplus E_i(i)\bigr)\oplus\bigoplus_{0<s\leq t}L_s\qquad\text{for every }t.
\end{equation}

\subsection{Computable categoricity}\label{sec:sharp-cc}

Let $(P',\chi')$ be a computable pair, and suppose that there is an isomorphism of pairs $\Phi:(P,\chi)\to(P',\chi')$. We do not assume that $\Phi$ is computable; it is used only to speak of the \emph{components} of an element $x\in P'$, namely the components of $\Phi^{-1}(x)$ in $D$ and in the $\langle y_j\rangle$. Write $D'=\Phi(D)$, the divisible part of $P'$, and $\bar x=x+D'$. If $x\notin D'$ and $c_jy_j$ ($j<\omega$) are its components in the cyclic summands, then its height is $h(x)=\min\{v_p(c_j):c_jy_j\neq0\}$, where $v_p$ is the $p$-adic valuation; and if $x$ has order $p$, then $h(x)=\lambda_j-1$ for the least $j$ with $c_jy_j\neq0$. Heights in $P'$ can be approximated from below: $h(x)\geq n$ iff $x=p^nw$ for some $w\in P'$, which is a c.e.\ condition.

\begin{lemma}\label{lem:sharp-ce}
There is a computable function $\beta$ on $P'\setminus\{0\}$ such that $h(x)<\beta(x)$ for every $x\notin D'$. Hence $D'$ is c.e.
\end{lemma}

\begin{proof}
For $x\neq0$ let $p^{m(x)}$ be its order. We assign to every $x\neq0$ infinitely many indices $i$ with $W_i+1\geq m(x)$, no index to two elements, computably: we go through the pairs $\langle x,n\rangle$ in order and assign to $x$ the least $i$ with $W_i+1\geq m(x)$ that is larger than all indices assigned before. As the assigned indices increase, it is decidable whether an index is assigned, and to which element. For $i<j$ let $V_{i,j}=\emptyset$ if $i$ is not assigned. If $i$ is assigned to $x$, we search for a stage $t$ and an element $w$ with $p^{\lambda_j[t]-m(x)}w=x$ (any $w$ if $\lambda_j[t]\leq m(x)$), and at the first success we let $V_{i,j}=[\lambda_j[t]-m(x)+1,\lambda_j[t]]\cap[A_j,B_j]$. This is a uniformly c.e.\ family with $|V_{i,j}|\leq m(x)\leq W_i+1$.

Suppose that $x\notin D'$, that $i$ is assigned to $x$, and that the least $j$ with a non-zero component $c_jy_j$ of $x$ is larger than $i$. Every non-zero component $c_{j'}y_{j'}$ of $x$ has order at most $p^{m(x)}$, so $v_p(c_{j'})\geq\lambda_{j'}-m(x)\geq\lambda_j-m(x)$, and $h(x)\geq\lambda_j-m(x)$. Hence the search succeeds, at the latest at a stage $t$ with $\lambda_j[t]=\lambda_j$. At the first success, $\lambda_j[t]-m(x)\leq h(x)\leq v_p(c_j)<\lambda_j\leq\lambda_j[t]$, so $\lambda_j\in V_{i,j}$.

Let $i_0$ be as in Definition \ref{def:avoid} for this family, and let $\beta(x)=B_i$ for the least index $i\geq i_0$ assigned to $x$. If $x\notin D'$, then the least $j$ with $c_jy_j\neq0$ satisfies $j\leq i$, by the previous paragraph, and so $h(x)\leq v_p(c_j)<\lambda_j\leq\lambda_i\leq B_i$. Thus $x\in D'$ iff $x=0$ or $x\in p^{\beta(x)}P'$, and $D'$ is c.e.
\end{proof}

\begin{lemma}\label{lem:sharp-basis}
There are elements $u_i\in P'$ ($i<\omega$), computable from $i$, with $\chi'(u_i)=p^{-(i+1)}+\Z$, such that $\bar u_i$ has order exactly $p^{\lambda_i}$ and $P'/D'=\bigoplus_{i<\omega}\langle\bar u_i\rangle$.
\end{lemma}

\begin{proof}
For each $i$ we first find by search $u_i\in P'$ with $p^{B_i}u_i=0$ and $\chi'(u_i)=p^{-(i+1)}+\Z$; such elements exist, for instance $\Phi(y_i)$. Let $c_jy_j$ be the components of $u_i$ in the cyclic summands. If $j<i$, then $\chi(c_jy_j)$ has order at most $p^{j+1}\leq p^i$. If $j>i$, then $p^{B_i}c_jy_j=0$ gives $v_p(c_j)\geq\lambda_j-B_i\geq1$, so $\chi(c_jy_j)=c_jp^{-(j+1)}+\Z$ has order at most $p^{\max(0,\,j+1-\lambda_j+B_i)}\leq p^i$, because $\lambda_j\geq A_j\geq B_i+2(j-i)$. As $\chi(u_i)$ has order $p^{i+1}$, it follows that $p\nmid c_i$, and $p\mid c_j$ for all $j>i$. We use these two properties below.

Next we show that the orders are exact. Let $p^{r_i}$ be the order of $\bar u_i$; then $\lambda_i\leq r_i\leq B_i$. For $i<j$ we define $V_{i,j}$ as follows. For every $k\in[A_i+1,B_i]$, we wait until $p^ku_i\in D'$ (Lemma \ref{lem:sharp-ce}), find $d\in D'$ with $pd=p^ku_i$, and put $z=p^{k-1}u_i-d$, so $pz=0$. If we then find a stage $t$ and an element $w$ with $p^{\lambda_j[t]-1}w=z$, we put the first such $\lambda_j[t]$ into $V_{i,j}$. This is a uniformly c.e.\ family with $|V_{i,j}|\leq W_i$. Suppose that $r_i>\lambda_i$, and consider $k=r_i$. Then $z\notin D'$, and its components with indices $j\leq i$ vanish: for $j<i$ because $c_jy_j$ has order at most $p^{\lambda_j}<p^{\lambda_i}\leq p^{k-1}$, and for $j=i$ because $k-1\geq\lambda_i$. Let $j>i$ be least such that $z$ has a non-zero component in $\langle y_j\rangle$. Then $h(z)=\lambda_j-1$, so the search for a root succeeds, and every success has $\lambda_j[t]-1\leq\lambda_j-1$, that is, $\lambda_j[t]=\lambda_j$. So $\lambda_j\in V_{i,j}$. By Definition \ref{def:avoid}, this happens for only finitely many $i$. For these $i$ we replace $u_i$ by $\Phi(y_i)$, which keeps the two properties above. Now $r_i=\lambda_i$ for all $i$.

Next we show that the $\bar u_i$ are independent. Let $S$ be the subgroup of $P'/D'$ generated by the $\bar u_i$. Suppose that $\sum_im_i\bar u_i=0$ with $0\leq m_i<p^{\lambda_i}$, not all $m_i=0$. Multiplying by $p^a$, where $a$ is the largest of the numbers $\lambda_i-1-v_p(m_i)$ with $m_i\neq0$, we may assume that every $m_i$ is $0$ or $n_ip^{\lambda_i-1}$ with $p\nmid n_i$. Let $i$ be least with $m_i\neq0$. The component of $\sum_im_iu_i$ in $\langle y_i\rangle$ is $n_ip^{\lambda_i-1}c_iy_i\neq0$ from $u_i$, plus contributions from the $u_{i'}$ with $i'>i$, which vanish because $p^{\lambda_{i'}-1}$ kills $\langle y_i\rangle$. This is a contradiction. So $S=\bigoplus_i\langle\bar u_i\rangle$.

Finally we show that the $\bar u_i$ generate $P'/D'$. Suppose that $S\neq P'/D'$, and fix $x_0\in P'$ with $\bar x_0\notin S$ and $p^m\bar x_0=0$. We use the following fact about $R=P'/D'\cong\bigoplus_j\langle y_j\rangle$: for every $h$, the image of $R[p^h]$ in $R/pR$ is spanned by the images of the $y_j$ with $\lambda_j\leq h$; and since the $\lambda_j$ increase with $j$ and the matrix of the components of the $u_i$ modulo $p$ is triangular with units on the diagonal, it is also spanned by the images of the $\bar u_i$ with $\lambda_i\leq h$. We compute $x_n\in p^nP'$ with $\bar x_n\in\bar x_0+S$ and $p^m\bar x_n=0$, as follows. Given $x_n$, we find $z_n$ with $p^nz_n=x_n$. Then $p^{n+m}\bar z_n=0$, so by the fact there is an element $v_n$ of the subgroup generated by the $u_i$ such that $p^{n+m}v_n\in D'$ and $v_n-z_n\in pP'+D'=pP'$. Both conditions are c.e., by Lemma \ref{lem:sharp-ce}, so we find such $v_n$ by search; we do not need to know the $\lambda_i$. Put $x_{n+1}=x_n-p^nv_n=p^n(z_n-v_n)\in p^{n+1}P'$. Then $\bar x_{n+1}\in\bar x_0+S$ and $p^m\bar x_{n+1}=0$. Each $\bar x_n$ is non-zero, as $\bar x_n\notin S$. Let $k\geq1$ be least such that $\bar x_n$ has order $p^k$ for infinitely many $n$, and fix $N_0$ such that $\bar x_n$ has order at least $p^k$ for $n\geq N_0$. For $n\geq N_0$, the c.e.\ condition $p^kx_n\in D'$ holds iff $\bar x_n$ has order $p^k$; for such $n$ we find $e\in D'$ with $pe=p^kx_n$ and put $w_n=p^{k-1}x_n-e$. Then $w_n$ has order $p$, $w_n\notin D'$, and $w_n\in p^nP'$, so $n\leq h(w_n)<\beta(w_n)$. Choose computably $n_0<n_1<\cdots$ such that $n_l\geq N_0$, $p^kx_{n_l}\in D'$, and $n_{l+1}>\beta(w_{n_l})$. Then the heights $h(w_{n_l})$ strictly increase, and each of them has the form $\lambda_j-1$. Let $g(l,t)$ be $1$ plus the largest $h\leq t$ such that an element $w$ with $p^hw=w_{n_l}$ is found by stage $t$ (and $0$ if $w_{n_l}$ is not yet computed by stage $t$); its limit is $1+h(w_{n_l})$. This function contradicts Lemma \ref{lem:no-increasing}. Hence $S=P'/D'$.
\end{proof}

\begin{proposition}\label{prop:sharp-cc}
Any two computable pairs that are isomorphic to $(P,\chi)$ are computably isomorphic. Hence $G$ and $(G,b)$ are computably categorical.
\end{proposition}

\begin{proof}
Let $(P',\chi')$ and $(P'',\chi'')$ be computable pairs isomorphic to $(P,\chi)$, with divisible parts $D'$ and $D''$, and let $u'_i$ and $u''_i$ be as in Lemma \ref{lem:sharp-basis}. The map $\rho:P'/D'\to P''/D''$ with $\rho(\bar u'_i)=\bar u''_i$ is an isomorphism, and it is computable on representatives: from $x\in P'$ we find, by search, integers $m_i$ with $x-\sum_im_iu'_i\in D'$ (the set $D'$ is c.e.), and $\sum_im_iu''_i$ is a representative of $\rho(\bar x)=\sum_im_i\bar u''_i$; symmetrically for $\rho^{-1}$. Since $\chi'$ and $\chi''$ vanish on the divisible parts and $\chi'(u'_i)=\chi''(u''_i)$, every homomorphism $f:P'\to P''$ with $\overline{f(x)}=\rho(\bar x)$ satisfies $\chi''\circ f=\chi'$.

We build such an $f$ by a back-and-forth argument through finite isomorphisms $f_n:F_n\to F'_n$ between finite subgroups, with $\overline{f_n(x)}=\rho(\bar x)$ for $x\in F_n$. To put a new element $x$ into the domain, let $p^k$ be the order of $x+F_n$ in $P'/F_n$. If $k=0$ there is nothing to do. Otherwise we let $y_0\in P''$ be the representative of $\rho(\bar x)$ computed from $x$. Then $p^ky_0-f_n(p^kx)\in D''$, and we find $\delta\in D''$ with $p^k\delta=p^ky_0-f_n(p^kx)$ and put $y_1=y_0-\delta$. Finally we find $\eta\in D''$ of order $p^k$ with $\langle\eta\rangle\cap(F'_n+\langle y_1\rangle)=0$, which exists because $D''\cong\Zpinf^{(\omega)}$ and $F'_n+\langle y_1\rangle$ is finite, and put $y=y_1+\eta$. Then $p^ky=f_n(p^kx)$, $p^jy\notin F'_n$ for $j<k$, and $\bar y=\rho(\bar x)$; so $f_{n+1}(a+lx)=f_n(a)+ly$ defines an isomorphism of $F_n+\langle x\rangle$ onto $F'_n+\langle y\rangle$ as required. Every search uses only the c.e.\ sets $D'$, $D''$ and finite computations, and it terminates. The steps that put elements of $P''$ into the range are symmetric, with $\rho^{-1}$. The union $f$ is a computable isomorphism of pairs.

Let $H$ be a computable copy of $G$, let $\Psi:G\to H$ be an isomorphism, and let $c=\Psi(b)$. By Lemma \ref{lem:pair}, the pair of $(H,c)$ is computable and isomorphic to $(P,\chi)$, and a computable isomorphism of pairs lifts to a computable isomorphism $G\to H$ that maps $b$ to $c$. Thus $G$ and $(G,b)$ are computably categorical.
\end{proof}

\subsection{The lower bound}\label{sec:sharp-lower}

Recall that a computable $\Sigma_2$ formula is a c.e.\ disjunction of formulas $\exists\bar w\,\psi$ with $\psi$ a computable $\Pi_1$ formula, and a computable $\Pi_1$ formula is a c.e.\ conjunction of finitary universal formulas \cite{AK}. In a computable structure, the set of tuples at which a given computable $\Pi_1$ formula fails is c.e. We identify an element $x$ of $D$ with the element $(x,0)$ of $G$.

\begin{lemma}\label{lem:transfer}
Let $\bar a$ be a finite tuple of $G$, let $L=L_s$ be one of the summands of Section \ref{sec:sharp-group} such that the first coordinates of the entries of $\bar a$ have zero component in $L$, and let $x\in L$ have order $p$. Let $\bar w$ be a finite tuple of $G$ and $\theta(\bar u,z,\bar v)$ a computable $\Pi_1$ formula such that $\theta(\bar a,x,\bar w)$ holds in $G$. Then there are $x^*\in T(G)\setminus D$ and a tuple $\bar w^*$ such that $\theta(\bar a,x^*,\bar w^*)$ holds.
\end{lemma}

\begin{proof}
Choose $M\geq1$ and $v\in L$ of order $p^M$ with $p^{M-1}v=x$, such that the components in $L$ of the first coordinates of the entries of $\bar w$ lie in $\langle v\rangle$. Let $C$ be the subgroup of $P$ generated by the components of these first coordinates, and of those of $\bar a$, in the summands other than $L$, and choose a stage $t_0$ such that $C$ and $v$ lie in $P_{t_0}$. Fix $j_0\geq t_0$ such that $A_j\geq M+j+1$ for all $j\geq j_0$; it exists because $A_j\geq2j+1$.

Let $j\geq j_0$, and put $Y_j=\langle y_j\rangle\oplus E_j(j)$. By \eqref{eq:early}, every element of $P_{t_0}$, and in particular every element of $C$, has zero components in the summands of $Y_j$, because $j\geq t_0$. For every stage $t>j$ put $v_t=p^{\lambda_j[t]-M}y_j[t]$. This element has order $p^M$, and $\chi(v_t)=p^{\lambda_j[t]-M}p^{-(j+1)}+\Z=0$ as $\lambda_j[t]-M\geq j+1$. By \eqref{eq:retired}, $v_t\in Y_j$. As $C$ has zero components in $L$ and in $Y_j$, the map $\langle v\rangle\oplus C\to P$, $lv+c\mapsto lv_t+c$, is an injective homomorphism, and it preserves $\chi$ because $\chi(v)=\chi(v_t)=0$. Applying it to the first coordinates of the entries of $\bar a$, $x$ and $\bar w$, and keeping the rational coordinates, we obtain tuples $\bar a$, $x_t=p^{M-1}v_t$ and $\bar w_t$ of $G$. We say that $\theta$ \emph{fails at} $t$ if $\theta(\bar a,x_t,\bar w_t)$ fails.

If $\lambda_j[t]\geq\lambda_j+M$, then $\theta$ does not fail at $t$. Indeed, $p^{\lambda_j[t]-M}y_j=0$, so by \eqref{eq:retired}, $v_t$ lies in $Q=E_j(t)$, a finite sum of quasi-cyclic groups. Choose elements $q_1,q_2,\dots$ of $Q$ with $pq_1=v_t$ and $pq_{s+1}=q_s$; their union $Q_0=\bigcup_s\langle q_s\rangle$ is a quasi-cyclic subgroup of $Q$ containing $v_t$, and, being divisible, it is a direct summand of $Q$. Let $\alpha$ be the automorphism of $P$ which maps $L$ onto $Q_0$ by an isomorphism sending $v$ to $v_t$ (both have order $p^M$), maps $Q_0$ onto $L$ by its inverse, and is the identity on a complement of $Q_0$ in $Q$ and on all other summands. It preserves $\chi$, which vanishes on $D$, and it fixes $C$, which has zero components in $L$ and in $Q\subseteq Y_j$. By Lemma \ref{lem:pair}(b) it lifts to an automorphism of $G$ which fixes the rational coordinates. This automorphism fixes $\bar a$ and maps $x$ and $\bar w$ to $x_t$ and $\bar w_t$, so $\theta(\bar a,x_t,\bar w_t)$ holds.

Now define a uniformly c.e.\ family as follows. For $j\geq j_0$, search for a stage $t>j$ at which $\theta$ fails, and at the first one found put $[\lambda_j[t]-M+1,\lambda_j[t]]\cap[A_j,B_j]$ into $V_{i,j}$ for every $i<j$ with $W_i+1\geq M$. All other $V_{i,j}$ are empty. Then $|V_{i,j}|\leq W_i+1$, and if $V_{i,j}\neq\emptyset$, then $\lambda_j[t]<\lambda_j+M$ for the stage $t$ found, so $\lambda_j\in V_{i,j}$. Let $i_0$ be as in Definition \ref{def:avoid}, and choose $i\geq i_0$ with $W_i+1\geq M$. For every $j>i$ with $j\geq j_0$, $\theta$ fails at no stage $t>j$. Take such a $j$ and a stage $t>j$ with $y_j[t]=y_j$. Then $x^*=x_t=(p^{\lambda_j-1}y_j,0)$ is not in $D$, and $\theta(\bar a,x^*,\bar w^*)$ holds for $\bar w^*=\bar w_t$.
\end{proof}

\begin{proof}[Proof of Theorem \ref{thm:sharp}]
Let $G$ be the group of Section \ref{sec:sharp-group}. It is computably categorical by Proposition \ref{prop:sharp-cc}. Let $\bar c$ be a finite tuple of $G$, and suppose that $(G,\bar c)$ is relatively $\Delta^0_2$-categorical. By the theorem of Ash, Knight, Manasse and Slaman \cite{AKMS} and Chisholm \cite{Chi90}, $(G,\bar c)$ has a c.e.\ Scott family of computable $\Sigma_2$ formulas with finitely many parameters $\bar d$: every tuple of $G$ satisfies one of the formulas, and any two tuples that satisfy the same formula are mapped to each other by an automorphism of $(G,\bar c)$. Let $\bar a=\bar c\bar d$. Choose $s$ such that the first coordinates of the entries of $\bar a$ have zero component in $L_s$, and $x\in L_s$ of order $p$. Let $\varphi(z,\bar a)$ be a formula of the Scott family satisfied by $x$. Automorphisms of $G$ preserve $D_p(G)$, which corresponds to $D$, so every element satisfying $\varphi(z,\bar a)$ lies in $D$. Choose a disjunct $\exists\bar v\,\psi(\bar a,z,\bar v)$ of $\varphi$ and a tuple $\bar w$ with $\psi(\bar a,x,\bar w)$. By Lemma \ref{lem:transfer} there are $x^*\notin D$ and $\bar w^*$ with $\psi(\bar a,x^*,\bar w^*)$. Then $x^*$ satisfies $\varphi(z,\bar a)$, a contradiction.
\end{proof}
\section{The index set of computably categorical abelian groups}\label{sec:index}

Let $(G_e)_{e\in\omega}$ be an effective enumeration of all partial computable structures with domain $\omega$ in the language of groups. The statement ``$G_e$ is an abelian group'' is $\Pi^0_2$; if it holds, we call $e$ \emph{valid}. For $d\geq1$ let
\[
I_d=\{e:\ e\text{ is valid and }G_e\text{ has computable dimension at most }d\}.
\]
Thus $I_1$ is the index set of computably categorical abelian groups. Since the domain is $\omega$, only infinite groups are considered; finite groups are trivially computably categorical. In this section we prove Theorem E.

\begin{theorem}[Theorem E]\label{thm:index}
For every $d\geq1$ the set $I_d$ is $\Pi^0_4$-hard and belongs to $\Pi^0_5$. The $\Pi^0_4$-hardness holds already for groups of rank one whose $p$-primary components $T_p$ are finite for every prime $p$.
\end{theorem}

For $d=1$ this answers Question 9.3 of \cite{Mel26}: the index set of computably categorical abelian groups is arithmetical. The two bounds do not determine its exact complexity. The lower bound essentially comes from \cite{MN}, where the index set of computably categorical torsion abelian groups is shown to be $\Pi^0_4$-complete \cite[Theorem 1.4]{MN}; we observe in Section \ref{sec:index-proof} that their groups, together with \cite[Theorem 1.5]{MN}, give the lower bound for every $d$ and for groups of any fixed rank. The new part of Theorem \ref{thm:index} is the upper bound. On the class of groups whose reduced primary parts are bounded the complexity is exactly $\Pi^0_4$ (Theorem \ref{thm:index-bounded} below).

The idea of the upper bound is as follows. A group of finite computable dimension satisfies two $\Pi^0_5$ conditions (Lemma \ref{lem:S12}, which rests on Theorem \ref{thm:obstruction}), and under these conditions its Ulm invariants at the levels $\geq\omega$ are described by $\Pi^0_4$ conditions (clauses (M1) and (M2) below). Then the isomorphism type of the group together with a rational basis is described by a $\Pi^0_4$ relation, by the extension theorem (Theorem \ref{thm:ext}). We can then say that there are no $d+1$ computable groups that satisfy this relation with $G_e$ and are pairwise not computably isomorphic.

\subsection{Two conditions on groups of finite computable dimension}\label{sec:index-conditions}

For a group $G$ and a prime $p$ we write $U_p=U_p(G)=p^\omega T_p(G)$, as before. Let $\mathrm{Pr}(G,p)$ be the statement that there is a computable injective homomorphism of $\Zpinf^{(\omega)}$, the direct sum of countably many copies of $\Zpinf$ with its standard computable presentation, into $G$. For a computable group $G$ this is a $\Sigma^0_3$ statement: we guess a program and check that it is total, additive and injective. The image of such a homomorphism is a divisible subgroup of $T_p(G)$, so $\mathrm{Pr}(G,p)$ implies that $D_p(G)$ has infinite $p$-rank. Consider the conditions
\phantomsection\begin{align*}
&(\forall p)\bigl(U_p\text{ is divisible}\ \vee\ U_p[p]\text{ is finite}\bigr),\label{eq:S1}\tag{S1}\\
&(\forall p)\bigl(U_p[p]\text{ is finite}\ \vee\ \mathrm{Pr}(G,p)\bigr).\label{eq:S2}\tag{S2}
\end{align*}
For a computable group $G$, membership in $p^nT_p$ is $\Sigma^0_1$ uniformly in $p$ and $n$, so membership in $U_p$ is $\Pi^0_2$. Hence ``$U_p$ is divisible'', that is, $(\forall x\in U_p)(\exists y\in U_p)\,py=x$, is $\Pi^0_4$, and ``$U_p[p]$ is finite'' is $\Sigma^0_4$. So \eqref{eq:S1} and \eqref{eq:S2} are $\Pi^0_5$ conditions on valid indices.

\begin{lemma}\label{lem:S12}
Every computable abelian group $G$ of finite computable dimension satisfies \eqref{eq:S1} and \eqref{eq:S2}. If a group $G$ satisfies \eqref{eq:S1}, then for every prime $p$ there is $k<\omega$ with $p^{\omega+k}T_p(G)=D_p(G)$.
\end{lemma}

\begin{proof}
By Theorem \ref{thm:infrank}, $G$ has finite rank, and \eqref{eq:S1} is Theorem \ref{thm:obstruction}.

For \eqref{eq:S2}, suppose that $U_p[p]$ is infinite. By \eqref{eq:S1}, $U_p$ is divisible, so $U_p=D_p$ has infinite $p$-rank. Hence $G\oplus\Zpinf^i\cong G$ for every $i<\omega$, and the groups $G\oplus\Zpinf^i$ are computable copies of $G$. Since $G$ has finite computable dimension, there are $i<j$ and a computable isomorphism $\varphi:G\oplus\Zpinf^i\to G\oplus\Zpinf^j$. Let $L=G\oplus\Zpinf^i$, and let $s:L\to L$ be the composition of the inclusion $L\to L\oplus\Zpinf^{j-i}=G\oplus\Zpinf^j$ with $\varphi^{-1}$. Then $s$ is a computable embedding, and $L=s(L)\oplus E$, where $E=\varphi^{-1}(0\oplus\Zpinf^{j-i})$. It follows that the sum $E+s(E)+s^2(E)+\cdots$ is direct: if $L_n=s^n(L)$, then $L_n=s^n(E)\oplus L_{n+1}$ for every $n$. Inside $E$ we find, by search, elements $c_1,c_2,\dots$ with $c_1\neq0$, $pc_1=0$ and $pc_{m+1}=c_m$; they generate a copy of $\Zpinf$, and its images under $s^n$, $n<\omega$, give a computable embedding $\varepsilon$ of $\Zpinf^{(\omega)}$ into $L$, which maps the $n$-th summand into $s^n(E)$. Let $\pi:L\to G$ be the projection. Its kernel $0\oplus\Zpinf^i$ has a socle of dimension $i$. The elements $\pi(s^n(c_1))$, $n<\omega$, therefore span an infinite-dimensional subspace of $G[p]$, and we can choose $n_0<n_1<\cdots$ effectively such that $\pi(s^{n_0}(c_1)),\pi(s^{n_1}(c_1)),\dots$ are linearly independent (linear independence of finitely many elements of order $p$ is decidable). The restriction of $\pi\circ\varepsilon$ to the summands with indices $n_0,n_1,\dots$ is a computable homomorphism of $\Zpinf^{(\omega)}$ into $G$. It is injective, because a non-zero kernel of a homomorphism defined on a $p$-group contains an element of order $p$, and the elements of order $p$ of this direct sum are mapped to non-trivial combinations of the independent elements $\pi(s^{n_l}(c_1))$. Thus $\mathrm{Pr}(G,p)$ holds.

For the last claim, fix $p$ and let $T_p=D_p\oplus R$. If $U_p$ is divisible, then $U_p=D_p$ and $k=0$ works. Otherwise $U_p[p]$ is finite, and $p^\omega R\leq U_p$ is a reduced $p$-group with finite socle, so it is finite by Lemma \ref{lem:std}(c). Thus $p^{\omega+k}R=p^k(p^\omega R)=0$ for some $k$, and $p^{\omega+k}T_p=D_p\oplus p^{\omega+k}R=D_p$.
\end{proof}

\subsection{A $\Pi^0_4$ description of the isomorphism type}\label{sec:index-matcher}

Let $G$ and $H$ be computable groups with rational bases $\bar b$ and $\bar c$ of the same length $r$. We describe a relation $\mathrm{Match}(G,\bar b,H,\bar c)$, uniformly $\Pi^0_4$ in indices for $G,\bar b,H,\bar c$ (for valid indices and rational bases), such that the following lemma holds.

\begin{lemma}\label{lem:matcher}
Suppose that $G$ satisfies \eqref{eq:S1} and \eqref{eq:S2}. If there is an isomorphism $G\to H$ mapping $\bar b$ to $\bar c$, then $\mathrm{Match}(G,\bar b,H,\bar c)$ holds. If $\mathrm{Match}(G,\bar b,H,\bar c)$ holds, then there is an isomorphism $G\to H$ mapping $\bar b$ to $\bar c$.
\end{lemma}

The relation $\mathrm{Match}(G,\bar b,H,\bar c)$ is the conjunction, over all primes $p$, of the following three clauses.
\begin{enumerate}[label=(M\arabic*)]
\item For all $n,j<\omega$ and $k\geq1$: $u_n(T_p(G))\geq k$ iff $u_n(T_p(H))\geq k$, and $|U_p(G)[p^j]|\geq k$ iff $|U_p(H)[p^j]|\geq k$.
\item If $\mathrm{Pr}(G,p)$, then $U_p(H)$ is divisible.
\item $L^p_\xi(\bar b)=L^p_\xi(\bar c)$ for every $\xi<\omega\cdot2$, where $L^p_\xi(\bar b)$ is computed in $M_p(G)$ and $L^p_\xi(\bar c)$ in $M_p(H)$.
\end{enumerate}

We check the complexity. The statement $u_n(T_p)\geq k$ is $\Sigma^0_2$: it says that there are $x_1,\dots,x_k\in(p^nT_p)[p]$ (a $\Sigma^0_1$ condition) such that no non-trivial $\F_p$-linear combination of them lies in $p^{n+1}T_p$ (a $\Pi^0_1$ condition). The statement $|U_p[p^j]|\geq k$ is $\Sigma^0_3$, witnessed by $k$ distinct elements of $U_p[p^j]$. So the first part of (M1) is $\Pi^0_3$, and the second part is $\Pi^0_4$. Clause (M2) is $\Pi^0_4$, as $\mathrm{Pr}(G,p)$ is $\Sigma^0_3$. For (M3) we use the following lemma.

\begin{lemma}\label{lem:L-complexity}
For computable groups with rational bases, the relation $L^p_\xi(\bar b)=L^p_\xi(\bar c)$ for all primes $p$ and all $\xi<\omega\cdot2$ is uniformly $\Pi^0_4$.
\end{lemma}

\begin{proof}
Let $(P,\chi)$ be the pair of $(G,\bar b)$ and $M=M_p(G)$. For $x\in P_p$, $v\in\Q^r$ and a non-zero $c\in\Q$, consider the statement
\[
\Theta_\xi(x,v,c):\qquad(\exists z\in\J_p^r)\ (x,v+cz)\in p^\xi M.
\]
For $\xi=0$, $\Theta_0(x,v,c)$ says that $v+cz\in\chi(x)+\J_p^r$ for some $z\in\J_p^r$; this is a congruence condition on the finitely many denominators involved, and it is decidable. For $n\geq1$ we have $(x,v+cz)\in p^{\xi+n}M$ iff $(x,v+cz)=p^n(x',v')$ for some $(x',v')\in p^\xi M$, that is, $p^nx'=x$ and $v'=p^{-n}v+p^{-n}cz$. Hence
\[
\Theta_{\xi+n}(x,v,c)\iff(\exists x'\in P_p)\bigl(p^nx'=x\ \wedge\ \Theta_\xi(x',p^{-n}v,p^{-n}c)\bigr).
\]
Thus $\Theta_n$ is $\Sigma^0_1$ for $n<\omega$, uniformly in $n$. We claim that $\Theta_\omega(x,v,c)$ holds iff $\Theta_n(x,v,c)$ holds for all $n<\omega$. Let $Z_n=\{z\in\J_p^r:(x,v+cz)\in p^nM\}$. Since $\{0\}\times p^n\J_p^r\subseteq p^nM$, the set $Z_n$ is a union of cosets of the open subgroup $\{z:cz\in p^n\J_p^r\}$, so it is closed in the compact space $\J_p^r$. The $Z_n$ decrease, so if they are all non-empty, they have a common element $z$, and then $(x,v+cz)\in p^\omega M$. Hence $\Theta_\omega$ is $\Pi^0_2$, and $\Theta_{\omega+n}$ is $\Sigma^0_3$ for $n\geq1$. The same argument applies to a joint statement about two modules: if $Z_n$ is as above for $(x,v,c)$ in $M=M_p(G)$ and $Z'_n$ is defined in the same way for $(x',v',c')$ in $M'=M_p(H)$, then the sets $Z_n\cap Z'_n$ are closed and decrease, so some single $z$ satisfies $(x,v+cz)\in p^\omega M$ and $(x',v'+c'z)\in p^\omega M'$ iff $Z_n\cap Z'_n\neq\emptyset$ for every $n$.

The submodule $L^p_\xi(\bar b)$ of $\J_p^r$ is closed, so it is determined by the residue classes $v+p^j\J_p^r$ ($v\in\Z^r$, $j<\omega$) that it meets, and it meets $v+p^j\J_p^r$ iff $\Theta_\xi(0,v,p^j)$. Thus $L^p_\xi(\bar b)=L^p_\xi(\bar c)$ iff for all $v,j$ the statement $\Theta_\xi(0,v,p^j)$ holds in $M_p(G)$ iff it holds in $M_p(H)$. For $\xi<\omega\cdot2$ each of these statements is $\Sigma^0_3$, uniformly in $p$, $\xi$, $v$ and $j$, so the equivalence of two of them is $\Delta^0_4$, and the conjunction over all $p,\xi,v,j$ is $\Pi^0_4$.
\end{proof}

\begin{proof}[Proof of Lemma \ref{lem:matcher}]
Suppose that $\Psi:G\to H$ is an isomorphism with $\Psi(\bar b)=\bar c$. Clauses (M1) and (M3) clearly hold. For (M2), if $\mathrm{Pr}(G,p)$ holds, then $U_p(G)[p]$ is infinite, so $U_p(G)$ is divisible by \eqref{eq:S1}, and so is $U_p(H)=\Psi(U_p(G))$.

Conversely, suppose that $\mathrm{Match}(G,\bar b,H,\bar c)$ holds, and fix $p$. We first show that $u_\xi(T_p(G))=u_\xi(T_p(H))$ for all $\xi$, including $\xi=\infty$. For finite $\xi$ this is (M1). Suppose that $U_p(G)[p]$ is infinite. Then $U_p(G)=D_p(G)$ by \eqref{eq:S1}, and $\mathrm{Pr}(G,p)$ holds by \eqref{eq:S2}. By (M1), $U_p(H)[p]$ is infinite, and by (M2), $U_p(H)$ is divisible. So both $U_p(G)$ and $U_p(H)$ are divisible of $p$-rank $\aleph_0$. Now suppose that $U_p(G)[p]$ is finite. Then so is $U_p(H)[p]$ by (M1), and by Lemma \ref{lem:std}(c) each of $U_p(G)$, $U_p(H)$ is the direct sum of a finite group and a divisible group of finite $p$-rank. Such a group $X$ is determined up to isomorphism by the numbers $|X[p^j]|$, $j<\omega$: if $X\cong\Zpinf^m\oplus\bigoplus_{l\geq1}\Z_{p^l}^{n_l}$, then $\log_p|X[p^j]|-\log_p|X[p^{j-1}]|=m+\sum_{l\geq j}n_l$, which determines $m$ (its eventual value) and every $n_l$. So $U_p(G)\cong U_p(H)$ by (M1). In both cases $U_p(G)\cong U_p(H)$, and since $p^{\omega+n}T_p=p^nU_p$, the Ulm invariants of $T_p(G)$ and $T_p(H)$ at all levels $\geq\omega$, and at $\infty$, are equal.

Let $M=M_p(G)$ and $M'=M_p(H)$. By Lemma \ref{lem:S12}, $p^{\omega+k}T_p(G)$ is divisible for some $k<\omega$, and the same holds for $H$ because $U_p(H)\cong U_p(G)$. By Lemma \ref{lem:Mheights}(c), applied with $\beta=\omega+k$ (recall that $T(M)\cong T_p(G)$ by Lemma \ref{lem:scalar}(b)), $p^{\omega\cdot2}M=p^\infty M$ and $p^{\omega\cdot2}M'=p^\infty M'$. By (M3), $L^p_\xi(\bar b)=L^p_\xi(\bar c)$ for $\xi<\omega\cdot2$, and therefore also for $\xi=\omega\cdot2$, by taking intersections, and for all larger $\xi$. Also $\mathrm{Rel}^p(\bar b)=0=\mathrm{Rel}^p(\bar c)$, because $\bar b$ and $\bar c$ are free bases of $\J_pF$ and $\J_pF'$ by Lemma \ref{lem:scalar}(c), where $F'=\langle\bar c\rangle$. Since $p$ was arbitrary, Lemma \ref{lem:criterion} (with $\bar a$ empty) gives an isomorphism $G\to H$ that maps $\bar b$ to $\bar c$.
\end{proof}

\subsection{Proof of Theorem \ref{thm:index}}\label{sec:index-proof}

\emph{The upper bound.} Let ``$\bar b$ is a rational basis of $G_e$'' abbreviate the $\Pi^0_2$ statement that the entries of $\bar b$ are independent and every element of $G_e$ has a non-zero multiple in $\langle\bar b\rangle$. We claim that $e\in I_d$ iff $e$ is valid, \eqref{eq:S1} and \eqref{eq:S2} hold for $G_e$, $G_e$ has a finite rational basis, and for every finite tuple $\bar b$ that is a rational basis of $G_e$ there are no $e_0,\dots,e_d$ and tuples $\bar c_0,\dots,\bar c_d$ such that every $e_l$ is valid, every $\bar c_l$ is a rational basis of $G_{e_l}$ of the same length as $\bar b$, $\mathrm{Match}(G_e,\bar b,G_{e_l},\bar c_l)$ holds for every $l\leq d$, and $G_{e_l}$ and $G_{e_{l'}}$ are not computably isomorphic for $l\neq l'$; we call such $e_0,\dots,e_d$, $\bar c_0,\dots,\bar c_d$ a \emph{forbidden configuration} for $\bar b$.

Suppose that $e\in I_d$. Then $G_e$ satisfies \eqref{eq:S1} and \eqref{eq:S2} by Lemma \ref{lem:S12}, and it has finite rank by Theorem \ref{thm:infrank}. Let $\bar b$ be any rational basis of $G_e$, and suppose that $e_0,\dots,e_d$ and $\bar c_0,\dots,\bar c_d$ are as described. By Lemma \ref{lem:matcher}, every $G_{e_l}$ is a computable copy of $G_e$, and so two of them are computably isomorphic. Conversely, suppose that $e$ is valid and satisfies the stated conditions, and that $e\notin I_d$. Fix a rational basis $\bar b$ of $G_e$. Then there are $d+1$ computable copies $G_{e_0},\dots,G_{e_d}$ of $G_e$ that are pairwise not computably isomorphic. Let $\bar c_l$ be the image of $\bar b$ under an isomorphism $G_e\to G_{e_l}$. By Lemma \ref{lem:matcher}, $\mathrm{Match}(G_e,\bar b,G_{e_l},\bar c_l)$ holds, a contradiction. This proves the claim.

``Computably isomorphic'' is a $\Sigma^0_3$ relation (we guess a program and check, in a $\Pi^0_2$ way, that it is a total bijective homomorphism). So the matrix of the forbidden configuration is $\Pi^0_4$, the forbidden configuration is $\Sigma^0_5$, and its negation is $\Pi^0_5$. The clause ``for every $\bar b$, if $\bar b$ is a rational basis of $G_e$, then there is no forbidden configuration'' has the form $(\forall\bar b)(\Sigma^0_2\vee\Pi^0_5)$, so it is $\Pi^0_5$. Together with the $\Pi^0_5$ conditions \eqref{eq:S1}, \eqref{eq:S2} and the $\Sigma^0_3$ existence of a rational basis, this shows that $I_d\in\Pi^0_5$. The description is uniform in $d$, so, without using Theorem A, the set of indices of computable abelian groups of finite computable dimension is $\Sigma^0_6$. By Theorem A this set is $I_1$, so it is $\Pi^0_5$ by the bound just proved, and $\Pi^0_4$-hard by the lower bound below.

\emph{The lower bound.} In \cite[Section 4]{MN} a computable torsion abelian group $M^e$ is constructed, uniformly in $e$, such that $M^e$ is computably categorical if $e\in S$, and not computably categorical if $e\notin S$, where $S$ is a fixed $\Pi^0_4$-complete set; this is the hardness half of \cite[Theorem 1.4]{MN}. By the construction in \cite[Sections 4.0.1--4.0.4]{MN}, every $p$-primary component of $M^e$ is finite (each prime is used by at most one strategy, and each $p$-component of $M^e$ embeds in $\Z_{p^2}\oplus\Z_{p^2}$), and $M^e$ is infinite: the true path of the construction contains infinitely many guessing-diagonalisation strategies, which use pairwise distinct primes, and each of them, when it is first visited, makes the component of $M^e$ at one of its primes non-zero: these components are $0$ at first, and the strategy then makes the component at its current prime $p$ isomorphic to $\Z_p$ (Case 1) or to $\Z_{p^2}\oplus\Z_{p^2}$ (Case 2), and no later action makes such a component zero \cite[Sections 4.0.1, 4.0.2 and 4.0.4]{MN}. If $e\notin S$, then $M^e$ has computable dimension $\omega$ by \cite[Theorem 1.5]{MN}. We claim that for every $r\geq1$ the groups $\Z^r\oplus M^e$ and $M^e$ have the same computable dimension. Let $X$ be a computable copy of $\Z^r\oplus M^e$, and fix $z_1,\dots,z_r\in X$ whose images form a basis of $X/T(X)\cong\Z^r$. For every $x\in X$ there are a unique $m\in\Z^r$ and some $k\geq1$ with $k(x-\sum_im_iz_i)=0$, and they can be found by search. So $T(X)$ is a computable subgroup of $X$, it is a computable copy of $M^e$, and $x\mapsto(m,x-\sum_im_iz_i)$ is a computable isomorphism of $X$ onto $\Z^r\oplus T(X)$. Every computable isomorphism $X\to X'$ between two such copies restricts to a computable isomorphism $T(X)\to T(X')$; conversely, every computable isomorphism $T(X)\to T(X')$ extends, by $z_i\mapsto z'_i$, to a computable isomorphism $X\to X'$ (where $z'_1,\dots,z'_r\in X'$ are chosen as $z_1,\dots,z_r$). Since every computable copy $N$ of $M^e$ is $T(X)$ for the computable copy $X=\Z^r\oplus N$ of $\Z^r\oplus M^e$, the claim follows. Let $G_{f(e)}=\Z\oplus M^e$, where $f$ is computable. By the claim with $r=1$, $f$ reduces $S$ to $I_d$ for every $d\geq1$.

\subsection{Bounded reduced primary parts}\label{sec:index-bounded}

\begin{theorem}\label{thm:index-bounded}
For every $d\geq1$, the set of valid $e$ such that $G_e$ has computable dimension at most $d$ and $T_p(G_e)/D_p(G_e)$ is bounded for every prime $p$ is $\Pi^0_4$-complete. The same holds if we require in addition that $G_e$ has rank $r$, for any fixed $r<\omega$.
\end{theorem}

\begin{proof}
\emph{The condition on the reduced primary parts.} We have $p^mT_p=p^{m+1}T_p$ iff $p^mT_p=D_p$: if $p^mT_p=p^{m+1}T_p$, then the $p$-group $p^mT_p$ is divisible, so $p^mT_p\subseteq D_p$, and $D_p\subseteq p^mT_p$ always; the converse is clear. So ``$T_p/D_p$ is bounded for every $p$'' is the statement $(\forall p)(\exists m)\,p^mT_p=p^{m+1}T_p$. For given $p$ and $m$, the equality of the two c.e.\ sets $p^mT_p$ and $p^{m+1}T_p$ is $\Pi^0_2$, so the statement is $\Pi^0_4$.

\emph{A $\Pi^0_3$ description.} Let $G$, $H$ be computable groups with rational bases $\bar b$, $\bar c$ of the same length $r$, with pairs $(P,\chi)$ and $(P',\chi')$. Let $\mathrm{Match}_0(G,\bar b,H,\bar c)$ be the conjunction, over all primes $p$ and all $n<\omega$, of the following: $u_n(T_p(G))=u_n(T_p(H))$; $\dim(p^nT_p(G))[p]=\dim(p^nT_p(H))[p]$; and $\chi(P_p[p^n])=\chi'(P'_p[p^n])$. Each of these equalities is an equality of the finite lower cuts of two numbers in $\omega\cup\{\infty\}$, or of two c.e.\ subsets of $(\Q/\Z)^r$. The lower cuts of $u_n$ are $\Sigma^0_2$, and the lower cuts of $\dim(p^nT_p)[p]$ are $\Sigma^0_1$. So $\mathrm{Match}_0$ is $\Pi^0_3$. Clearly it holds if there is an isomorphism $G\to H$ that maps $\bar b$ to $\bar c$.

Conversely, suppose that $\mathrm{Match}_0(G,\bar b,H,\bar c)$ holds and that $T_p(G)/D_p(G)$ is bounded for every prime $p$. Fix a prime $p$, and $m$ with $p^mT_p(G)=D_p(G)$. Then $u_n(T_p(H))=u_n(T_p(G))=0$ for all $n\geq m$. Let $L=p^mT_p(H)$; then $u_n(L)=u_{m+n}(T_p(H))=0$ for all $n$, that is, $(p^nL)[p]=(p^{n+1}L)[p]$. We show that $L=pL$, by induction on the order $p^l$ of $x\in L$. If $l=1$, then $x\in L[p]=(pL)[p]$. If $l>1$, then $p^{l-1}x\in L[p]=(p^lL)[p]$, so $p^{l-1}x=p^ly$ for some $y\in L$; then $p^{l-1}(x-py)=0$, so $x-py\in pL$ by induction, and $x\in pL$. Thus $L$ is divisible, and $p^mT_p(H)=D_p(H)$. Now $u_\xi(T_p(G))=u_\xi(T_p(H))=0$ for $\omega\leq\xi<\infty$, and $u_\infty(T_p(G))=\dim(p^mT_p(G))[p]=\dim(p^mT_p(H))[p]=u_\infty(T_p(H))$. So all Ulm invariants agree.

Next, for $n<\omega$ and $v\in\J_p^r$, we have $(0,v)\in p^nM_p(G)$ iff $(0,v)=p^n(x,v')$ for some $(x,v')\in M_p(G)$, that is, iff $p^{-n}v+\J_p^r\in\chi(P_p[p^n])$, where we identify $\Q_p^r/\J_p^r$ with $(\Z[1/p]/\Z)^r$. Hence $L^p_n(\bar b)=L^p_n(\bar c)$ for every $n<\omega$, and by taking intersections also $L^p_\omega(\bar b)=L^p_\omega(\bar c)$. By Lemma \ref{lem:Mheights}(c) with $\beta=m$ (recall that $T(M_p(G))\cong T_p(G)$ by Lemma \ref{lem:scalar}(b)), all heights in $M_p(G)$ and in $M_p(H)$ lie in $\omega\cup\{\infty\}$, so $L^p_\xi(\bar b)=L^p_\xi(\bar c)$ for all $\xi$. As in the proof of Lemma \ref{lem:matcher}, $\mathrm{Rel}^p(\bar b)=0=\mathrm{Rel}^p(\bar c)$. Since $p$ was arbitrary, Lemma \ref{lem:criterion} gives an isomorphism $G\to H$ that maps $\bar b$ to $\bar c$.

\emph{The upper bound.} As in the proof of Theorem \ref{thm:index}, $e$ belongs to the set iff $e$ is valid, $T_p(G_e)/D_p(G_e)$ is bounded for every $p$, $G_e$ has a rational basis (of length $r$, in the second version), and for every rational basis $\bar b$ of $G_e$ there are no $d+1$ pairwise not computably isomorphic computable groups $G_{e_l}$ with rational bases $\bar c_l$ such that $\mathrm{Match}_0(G_e,\bar b,G_{e_l},\bar c_l)$. The forbidden configuration is now $\Sigma^0_4$, the clause over all $\bar b$ is $\Pi^0_4$, and so the set is $\Pi^0_4$.

\emph{The lower bound.} The groups $M^e$ in the proof of Theorem \ref{thm:index} have finite primary components, so their reduced primary parts are bounded. This gives $\Pi^0_4$-hardness for $r=0$, and for $r\geq1$ the groups $\Z^r\oplus M^e$ give it, because they have the same computable dimension as $M^e$ by the claim in that proof.
\end{proof}
\section{Computable dimension}\label{sec:dimension}

Goncharov \cite{Gon81} conjectured that every computable abelian group which is not computably categorical has computable dimension $\omega$; this is \cite[Question 9.5]{Mel26}. The answer is positive for torsion-free groups and for $p$-groups \cite{Gon80}, for torsion groups \cite[Theorem 1.5]{MN}, and for groups of infinite rank (Theorem \ref{thm:infrank}). The open case is that of mixed groups of finite positive rank. In this section we reduce Theorem A to a statement about a single prime, and we prove that statement for all primes except those of the third kind below. Primes of the third kind are treated in Sections \ref{sec:fixed-powers}--\ref{sec:long}.

\begin{theorem}[Theorem A]\label{thm:dimension}
Every computable abelian group has computable dimension $1$ or $\omega$.
\end{theorem}

\emph{Three kinds of primes.} Let $G$ be a computable group of finite rank and finite computable dimension. By Lemma \ref{lem:primes}, every prime $p$ is of exactly one of the following three kinds:
\begin{enumerate}[label=(\roman*)]
\item $T_p/D_p$ is bounded (and then $U_p=D_p$);
\item $T_p/D_p$ is unbounded, $D_p=0$, and $U_p$ is finite;
\item $T_p/D_p$ is unbounded, $D_p$ has infinite $p$-rank, $U_p=D_p$, and $\mathrm{Pr}(G,p)$ holds.
\end{enumerate}
Indeed, if $T_p/D_p$ is unbounded, then the first alternative of Lemma \ref{lem:primes} requires $\mathrm{Pr}(G,p)$, and $\mathrm{Pr}(G,p)$ implies that $D_p$ has infinite $p$-rank. The kind of a prime is determined by whether $T_p/D_p$ is bounded and whether $D_p=0$; so it is the same for every computable copy of $G$ (for $\mathrm{Pr}(B,p)$ in a computable copy $B$, use Lemma \ref{lem:S12}). The group of Theorem D has a prime of the third kind, so primes of the third kind occur even in computably categorical groups.

\emph{Replacing one primary component.} Let $G$ be a computable group of finite rank $r$, and let $\bar b$ be a rational basis of $G$ with pair $(P,\chi)$. For a prime $p$ write $P_{p'}$ for the subgroup of elements of $P$ whose order is prime to $p$, so that $P=P_p\oplus P_{p'}$; both summands, and the projections onto them, are computable. Let $(Q,\psi)$ be a computable $p$-primary pair, that is, $Q$ is a computable $p$-group and $\psi:Q\to(\Z[1/p]/\Z)^r$ is a computable homomorphism. We write $G[p,Q]$ for the pullback of the pair $(Q\oplus P_{p'},\psi\oplus\chi|_{P_{p'}})$, with its rational basis $(0,e_1),\dots,(0,e_r)$. We write $\cong_c$ for ``computably isomorphic''. By Lemma \ref{lem:pair}:
\begin{enumerate}[label=(\alph*)]
\item $G[p,Q]$ is a computable group;
\item if $\theta:(Q,\psi)\to(Q',\psi')$ is a computable isomorphism of computable $p$-primary pairs, then $\theta\oplus\mathrm{id}$ lifts to a computable isomorphism $G[p,Q]\to G[p,Q']$;
\item the map $(x,y)\mapsto x+y$ is a computable isomorphism of the pair $(P_p\oplus P_{p'},\chi_p\oplus\chi|_{P_{p'}})$ onto $(P,\chi)$; hence $G[p,P_p]\cong_cG$;
\item if $(Q,\psi)\cong(P_p,\chi_p)$, then every isomorphism of pairs $(P_p,\chi_p)\to(Q,\psi)$, extended by the identity on $P_{p'}$, lifts to an isomorphism $G\to G[p,Q]$ that maps $\bar b$ to the new basis; so $G[p,Q]$ is a computable copy of $G$.
\end{enumerate}
Indeed, (a) is Lemma \ref{lem:pair}(c); (b) follows from Lemma \ref{lem:pair}(b),(c); and (c) and (d) follow from Lemma \ref{lem:pair}(a)--(c) together with item (a) above. We say that \emph{one primary component can be replaced at $p$} in $(G,\bar b)$ if $G[p,Q]\cong_cG$ for every computable $p$-primary pair $(Q,\psi)$ isomorphic to $(P_p,\chi_p)$; the computable isomorphism need not map $\bar b$ to the new basis.

The proof of Theorem A consists of the following three results. The first is proved below, using Lemmas \ref{lem:high-finite} and \ref{lem:local}, which are proved in Sections \ref{sec:high-finite} and \ref{sec:local}. The second is proved in Section \ref{sec:long}, and the third in Section \ref{sec:amplify}.

\begin{lemma}\label{lem:replace-local}
Let $G$ be a computable group of finite rank and finite computable dimension, $\bar b$ a rational basis of $G$, and $p$ a prime of the first or second kind. Then one primary component can be replaced at $p$ in $(G,\bar b)$.
\end{lemma}

\begin{theorem}\label{thm:long}
Let $G$ be a computable group of finite rank and finite computable dimension, $\bar b$ a rational basis of $G$, and $p$ a prime of the third kind. Then one primary component can be replaced at $p$ in $(G,\bar b)$.
\end{theorem}

\begin{lemma}\label{lem:assembly}
Let $G$ be a computable group of finite rank and finite computable dimension. Suppose that for every computable copy $B$ of $G$, every rational basis $\bar\epsilon$ of $B$ and every prime $p$, one primary component can be replaced at $p$ in $(B,\bar\epsilon)$. Then $G$ is computably categorical.
\end{lemma}

\begin{proof}[Proof of Theorem \ref{thm:dimension}]
Let $G$ be a computable abelian group of finite computable dimension. By Theorem \ref{thm:infrank}, $G$ has finite rank. If $G$ has rank $0$, then $G$ is a torsion group and it is computably categorical by \cite[Theorem 1.5]{MN}; so we may assume that $G$ has positive rank. Every computable copy $B$ of $G$ has finite rank and finite computable dimension, and every prime is of the same kind for $B$ as for $G$. By Lemma \ref{lem:replace-local} and Theorem \ref{thm:long}, one primary component can be replaced at every prime in $(B,\bar\epsilon)$, for every rational basis $\bar\epsilon$ of $B$. By Lemma \ref{lem:assembly}, $G$ is computably categorical.
\end{proof}

By \eqref{eq:L3}, the localisation $G_{(p)}$ of a computable group $G$ with a rational basis $\bar b$ has a computable copy, uniformly in $G$, $\bar b$ and $p$ (because $P_p$ and $\chi$ are computable: for $x\in P_p$ pick $g\in G$ with $(g+F)_p=x$; then $v\in\chi(x)+\Z_{(p)}^r$ iff $v-q(g)\in\Z_{(p)}^r$, which is decidable), in which the map $g\mapsto g/1$ is computable; we always use this copy. The following two lemmas give, at primes of the first two kinds, local isomorphisms computable in $\emptyset'$.

\begin{lemma}\label{lem:high-finite}
Let $G$ be a computable group of finite rank and finite computable dimension, $\bar b$ a rational basis of $G$ with pair $(P,\chi)$, and $p$ a prime. Suppose that $V_j(G)$ is infinite for every $j<\omega$, and that $U_p(G)$ is finite. Then $p^\omega P_p$ is finite.
\end{lemma}

\begin{lemma}\label{lem:local}
Let $G$ and $H$ be computable groups of finite rank, and let $\bar b$ and $\bar c$ be rational bases of $G$ and $H$ such that some isomorphism $G\to H$ maps $\bar b$ to $\bar c$. Let $p$ be a prime and $(P,\chi)$ the pair of $(G,\bar b)$. Suppose that $p^\omega P_p$ is finite or that $T_p(G)/D_p(G)$ is bounded. Then there is an isomorphism $g_p:G_{(p)}\to H_{(p)}$ with $g_p(\bar b)=\bar c$ which is computable in $\emptyset'$.
\end{lemma}

\begin{proof}[Proof of Lemma \ref{lem:replace-local}]
Let $(P,\chi)$ be the pair of $(G,\bar b)$, let $(Q,\psi)$ be a computable pair isomorphic to $(P_p,\chi_p)$, and let $H=G[p,Q]$ with its rational basis $\bar c$. As noted above, some isomorphism $G\to H$ maps $\bar b$ to $\bar c$. If $p$ is of the first kind, then Lemma \ref{lem:local} applies. If $p$ is of the second kind, then $T_p(G)$ is reduced and unbounded, so for every $j$ the group $p^jT_p(G)$ is reduced and unbounded, and its socle $V_j(G)$ is infinite by Lemma \ref{lem:std}(c); as $U_p(G)$ is finite, $p^\omega P_p$ is finite by Lemma \ref{lem:high-finite}, and again Lemma \ref{lem:local} applies. So in both cases there is an isomorphism $g_p:G_{(p)}\to H_{(p)}$ with $g_p(\bar b)=\bar c$ which is computable in $\emptyset'$.

The map $g_p$ preserves rational coordinates, because it maps $\bar b$ to $\bar c$. In the coordinates \eqref{eq:L3} it therefore has the form $(x,v)\mapsto(\gamma(x,v),v)$, and $\gamma(x,v)$ does not depend on $v$: if $(x,v)$ and $(x,v')$ both lie in $G_{(p)}$, then $v-v'\in\Z_{(p)}^r$, and $(0,v-v')=\sum_l(v_l-v'_l)b_l$ is mapped to $\sum_l(v_l-v'_l)c_l=(0,v-v')$. So $g_p$ induces a homomorphism $\gamma:P_p\to Q$, which is computable in $\emptyset'$; the same argument applied to $g_p^{-1}$ gives its inverse. Moreover $\psi(\gamma(x))=\chi_p(x)$ for $x\in P_p$: if $(x,v)\in G_{(p)}$, then $\chi_p(x)$ and $\psi(\gamma(x))$ are cosets of $\Z^r$ in $\Z[1/p]^r$ that both meet $v+\Z_{(p)}^r$, and $\Z[1/p]^r\cap\Z_{(p)}^r=\Z^r$. So $\gamma$ is an isomorphism of pairs $(P_p,\chi_p)\to(Q,\psi)$. Together with the identity on $P_{p'}$ it gives an isomorphism of pairs which is computable in $\emptyset'$, and by Lemma \ref{lem:pair} it lifts to an isomorphism $G\to H$ computable in $\emptyset'$. Since $G$ has finite computable dimension, $G$ and $H$ are computably isomorphic by Theorem \ref{thm:delta2}.
\end{proof}

\subsection{Proof of Lemma \ref{lem:high-finite}}\label{sec:high-finite}

We use Appendix \ref{sec:lists}. Write $Y=p^\omega P_p$, let $K=\ker\chi\cap P_p$ and $M=M_p(G)$, and suppose, towards a contradiction, that $Y$ is infinite. By Lemma \ref{lem:deep-module}, $Y[p^k]$ is finite for every $k$. A bounded $p$-group whose socle is finite is finite, so $Y$ contains elements of arbitrarily large order. By Lemma \ref{lem:fixed-prime}, $Y$ is a computable subset of $P_p$.

We build a computable copy $B$ of $G$ that is $\Delta^0_2$-isomorphic to $G$ but not computably isomorphic to it. Then $G$ has computable dimension $\omega$ by Theorem \ref{thm:delta2}, which is a contradiction. We use the notation of Section \ref{sec:frame} with $C=G$; the pullback $B$ of $(P',\chi')$ has the rational basis $\bar\epsilon=(\epsilon_1,\dots,\epsilon_r)$, where $\epsilon_l=(0,e_l)$. For $y=(y_0,v)\in B$ we write $y_p$ for the $p$-component of $y_0\in P'$. For $x\in P_p$ we fix $a_x\in G$ with $a_x+F=x$, computably in $x$. We meet the requirements
\[
R_e:\quad\varphi_e\text{ is not an isomorphism from }G\text{ onto }B\qquad(e\in\omega).
\]
The restraints $\Res(e)$, the protected subgroups $S(e,s)$ and the initialisation of requirements are defined exactly as in the proof of Lemma \ref{lem:primes}. Initialising $R_e$ also returns it to phase (i) and discards $c_1,\dots,c_r$.

\emph{The strategy for $R_e$.} The strategy has two waiting phases.
\begin{enumerate}[label=(\roman*)]
\item Wait until $\varphi_e$ converges on $b_1,\dots,b_r$ to elements $y^{(l)}$ of $B$ with first coordinates in $P'_s$. Then put $c_l=f_s^{-1}(y^{(l)}_p)$ for $l\leq r$, let $\Res(e)=\{c_1,\dots,c_r\}$, and initialise every $R_{e'}$ with $e'>e$.
\item Let $W=S(e,s)+\langle c_1,\dots,c_r\rangle$, and let $p^m$ be the exponent of $W\cap P_p$. Wait for $x\in Y$ such that $\varphi_e(a_x)$ converges to an element $y$ of $B$ whose first coordinate lies in $P'_s$ and such that $y_p$ has order greater than $p^m$. Put $z=f_s^{-1}(y_p)$; then $z\in P_p\setminus W$. Let $p^l$ be the order of $z+W$ in $D_s/W$ (so $l\geq1$) and $u=p^{l-1}z$. Choose $\psi:D_s/W\to\Q/\Z$ with $\psi(u+W)=1/p+\Z$, let $p^N$ be the order of the image of $\psi_p$, and search for $t\in K$ with $pt=0$, $t\in p^{N-1}K$ and $t\notin D_s+Y$. Act with the swap $g$ of Lemma \ref{lem:swap} (for $S=W$, $D=D_s$ and $u$ in place of $z$), put $\Res(e)=\{c_1,\dots,c_r,g(z)\}$, declare $R_e$ satisfied, and initialise every $R_{e'}$ with $e'>e$.
\end{enumerate}
The search for $t$ terminates. Indeed, $(D_s+Y)[p]$ is finite, since for each $d\in D_s$ the equation $pw=-pd$ has at most $|Y[p]|$ solutions $w\in Y$; and $(p^{N-1}K)[p]$ is infinite, because the torsion lift maps it onto $V_{N-1}(G)$. A candidate $t$ is recognised because $Y$ is computable and $D_s$ is finite. The choice of $t$ gives
\begin{equation}\label{eq:high-avoid}
g(z)\notin W+Y.
\end{equation}
Indeed, $p^{l-1}g(z)=g(u)=u+t$, and if $g(z)\in W+Y$, then $u+t\in W+Y$ and $t\in D_s+Y$.

\emph{Construction.} At stage $s$ we perform the expansion step that adjoins $x_0,\dots,x_s$. Then the least $e<s$ such that $R_e$ is not satisfied and its current wait is over (within $s$ steps) receives attention, if there is such an $e$: it carries out the instructions at the end of its current phase.

\emph{Verification.} As in the proof of Lemma \ref{lem:primes}, by induction on $e$, every $R_e$ is initialised only finitely often and receives attention only finitely often: after the last change of $S(e,s)$, it receives attention at most twice. Every action of $R_e$ is the identity on $W\supseteq S(e,s)$, so, as there, $f_s(x_j)$ and $f_s^{-1}(j)$ are eventually constant. By Lemma \ref{lem:frame-limit}, $f=\lim_sf_s$ is an isomorphism of pairs computable in $\emptyset'$, and its lift $\Phi:G\to B$, $\Phi(x,v)=(f(x),v)$ in the coordinates of Lemma \ref{lem:pair}(a), is a $\Delta^0_2$ isomorphism.

Suppose that $\varphi_e$ is an isomorphism of $G$ onto $B$, and consider $R_e$ after its last initialisation. Phase (i) ends, as $\varphi_e$ is total. We claim that the wait in phase (ii) is over at some stage. Otherwise, $\varphi_e(a_x)_p$ has order at most $p^m$ for every $x\in Y$. Then the first coordinate of $p^m\varphi_e(a_x)$ has trivial $p$-component, so $np^m\varphi_e(a_x)\in\langle\bar\epsilon\rangle$ for some integer $n$ coprime to $p$, and $np^ma_x\in\langle\varphi_e^{-1}(\epsilon_1),\dots,\varphi_e^{-1}(\epsilon_r)\rangle$. Let $p^L$ bound the orders of the $p$-components of the elements $\varphi_e^{-1}(\epsilon_l)+F$ of $P$. Then $np^mx=(np^ma_x+F)_p$ is killed by $p^L$, and so $p^{m+L}x=0$ for every $x\in Y$. This contradicts the fact that $Y$ has elements of arbitrarily large order.

So $R_e$ acts in phase (ii), at a stage $s_2$ say, with elements $x$, $z$, $u$, $t$, the subgroup $W$ and the swap $g$. It is never initialised again, so its restraint is respected by all later actions, and no later action moves $c_1,\dots,c_r$ or $g(z)$. Hence $f^{-1}(\varphi_e(b_l)_p)=c_l$ for $l\leq r$, and $f^{-1}(\varphi_e(a_x)_p)=g(z)$. Let $\alpha=\Phi^{-1}\circ\varphi_e$; this is an automorphism of $G$. Since $\Phi^{-1}(y_0,v)=(f^{-1}(y_0),v)$ and $f^{-1}$ preserves primary components, the $p$-components of $\alpha(b_l)+F$ and of $\alpha(a_x)+F$ are $c_l$ and $g(z)$, respectively. By \eqref{eq:induced}, $\alpha$ induces a $\J_p$-linear automorphism $\alpha_M$ of $M$ with $\alpha_M\circ\iota=\iota\circ\alpha$, and $\alpha_M$ preserves heights. By Lemma \ref{lem:deep-module}(a), there is $v$ with $(x,v)\in p^\omega M$. Write $(x,v)=\iota(a_x)+\sum_lw_lb_l$ with $w\in\J_p^r$. Then
\[
\alpha_M(x,v)=\iota(\alpha(a_x))+\sum_lw_l\,\iota(\alpha(b_l)),
\]
and its first coordinate is $g(z)+\sum_lw_lc_l\in g(z)+W$, by~\ref{O:pgroups}. On the other hand $\alpha_M(x,v)\in p^\omega M$, so its first coordinate lies in $Y$. Hence $g(z)\in W+Y$, which contradicts \eqref{eq:high-avoid}. Thus no $\varphi_e$ is an isomorphism of $G$ onto $B$, and the proof of Lemma \ref{lem:high-finite} is complete.

\subsection{Proof of Lemma \ref{lem:local}}\label{sec:local}

Fix an isomorphism $\Psi:G\to H$ with $\Psi(\bar b)=\bar c$. Let $(P',\chi')$ be the pair of $(H,\bar c)$, and $M=M_p(G)$, $M'=M_p(H)$. By Lemma \ref{lem:pair}(b) and \eqref{eq:induced}, $\Psi$ induces an isomorphism of the $p$-primary pairs and a height-preserving isomorphism $\Psi_M:M\to M'$ with $\Psi_M(\bar b)=\bar c$, and these commute with the projections $\pi:M\to P_p$ and $\pi':M'\to P'_p$, $(x,v)\mapsto x$; indeed $\Psi_M(x,v)=(\Psi_P(x),v)$, where $\Psi_P$ is the induced isomorphism of the $p$-primary pairs, as both sides are $\J_p$-linear (see~\ref{O:pgroups}) and agree on the generators $\iota(g)$, $g\in G$, of $M$. Recall that the heights of elements of $G_{(p)}$ are the same in $G_{(p)}$ and in $M$ (Section \ref{subsec:scalar}).

\emph{Case 1: $p^\omega P_p$ is finite.} We follow the proof of the extension theorem (Theorem \ref{thm:ext}), and check that $\emptyset'$ suffices. We first note how heights of cosets reduce to heights in $P_p$. Let $S\leq M$ be a submodule with $\J_pF\subseteq S$, and let $\bar S=\pi(S)$. Since $\ker\pi=\J_pF$, we have $S=\pi^{-1}(\bar S)$. For $y\in M$ and $n<\omega$,
\begin{equation}\label{eq:coset-height}
(y+S)\cap p^nM\neq\emptyset\iff(\pi(y)+\bar S)\cap p^nP_p\neq\emptyset.
\end{equation}
The direction from left to right is clear. Conversely, if $\pi(y)+\bar s=p^nz$ with $\bar s\in\bar S$ and $z\in P_p$, choose $w\in\chi(z)+\J_p^r$. Then $(z,w)\in M$, and $p^n(z,w)-y\in M$ has first coordinate $\bar s$, so it lies in $S$. The same holds in $M'$.

Choose $a_1,\dots,a_t\in G$ such that the elements $a_i+F$ lie in $P_p$ and generate the finite group $p^\omega P_p$. Let $S_0\leq M$ be the submodule generated by $\bar b$ and $\iota(a_1),\dots,\iota(a_t)$, and $S'_0=\Psi_M(S_0)$. Then $\pi(S_0)=p^\omega P_p$, and therefore $p^\omega M\subseteq S_0$. Let $\varphi_0=\Psi_M|_{S_0}$. This is a height-preserving isomorphism, and it is determined by the finite data $\bar c$ and $\Psi(a_1),\dots,\Psi(a_t)$.

We build height-preserving isomorphisms $\varphi_0\subseteq\varphi_1\subseteq\cdots$ between finitely generated submodules $S_k\leq M$ and $S'_k\leq M'$ which contain $\J_pF$ and $\J_pF'$, as in the proof of Theorem \ref{thm:ext}. Each $S_k$ is given by finitely many generators in $G_{(p)}$, and $\varphi_k$ by their images in $H_{(p)}$. Then the finite group $\pi(S_k)$ can be computed, membership of an element $y$ of $G_{(p)}$ in $S_k$ is decidable (it means $\pi(y)\in\pi(S_k)$), and $\varphi_k$ is computable on $S_k\cap G_{(p)}$: if $\pi(y)=\sum_im_i\pi(s_i)$ with integers $m_i$ and generators $s_i$, then $y-\sum_im_is_i=(0,w)$ with $w\in\J_p^r\cap\Q^r=\Z_{(p)}^r$, and $\varphi_k(y)=\sum_im_i\varphi_k(s_i)+\sum_jw_jc_j$. Every $\varphi_k$ satisfies $q_{M'}\circ\varphi_k=q_M$ on $S_k$, because $\varphi_0$ does and the extensions below preserve this.

To put an element $y$ of $G_{(p)}$ into the domain, we compute $n$ with $p^ny\in S_k$ and adjoin $p^{n-1}y,\dots,y$ one at a time, as in the proof of Theorem \ref{thm:ext}. Suppose that $y\in G_{(p)}\setminus S_k$ with $py\in S_k$. The coset $y+S_k$ does not meet $p^\omega M$, because $p^\omega M\subseteq S_0\subseteq S_k$ and $y\notin S_k$. Hence its maximal height $\eta$, which exists by Lemma \ref{lem:nice}, is finite, and by \eqref{eq:coset-height} it is the largest $n$ such that $(\pi(y)+\pi(S_k))\cap p^nP_p\neq\emptyset$. For each $n$ the condition $(\pi(y)+\pi(S_k))\cap p^nP_p\neq\emptyset$ is $\Sigma^0_1$; it holds for $n=0$, it is downward closed in $n$, and it fails for $n=\eta+1$. So $\emptyset'$ computes $\eta$ by testing $n=1,2,\dots$ until the first failure and taking the preceding value, and then finds $\bar s\in\pi(S_k)$ and $z\in P_p$ with $p^\eta z=\pi(y)+\bar s$. Choosing $w\in\chi(z)+\Z^r_{(p)}$, we obtain the element $y_0=p^\eta(z,w)$ of $G_{(p)}$, which lies in $y+S_k$ and has height $\eta$. Next, $\emptyset'$ searches for $y'\in H_{(p)}$ such that
\[
py'=\varphi_k(py_0),\qquad y'\in p^\eta H_{(p)},\qquad (\pi'(y')+\pi'(S'_k))\cap p^{\eta+1}P'_p=\emptyset.
\]
The first condition is decidable, the second is $\Sigma^0_1$, and the third is $\Pi^0_1$. By \eqref{eq:coset-height}, they say that $py'=\varphi_k(py_0)$, $h(y')\geq\eta$ and $h(y'+s')\leq\eta$ for all $s'\in S'_k$. Taking $s'=0$ gives $h(y')=\eta$, and $y'\notin S'_k$, since otherwise $s'=-y'$ would give $h(0)\leq\eta$. Such $y'$ exists in $M'$: by Lemma \ref{lem:onepoint}, whose hypothesis holds because $T(M)\cong T_p(G)\cong T_p(H)\cong T(M')$ (Lemma \ref{lem:scalar}(b)), $\varphi_k$ extends to a height-preserving isomorphism $\varphi^+$ of $S_k+\J_py_0$ onto $S'_k+\J_py''$ for some $y''\in M'$; then $y'=\varphi^+(y_0)$ satisfies $py'=\varphi_k(py_0)$, $h(y')=\eta$, $h(y'+\varphi_k(s))=h(y_0+s)\leq\eta$ for $s\in S_k$, and $y'\notin S'_k$. Every such $y'$ has $q_{M'}(y')=q_{M'}(\varphi_k(py_0))/p=q_M(y_0)\in\Q^r$, so $y'\in H_{(p)}$ by Lemma \ref{lem:scalar}(d). Thus the search terminates. As in the proof of Lemma \ref{lem:onepoint}, $\varphi_{k+1}(s+jy_0)=\varphi_k(s)+jy'$ ($s\in S_k$, $j\in\J_p$) is a height-preserving isomorphism of $S_k+\J_py_0=S_k+\J_py$ onto $S'_k+\J_py'$. Elements of $H_{(p)}$ are put into the range symmetrically, using $\varphi_k^{-1}$. This works because $S'_0=\Psi_M(S_0)\supseteq\Psi_M(p^\omega M)=p^\omega M'$, and $\varphi_k^{-1}$ is computed on $S'_k\cap H_{(p)}$ by the formula above with $\bar b$ and $\bar c$ exchanged.

The union $\varphi$ of the $\varphi_k$ is defined on a submodule containing $G_{(p)}$ and $\J_pF$, that is, on all of $M$ by Lemma \ref{lem:scalar}(e), and similarly its range is $M'$. By Lemma \ref{lem:scalar}(d), $\varphi$ restricts to an isomorphism $g_p:G_{(p)}\to H_{(p)}$, which maps $\bar b$ to $\bar c$ and is computable in $\emptyset'$.

\emph{Case 2: $T_p(G)/D_p(G)$ is bounded.} The argument below is the proof of \cite[Theorem 8.1]{Mel26}, carried out at the single prime $p$; two numbers are used as finite information, and this replaces the oracle $\emptyset''$ of that proof by $\emptyset'$. We write $q$ and $q'$ for the coordinate maps of $(G,\bar b)$ and $(H,\bar c)$, and $F'=\langle\bar c\rangle$. Note that $q'\circ\Psi=q$, so $q(G)=q'(H)$. Fix $m\geq1$ with $p^mT_p(G)=D_p(G)$; then $p^mT_p(H)=D_p(H)$.

\emph{Step 1: the divisible part.} Let $D=D_p(G)=p^mT_p(G)$. As $T_p(G)$ is decidable, $D$ is c.e., and so $D$ and $D+F$ are decidable in $\emptyset'$ (note that $D\cap F=0$, and that $x\in D+F$ iff $q(x)\in\Z^r$ and $x-q(x)\cdot\bar b\in D$). We build a homomorphism $d:G\to D$ that is the identity on $D$ and zero on $F$. On $D+F$ this determines $d$. We then adjoin the elements $g_0,g_1,\dots$ of $G$ one at a time. Suppose that $d$ is already defined on the subgroup $G_k=D+F+\langle g_0,\dots,g_{k-1}\rangle$. Since $G/F$ is a torsion group, $G_k$ is the union of finitely many cosets of $D+F$; we keep their representatives, so $G_k$ is decidable in $\emptyset'$. Let $n$ be the order of $g_k$ modulo $G_k$. Since $D$ is divisible, there is $u\in D$ with $nu=d(ng_k)$; we find such a $u$ by search and put $d(x+jg_k)=d(x)+ju$ for $x\in G_k$ and $j\in\Z$. This is well-defined: if $x+jg_k=x'+j'g_k$ with $x,x'\in G_k$, then $n$ divides $j-j'$, and $d(x'-x)=d((j-j')g_k)=(j-j')u$. Thus $d$ is computable in $\emptyset'$.

Let $N=\ker d$. Then $N$ is decidable in $\emptyset'$, $G=D\oplus N$ and $F\leq N$. Since $q$ vanishes on $D$, we have $q(N)=q(G)$. The group $T_p(N)\cong T_p(G)/D$ is killed by $p^m$, and $T_\ell(G)\leq N$ for every prime $\ell\neq p$, because $d$ maps $T_\ell(G)$ into the $p$-group $D$. We define $D'$, $d'$ and $N'$ in $H$ in the same way.

The groups $D$ and $D'$ are isomorphic divisible $p$-groups, and we obtain a computable isomorphism $w:D\to D'$ as follows. Using a computable enumeration of $D$, we choose greedily a basis $\zeta_0,\zeta_1,\dots$ of the socle $D[p]$: an element of order $p$ is put into the basis if it does not lie in the finite subgroup generated by the elements chosen before. For each $\zeta_i$ we choose a sequence $\zeta_i=\zeta_{i,1},\zeta_{i,2},\dots$ in $D$ with $p\zeta_{i,n+1}=\zeta_{i,n}$. The subgroup of $D$ generated by all the $\zeta_{i,n}$ is divisible and contains $D[p]$, so it is equal to $D$; hence $D$ is the direct sum of the Pr\"ufer groups $\langle\zeta_{i,n}:n\geq1\rangle$. We do the same in $D'$, and we let $w$ map $\zeta_{i,n}$ to the corresponding element of $D'$. Since $D$ and $D'$ are c.e., the greedy choices and the $p$-th roots are found by search (all these searches are run in parallel; if $D$ has finite $p$-rank, the search for a further basis element does not terminate, which does no harm), and $w(x)$ is found by searching for an expression of $x$ in terms of the chosen elements. So $w$ is a partial computable function with domain $D$ (and not only a function computable in $\emptyset'$).

\emph{Step 2: the local invariant.} Let
\[
T^\circ=T_p(N),\qquad U=N/p^mN,\qquad V=q(N)/p^mq(N),
\]
let $\kappa:T^\circ\to U$ be the natural map, and let $\rho:U\to V$ be the map induced by $q$. We check four properties. First, $\kappa$ is injective: if $t=p^mz$ with $t\in T^\circ$ and $z\in N$, then $z$ is a torsion element, and its $p$-component $z_p\in T^\circ$ satisfies $t=p^mz_p=0$. Secondly, the image of $\kappa$ is pure in $U$: if $t=p^jx+p^mz$ with $t\in T^\circ$, $x,z\in N$ and $j\leq m$, then $t=p^j(x+p^{m-j}z)$, and the $p$-component of the torsion element $x+p^{m-j}z$ is a $p^j$-th root of $t$ in $T^\circ$. Thirdly, $\ker\rho=\kappa(T^\circ)$. Indeed, if $q(x)\in p^mq(N)$ for some $x\in N$, then $x\in T(N)+p^mN$; and $T(N)\subseteq T^\circ+p^mN$, because $T_\ell(N)=p^mT_\ell(N)$ for every prime $\ell\neq p$. Finally, $V$ is finite, of order at most $p^{mr}$, because $q(N)$ is a torsion-free group of rank $r$.

We define $T^{\circ\prime}$, $U'$, $\kappa'$ and $\rho'$ for $N'$ in the same way; the group $V$ is the same, because $q(N)=q(G)=q'(H)=q'(N')$. Let $I_p$ be the set of isomorphisms $\gamma:U\to U'$ with $\rho'\gamma=\rho$ and $\gamma(b_i+p^mN)=c_i+p^mN'$ for all $i$. The set $I_p$ is not empty. Indeed, the composition of $\Psi|_N$ with the projection of $H=D'\oplus N'$ onto $N'$ is an isomorphism $N\to N'$, because $\Psi(D)=D'$; it maps $\bar b$ to $\bar c$ and preserves the rational coordinates, and the isomorphism $U\to U'$ that it induces belongs to $I_p$.

\emph{Step 3: from an element of $I_p$ to an isomorphism of the localisations.} Let $\gamma\in I_p$. For $x\in N$ choose $y\in N'$ with $q'(y)=q(x)$, and let $\tau(x,y)$ be the unique element of $T^{\circ\prime}$ with $\kappa'(\tau(x,y))=\gamma(x+p^mN)-(y+p^mN')$; it exists because the right-hand side lies in $\ker\rho'$. Put $f(x)=(y+\tau(x,y))/1\in N'_{(p)}$. If $y$ is replaced by $y+t$ with $t\in T(N')$, then $\tau$ changes by $-t_p$, so $y+\tau$ changes by $t-t_p$, which has order coprime to $p$ and vanishes in $N'_{(p)}$. Thus $f:N\to N'_{(p)}$ is a well-defined homomorphism; it vanishes on $T_\ell(N)$ for $\ell\neq p$ (take $y=0$), and so it extends to a homomorphism $f:N_{(p)}\to N'_{(p)}$ with $f(x/s)=f(x)/s$. Let $f^-:N'_{(p)}\to N_{(p)}$ be defined in the same way from $\gamma^{-1}$. For $x\in N$, with $y$ and $\tau=\tau(x,y)$ as above, we may compute $f^-(y+\tau)$ using $x$ itself as the element with the same coordinates; the corresponding torsion element is $0$, because $\gamma^{-1}(y+\tau+p^mN')=\gamma^{-1}(\gamma(x+p^mN))=x+p^mN$. So $f^-f(x/1)=x/1$, and similarly $ff^-=\mathrm{id}$. Thus $f$ is an isomorphism, with $f(\bar b)=\bar c$ (take $y=c_i$ for $x=b_i$). Since $G=D\oplus N$ and $D$ is a $p$-group, $G_{(p)}=D\oplus N_{(p)}$ and $H_{(p)}=D'\oplus N'_{(p)}$, and $g_p=w\oplus f$ is an isomorphism $G_{(p)}\to H_{(p)}$ with $g_p(\bar b)=\bar c$.

\emph{Step 4: computing an element of $I_p$ with $\emptyset'$.} The finite information that we use consists of the numbers $m$ and $|V|$. Since $G=D\oplus N$ and $D=p^jD$ for every $j$, we have $p^mN=N\cap p^mG$, and $T^\circ\cap p^jG=p^jT^\circ$ for every $j$ (Lemma \ref{lem:std}(a)). As $N$ and $T^\circ=T_p(N)$ are decidable in $\emptyset'$ and $p^jG$ is c.e., equality in $U$, membership in $T^\circ$, and the relation $x\in p^jT^\circ$ for $x\in T^\circ$ are decidable in $\emptyset'$; the same holds for $N'$. Equality in $V$ of the classes of two elements of $N$, or of an element of $N$ and an element of $N'$, is $\Sigma^0_1$. The completeness of a list of representatives of $V$ is $\Pi^0_2$; instead, using the number $|V|$, $\emptyset'$ finds $|V|$ pairwise inequivalent elements of $N$, which represent $V$, and the group table of $V$ and the map $\rho$ are computable in $\emptyset'$.

Since $\kappa(T^\circ)=\ker\rho$ is pure in the bounded group $U$, it is a direct summand (Lemma \ref{lem:std}(d)), so there is a homomorphism $\sigma:V\to U$ with $\rho\sigma=\mathrm{id}$, and $\emptyset'$ finds one by search; similarly $\sigma':V\to U'$. Thus $U=\kappa(T^\circ)\oplus\sigma(V)$ and $U'=\kappa'(T^{\circ\prime})\oplus\sigma'(V)$. Write $b_i+p^mN=\kappa(s_i)+\sigma(v_i)$ and $c_i+p^mN'=\kappa'(s'_i)+\sigma'(v_i)$, where $v_i=e_i+p^mq(N)$ is the class of the standard basis vector $e_i=q(b_i)$; $\emptyset'$ finds $s_i$ and $s'_i$.

We claim that the elements of $I_p$ are exactly the maps of the form
\begin{equation}\label{eq:gamma-form}
\gamma\bigl(\kappa(s)+\sigma(v)\bigr)=\kappa'\bigl(\theta(s)+\lambda(v)\bigr)+\sigma'(v)\qquad(s\in T^\circ,\ v\in V),
\end{equation}
where $\theta:T^\circ\to T^{\circ\prime}$ is an isomorphism and $\lambda:V\to T^{\circ\prime}$ is a homomorphism with $\theta(s_i)+\lambda(v_i)=s'_i$ for all $i$. Let $\gamma\in I_p$. Since $\rho'\gamma=\rho$, the map $\gamma$ sends $\ker\rho=\kappa(T^\circ)$ onto $\ker\rho'=\kappa'(T^{\circ\prime})$; so $\theta=(\kappa')^{-1}\gamma\kappa$ is an isomorphism $T^\circ\to T^{\circ\prime}$. For $v\in V$ we have $\rho'(\gamma(\sigma(v))-\sigma'(v))=0$, so $\gamma(\sigma(v))-\sigma'(v)=\kappa'(\lambda(v))$ for a unique $\lambda(v)\in T^{\circ\prime}$, and $\lambda$ is a homomorphism. Then \eqref{eq:gamma-form} holds, and comparing $\gamma(b_i+p^mN)$ with $c_i+p^mN'$ we get $\theta(s_i)+\lambda(v_i)=s'_i$. Conversely, let $\theta$ and $\lambda$ be as stated. Then \eqref{eq:gamma-form} defines a homomorphism $\gamma:U\to U'$ with $\rho'\gamma=\rho$ and $\gamma(b_i+p^mN)=c_i+p^mN'$. It is injective: if $\gamma(\kappa(s)+\sigma(v))=0$, then $v=0$ (apply $\rho'$), and then $\theta(s)=0$ and $s=0$. It is onto, because $\kappa'(s')+\sigma'(v)$ is the image of $\kappa(\theta^{-1}(s'-\lambda(v)))+\sigma(v)$. This proves the claim.

As $I_p\neq\emptyset$ and every finite subset of a bounded $p$-group lies in a finite direct summand, there are a homomorphism $\lambda:V\to T^{\circ\prime}$, finite pure subgroups $S_0\leq T^\circ$ and $S'_0\leq T^{\circ\prime}$, and an isomorphism $\theta_0:S_0\to S'_0$ with $s_i\in S_0$ and $\theta_0(s_i)=s'_i-\lambda(v_i)$ for all $i$. A finite subgroup $S\leq T^\circ$ is pure iff every $x\in S\cap p^jT^\circ$ lies in $p^jS$ for $j<m$, which is decidable in $\emptyset'$; so $\emptyset'$ finds such data by search.

An isomorphism between finite pure subgroups of $T^\circ$ and $T^{\circ\prime}$ extends to an isomorphism $T^\circ\to T^{\circ\prime}$, because these subgroups are direct summands and their complements are bounded countable $p$-groups with the same Ulm invariants (Lemma \ref{lem:std}(d); recall that $T^\circ\cong T_p(G)/D\cong T_p(H)/D'\cong T^{\circ\prime}$). Hence $\theta_0$ extends to an isomorphism $\theta$, computable in $\emptyset'$, by a back-and-forth argument through isomorphisms of finite pure subgroups in which each extension is found by a search that $\emptyset'$ can check. By the claim, the pair $(\theta,\lambda)$ defines an element $\gamma$ of $I_p$, and $\gamma$ is computable in $\emptyset'$. Finally, the map $f$ of Step 3 is computable in $\emptyset'$: for $x\in N$ we find $y$ by search and $\tau(x,y)$ by search, using that equality in $U'$ is decidable in $\emptyset'$. So $g_p=w\oplus f$ is computable in $\emptyset'$ (an element of $G_{(p)}=D\oplus N_{(p)}$ is split into its two components with the help of the retraction $d$). This proves Lemma \ref{lem:local}.

\subsection{Proof of Lemma \ref{lem:assembly}}\label{sec:amplify}

The construction is that of the proof of \cite[Theorem 1.5]{MN}, where the computable dimension of torsion groups is shown to be $1$ or $\omega$. There, each primary component of the copies being built is copied from one of two given computable copies, and the verification uses finitely many computable isomorphisms of primary components. We adapt it to groups of finite rank: the primary components are replaced by the $p$-primary pairs, and at the finitely many primes where the copies do not follow the requirement that fails, the hypothesis of the lemma is used instead of computable isomorphisms of primary components.

Let $H$ be a computable copy of $G$; we show that $G$ and $H$ are computably isomorphic. Fix a rational basis $\bar b$ of $G$ and an isomorphism $\Psi:G\to H$, and let $\bar c=\Psi(\bar b)$. Let $r$ be the rank, and let $(P,\chi)$ and $(P',\chi')$ be the pairs of $(G,\bar b)$ and $(H,\bar c)$. By Lemma \ref{lem:pair}, $(P_p,\chi_p)\cong(P'_p,\chi'_p)$ for every $p$. If $P$ is finite, then $G$ is finitely generated, hence computably categorical, and there is nothing to prove; so we assume that $P$ is infinite. Suppose, towards a contradiction, that $G$ and $H$ are not computably isomorphic. Let $p_0<p_1<\cdots$ be the primes.

\emph{The copies.} For every $i<\omega$ we build a computable pair $(P^{(i)},\chi^{(i)})$ with domain $\omega$, and $B_i$ is its pullback, with the rational basis $\bar\epsilon=(\epsilon_1,\dots,\epsilon_r)$, $\epsilon_l=(0,e_l)$. As in Section \ref{sec:frame}, $P^{(i)}$ is the union of finite groups $P^{(i)}_s$, and new elements receive the least unused numbers. At every prime $p$ and stage $s$, the group $B_i$ copies at $p$ either $G$ or $H$; we put $m(i,p,s)=0$ in the first case and $m(i,p,s)=1$ in the second. The construction has an isomorphism $f_{i,p,s}$ of a finite subgroup of $P_p$ (if $m(i,p,s)=0$) or of $P'_p$ (if $m(i,p,s)=1$) onto the $p$-component of $P^{(i)}_s$ which commutes with the characters. When $B_i$ first handles the prime $p=p_n$ (at stage $\max(i,n)$), $f_{i,p,s}$ is the map on $\{0\}$ and no switch is made. At stage $s$, for every $i\leq s$ and every $p\in\{p_0,\dots,p_s\}$, we do the following. If $m(i,p,s)\neq m(i,p,s-1)$, we search for an injective homomorphism $g$ from the current domain of $f_{i,p,s-1}$ into the other one of $P_p$ and $P'_p$ that commutes with the characters, and replace $f_{i,p,s-1}$ by $f_{i,p,s-1}\circ g^{-1}$; such $g$ exists, being the restriction of an isomorphism of $(P_p,\chi_p)$ onto $(P'_p,\chi'_p)$ or of its inverse, and it can be recognised because the groups involved are computable and the domain is finite. Then we perform an expansion step that adjoins the $p$-components of the elements of $P$ or of $P'$, according to $m(i,p,s)$, whose codes are less than $s$ (these $p$-components may coincide, and $P_p$ may be finite), and we let $P^{(i)}_s$ be the direct sum of the finite groups obtained at the primes $p_0,\dots,p_s$. The pairs $(P^{(i)},\chi^{(i)})$ are computable, uniformly in $i$, and so are the groups $B_i$ by Lemma \ref{lem:pair}(c).

\emph{Requirements and priorities.} Let $R_1,R_2,\dots$ be an effective list of the requirements
\[
R_{e,i,j}:\quad\varphi_e\text{ is not an isomorphism from }B_i\text{ onto }B_j\qquad(e,i,j\in\omega,\ i\neq j),
\]
such that $i,j\leq k$ whenever $R_k=R_{e,i,j}$ (for instance, list the triples by $\max(e,i,j)$ and then lexicographically), and let $R_0$ be an empty requirement, with $\ell(0,s)=0$ for all $s$. For $R_k=R_{e,i,j}$ let $\ell(k,s)=0$ if $s<k$; for $s\geq k$ (so that $B_i$ and $B_j$ are being built at stage $s$) let $\ell(k,s)$, computed at the end of stage $s$, be the largest $n\leq s$ such that for all elements $x,x'$ of $B_i$ and $y$ of $B_j$ whose codes are less than $n$ and whose first coordinates lie in $P^{(i)}_s$ and $P^{(j)}_s$, respectively, the values $\varphi_e(x)$ and $\varphi_e(x')$ converge within $s$ steps to elements of $B_j$ whose first coordinates lie in $P^{(j)}_s$; $\varphi_e(x)\neq\varphi_e(x')$ if $x\neq x'$; $\varphi_e(x+x')=\varphi_e(x)+\varphi_e(x')$ if $x+x'$ has code less than $n$; and $y=\varphi_e(x'')$ for some element $x''$ of $B_i$ with code less than $s$, whose first coordinate lies in $P^{(i)}_s$ and whose image converges within $s$ steps. Let $\ell^*(k,s)=\max_{t\leq s}\ell(k,t)$. Since the finite groups $P^{(i)}_s$ and $P^{(j)}_s$, with their characters, never change once they are built (so the diagrams of $B_i$ and $B_j$ never change once they are defined), and every number is eventually used as a name, $\ell^*(k,s)$ is unbounded iff $\varphi_e$ is an isomorphism of $B_i$ onto $B_j$, as in Section \ref{sec:frame}. That every number is eventually used as a name follows from the first paragraph of the verification below, which does not use this equivalence: it shows that for every prime $p$ the $p$-component of $P^{(i)}$ is isomorphic to $P_p$, so $P^{(i)}\cong P$ and the union of the finite groups $P^{(i)}_s$ is infinite; since new elements receive the least unused numbers, every number is used.

At stage $s$ the prime $p_n$ is \emph{controlled} by $R_k$ for the least $k<s$ with $\ell^*(k,s-1)>n$, if there is such a $k$. This is decidable at stage $s$, since only $k<s$ are considered. The rule differs from that of \cite[Section 5.0.1]{MN}, where a requirement controls $\ell+1$ primes after those controlled by the requirements of higher priority; the verification below is written for the present rule. If $p_n$ is controlled by $R_{e,i,j}$, then $m(j,p_n,s)=1$, and $m(i',p_n,s)=0$ for all $i'\neq j$; if $p_n$ is not controlled by any requirement, then $m(i',p_n,s)=0$ for all $i'$.

\emph{Verification.} Since $\ell^*(k,s)$ is non-decreasing in $s$, the set of $k<s$ with $\ell^*(k,s-1)>n$ can only grow with $s$. So the requirement controlling $p_n$ can change only from none to some $R_k$, or from $R_k$ to some $R_{k'}$ with $k'<k$. Hence every limit $m(i,p)=\lim_sm(i,p,s)$ exists. After the last change of $m(i,p,s)$, $f_{i,p,s}$ is only extended, and the expansion steps put every element of $P_p$ (or of $P'_p$) into its domain. So $f_{i,p}=\bigcup_sf_{i,p,s}$, the union over the stages after the last change, is an isomorphism of $(P_p,\chi_p)$ or of $(P'_p,\chi'_p)$ onto the $p$-primary pair of $B_i$. In particular $B_i\cong G$.

Suppose that some requirement is not met, and let $R_k=R_{e,i,j}$ be the first one. Then $h=\varphi_e$ is a computable isomorphism of $B_i$ onto $B_j$, and $\ell^*(k',s)$ is bounded for every $k'<k$. Fix $n_0$ such that $\ell^*(k',s)\leq n_0$ for all $k'<k$ and all $s$, and a stage $s_0>k$ after which $\ell^*(k',s)$ does not change for any $k'<k$. For $n\geq n_0$ let $t_n$ be the least stage $t>\max(s_0,n)$ with $\ell^*(k,t-1)>n$; it exists because $\ell^*(k,s)$ is unbounded, and it is computable from $n$, given $n_0$, $s_0$ and $k$. At every stage $s\geq t_n$ the prime $p_n$ is controlled by $R_k$, because $\ell^*(k',s-1)\leq n_0\leq n$ for $k'<k$ and $\ell^*(k,s-1)\geq\ell^*(k,t_n-1)>n$. Hence $m(i,p_n,s)=0$ and $m(j,p_n,s)=1$ for all $s\geq t_n$, no switch occurs at $p_n$ after stage $t_n$, and
\[
f_{i,p_n}=\bigcup_{s\geq t_n}f_{i,p_n,s},\qquad f_{j,p_n}=\bigcup_{s\geq t_n}f_{j,p_n,s},
\]
where $f_{i,p,s}$ denotes the map at the end of stage $s$. So $f_{i,p_n}$ is an isomorphism of $(P_{p_n},\chi_{p_n})$ onto the $p_n$-primary pair of $B_i$, $f_{j,p_n}$ is an isomorphism of $(P'_{p_n},\chi'_{p_n})$ onto the $p_n$-primary pair of $B_j$, and both are computable, uniformly in $n\geq n_0$.

Let $\widetilde B_i$ be the pullback of the pair obtained from the pair $(P^{(i)},\chi^{(i)})$ of $(B_i,\bar\epsilon)$ by replacing its $p_n$-primary component by $(P_{p_n},\chi_{p_n})$ for every $n<n_0$, and define $\widetilde B_j$ in the same way from $(B_j,\bar\epsilon)$ and the pairs $(P'_{p_n},\chi'_{p_n})$, $n<n_0$. The $p_n$-primary pairs of $(B_i,\bar\epsilon)$ and $(B_j,\bar\epsilon)$ are isomorphic to $(P_{p_n},\chi_{p_n})\cong(P'_{p_n},\chi'_{p_n})$, by the first paragraph of the verification. For $m\leq n_0$ let $B_i^{(m)}$ be the pullback of the pair obtained from $(P^{(i)},\chi^{(i)})$ by replacing its $p_n$-primary component by $(P_{p_n},\chi_{p_n})$ for every $n<m$; thus $B_i^{(0)}=B_i$, $B_i^{(n_0)}=\widetilde B_i$, and every $B_i^{(m)}$ is a computable copy of $G$. The map $(y,v)+\langle\bar\epsilon\rangle\mapsto y$ is an isomorphism of the pair of $(B_i^{(m)},\bar\epsilon)$ onto the pair from which $B_i^{(m)}$ was formed, and it is computable by Lemma \ref{lem:pair}(c). For $m<n_0$ the $p_m$-primary part of this pair is the $p_m$-primary pair of $(B_i,\bar\epsilon)$, so it is isomorphic to $(P_{p_m},\chi_{p_m})$. Hence, by Lemma \ref{lem:pair}(b),(c), the group $B_i^{(m)}[p_m,P_{p_m}]$ is computably isomorphic to $B_i^{(m+1)}$, and by the hypothesis of the lemma for $(B_i^{(m)},\bar\epsilon)$ and the prime $p_m$, it is computably isomorphic to $B_i^{(m)}$. By induction on $m$, $\widetilde B_i$ is computably isomorphic to $B_i$. Similarly $\widetilde B_j$ is computably isomorphic to $B_j$.

On the other hand, the pair of $(\widetilde B_i,\bar\epsilon)$ is computably isomorphic to $(P,\chi)$: let the isomorphism be the identity on the $p_n$-primary components for $n<n_0$, and $f_{i,p_n}^{-1}$ on the $p_n$-primary component for $n\geq n_0$. It is computable, because the order of an element of a computable torsion group can be found by search, and then its primary components can be computed; its inverse is computable in the same way. By Lemma \ref{lem:pair}(b),(c), $\widetilde B_i$ is computably isomorphic to $G$. In the same way, $\widetilde B_j$ is computably isomorphic to $H$. Composing these isomorphisms with $h$, we obtain a computable isomorphism
\[
G\longrightarrow\widetilde B_i\longrightarrow B_i\xrightarrow{\ h\ }B_j\longrightarrow\widetilde B_j\longrightarrow H,
\]
which contradicts our assumption on $G$ and $H$.

Thus every requirement is met. The groups $B_i$, $i<\omega$, are computable copies of $G$ that are pairwise not computably isomorphic, so $G$ has computable dimension $\omega$, which contradicts the hypothesis of the lemma. Hence $G$ and $H$ are computably isomorphic. As $H$ was an arbitrary computable copy, $G$ is computably categorical. This proves Lemma \ref{lem:assembly} and completes the proof of Theorem \ref{thm:dimension}, given Theorem \ref{thm:long}.
\section{Fixed powers, divisible subgroups and Ulm invariants of the primary part}\label{sec:fixed-powers}

Throughout this section and Sections \ref{sec:towers} and \ref{sec:long}, $G$ is a computable group of finite rank $r$ and finite computable dimension, $\bar b$ is a rational basis of $G$ with pair $(P,\chi)$, $F=\langle\bar b\rangle$, and $p$ is a prime. As in Section \ref{subsec:pair}, $K=\ker\chi\cap P_p$, and the torsion lift is a computable isomorphism of $K$ onto $T_p(G)$ which maps $p^jK$ onto $p^jT_p(G)$ for every $j$. We write $\pi_p:P\to P_p$ for the projection onto the $p$-component; it is computable. Every computable copy of $G$ has finite rank and finite computable dimension, so the results of this section apply to every computable copy of $G$ and every rational basis of it.

We prove three properties of $G$ which are used at primes of the third kind (Section \ref{sec:dimension}) in the proof of Theorem \ref{thm:long}. Lemma \ref{lem:fixed-powers} says that $p^aT_p(G)$, $p^aP_p$ and $nG$ are computable subsets of $G$, $P_p$ and $G$, respectively; these sets are c.e., and the point is that their complements are c.e. Lemma \ref{lem:split-divisible} gives, when $D_p(G)$ has infinite $p$-rank, a computable direct summand of $G$ which is contained in $D_p(G)$ and isomorphic to $\Zpinf^{(\omega)}$. Lemma \ref{lem:late-grades} says that the elements of $K$ contribute only finitely much to each Ulm invariant $u_{m-1}(P_p)$, and nothing for large $m$. The proofs of Lemmas \ref{lem:fixed-powers} and \ref{lem:late-grades} build computable copies of $G$ in the frame of Section \ref{sec:frame} and use Theorem \ref{thm:delta2}.

\subsection{\texorpdfstring{The subgroups $p^aT_p(G)$ and $nG$}{The subgroups p\^{}aT\_p(G) and nG}}\label{sec:fp-powers}

\begin{lemma}\label{lem:fixed-powers}
\begin{enumerate}
\item For every prime $p$ and every $a\geq1$, the subgroup $p^aT_p(G)$ is a computable subset of $G$.
\item For every prime $p$ and every $a\geq1$, the subgroup $p^aP_p$ is a computable subset of $P_p$.
\item For every $n\geq1$, the subgroup $nG$ is a computable subset of $G$.
\end{enumerate}
\end{lemma}

The decision procedures use finite information which depends on $p$, $a$ and $n$; no uniformity is claimed. We first derive (b) and (c) from (a).

\begin{proof}[Proof of (b) and (c), assuming (a)]
(b) Fix $p$ and $a$. Let $R=\chi(P_p)$, a subgroup of $(\Z[1/p]/\Z)^r$. Its socle has dimension at most $r$, so by Lemma \ref{lem:std}(c), $R$ is the direct sum of a divisible group and a finite group, and therefore $R/p^aR$ is finite. The group $R[p^a]$ is finite, as it is contained in $(p^{-a}\Z/\Z)^r$. The rule $\mu\mapsto p^av+p^aK$, where $v\in P_p$ is any element with $\chi(v)=\mu$, defines a homomorphism from $R[p^a]$ onto $(p^aP_p\cap K)/p^aK$: two choices of $v$ differ by an element of $K$; the value lies in $K$ since $\chi(p^av)=p^a\mu=0$; and every $z=p^av\in p^aP_p\cap K$ is the image of $\chi(v)$, which lies in $R[p^a]$ because $p^a\chi(v)=\chi(z)=0$. Hence $(p^aP_p\cap K)/p^aK$ is finite. We fix $c_1,\dots,c_k\in P_p$ with $c_1=0$ such that $\chi(c_1),\dots,\chi(c_k)$ represent the cosets of $p^aR$ in $R$, and $d_1,\dots,d_l\in p^aP_p\cap K$ which represent the cosets of $p^aK$ in $p^aP_p\cap K$.

Given $x\in P_p$, we search for $i\leq k$ and $v\in P_p$ with $\chi(x)-\chi(c_i)=p^a\chi(v)$. The search terminates, and $i$ is unique. If $i\neq1$, then $\chi(x)\notin p^aR=\chi(p^aP_p)$, so $x\notin p^aP_p$. If $i=1$, then $z=x-p^av\in K$, and $x\in p^aP_p$ iff $z\in p^aP_p\cap K$ iff $z-d_h\in p^aK$ for some $h\leq l$. By (a) and the torsion lift, $p^aK$ is a computable subset of $K$, so this is decidable.

(c) Fix $n$, and let $q:G\to\Q^r$ be the map of rational coordinates (Section \ref{subsec:coord}); it is computable, and $T(G)=\ker q$ is a computable subset of $G$. Let $R=q(G)$. If $c_1,\dots,c_k\in R$ are pairwise incongruent modulo $nR$, then they are pairwise incongruent modulo $nE$, where $E=\langle c_1,\dots,c_k\rangle$; the finitely generated torsion-free group $E$ has rank at most $r$, so it is free of rank at most $r$, and $k\leq|E/nE|\leq n^r$. So $R/nR$ is finite. Fix $g_1,\dots,g_k\in G$ with $g_1=0$ such that $q(g_1),\dots,q(g_k)$ represent the cosets of $nR$ in $R$. Given $x\in G$, we search for $i\leq k$ and $y\in G$ with $q(x)-q(g_i)=nq(y)$; again $i$ is unique. If $i\neq1$, then $q(x)\notin nR=q(nG)$, so $x\notin nG$. If $i=1$, let $z=x-ny$; then $z\in T(G)$. We claim that $x\in nG$ iff $z\in nT(G)$. If $z=nt$ with $t\in T(G)$, then $x=n(y+t)$. If $x=ng$, then $z=n(g-y)$ and $nq(g-y)=q(x)-q(x)=0$, so $g-y\in T(G)$. Now $nT(G)=\bigoplus_\ell nT_\ell(G)$. If $\ell\nmid n$, then $nT_\ell(G)=T_\ell(G)$; if $\ell^{a_\ell}$ is the largest power of $\ell$ dividing $n$, then $nT_\ell(G)=\ell^{a_\ell}T_\ell(G)$, because multiplication by $n\ell^{-a_\ell}$ is an automorphism of $T_\ell(G)$. So $z\in nT(G)$ iff, for each of the finitely many primes $\ell$ dividing $n$, the $\ell$-component of $z$ lies in $\ell^{a_\ell}T_\ell(G)$. The components of $z$ are computable from $z$ and its order, and the last condition is decidable by (a).
\end{proof}

\emph{The proof of (a): set-up.} Suppose that (a) fails. Fix a prime $p$, and let $a\geq1$ be least such that $p^aT_p(G)$ is not a computable subset of $G$. The set $T_p(G)$ is computable (Section \ref{subsec:coord}); so, using the torsion lift, $p^jK$ is a computable subset of $K$ for every $j<a$, and $p^aK$ is not. In particular $K$ is infinite. For $j<a$ we have $p^aK\subseteq p^jK$, and $p^jK\neq p^aK$, because one of them is computable and the other is not. So there is $t\in K$ with $p^jt\notin p^aK$; let $t_j$ be such an element of least possible order, say of order $p^{b_j}$. Then $b_j>j$, because $p^jt_j\neq0$, and by the choice of $t_j$,
\begin{equation}\label{eq:fp-bj}
p^jy\in p^aK\qquad\text{for every }j<a\text{ and every }y\in K[p^{b_j-1}].
\end{equation}
The elements $t_0,\dots,t_{a-1}$ and the numbers $b_0,\dots,b_{a-1}$ are fixed as finite information.

Let $S\leq H\leq P_p$ be finite subgroups with $t_0,\dots,t_{a-1}\in S$. Let $\Delta(S,H)$ be the set of tuples $\xi=(u,w,v_0,\dots,v_{a-1})$ with $u,v_0,\dots,v_{a-1}\in H$ and $w\in S$ such that $p^{b_j-1}v_j\in S$ for every $j<a$ and
\[
\sigma(\xi)=p^au+w+\sum_{j<a}p^jv_j
\]
lies in $K$. For such $\xi$ put
\[
\nu(\xi)=\bigl(w,\ \chi(u),\ p^{b_0-1}v_0,\dots,p^{b_{a-1}-1}v_{a-1},\ \chi(v_0),\dots,\chi(v_{a-1})\bigr),
\]
and let $\Gamma(S,H)=\{\sigma(\xi):\xi\in\Delta(S,H)\}$, a subset of $H\cap K$. Let $\Delta(S)$ be the union of the sets $\Delta(S,H)$ over all finite subgroups $H$ with $S\leq H\leq P_p$, and let
\[
\mathcal V(S)=\{\nu(\xi):\xi\in\Delta(S),\ \sigma(\xi)\in p^aK\}.
\]
Recall from Section \ref{sec:frame} the computable enumeration $x_0,x_1,\dots$ of $P$ and the subgroups $K_s=K\cap\langle x_0,\dots,x_s\rangle$. For $s<\omega$ let $H_s(S)=S+(\langle x_0,\dots,x_s\rangle\cap P_p)$, and let $\mathcal V_s(S)$ be the set of all $\nu(\xi)$ with $\xi\in\Delta(S,H_s(S))$ and $\sigma(\xi)\in p^aK_s$.

\begin{lemma}\label{lem:fp-tuples}
Let $S\leq P_p$ be a finite subgroup containing $t_0,\dots,t_{a-1}$.
\begin{enumerate}
\item If $\xi,\xi'\in\Delta(S)$ and $\nu(\xi)=\nu(\xi')$, then $\sigma(\xi)-\sigma(\xi')\in p^aK$. Consequently, for $\xi\in\Delta(S)$ we have $\sigma(\xi)\in p^aK$ iff $\nu(\xi)\in\mathcal V(S)$.
\item The set $\{\nu(\xi):\xi\in\Delta(S)\}$ is finite. The sets $\mathcal V_s(S)$ are computable from $s$ and a canonical index of $S$, they increase with $s$, and their union is $\mathcal V(S)$. Hence $\mathcal V_s(S)=\mathcal V(S)$ for all sufficiently large $s$.
\item Let $S\leq H\leq H'\leq P_p$ be finite. Then $\Gamma(S,H)\subseteq\Gamma(S,H')$. Let $g:H\to P$ be an injective homomorphism with $\chi\circ g=\chi$ which is the identity on $S$. Then $g(H)\leq P_p$, and for $\xi=(u,w,v_0,\dots,v_{a-1})\in\Delta(S,H)$ the tuple $g(\xi)=(g(u),w,g(v_0),\dots,g(v_{a-1}))$ lies in $\Delta(S,g(H))$, with $\sigma(g(\xi))=g(\sigma(\xi))$ and $\nu(g(\xi))=\nu(\xi)$. In particular $g(\Gamma(S,H))\subseteq\Gamma(S,g(H))$, and $g(z)-z\in p^aK$ for every $z\in\Gamma(S,H)$.
\item Let $S\leq H\leq P_p$ be finite and $z\in(H\cap K)\setminus\Gamma(S,H)$. Then there are $j<a$ and a homomorphism $\psi:H\to\Z_{p^{b_j}}$ with $\psi(S)=0$ and $\psi(z)=p^j$. Whether an element $z\in H\cap K$ lies in $\Gamma(S,H)$, and if not, such $j$ and $\psi$, can be computed from canonical indices of $S$, $H$ and $z$.
\end{enumerate}
\end{lemma}

\begin{proof}
(a) Let $\xi=(u,w,v_0,\dots,v_{a-1})$ and $\xi'=(u',w',v'_0,\dots,v'_{a-1})$. Then $w=w'$. The element $u-u'$ lies in $P_p$ and has character $0$, so $u-u'\in K$. For $j<a$, likewise $v_j-v'_j\in K$, and $p^{b_j-1}(v_j-v'_j)=0$; so $p^j(v_j-v'_j)\in p^aK$ by \eqref{eq:fp-bj}. Hence $\sigma(\xi)-\sigma(\xi')=p^a(u-u')+\sum_{j<a}p^j(v_j-v'_j)\in p^aK$. For the second sentence, if $\nu(\xi)\in\mathcal V(S)$, then $\nu(\xi)=\nu(\xi')$ for some $\xi'\in\Delta(S)$ with $\sigma(\xi')\in p^aK$, and so $\sigma(\xi)\in p^aK$; the converse holds by the definition of $\mathcal V(S)$.

(b) Let $p^c$ be the exponent of $S$, let $b=\max_jb_j$, and let $\xi\in\Delta(S)$. For $j<a$ we have $p^{b_j-1}v_j\in S$, so $p^{b+c}v_j=0$ and $\chi(v_j)\in(p^{-(b+c)}\Z/\Z)^r$. Since $\chi(\sigma(\xi))=0$, we have $p^a\chi(u)=-\chi(w)-\sum_jp^j\chi(v_j)$, which is killed by $p^{b+c}$; so $\chi(u)\in(p^{-(a+b+c)}\Z/\Z)^r$. Thus $\nu(\xi)$ lies in the finite set $S\times Y\times S^a\times Y^a$, where $Y=(p^{-(a+b+c)}\Z/\Z)^r$. The finite group $H_s(S)$ is computable from $s$ and $S$; since $K$ is a computable subset of $P$, so is the finite set $\Delta(S,H_s(S))$, and $p^aK_s=\{p^ay:y\in K_s\}$ is a finite computable set. So $\mathcal V_s(S)$ is computable. Since $H_s(S)$ and $K_s$ increase with $s$, so does $\mathcal V_s(S)$, and $\mathcal V_s(S)\subseteq\mathcal V(S)$ because $p^aK_s\subseteq p^aK$. Conversely, let $\xi\in\Delta(S,H)$ with $\sigma(\xi)=p^ay$, $y\in K$. Every element of $P$ is some $x_i$, so for all large $s$ we have $H\subseteq H_s(S)$ and $y\in K_s$, and then $\nu(\xi)\in\mathcal V_s(S)$. As $\mathcal V(S)$ is finite, the last sentence follows.

(c) The first sentence holds because $\Delta(S,H)\subseteq\Delta(S,H')$. As $g$ is injective, it preserves orders, so $g(H)\leq P_p$. Let $\xi\in\Delta(S,H)$. Since $g$ is the identity on $S$, we have $g(w)=w$ and $p^{b_j-1}g(v_j)=g(p^{b_j-1}v_j)=p^{b_j-1}v_j\in S$; also $\chi(g(u))=\chi(u)$ and $\chi(g(v_j))=\chi(v_j)$. Hence $\sigma(g(\xi))=g(\sigma(\xi))$, which lies in $P_p$ and has character $\chi(\sigma(\xi))=0$, so it lies in $K$. Thus $g(\xi)\in\Delta(S,g(H))$ and $\nu(g(\xi))=\nu(\xi)$. The last claim follows from (a).

(d) The quotient $H/S$ is a finite $p$-group, so $H/S=\bigoplus_{i=1}^k\langle c_i+S\rangle$ for some $c_i\in H$, where $c_i+S$ has order $p^{n_i}$ with $n_i\geq1$. Write $z+S=\sum_im_i(c_i+S)$ with $0\leq m_i<p^{n_i}$. Suppose that for every $i$ with $m_i\neq0$, either $p^a$ divides $m_i$, or $m_i=p^jm'_i$ with $j<a$, $p\nmid m'_i$ and $n_i\leq b_j-1$. Let $u$ be the sum of the elements $(m_i/p^a)c_i$ over the $i$ of the first kind, and for $j<a$ let $v_j$ be the sum of the elements $m'_ic_i$ over the $i$ of the second kind with this $j$. Then $p^{b_j-1}v_j\in S$, and $w=z-p^au-\sum_jp^jv_j=z-\sum_im_ic_i\in S$. So $\xi=(u,w,v_0,\dots,v_{a-1})\in\Delta(S,H)$ and $z=\sigma(\xi)\in\Gamma(S,H)$, which is not the case. Therefore there is $i$ with $m_i=p^jm'_i$, $j<a$, $p\nmid m'_i$ and $n_i\geq b_j$. For $x\in H$ let $\psi(x)$ be the coefficient of $x+S$ at $c_i+S$, which is an element of $\Z_{p^{n_i}}$, reduced modulo $p^{b_j}$ and multiplied by an inverse of $m'_i$ modulo $p^{b_j}$. Since $n_i\geq b_j$, this defines a homomorphism $\psi:H\to\Z_{p^{b_j}}$. It vanishes on $S$, and $\psi(z)=p^j$. The set $\Delta(S,H)$ is finite and computable, and so is the set of homomorphisms $H\to\Z_{p^{b_j}}$; this gives the last sentence.
\end{proof}

\emph{The idea.} Membership in $p^aK$ is c.e., and we have to recognise non-membership. Let $S\leq H\leq P_p$ be finite with $t_0,\dots,t_{a-1}\in S$, and let $z\in H\cap K$. If $z\in\Gamma(S,H)$, then by Lemma \ref{lem:fp-tuples}(a),(c), no injective homomorphism $H\to P$ which respects $\chi$ and fixes $S$ changes whether $z$ lies in $p^aK$, and the answer is given by the finite tuple $\nu(\xi)$, for any $\xi$ with $\sigma(\xi)=z$, together with the finite set $\mathcal V(S)$. If $z\notin\Gamma(S,H)$ and $z\in p^aK$, then the homomorphism $\psi$ of Lemma \ref{lem:fp-tuples}(d) gives an automorphism $x\mapsto x+\psi(x)t_j$ of $H$ which fixes $S$ and moves $z$ to $z+p^jt_j\notin p^aK$. We build two computable copies $B^{(1)}$ and $B^{(2)}$ of $G$ which are $\Delta^0_2$-isomorphic to $G$; by Theorem \ref{thm:delta2} they are computably isomorphic, say by $\varphi_e$. The requirement $R_e$ watches the pairs $y^{(1)}$, $y^{(2)}=\varphi_e(y^{(1)})$ of elements of $T_p(B^{(1)})$ and $T_p(B^{(2)})$. If at some stage the pre-images of both elements are about to enter $\Gamma$, with tuples showing that both lie in $p^aK$, while one of them is not yet in $\Gamma$, then $R_e$ moves that one out of $p^aK$, and so $\varphi_e$ does not preserve $p^aT_p$. As $\varphi_e$ is an isomorphism, $R_e$ eventually stops acting. Then $p^aT_p(B^{(1)})$ is decidable: given $y^{(1)}$, we wait for a late stage at which $y^{(1)}$ and $y^{(2)}$ have appeared. If the pre-image of one of them lies in $\Gamma$, the tuple decides. If neither does, then $y^{(1)}\notin p^aT_p(B^{(1)})$, since otherwise both pre-images would later enter $\Gamma$, and at the first stage at which both are in $\Gamma$, $R_e$ would act. This argument needs that whichever of the two pre-images enters $\Gamma$ last can still be moved; this is why both copies are built by us, rather than one built copy being compared with $G$. It also needs that $R_e$ sees the final identifications of its stage; this is why the requirements are visited in reverse order of priority, and before the expansion step. We give the construction in detail, because this order of the steps within a stage is used in the verification (Lemma \ref{lem:fp-decide}).

\emph{The two pairs.} We build two computable pairs $(P^{(1)},\chi^{(1)})$ and $(P^{(2)},\chi^{(2)})$ by running the frame of Section \ref{sec:frame} twice, with $C=G$ and with a common sequence of finite subgroups $D_s\leq P$. So for $i=1,2$ we build $P^{(i)}=\bigcup_sP^{(i)}_s$ and isomorphisms $f^{(i)}_s:D_s\to P^{(i)}_s$ with $\chi^{(i)}\circ f^{(i)}_s=\chi$. Every action in this construction is an action \emph{on one side} $i\in\{1,2\}$, given by an automorphism $g$ of the current domain $D$ with $\chi\circ g=\chi$: it replaces $f^{(i)}$ by $f^{(i)}\circ g^{-1}$, and it changes neither $D$ nor $f^{(3-i)}$. An expansion step adjoins elements of $P$ to $D$ and extends both $f^{(1)}$ and $f^{(2)}$, as in Section \ref{sec:frame}. Unlike the convention of Section \ref{sec:frame}, the expansion step of stage $s$ is performed at the end of stage $s$. We write $D_s$ and $f^{(i)}_s$ for the values at the end of stage $s$, and $f^{(i)}$ for the current value during a stage. Let $B^{(i)}$ be the pullback of $(P^{(i)},\chi^{(i)})$, and $K^{(i)}=\ker\chi^{(i)}\cap P^{(i)}_p$. By Lemma \ref{lem:pair}(a), applied to $B^{(i)}$ and its rational basis $(0,e_1),\dots,(0,e_r)$, the map $y\mapsto(y,0)$ is an isomorphism of $K^{(i)}$ onto $T_p(B^{(i)})$, and it maps $p^aK^{(i)}$ onto $p^aT_p(B^{(i)})$. For every $e$ we have the requirement
\[
R_e:\quad\varphi_e\text{ is not an isomorphism from }B^{(1)}\text{ onto }B^{(2)}.
\]
We shall see that some $R_e$ is not met, and that this gives a decision procedure for $p^aT_p(B^{(1)})$. The priority ordering is $R_0,R_1,\dots$.

\emph{Restraints and initialisation.} Each $R_e$ has a finite restraint $\Res(e)\subseteq P$, initially empty. The requirement $R_e$ is visited only at stages $s>e$. When it is visited at stage $s$, the subgroup protected from $R_e$ is
\begin{align*}
S(e,s)=\Bigl\langle&\{t_j:j<a\}\cup\{x_k:k\leq e\}\\
&\cup\{(f^{(i)})^{-1}(k):i=1,2,\ k\leq e,\ k\in P^{(i)}_{s-1}\}\cup\bigcup_{e'<e}\Res(e')\Bigr\rangle\leq D_{s-1},
\end{align*}
computed with the current maps $f^{(1)}$, $f^{(2)}$, and $R_e$ is only allowed actions that are the identity on $S(e,s)$. (Here $x_k\in D_{s-1}$ because $k\leq e<s$.) We \emph{initialise} $R_e$, that is, we empty its restraint and declare it unsatisfied, whenever some $R_{e'}$ with $e'<e$ acts, and at the beginning of a visit at stage $s$ if $S(e,s)$ differs from its value at the previous visit of $R_e$.

\emph{When $R_e$ requires attention.} Consider a visit of $R_e$ at stage $s>e$. Let $S=S(e,s)\cap P_p$, $H=D_{s-1}\cap P_p$ and $H^+=\langle D_{s-1},x_0,\dots,x_s\rangle\cap P_p$. Then $S\leq H\leq H^+\leq P_p$, and $t_0,\dots,t_{a-1}\in S$. We say that $R_e$ \emph{requires attention} if it is unsatisfied and there are $y^{(1)}\in K^{(1)}\cap P^{(1)}_{s-1}$ and $y^{(2)}\in K^{(2)}\cap P^{(2)}_{s-1}$ such that, with $z^{(i)}=(f^{(i)})^{-1}(y^{(i)})\in H\cap K$ for $i=1,2$,
\begin{enumerate}[label=(\roman*)]
\item $\varphi_e$ converges within $s$ steps on the element $(y^{(1)},0)$ of $B^{(1)}$, with output $(y^{(2)},0)$;
\item for $i=1,2$ there is $\xi^{(i)}\in\Delta(S,H^+)$ with $\sigma(\xi^{(i)})=z^{(i)}$ and $\nu(\xi^{(i)})\in\mathcal V_s(S)$;
\item $z^{(i)}\notin\Gamma(S,H)$ for at least one $i\in\{1,2\}$.
\end{enumerate}
By Lemma \ref{lem:fp-tuples}(b),(d), it is decidable whether $R_e$ requires attention.

\emph{The action.} If $R_e$ requires attention, we take the pair $(y^{(1)},y^{(2)})$ with the least code for which (i)--(iii) hold, and the least $i$ with $z^{(i)}\notin\Gamma(S,H)$; we write $z=z^{(i)}$ and $i'=3-i$. By Lemma \ref{lem:fp-tuples}(d) we compute $j<a$ and a homomorphism $\psi:H\to\Z_{p^{b_j}}$ with $\psi(S)=0$ and $\psi(z)=p^j$. Let
\[
g(x)=x+\psi(\pi_p(x))\,t_j\qquad(x\in D_{s-1}).
\]
Then $R_e$ acts on side $i$ with $g$, puts $\Res(e)=\{g(z),z^{(i')}\}$, declares itself satisfied, and initialises every $R_{e'}$ with $e'>e$.

The map $g$ is an automorphism of $D_{s-1}$ with $\chi\circ g=\chi$, it is the identity on $S(e,s)$, and $g(z)=z+p^jt_j$. Indeed, $\psi(\pi_p(x))t_j$ is defined because $t_j$ has order $p^{b_j}$, and it lies in $K\cap D_{s-1}$ because $t_j\in S$; so $\chi\circ g=\chi$ and $g(D_{s-1})\subseteq D_{s-1}$. Since $t_j\in S$, we have $\psi(t_j)=0$ and $\psi(\pi_p(g(x)))=\psi(\pi_p(x))$, so $x\mapsto x-\psi(\pi_p(x))t_j$ is an inverse of $g$. For $x\in S(e,s)$, the element $\pi_p(x)$ is an integer multiple of $x$, so it lies in $S$, and $g(x)=x$. Finally $\pi_p(z)=z$.

\emph{Construction.} At stage $0$ we let $D_0=\langle t_0,\dots,t_{a-1},x_0\rangle$, give its elements the numbers $0,\dots,|D_0|-1$ in the same way on both sides, and define the operations and the characters so that $f^{(1)}_0=f^{(2)}_0$ is an isomorphism with $\chi^{(i)}\circ f^{(i)}_0=\chi$. All requirements are unsatisfied and have empty restraints. At stage $s\geq1$ we visit $R_{s-1},R_{s-2},\dots,R_0$ in this order. At the visit of $R_e$ we first initialise $R_e$ if $S(e,s)$ has changed, and then $R_e$ acts if it requires attention. After the visit of $R_0$ we perform the expansion step that adjoins $x_0,\dots,x_s$ on both sides; so $D_s=\langle D_{s-1},x_0,\dots,x_s\rangle$, because the actions do not change the domain. In particular $H^+=D_s\cap P_p$ at every visit of stage $s$.

Each stage is a finite computation. So the pairs $(P^{(i)},\chi^{(i)})$ are computable, and $B^{(1)}$ and $B^{(2)}$ are computable groups by Lemma \ref{lem:pair}(c).

\emph{Verification.}

\begin{lemma}\label{lem:fp-limit}
Every $R_e$ is initialised only finitely often and acts only finitely often. For $i=1,2$ the limit $f^{(i)}_\infty=\lim_sf^{(i)}_s$ exists and is an isomorphism of pairs $(P,\chi)\to(P^{(i)},\chi^{(i)})$. The group $G$ is computably isomorphic to $B^{(1)}$ and to $B^{(2)}$.
\end{lemma}

\begin{proof}
We prove the first sentence by induction on $e$. Let $s_0$ be a stage after which no $R_{e'}$ with $e'<e$ acts or is initialised; then for $e'<e$ the restraint $\Res(e')$ is constant after $s_0$, since it changes only when $R_{e'}$ acts or is initialised. Every action at a stage $s>s_0$ is an action of some $R_{e''}$ with $e''\geq e$, and it is the identity on $S(e'',s)$, which contains the current values of the elements $x_k$ and $(f^{(i)})^{-1}(k)$ for $k\leq e$ (when $k\in P^{(i)}_{s-1}$), and the sets $\Res(e')$ for $e'<e$. So after $s_0$ none of these elements is moved, and the generators of $S(e,s)$ change only when some number $k\leq e$ enters $P^{(1)}$ or $P^{(2)}$, which happens at most $2(e+1)$ times. Let $s_1\geq s_0$ be a stage after the last such change. Then $R_e$ is not initialised after $s_1$, and it acts at most once after $s_1$, since it is satisfied after acting. As each stage contains only finitely many initialisations, this completes the induction.

Fix $k<\omega$. The element $x_k$ lies in $D_s$ for all $s\geq k$, and an action of $R_{e''}$ with $e''\geq k$ is the identity on $x_k\in S(e'',s)$. Since the requirements $R_{e''}$ with $e''<k$ act only finitely often, $f^{(i)}_s(x_k)$ is eventually constant. The number $k$ lies in $P^{(i)}_s$ for all large $s$, because $D_s\supseteq\langle x_0,\dots,x_s\rangle$, $P$ is infinite, and new elements receive the least unused numbers. Once $k\in P^{(i)}_{s-1}$, an action of $R_{e''}$ with $e''\geq k$ at stage $s$ is the identity on $(f^{(i)})^{-1}(k)\in S(e'',s)$; so $(f^{(i)}_s)^{-1}(k)$ is eventually constant. By Lemma \ref{lem:frame-limit}, applied to each side (its proof uses only the maps at the ends of the stages), $f^{(i)}_\infty$ is an isomorphism of pairs, and its lift $\Phi^{(i)}:G\to B^{(i)}$ is an isomorphism computable in $\emptyset'$. Since $G$ has finite computable dimension, $G$ and $B^{(i)}$ are computably isomorphic by Theorem \ref{thm:delta2}.
\end{proof}

\begin{lemma}\label{lem:fp-act}
If $R_e$ acts at a stage $s$ and is not initialised after this action, then $\varphi_e$ is not an isomorphism of $B^{(1)}$ onto $B^{(2)}$.
\end{lemma}

\begin{proof}
Let $y^{(1)},y^{(2)}$, $i$, $i'$, $z=z^{(i)}$, $z^{(i')}$, $j$, $g$, $S$ and $H^+$ be as in the action. By (ii) and Lemma \ref{lem:fp-tuples}(a), $z\in p^aK$ and $z^{(i')}\in p^aK$, because $\mathcal V_s(S)\subseteq\mathcal V(S)$. Since $p^jt_j\notin p^aK$, we have $g(z)=z+p^jt_j\notin p^aK$. After the action, no $R_{e''}$ with $e''<e$ acts, as this would initialise $R_e$, and $R_e$ does not act again, as it remains satisfied. So every later action is an action of some $R_{e'}$ with $e'>e$ at some stage $s'$, and it is the identity on $S(e',s')\supseteq\Res(e)=\{g(z),z^{(i')}\}$. Expansion steps do not change pre-images. Hence $(f^{(i)}_{s'})^{-1}(y^{(i)})=g(z)$ and $(f^{(i')}_{s'})^{-1}(y^{(i')})=z^{(i')}$ for all $s'\geq s$, and so $f^{(i)}_\infty(g(z))=y^{(i)}$ and $f^{(i')}_\infty(z^{(i')})=y^{(i')}$. The isomorphisms of pairs $f^{(i)}_\infty$ and $f^{(i')}_\infty$ (Lemma \ref{lem:fp-limit}) map $K$ onto $K^{(i)}$ and $K^{(i')}$, and $p^aK$ onto $p^aK^{(i)}$ and $p^aK^{(i')}$, respectively. So $y^{(i)}\notin p^aK^{(i)}$ and $y^{(i')}\in p^aK^{(i')}$. Thus exactly one of the statements $(y^{(1)},0)\in p^aT_p(B^{(1)})$ and $(y^{(2)},0)\in p^aT_p(B^{(2)})$ holds. By (i), $\varphi_e(y^{(1)},0)=(y^{(2)},0)$; as an isomorphism of $B^{(1)}$ onto $B^{(2)}$ maps $p^aT_p(B^{(1)})$ onto $p^aT_p(B^{(2)})$, $\varphi_e$ is not such an isomorphism.
\end{proof}

\begin{lemma}\label{lem:fp-decide}
If $\varphi_e$ is an isomorphism of $B^{(1)}$ onto $B^{(2)}$, then $p^aT_p(B^{(1)})$ is a computable subset of $B^{(1)}$.
\end{lemma}

\begin{proof}
By Lemma \ref{lem:fp-limit}, $R_e$ is initialised only finitely often, and by Lemma \ref{lem:fp-act} it does not act after its last initialisation. So there is a stage $s^*>e$ after which $R_e$ is neither initialised nor acts. Then $S(e,s)$ has a constant value $S(e)$ for $s>s^*$; let $S=S(e)\cap P_p$. As in the proof of Lemma \ref{lem:fp-limit}, every action after $s^*$ is an action of some $R_{e'}$ with $e'>e$ and is the identity on $S(e)$; so $f^{(i)}_s$ agrees with $f^{(i)}_\infty$ on $S(e)$ for $s\geq s^*$. By Lemma \ref{lem:fp-tuples}(b) we may also assume that $\mathcal V_s(S)=\mathcal V(S)$ for $s\geq s^*$. The numbers $e$ and $s^*$, the group $S$ and the finite set $\mathcal V(S)$ are fixed as finite information. For $y\in K^{(i)}$ and $s\geq s^*$ with $y\in P^{(i)}_s$ we write $z_s(y)=(f^{(i)}_s)^{-1}(y)$.

\emph{Claim 1.} Let $s\geq s^*$, $y\in K^{(i)}\cap P^{(i)}_s$, and $\xi\in\Delta(S,D_s\cap P_p)$ with $\sigma(\xi)=z_s(y)$. Then $y\in p^aK^{(i)}$ iff $\nu(\xi)\in\mathcal V(S)$. Indeed, $h=(f^{(i)}_\infty)^{-1}\circ f^{(i)}_s$ is an injective homomorphism of $D_s$ into $P$ with $\chi\circ h=\chi$, and it is the identity on $S(e)$. By Lemma \ref{lem:fp-tuples}(c), applied to the restriction of $h$ to $D_s\cap P_p$, we have $h(\xi)\in\Delta(S)$, $\sigma(h(\xi))=h(z_s(y))=(f^{(i)}_\infty)^{-1}(y)$ and $\nu(h(\xi))=\nu(\xi)$. By Lemma \ref{lem:fp-tuples}(a), $(f^{(i)}_\infty)^{-1}(y)\in p^aK$ iff $\nu(\xi)\in\mathcal V(S)$; and $(f^{(i)}_\infty)^{-1}(y)\in p^aK$ iff $y\in p^aK^{(i)}$.

\emph{Claim 2.} Let $s>s^*$ and $y\in K^{(i)}\cap P^{(i)}_{s-1}$. At every point of stage $s$ before the expansion step, the current pre-image $(f^{(i)})^{-1}(y)$ lies in $\Gamma(S,D_{s-1}\cap P_p)$ iff $z_{s-1}(y)$ does. Indeed, during stage $s$ the pre-image changes only by actions on side $i$, and each of them is given by an automorphism $g$ of $D_{s-1}$ with $\chi\circ g=\chi$ which is the identity on $S(e)$. The map $g$ maps $D_{s-1}\cap P_p$ onto itself, and by Lemma \ref{lem:fp-tuples}(c), applied to $g$ and to $g^{-1}$, it maps $\Gamma(S,D_{s-1}\cap P_p)$ onto itself.

We now decide, for $y^{(1)}\in K^{(1)}$, whether $y^{(1)}\in p^aK^{(1)}$. Since $\varphi_e$ is an isomorphism, $\varphi_e(y^{(1)},0)=(y^{(2)},0)$ for some $y^{(2)}\in K^{(2)}$, and $y^{(1)}\in p^aK^{(1)}$ iff $y^{(2)}\in p^aK^{(2)}$. We search for $s\geq s^*$ such that $\varphi_e$ converges on $(y^{(1)},0)$ within $s$ steps and $y^{(1)}\in P^{(1)}_s$, $y^{(2)}\in P^{(2)}_s$. If $z_s(y^{(i)})\in\Gamma(S,D_s\cap P_p)$ for some $i$, then we find $\xi\in\Delta(S,D_s\cap P_p)$ with $\sigma(\xi)=z_s(y^{(i)})$, and we answer that $y^{(1)}\in p^aK^{(1)}$ iff $\nu(\xi)\in\mathcal V(S)$; this is correct by Claim 1. Otherwise we answer that $y^{(1)}\notin p^aK^{(1)}$.

We show that the last answer is correct. Suppose that $z_s(y^{(i)})\notin\Gamma(S,D_s\cap P_p)$ for $i=1,2$, but $y^{(1)}\in p^aK^{(1)}$; then $y^{(2)}\in p^aK^{(2)}$. For $i=1,2$ choose $u^{(i)}\in K^{(i)}$ with $p^au^{(i)}=y^{(i)}$. For every $s'$ with $u^{(i)}\in P^{(i)}_{s'}$, the tuple $(z_{s'}(u^{(i)}),0,0,\dots,0)$ lies in $\Delta(S,D_{s'}\cap P_p)$, and $\sigma$ of it is $p^az_{s'}(u^{(i)})=z_{s'}(y^{(i)})$. So $z_{s'}(y^{(i)})\in\Gamma(S,D_{s'}\cap P_p)$ for $i=1,2$ and all large $s'$. Let $s'>s$ be least such that this holds for both $i$. By the choice of $s'$ (and by the case assumption if $s'=s+1$), there is $i$ with $z_{s'-1}(y^{(i)})\notin\Gamma(S,D_{s'-1}\cap P_p)$. Consider the visit of $R_e$ at stage $s'$. Since $R_e$ neither acts nor is initialised at stage $s'$, no action is performed at stage $s'$ from this visit on: an action after the visit would be an action of some $R_{e''}$ with $e''<e$, which would initialise $R_e$. So at the visit, the current pre-images of $y^{(1)}$ and $y^{(2)}$ are $z_{s'}(y^{(1)})$ and $z_{s'}(y^{(2)})$, and $H^+=D_{s'}\cap P_p$ and $S(e,s')=S(e)$. We check that $R_e$ requires attention. It is unsatisfied, since it has not acted after its last initialisation. We have $y^{(i)}\in P^{(i)}_s\subseteq P^{(i)}_{s'-1}$, and (i) holds because $s<s'$. For (ii), there is $\xi^{(i)}\in\Delta(S,H^+)$ with $\sigma(\xi^{(i)})=z_{s'}(y^{(i)})$, and $\nu(\xi^{(i)})\in\mathcal V(S)=\mathcal V_{s'}(S)$ by Claim 1, because $y^{(i)}\in p^aK^{(i)}$. For (iii), by Claim 2 the current pre-image of $y^{(i)}$, for the $i$ found above, does not lie in $\Gamma(S,D_{s'-1}\cap P_p)$. So $R_e$ requires attention at stage $s'$ and acts, contrary to the choice of $s^*$.

This decides $p^aK^{(1)}$. Since $T_p(B^{(1)})=\{(y,0):y\in K^{(1)}\}$ and $p^aT_p(B^{(1)})=\{(y,0):y\in p^aK^{(1)}\}$, and $K^{(1)}$ is a computable subset of $P^{(1)}$, the set $p^aT_p(B^{(1)})$ is a computable subset of $B^{(1)}$.
\end{proof}

\begin{proof}[Proof of Lemma \ref{lem:fixed-powers}(a)]
By Lemma \ref{lem:fp-limit}, $B^{(1)}$ and $B^{(2)}$ are computably isomorphic to $G$, and hence to each other; let $\varphi_e$ be a computable isomorphism of $B^{(1)}$ onto $B^{(2)}$. By Lemma \ref{lem:fp-decide}, $p^aT_p(B^{(1)})$ is a computable subset of $B^{(1)}$. A computable isomorphism of $G$ onto $B^{(1)}$ maps $p^aT_p(G)$ onto $p^aT_p(B^{(1)})$, so $p^aT_p(G)$ is a computable subset of $G$. This contradicts the choice of $a$.
\end{proof}

\subsection{A computable summand of the divisible part}\label{sec:fp-split}

We write $L=\Zpinf^{(\omega)}$, with its standard computable presentation.

\begin{lemma}\label{lem:split-divisible}
\begin{enumerate}
\item Let $A$ be a computable group all of whose elements have order a power of $p$, and let $S\leq A$ be a c.e.\ divisible subgroup of infinite $p$-rank. Then there are computable homomorphisms $\iota:L\to A$ and $\rho:A\to L$ such that $\iota(L)\subseteq S$ and $\rho\circ\iota=\mathrm{id}_L$.
\item Suppose that $D_p(G)$ has infinite $p$-rank. Then there are a computable injective homomorphism $\iota:L\to G$ with $\iota(L)\subseteq D_p(G)$ and a computable homomorphism $\rho:G\to L$ with $\rho\circ\iota=\mathrm{id}_L$. In particular, $\ker\rho$ is a computable subgroup of $G$, $G=\iota(L)\oplus\ker\rho$, and $g\mapsto(\rho(g),g-\iota\rho(g))$ is a computable isomorphism of $G$ onto $L\oplus\ker\rho$.
\end{enumerate}
\end{lemma}

The proof of (a) uses only that $A$ is a c.e.\ subgroup of a computable group and that every element of $A$ has order a power of $p$; in this case $\rho$ is a partial computable function defined on $A$.

\begin{proof}
(a) Fix computable enumerations $a_0,a_1,\dots$ of $A$ and $c_0,c_1,\dots$ of $L$. We build finite subgroups $H_0\leq H_1\leq\cdots$ of $A$ and $M_0\leq M_1\leq\cdots$ of $L$, and homomorphisms $\rho_n:H_n\to L$ and $\iota_n:M_n\to H_n\cap S$ with $\rho_n\circ\iota_n=\mathrm{id}_{M_n}$, such that $\rho_{n+1}$ extends $\rho_n$ and $\iota_{n+1}$ extends $\iota_n$. Let $H_0=M_0=0$. Step $2n+1$ adjoins $a_n$ to the domain of $\rho$, and step $2n+2$ adjoins $c_n$ to the domain of $\iota$. We write $H$, $M$, $\rho$, $\iota$ for the current values.

To adjoin $x=a_n$: if $x\in H$, nothing changes. Otherwise let $k\geq1$ be least with $p^kx\in H$; it exists because $x$ has order a power of $p$, and it can be found because $H$ is finite. Search for $b\in L$ with $p^kb=\rho(p^kx)$; it exists because $L$ is divisible. Replace $H$ by $H+\langle x\rangle$, and extend $\rho$ by $\rho(h+mx)=\rho(h)+mb$ for $h\in H$ and $m\in\Z$. This is well-defined: the integers $m$ with $mx\in H$ form the subgroup $p^k\Z$ of $\Z$, by the choice of $k$; so if $h+mx=h'+m'x$, then $m-m'=p^kc$ for some integer $c$, and $\rho(h')-\rho(h)=\rho(cp^kx)=cp^kb=(m-m')b$.

To adjoin $c=c_n$: if $c\in M$, nothing changes. Otherwise let $k\geq1$ be least with $p^kc\in M$. Search the enumeration of $S$ for $y$ with $p^ky=\iota(p^kc)$ and $p^{k-1}y\notin H$. Such $y$ exists: since $S$ is divisible and $\iota(p^kc)\in S$, there is $y_0\in S$ with $p^ky_0=\iota(p^kc)$; every $y_0+d$ with $d\in S[p^k]$ satisfies the first condition, and $p^{k-1}(y_0+d)=p^{k-1}y_0+p^{k-1}d$. As $S$ is divisible, $p^{k-1}S[p^k]=S[p]$, which is infinite, while $H$ is finite; so some $d$ gives $p^{k-1}(y_0+d)\notin H$. Replace $M$ by $M+\langle c\rangle$ and $H$ by $H+\langle y\rangle$, and extend $\iota$ by $\iota(m+lc)=\iota(m)+ly$ and $\rho$ by $\rho(h+ly)=\rho(h)+lc$. These extensions are well-defined, as in the previous step: $c+M$ has order $p^k$ in $L/M$ and $\iota(p^kc)=p^ky$; and $y+H$ has order $p^k$ in $A/H$, because $p^ky\in\iota(M)\subseteq H$ and $p^{k-1}y\notin H$, while $\rho(p^ky)=\rho(\iota(p^kc))=p^kc$. The new $\iota$ takes its values in $H\cap S$, and $\rho(\iota(m+lc))=m+lc$.

Each step is a finite computation, and every $a_n$ and every $c_n$ is adjoined at some step. So the unions of the maps $\rho_n$ and $\iota_n$ are computable homomorphisms $\rho:A\to L$ and $\iota:L\to A$ with $\iota(L)\subseteq S$ and $\rho\circ\iota=\mathrm{id}_L$. If $A$ is only a c.e.\ subgroup of a computable group, the same construction works with an enumeration of $A$, because membership in the finite groups $H$ is decidable in the ambient group.

(b) By Lemma \ref{lem:S12}, $G$ satisfies \eqref{eq:S2}. As $U_p(G)[p]\supseteq D_p(G)[p]$ is infinite, $\mathrm{Pr}(G,p)$ holds; that is, there is a computable injective homomorphism $\varepsilon:L\to G$. Its image $S_G$ is a c.e.\ divisible subgroup of $T_p(G)$, so $S_G\subseteq D_p(G)$, and $S_G$ has infinite $p$-rank. Let $S=\{g+F:g\in S_G\}$. This is a c.e.\ subgroup of $K$. Since $T(G)\cap F=0$, the map $g\mapsto g+F$ is an isomorphism of $S_G$ onto $S$, whose inverse is the torsion lift. So $S$ is a c.e.\ divisible subgroup of $P_p$ of infinite $p$-rank, and $P_p$ is a computable group all of whose elements have order a power of $p$. By (a) there are computable homomorphisms $\iota_0:L\to P_p$ and $\rho_0:P_p\to L$ with $\iota_0(L)\subseteq S$ and $\rho_0\circ\iota_0=\mathrm{id}_L$. Let $\iota(c)$ be the torsion lift of $\iota_0(c)$, and $\rho(g)=\rho_0(\pi_p(g+F))$. Both are computable homomorphisms, $\iota(L)\subseteq S_G\subseteq D_p(G)$, and $\rho(\iota(c))=\rho_0(\iota_0(c))=c$, because $\iota(c)+F=\iota_0(c)\in P_p$. Hence $\iota$ is injective. The remaining claims follow from $\rho\circ\iota=\mathrm{id}_L$: every $g\in G$ is the sum of $\iota\rho(g)$ and $g-\iota\rho(g)\in\ker\rho$, and $\iota(L)\cap\ker\rho=0$.
\end{proof}

\subsection{\texorpdfstring{The Ulm invariants of $P_p$}{The Ulm invariants of P\_p}}\label{sec:fp-grades}

For $m\geq1$, the dimension of the $\F_p$-space $(p^{m-1}P_p)[p]/(p^mP_p)[p]$ is the Ulm invariant $u_{m-1}(P_p)$ (Section \ref{subsec:conv}). The elements $p^{m-1}t$ with $t\in K[p^m]$ are exactly the elements of $(p^{m-1}K)[p]$, and they lie in $(p^{m-1}P_p)[p]$.

\begin{lemma}\label{lem:late-grades}
Let $p$ be a prime of the third kind, or more generally a prime such that $V_j(G)$ is infinite for every $j<\omega$. For $m\geq1$ let $\mathcal I_m$ be the image of
\[
(p^{m-1}K)[p]=\{p^{m-1}t:t\in K[p^m]\}
\]
in $(p^{m-1}P_p)[p]/(p^mP_p)[p]$. Then $\mathcal I_m$ is finite for every $m\geq1$, and $\mathcal I_m=0$ for all sufficiently large $m$. Consequently $u_{m-1}(P_p)$ is finite for every $m\geq1$.
\end{lemma}

The proof uses only that $G$ is a computable group of finite rank and finite computable dimension, through Theorem \ref{thm:delta2} and Lemma \ref{lem:fixed-powers}(a), and that $V_j(G)$ is infinite for every $j$. At a prime of the third kind, $D_p(G)$ has infinite $p$-rank and $V_j(G)\supseteq D_p(G)[p]$; the condition also holds at primes of the second kind (see the proof of Lemma \ref{lem:replace-local}).

The idea is as follows. If the conclusion fails, then for every finite subgroup $P_0\leq P_p$ some $t\in K$ satisfies $p^{m-1}t\notin P_0+p^mP_p$, and so a homomorphism of $P_p$ onto $\Z_{p^m}$ that kills $P_0$ sends $t$ to $1$. We build a computable copy $B$ of $G$. For each computable $\varphi_e:G\to B$, an action on $B$ makes the image under $\varphi_e$ of such an element $t\notin pT_p(G)$ divisible by $p$ in $B$. The construction is that of the proof of Lemma \ref{lem:primes} with a different strategy; we write it out in full, because the action is different.

\begin{proof}
We first show that if the first two assertions fail, then
\begin{equation}\label{eq:lg-avoid}
\text{for every finite }P_0\leq P_p\text{ there are }m\geq1\text{ and }t\in K[p^m]\text{ with }p^{m-1}t\notin P_0+p^mP_p.
\end{equation}
As $(p^{m-1}P_p)[p]\cap p^mP_p=(p^mP_p)[p]$, the inclusion induces an injective homomorphism of $(p^{m-1}P_p)[p]/(p^mP_p)[p]$ into $P_p/p^mP_p$, and so $\mathcal I_m$ is isomorphic to the image of $(p^{m-1}K)[p]$ in $P_p/p^mP_p$. Let $P_0\leq P_p$ be finite. If $\mathcal I_m$ is infinite for some $m$, then, as the image of $P_0$ in $P_p/p^mP_p$ is finite, some $p^{m-1}t$ with $t\in K[p^m]$ does not lie in $P_0+p^mP_p$. Otherwise $\mathcal I_m\neq0$ for infinitely many $m$. The subgroups $P_0\cap p^nP_p$ ($n<\omega$) of the finite group $P_0$ decrease, so there is $n_0$ with $P_0\cap p^nP_p=P_0\cap p^\omega P_p$ for all $n\geq n_0$. Choose $m>n_0$ with $\mathcal I_m\neq0$, and $t\in K[p^m]$ with $p^{m-1}t\notin p^mP_p$. If $p^{m-1}t=c+p^mx$ with $c\in P_0$ and $x\in P_p$, then $c\in P_0\cap p^{m-1}P_p\subseteq p^\omega P_p\subseteq p^mP_p$, so $p^{m-1}t\in p^mP_p$, which is not the case. This proves \eqref{eq:lg-avoid}.

Next, \eqref{eq:lg-avoid} implies the following:
\begin{equation}\label{eq:lg-hom}
\begin{gathered}
\text{for every tuple }(c_1,\dots,c_n)\text{ of elements of }G\text{ there are }m\geq1,\ t\in T_p(G)\text{ with }p^mt=0,\\
\text{and a homomorphism }\Theta:G\to\Z_{p^m}\text{ with }\Theta(c_1)=\dots=\Theta(c_n)=0\text{ and }\Theta(t)=1.
\end{gathered}
\end{equation}
Indeed, let $P_0$ be the subgroup of $P_p$ generated by the elements $\pi_p(c_k+F)$; it is finite because $P$ is a torsion group. Take $m$ and $t_0\in K[p^m]$ as in \eqref{eq:lg-avoid}. In $X=P_p/(P_0+p^mP_p)$, the element $\bar x=t_0+(P_0+p^mP_p)$ has order exactly $p^m$. Since $\Q/\Z$ is injective, the homomorphism $\langle\bar x\rangle\to\Q/\Z$ with $\bar x\mapsto p^{-m}+\Z$ extends to $X$; as $p^mX=0$, the extension takes its values in the subgroup of order $p^m$, which we identify with $\Z_{p^m}$ so that $p^{-m}+\Z$ corresponds to $1$. Composing with the quotient map, we obtain $\theta:P_p\to\Z_{p^m}$ with $\theta(P_0)=0$ and $\theta(t_0)=1$. Let $\Theta(g)=\theta(\pi_p(g+F))$ for $g\in G$, and let $t$ be the torsion lift of $t_0$. Then $\Theta(c_k)=0$ for every $k$, $\Theta(t)=\theta(t_0)=1$, and $p^mt=0$.

Now suppose that \eqref{eq:lg-hom} holds. We build a computable copy $B$ of $G$ that is $\Delta^0_2$-isomorphic to $G$ but not computably isomorphic to it; then $G$ has computable dimension $\omega$ by Theorem \ref{thm:delta2}, which is a contradiction. We use the notation of Section \ref{sec:frame} with $C=G$, and we meet the requirements
\[
R_e:\quad\varphi_e\text{ is not an isomorphism from }G\text{ onto }B\qquad(e\in\omega).
\]
The restraints $\Res(e)$, the protected subgroups $S(e,s)$ and the initialisation of requirements are defined exactly as in the proof of Lemma \ref{lem:primes}. By Lemma \ref{lem:fixed-powers}(a) we fix a decision procedure for $pT_p(G)$.

\emph{The strategy for $R_e$.} While $R_e$ is unsatisfied, it waits for $m\geq1$, $t\in T_p(G)$ and a homomorphism $\psi:D_s\to\Z_{p^m}$ such that
\begin{enumerate}[label=(\roman*)]
\item $p^mt=0$ and $t\notin pT_p(G)$;
\item $\varphi_e(t)$ converges to an element $(y',v)$ of $B$ with $v=0$, $y'\in P'_s$ and $p^my'=0$;
\item $\psi(S(e,s))=0$ and $\psi(f_s^{-1}(y'))=1$.
\end{enumerate}
When this happens, let $y=f_s^{-1}(y')$, and search for $w\in K$ with $p^{m+1}w=0$ and $p^mw\notin D_s$. Act with the map $g:D_s\to P$ given by
\[
g(x)=x+\psi(x)\,(pw-y),
\]
put $\Res(e)=\{pw\}$, and declare $R_e$ satisfied. The wait is over at stage $s$ if such $m$ and $t$ with $m,t<s$, a convergent computation of $\varphi_e(t)$ within $s$ steps, and such $\psi$ exist; there are only finitely many homomorphisms $D_s\to\Z_{p^m}$.

The search for $w$ terminates. Indeed, the torsion lift maps $(p^mK)[p]$ onto $V_m(G)$, so $(p^mK)[p]$ is infinite, while $D_s$ is finite. For $c\in(p^mK)[p]\setminus D_s$ and $w\in K$ with $p^mw=c$ we have $p^{m+1}w=pc=0$ and $p^mw\notin D_s$.

The map $g$ is an action that is the identity on $S(e,s)$, and $g(y)=pw$. Indeed, $\chi(y)=\chi'(y')=0$ and $f_s^{-1}$ preserves orders, so $y\in K$ and $p^my=0$; also $pw\in K$ has order $p^m$. So $\psi(x)(pw-y)$ is defined, it lies in $K$, and $\chi\circ g=\chi$. Since $\psi(S(e,s))=0$, $g$ is the identity on $S(e,s)$, and $g(y)=y+(pw-y)=pw$ because $\psi(y)=1$. To see that $g$ is injective, let $g(x)=0$. Then $\psi(x)pw=\psi(x)y-x\in D_s$. The cyclic group $\langle pw\rangle$ has order $p^m$, and its unique subgroup of order $p$ is generated by $p^mw\notin D_s$; so $\langle pw\rangle\cap D_s=0$. Hence $\psi(x)pw=0$, so $\psi(x)=0$, and $x=-\psi(x)(pw-y)=0$.

\emph{Construction.} At stage $s$ we perform the expansion step that adjoins $x_0,\dots,x_s$. Then the least $e<s$ such that $R_e$ is unsatisfied and its wait is over acts, if there is such an $e$.

\emph{Verification.} As in the proof of Lemma \ref{lem:primes}, every $R_e$ is initialised only finitely often and acts at most once after its last initialisation; every action of $R_e$ is the identity on $S(e,s)$; and so $f_s(x_j)$ and $f_s^{-1}(j)$ are eventually constant for every $j$. By Lemma \ref{lem:frame-limit}, $f=\lim_sf_s$ is an isomorphism of pairs computable in $\emptyset'$, and its lift $\Phi:G\to B$ is an isomorphism computable in $\emptyset'$; in the coordinates of Lemma \ref{lem:pair}(a), $\Phi(g)=(f(g+F),q(g))$.

Suppose that $\varphi_e$ is an isomorphism of $G$ onto $B$. Let $s_0$ be the stage at which $R_e$ is initialised for the last time ($s_0=0$ if it is never initialised). Every change of $S(e,s)$ initialises $R_e$: a change caused by the expansion step, or by the initialisation of some $R_{e'}$ with $e'<e$ that this step triggers, takes place right after the expansion step, where it is detected; a change during a stage is caused by an action of some $R_{e'}$ with $e'<e$, and actions of requirements $R_{e''}$ with $e''\geq e$ are the identity on $S(e'',s)\supseteq S(e,s)$. Hence, from the last initialisation of $R_e$ on, and in particular for all $s>s_0$, the group $S(e,s)$ has a constant value $S(e)$, and every action of $R_e$ after its last initialisation takes place at a stage $s\geq s_0$.

Suppose first that $R_e$ acts after its last initialisation, at a stage $s_1\geq s_0$, with $m$, $t$, $y'$, $y$, $\psi$, $w$ and $g$. Every later action is an action of some $R_{e'}$ with $e'>e$, and it is the identity on $S(e',s)\supseteq\Res(e)=\{pw\}$; so $f^{-1}(y')=pw$. Hence $y'=pf(w)$, and $\varphi_e(t)=(y',0)=p\,(f(w),0)$, where $(f(w),0)\in B$ because $\chi'(f(w))=\chi(w)=0$. As $\varphi_e$ is an isomorphism, $t\in pG\cap T_p(G)=pT_p(G)$ (Lemma \ref{lem:std}(a)), contradicting (i).

So $R_e$ does not act after its last initialisation. Let $\alpha=\Phi^{-1}\circ\varphi_e$, an automorphism of $G$. Choose $c_1,\dots,c_n\in G$ such that $c_1+F,\dots,c_n+F$ generate $S(e)$, and apply \eqref{eq:lg-hom} to the tuple $\alpha^{-1}(b_1),\dots,\alpha^{-1}(b_r),\alpha^{-1}(c_1),\dots,\alpha^{-1}(c_n)$. This gives $m\geq1$, $t\in T_p(G)$ with $p^mt=0$, and $\Theta$. Since $\Theta(t)=1\notin p\Z_{p^m}$, we have $t\notin pG$, and in particular $t\notin pT_p(G)$. The homomorphism $\Theta\circ\alpha^{-1}$ vanishes on $F$ and on $c_1,\dots,c_n$, so $\psi_\infty(g+F)=\Theta(\alpha^{-1}(g))$ defines a homomorphism $\psi_\infty:P\to\Z_{p^m}$ with $\psi_\infty(S(e))=0$. The element $\varphi_e(t)$ lies in $T_p(B)$ and is killed by $p^m$, so $\varphi_e(t)=(y',0)$ with $y'\in K'$ and $p^my'=0$. Since $\Phi(\alpha(t))=\varphi_e(t)$, we have $f(\alpha(t)+F)=y'$, and so $\psi_\infty(f^{-1}(y'))=\Theta(t)=1$. Let $s>s_0$ be so large that $e,m,t<s$, $\varphi_e(t)$ converges within $s$ steps, $y'\in P'_s$ and $f_s^{-1}(y')=f^{-1}(y')$. Then $m$, $t$ and the restriction of $\psi_\infty$ to $D_s$ satisfy (i)--(iii), so the wait of $R_e$ is over at stage $s$. The requirement $R_e$ is unsatisfied, since it has not acted after its last initialisation, and no $R_{e'}$ with $e'<e$ acts at stage $s$. So $R_e$ acts at stage $s$, a contradiction.

Hence no $\varphi_e$ is an isomorphism of $G$ onto $B$, and $G$ has computable dimension $\omega$ by Theorem \ref{thm:delta2}. This contradiction proves the first two assertions of the lemma.

For the last assertion, fix $m\geq1$ and put $X_k=\chi(P_p[p^k])$ for $k\geq0$; this is a subgroup of the finite group $(p^{-k}\Z/\Z)^r$. For $y\in(p^{m-1}P_p)[p]$ choose $w\in P_p$ with $p^{m-1}w=y$; then $p^mw=py=0$, so $\chi(w)\in X_m$. The rule $y\mapsto\chi(w)+(X_{m-1}+pX_{m+1})$ defines a homomorphism $\lambda$ from $(p^{m-1}P_p)[p]$ to the finite group $X_m/(X_{m-1}+pX_{m+1})$, because two choices of $w$ differ by an element of $P_p[p^{m-1}]$. If $y\in(p^mP_p)[p]$, say $y=p^mw'$ with $w'\in P_p$, then $w'\in P_p[p^{m+1}]$, and the choice $w=pw'$ shows that $\lambda(y)=0$. If $\lambda(y)=0$, then $\chi(w)=\chi(w_1)+p\chi(w_2)$ with $w_1\in P_p[p^{m-1}]$ and $w_2\in P_p[p^{m+1}]$; the element $t=w-w_1-pw_2$ lies in $K[p^m]$, and $y=p^{m-1}t+p^mw_2$ with $p^mw_2\in(p^mP_p)[p]$. So $\lambda$ induces a homomorphism of $(p^{m-1}P_p)[p]/(p^mP_p)[p]$ into a finite group whose kernel is contained in $\mathcal I_m$. As $\mathcal I_m$ is finite, so is $(p^{m-1}P_p)[p]/(p^mP_p)[p]$, and its dimension $u_{m-1}(P_p)$ is finite.
\end{proof}
\section{Computable towers and pure subgroups with divisible quotient}\label{sec:towers}

In this section we prove two effectiveness properties of a computable group of finite computable dimension. Theorem \ref{thm:dense} is used in Section \ref{sec:long}, at primes where $D_p$ has infinite $p$-rank, and Theorem \ref{thm:towers} is used in its proof. The first, Theorem \ref{thm:towers}, says that every element of $D_p$ has a computable sequence of successive $p$-th roots. The second, Theorem \ref{thm:dense}, says that the $p$-primary part of the pair may be replaced by a c.e.\ subgroup which is pure and has divisible quotient, without changing the computable isomorphism type.

Throughout the section $p$ is a fixed prime, and $\Zpinf=\Z[1/p]/\Z$ and $\Zpinf^{(\omega)}$ have their standard computable presentations. If $B$ is a group, a homomorphism $\tau:\Zpinf\to B$ is determined by the elements $d_i=\tau(p^{-i}+\Z)$, which satisfy $d_0=0$ and $pd_{i+1}=d_i$ for all $i$; conversely, every sequence $(d_i)_{i<\omega}$ in $B$ with these two properties defines a homomorphism $\tau(mp^{-i}+\Z)=md_i$, which is computable in the sequence.

\begin{theorem}\label{thm:towers}
Let $G$ be a computable group of finite computable dimension, and let $p$ be a prime. For every $d\in D_p(G)$ there is a computable homomorphism $\tau:\Zpinf\to G$ with $d\in\tau(\Zpinf)$.
\end{theorem}

Equivalently, every $d\in D_p(G)$ is the first term of a computable sequence $d=d'_0,d'_1,\dots$ of elements of $G$ with $pd'_{i+1}=d'_i$ for all $i$. The proof gives no uniformity: the homomorphism $\tau$ depends on $d$ in a way that we do not control.

For Theorem \ref{thm:dense} we need some notation. Let $G$ be a computable group of finite rank with a rational basis $\bar b$ and pair $(P,\chi)$, put $K=\ker\chi\cap P_p$, and let $P_{p'}$ and the groups $G[p,Q]$ be as in Section \ref{sec:dimension}, with the properties (a)--(d) stated there.

Let $H\leq P_p$ be an infinite c.e.\ subgroup. Fix a computable enumeration $h_0,h_1,\dots$ of $H$ without repetitions, and let $\widehat H$ be the computable pair with domain $\omega$ in which $m+n$ is the number $l$ with $h_l=h_m+h_n$, and the character of $n$ is $\chi(h_n)$. The map $n\mapsto h_n$ is a computable isomorphism of $\widehat H$ onto $(H,\chi|_H)$, and its inverse is computable on $H$ by search. We put
\[
G_H=G[p,\widehat H].
\]
Another enumeration of $H$ gives a computably isomorphic pair, and so a computably isomorphic group. For $H=P_p$ we have $G_{P_p}\cong_cG$. We write $D_K\subseteq K$ for the image of $D_p(G)$ under the inverse of the torsion lift; it is the largest divisible subgroup of $K$.

\begin{theorem}\label{thm:dense}
Let $G$ be a computable group of finite computable dimension, $\bar b$ a rational basis of $G$ with pair $(P,\chi)$, and $p$ a prime such that $D_p(G)$ has infinite $p$-rank; let $K=\ker\chi\cap P_p$. Let $L\leq P_p$ be a c.e.\ subgroup such that
\begin{enumerate}[label=\textup{(\roman*)}]
\item $L$ is pure in $P_p$, and $P_p/L$ is divisible;
\item $\chi(L[p^k])=\chi(P_p[p^k])$ for every $k\geq1$; and
\item $L\cap K$ contains a divisible subgroup of infinite $p$-rank.
\end{enumerate}
Then $(L,\chi|_L)\cong(P_p,\chi_p)$. Hence $G_L$ is a computable copy of $G$, and $G_L$ is computably isomorphic to $G$.
\end{theorem}

Every prime of the third kind (Section \ref{sec:dimension}) satisfies the hypothesis on $D_p(G)$. The proof below uses no further assumption on the rational basis (such as $p^\omega P_p\cap K=p^\omega K$), and it does not need the divisible subgroup in (iii) to be c.e.

\subsection{Idea}\label{sec:towers-idea}

The discussion in this subsection is informal, and it is not used in the proofs.

\emph{Theorem \ref{thm:towers}.} For a computable copy $B$ of $G$ and a set $X$ let $D^X_p(B)$ be the set of values of homomorphisms $\Zpinf\to B$ that are computable in $X$. This is a divisible subgroup of $D_p(B)$, and Theorem \ref{thm:towers} says that $D^\emptyset_p(G)=D_p(G)$. If $D_p$ has finite $p$-rank, this follows easily from Lemma \ref{lem:primes}. So suppose that $D_p$ has infinite $p$-rank. Then $\mathrm{Pr}(B,p)$ holds by Lemma \ref{lem:S12}, and $D^\emptyset_p(B)$ has infinite $p$-rank; the question is whether it can be a proper subgroup of $D_p(B)$. A diagonalisation against a proper subgroup needs a way to recognise elements outside it, and for $D^\emptyset_p(B)$ we have none. We work instead with $D^A_p$ for a noncomputable c.e.\ set $A$, in two steps.

First we show that $D^A_p(B)=D_p(B)$ for every noncomputable c.e.\ set $A$. Suppose not. If $a\in D_p(B)$ has order $p$ and $a\notin D^A_p(B)$, then $B/\langle a\rangle\cong B$, and the quotient map is injective on $D^A_p(B)$ and maps it onto $D^A_p(B/\langle a\rangle)$. Repeating this, we obtain more computable copies than the computable dimension, so two of them are computably isomorphic. As in the cycle of quotient maps of \cite[Section 4.1]{Mel26}, composing the quotient maps with a computable isomorphism gives a computable surjective endomorphism $f$ of a computable copy $C$, whose kernel $N$ is a non-zero finite subgroup of $D_p(C)$ with $N\cap D^A_p(C)=0$, and which maps $D^A_p(C)$ bijectively onto itself. Dividing by $p$ along $f$, that is, putting $\lambda(z)=py+pN$ where $f(y)=z$, gives a computable homomorphism on the socle of $T_p(C)$ that vanishes on $D^A_p(C)$ but not on $D_p(C)$. This is a certificate in the sense of \cite[Lemma 4.4]{Mel26}, but of a different kind: $\lambda(z)\neq0$ shows that $z\notin D^A_p(C)$, while $z$ may well lie in $D_p(C)$.

We then build a computable copy $B$ of $C$ as in Section \ref{sec:frame}, and diagonalise against the computable maps $\varphi_e:C\to B$ as in \cite[Section 4]{Mel26}. The witnesses come from $\mathrm{Pr}(C,p)$: linearly independent elements $e_0,e_1,\dots$ of order $p$ that lie in $D^\emptyset_p(C)$. To defeat $\varphi_e$ we choose $x$ in the span of the $e_n$ such that the image $\varphi_e(x)$ is represented by an element $z$ of $C$ that is not protected; if $\lambda(z)=0$, we swap $z$ for $z+t$, where $t\in D_p(C)$ has order $p$ and $\lambda(t)\neq0$. Then $\lambda(z+t)\neq0$. Suppose that the isomorphism $\Phi:C\to B$ obtained in the limit is computable in $A$. If $\varphi_e$ were an isomorphism, then $\Phi^{-1}\varphi_e$ would be an automorphism of $C$ computable in $A$, so it would map $D^A_p(C)$ onto itself; but it maps $x\in D^A_p(C)$ to the torsion lift of $z+t$, which is not in $D^A_p(C)$. Since $\lambda$ gives no information about $D_p(C)$, an isomorphism $\Phi$ that is only computable in $\emptyset'$ would not suffice. To make $\Phi$ computable in $A$ we use permitting. The requirement for $\varphi_e$ acts only at a stage at which some number $a<u$ enters $A$, where $u$ is such that $\varphi_e$ has already mapped sufficiently many witnesses; and its action fixes the elements $x_j$ of the pair of $C$ and the preimages of the numbers $j$ for $j<u$. If $\varphi_e$ is an isomorphism and the requirement never acts, then every $u$ becomes ready for it at a stage $r(u)$ that we can compute, and no number below $u$ enters $A$ after $r(u)$; so $A$ would be computable. Thus $B$ is isomorphic to $C$ by an isomorphism computable in $A$, hence by a $\Delta^0_2$ one, but not computably isomorphic to it, which contradicts Goncharov's Theorem \ref{thm:delta2}.

Second, let $d\in D_p(G)$. The sequences $d=d'_0,d'_1,\dots$ with $pd'_{i+1}=d'_i$ form a non-empty $\Pi^0_1$ class in Baire space. If this class had no computable member, then by a theorem of Jockusch and Soare there would be a noncomputable c.e.\ set $A$ that computes no member of it. But $d\in D^A_p(G)$ by the first step, and a homomorphism $\tau$ computable in $A$ with $d\in\tau(\Zpinf)$ computes a member.

\emph{Theorem \ref{thm:dense}.} We first show, using finite computable dimension, that $P_p=L\oplus D''$ for some divisible subgroup $D''\subseteq K$; together with (iii) this gives $(L,\chi|_L)\cong(P_p,\chi_p)$. The point is that every element of order $p$ of $P_p/L$ is the image of an element of $D_K$. If some $v$ were not, a diagonalisation as in the proof of Lemma \ref{lem:primes} would swap the element representing the image of a computable element of $D_p(G)$ into the coset of $L$ that corresponds to $v$, hence out of $D_K$.

Even so, there is no direct way to compare $G_L$ with $G$: the summand $D''$ need not be c.e., $L$ need not be computable, and there is no evident computable isomorphism. We use finite computable dimension once more. Let $C_0,\dots,C_{d-1}$ be a complete list of computable copies of $G$ up to computable isomorphism. We build a computable copy $B$ of $G$ with requirements saying that $\varphi_e:C_i\to B$ is not an isomorphism. If $C_i$ is not computably isomorphic to $G$, then each time the length of agreement of $\varphi_e$ grows, the requirement protects the whole finite part of the pair built so far. If $C_i$ is computably isomorphic to $G$, the requirement chooses a c.e.\ subgroup $H$ with $L\leq H\leq P_p$ which contains the elements it has to protect and such that $H/L$ is divisible of finite $p$-rank; each time the length of agreement grows, it moves the finite part of the pair built so far into $H\oplus P_{p'}$ and protects it. If no $\varphi_e$ is an isomorphism, then $B$ is a computable copy of $G$ that is not computably isomorphic to any $C_i$, which is impossible. Otherwise, for the first $\varphi_e:C_i\to B$ which is an isomorphism, the pair of $B$ becomes computably isomorphic to that of $G$, or to that of $G_H$. In the first case $C_i\cong_cG$ after all, a contradiction. In the second case $G\cong_cC_i\cong_cB\cong_cG_H$. Finally $G_H\cong_cG_L$: the finitely many copies of $\Zpinf$ in $H/L$ are images of computable homomorphisms by Theorem \ref{thm:towers}, and they are absorbed by the computable copy of $\Zpinf^{(\omega)}$ that splits off $G_L$ by Lemma \ref{lem:split-divisible}.

\subsection{\texorpdfstring{Homomorphisms from $\Zpinf$ computable in an oracle}{Homomorphisms from the Pr\"ufer group computable in an oracle}}\label{sec:towers-oracle}

For a computable group $B$ and a set $X\subseteq\omega$ put
\[
D^X_p(B)=\{\tau(x):\ \tau:\Zpinf\to B\text{ is a homomorphism computable in }X,\ x\in\Zpinf\}.
\]

\begin{lemma}\label{lem:DX}
Let $B$ and $B'$ be computable groups and $X\subseteq\omega$.
\begin{enumerate}
\item $D^X_p(B)$ is a divisible subgroup of $D_p(B)$.
\item If $\theta:B\to B'$ is a homomorphism computable in $X$, then $\theta(D^X_p(B))\subseteq D^X_p(B')$. If $\theta$ is an isomorphism computable in $X$, then $\theta(D^X_p(B))=D^X_p(B')$.
\item Let $a\in B$ have order $p$, and let $q:B\to B/\langle a\rangle$ be the quotient map. Then $q(D^X_p(B))=D^X_p(B/\langle a\rangle)$.
\end{enumerate}
\end{lemma}

\begin{proof}
(a) The image of a homomorphism from the divisible $p$-group $\Zpinf$ is a divisible $p$-subgroup of $B$, so it lies in $D_p(B)$. Let $\tau_1(x_1)$ and $\tau_2(x_2)$ be elements of $D^X_p(B)$. Choose $n$ such that $p^nx_1=p^nx_2=0$; then $x_l=m_l(p^{-n}+\Z)$ for some integers $m_1,m_2$, and $\tau_1(x_1)-\tau_2(x_2)=(m_1\tau_1-m_2\tau_2)(p^{-n}+\Z)$, where $m_1\tau_1-m_2\tau_2$ is a homomorphism computable in $X$. As $0=\tau_1(0)$, the set $D^X_p(B)$ is a subgroup. It is divisible, because it is the union of the divisible subgroups $\tau(\Zpinf)$.

(b) If $\tau$ is computable in $X$, so is $\theta\circ\tau$. If $\theta$ is an isomorphism computable in $X$, then $\theta^{-1}$ is computable in $X$ (search for a pre-image), and we apply the first part to $\theta^{-1}$.

(c) The group $B/\langle a\rangle$ is computable (Section \ref{subsec:bf}), and so is $q$; by (b), $q(D^X_p(B))\subseteq D^X_p(B/\langle a\rangle)$. Conversely, let $\sigma:\Zpinf\to B/\langle a\rangle$ be a homomorphism computable in $X$. Using $X$, choose by search $y_i\in B$ with $q(y_i)=\sigma(p^{-i}+\Z)$ for every $i$. Then $py_{i+1}-y_i\in\langle a\rangle$, and $y_0\in\langle a\rangle$ because $\sigma(1+\Z)=0$. Since $pa=0$, the elements $d_i=py_i$ satisfy $d_0=0$ and $pd_{i+1}=py_i+p(py_{i+1}-y_i)=d_i$. So they define a homomorphism $\tau:\Zpinf\to B$ computable in $X$, and $q(\tau(p^{-i}+\Z))=p\,\sigma(p^{-i}+\Z)$ for all $i$. Thus $q\circ\tau=\sigma\circ\mu$, where $\mu$ is multiplication by $p$ on $\Zpinf$. As $\mu$ is onto, $\sigma(\Zpinf)=q(\tau(\Zpinf))\subseteq q(D^X_p(B))$.
\end{proof}

\subsection{A certificate}\label{sec:towers-certificate}

The next lemma adapts the cycle of quotient maps of \cite[Section 4.1]{Mel26} and the certificate of \cite[Lemma 4.4]{Mel26} to the subgroup $D^X_p$. In \cite{Mel26} the kernels lie in a subgroup $p^\alpha T_p$ with $\alpha\geq\omega$, and the certificate shows that an element is not in this subgroup; here the kernels lie in $D_p$, and the certificate shows only that an element is not in $D^X_p$.

\begin{lemma}\label{lem:certificate}
Let $G$ be a computable group of finite computable dimension, $p$ a prime and $X\subseteq\omega$. Suppose that $D^X_p(H)\neq D_p(H)$ for some computable copy $H$ of $G$. Then there are a computable copy $C$ of $G$, a finite group $\Lambda$, a computable homomorphism $\lambda:T_p(C)[p]\to\Lambda$, and an element $t_0\in D_p(C)[p]$ such that
\[
\lambda\bigl(D^X_p(C)[p]\bigr)=0\qquad\text{and}\qquad\lambda(t_0)\neq0.
\]
\end{lemma}

\begin{proof}
We define computable copies $B_0,B_1,\dots$ of $G$ and computable surjective homomorphisms $q_k:B_k\to B_{k+1}$ such that
\begin{enumerate}[label=(\arabic*)]
\item $D^X_p(B_k)\neq D_p(B_k)$;
\item $\ker q_k\subseteq D_p(B_k)$ has order $p$, $q_k(D_p(B_k))=D_p(B_{k+1})$, and $q_k$ maps $D^X_p(B_k)$ injectively onto $D^X_p(B_{k+1})$.
\end{enumerate}
Let $B_0=H$. Suppose that $B_k$ satisfies (1). By Lemma \ref{lem:DX}(a), $D^X_p(B_k)$ is a divisible subgroup of $D_p(B_k)$, so $D_p(B_k)=D^X_p(B_k)\oplus D'$ for some divisible $D'\neq0$ \cite[Section 21]{Fuchs}. Choose $a_k\in D'$ of order $p$ (non-uniformly), and let $B_{k+1}=B_k/\langle a_k\rangle$ and $q_k$ the quotient map. The group $B_{k+1}$ is computable (Section \ref{subsec:bf}).

We check that $B_{k+1}\cong G$. Write $D=D_p(B_k)$, and choose $c_1=a_k,c_2,c_3,\dots$ in $D$ with $pc_{i+1}=c_i$. The subgroup $Z=\langle c_i:i\geq1\rangle$ is isomorphic to $\Zpinf$, so it is divisible and $D=Z\oplus Z'$ for some $Z'$; also $B_k=D\oplus B''$ for some $B''$ \cite[Section 21]{Fuchs}. Multiplication by $p$ maps $Z$ onto $Z$ with kernel $Z[p]=\langle a_k\rangle$, so $Z/\langle a_k\rangle\cong Z$, and hence $B_{k+1}\cong Z/\langle a_k\rangle\oplus Z'\oplus B''\cong B_k\cong G$.

Next, $T_p(B_{k+1})=T_p(B_k)/\langle a_k\rangle$ (Section \ref{subsec:conv}). Writing $T_p(B_k)=D\oplus R$ with $R$ reduced, we get $T_p(B_{k+1})=q_k(D)\oplus q_k(R)$ with $q_k(D)$ divisible and $q_k(R)\cong R$ reduced. Hence $D_p(B_{k+1})=q_k(D)$. Since $\langle a_k\rangle\cap D^X_p(B_k)\subseteq D'\cap D^X_p(B_k)=0$, the map $q_k$ is injective on $D^X_p(B_k)$, and it maps $D^X_p(B_k)$ onto $D^X_p(B_{k+1})$ by Lemma \ref{lem:DX}(c). This proves (2). For (1) at $k+1$, note that $D_p(B_{k+1})=q_k(D^X_p(B_k))+q_k(D')=D^X_p(B_{k+1})+q_k(D')$, and that
\[
q_k(D')\cap q_k(D^X_p(B_k))=q_k\bigl(D'\cap(D^X_p(B_k)+\langle a_k\rangle)\bigr)=q_k(\langle a_k\rangle)=0,
\]
because $\langle a_k\rangle\subseteq D'$ and $D'\cap D^X_p(B_k)=0$. As $D'$ is a non-zero divisible $p$-group, it is infinite, so $q_k(D')\cong D'/\langle a_k\rangle\neq0$. Hence $D^X_p(B_{k+1})\neq D_p(B_{k+1})$.

Let $m$ be the computable dimension of $G$. Among $B_0,\dots,B_m$ two are computably isomorphic, say $B_i$ and $B_j$ with $i<j$, and let $\varphi:B_j\to B_i$ be a computable isomorphism. Let $g=q_{j-1}\circ\dots\circ q_i:B_i\to B_j$ and $N=\ker g$. By (2), $g$ is a computable surjection, $g(D_p(B_i))=D_p(B_j)$, $g$ maps $D^X_p(B_i)$ injectively onto $D^X_p(B_j)$, and $N$ is finite and non-zero. Also $N\subseteq D_p(B_i)$: by induction, if $g'=q_{k-1}\circ\dots\circ q_i$ has $\ker g'\subseteq D_p(B_i)$, then $\ker(q_k\circ g')=g'^{-1}(\langle a_k\rangle)\subseteq D_p(B_i)$, because $a_k\in D_p(B_k)=g'(D_p(B_i))$. Since $g$ is injective on $D^X_p(B_i)$, we have $N\cap D^X_p(B_i)=0$.

Let $C=B_i$ and $f=\varphi\circ g$. This is a computable surjective endomorphism of $C$ with kernel $N$; it maps $D_p(C)$ onto $D_p(C)$, and it maps $D^X_p(C)$ bijectively onto $D^X_p(C)$, by Lemma \ref{lem:DX}(b) applied to $\varphi$. Let $\Lambda=N/pN$, and for $z\in T_p(C)[p]$ put
\[
\lambda(z)=py+pN,\qquad\text{where }f(y)=z.
\]
Since $f(py)=pz=0$, we have $py\in N$; and $y$ is unique modulo $N$, so $py$ is unique modulo $pN$. Thus $\lambda$ is a well-defined homomorphism. It is computable: we find $y$ by search, and $N$ is a finite parameter. If $z\in D^X_p(C)[p]$, we may choose $y\in D^X_p(C)$; then $py\in N\cap D^X_p(C)=0$, so $\lambda(z)=0$. Finally, $N$ is a non-zero finite $p$-group, so there is $c\in N\setminus pN$. As $c\in D_p(C)$, there is $w\in D_p(C)$ with $pw=c$. Let $t_0=f(w)$. Then $t_0\in f(D_p(C))=D_p(C)$, $pt_0=f(c)=0$, and $\lambda(t_0)=c+pN\neq0$.
\end{proof}

\subsection{Permitting}\label{sec:towers-permitting}

\begin{lemma}\label{lem:permitting}
Let $G$ be a computable group of finite computable dimension such that $D_p(G)$ has infinite $p$-rank, and let $A$ be a noncomputable c.e.\ set. Then $D^A_p(H)=D_p(H)$ for every computable copy $H$ of $G$.
\end{lemma}

Suppose, towards a contradiction, that $D^A_p(H)\neq D_p(H)$ for some computable copy $H$ of $G$. Let $C$, $\Lambda$, $\lambda$ and $t_0$ be as in Lemma \ref{lem:certificate} for $X=A$. The group $C$ has finite computable dimension, and $U_p(C)[p]\supseteq D_p(C)[p]$ is infinite, so $\mathrm{Pr}(C,p)$ holds by Lemma \ref{lem:S12}. Fix a computable injective homomorphism $\varepsilon:\Zpinf^{(\omega)}\to C$, let $e_n$ be the image under $\varepsilon$ of the element $p^{-1}+\Z$ of the $n$-th summand, and put
\[
E_N=\langle e_0,\dots,e_{N-1}\rangle,\qquad E=\textstyle\bigcup_NE_N.
\]
The $e_n$ are linearly independent elements of order $p$, so $E_N\cong\F_p^N$, and each $E_N$ is a finite subgroup of $C$ which we can compute from $N$. Each $e_n$ lies in the image of the computable homomorphism $\varepsilon$ restricted to the $n$-th summand, so $E\subseteq D^\emptyset_p(C)\subseteq D^A_p(C)$, and therefore $\lambda(E)=0$.

We build a computable copy $B$ of $C$ and an isomorphism $\Phi:C\to B$ computable in $A$, such that no $\varphi_e$ is an isomorphism from $C$ onto $B$. Since $A$ is c.e., $\Phi$ is computable in $\emptyset'$, so $C$ has computable dimension $\omega$ by Theorem \ref{thm:delta2}. This contradicts $C\cong G$, and proves Lemma \ref{lem:permitting}. The construction is a variant of the diagonalisation of \cite[Section 4]{Mel26} with permitting added; we give it in full, since the permitting affects the protected subgroups and the verification.

We use the notation of Section \ref{sec:frame} for $C$, which has finite rank by Theorem \ref{thm:infrank}: a rational basis $\bar b$ of $C$, the pair $(P,\chi)$, $K=\ker\chi\cap P_p$, an enumeration $x_0,x_1,\dots$ of $P$, and the pair $(P',\chi')$, the groups $D_s$, the maps $f_s$ and the pullback $B$ that we build; $P$ is infinite since $K\supseteq D_K$ is. Via the torsion lift we identify $K$ with $T_p(C)$, and we write $\lambda(z)$ for $\lambda(\tilde z)$ when $z\in K[p]$; we write $e_n$, $E_N$, $E$ and $t_0$ also for the corresponding elements and subgroups of $K$. Let $D_K\subseteq K$ correspond to $D_p(C)$. Fix a computable enumeration $(A_s)_{s<\omega}$ of $A$ with $A_0=\emptyset$, $A_s\subseteq\{0,\dots,s-1\}$ and $|A_s\setminus A_{s-1}|\leq1$ for $s\geq1$; if $A_s\neq A_{s-1}$, let $a_s$ be the element of $A_s\setminus A_{s-1}$. We meet the requirements
\[
R_e:\quad\varphi_e\text{ is not an isomorphism from }C\text{ onto }B\qquad(e\in\omega).
\]

Each $R_e$ has a restraint $\Res(e)$, which is either undefined or an element of $D_s$; $R_e$ is \emph{satisfied} if $\Res(e)$ is defined, and to \emph{initialise} $R_e$ means to make $\Res(e)$ undefined. For $u\leq s$ let $N(e,u)=2u+e+1$ and
\[
S(e,u,s)=\Bigl\langle\{x_j:j<u\}\cup\{f_s^{-1}(j):j<u,\ j\in P'_s\}\cup\{\Res(e'):e'<e,\ \Res(e')\text{ defined}\}\Bigr\rangle;
\]
this subgroup is generated by at most $2u+e$ elements. We say that $u$ is \emph{ready for $R_e$ at stage $s$} if $u\leq s$, $\varphi_e$ converges within $s$ steps on every element of $E_{N(e,u)}$ to an element of $B$ whose first coordinate lies in $P'_s$, and the restriction of $\varphi_e$ to $E_{N(e,u)}$ is injective and additive. This is decidable at stage $s$: the group $E_{N(e,u)}$ is finite, we run $\varphi_e$ for $s$ steps on its elements, and we check that each output is the code of an element $(y,v)$ of $B$ with $y\in P'_s$, that is, $y\in P'_s$ and $\chi'(y)=v+\Z^r$; if so, injectivity and additivity of the restriction are decided with the table of $P'_s$, which never changes, and rational arithmetic on the second coordinates. These checks, once they have succeeded, remain valid at all later stages. If $u$ is ready for $R_e$ at stage $s$, then it is ready at every later stage, and every $u'\leq u$ is ready for $R_e$ at stage $s$, because $E_{N(e,u')}\leq E_{N(e,u)}$.

\emph{Construction.} At stage $s$ we first perform the expansion step that adjoins $x_0,\dots,x_s$. If $A_s\neq A_{s-1}$, let $u_s=a_s+1$, and call $R_e$ \emph{eligible} at stage $s$ if $e<s$, $R_e$ is not satisfied, and $u_s$ is ready for $R_e$ at stage $s$. If there is an eligible requirement, the least eligible $R_e$ \emph{acts} as follows, with $u=u_s$, $N=N(e,u)$ and $S=S(e,u,s)$; otherwise the stage ends.

Since $\varphi_e$ is additive on the group $E_N$ of exponent $p$, it maps $E_N$ to elements of order dividing $p$ of $B$, which have the form $(y,0)$ with $y\in K'[p]$. So
\[
Y=\{f_s^{-1}(y):(y,0)\in\varphi_e(E_N)\}
\]
is a subgroup of $D_s\cap K[p]$ (as $f_s$ commutes with the characters and preserves orders), and it has order $p^N$, because $\varphi_e$ is injective on $E_N$ and $f_s^{-1}$ is injective. As $S$ is generated by at most $2u+e$ elements, so is its subgroup $S[p]$, which therefore has order at most $p^{2u+e}<p^N$; hence $Y\not\subseteq S$. Let $z$ be the least element of $Y\setminus S$, let $y=f_s(z)$, and let $x$ be the element of $E_N$ with $\varphi_e(x)=(y,0)$.
\begin{enumerate}[label=(\roman*)]
\item If $\lambda(z)\neq0$, put $\Res(e)=z$.
\item If $\lambda(z)=0$, then $z+S$ has order $p$ in $D_s/S$. Choose a homomorphism $\psi:D_s/S\to\Q/\Z$ with $\psi(z+S)=1/p+\Z$, and let $p^M$ be the order of the image of its $p$-primary part. Search for $c\in E$ and $w\in K$ such that $t=t_0+c$ satisfies $t\notin D_s$ and $p^{M-1}w=t$. Perform the action given by the swap $g$ of Lemma \ref{lem:swap} for $S$, $D=D_s$, $z$, $\psi$ and $t$; so $g$ is the identity on $S$ and $g(z)=z+t$. Put $\Res(e)=z+t$.
\end{enumerate}
In both cases, initialise every $R_{e'}$ with $e'>e$, and end the stage.

The searches terminate. A homomorphism $\psi$ exists because $\Q/\Z$ is injective, and it can be found among the homomorphisms of the finite group $D_s/S$. As $E$ is infinite and $D_s$ is finite, some $c\in E$ has $t_0+c\notin D_s$; and since $t_0,c\in D_K$, the element $t$ lies in $D_K\subseteq p^{M-1}K$, so $w$ exists. Then $t\in K$, $pt=0$, $t\in p^{M-1}K$ and $t\notin D_s$, so Lemma \ref{lem:swap} applies. In case (ii), $\lambda(z+t)=\lambda(z)+\lambda(t_0)+\lambda(c)=\lambda(t_0)\neq0$. So in both cases
\begin{equation}\label{eq:perm-res}
\lambda(\Res(e))\neq0.
\end{equation}
Whenever $\Res(e)$ is defined, it lies in $D_s$, and every action since it was defined has been the identity on it: an action of $R_{e'}$ with $e'<e$ initialises $R_e$, an action of $R_{e'}$ with $e'>e$ is the identity on a subgroup that contains $\Res(e)$, and $R_e$ acts only when $\Res(e)$ is undefined. In particular $S(e,u,s)\leq D_s$ when $R_e$ acts; note that $u=a_s+1\leq s$, so $x_0,\dots,x_{u-1}$ are in $D_s$. Thus the construction is computable, and so are $(P',\chi')$ and $B$.

\emph{Verification.} In what follows, $f_s$ denotes the map at the end of stage $s$.

\begin{lemma}\label{lem:perm-finite}
Every $R_e$ acts at most $2^e$ times.
\end{lemma}

\begin{proof}
Between two consecutive initialisations $R_e$ acts at most once, since it acts only when it is not satisfied, and its action makes it satisfied. It is initialised only when some $R_{e'}$ with $e'<e$ acts. So by induction $R_e$ acts at most $1+\sum_{e'<e}2^{e'}=2^e$ times.
\end{proof}

\begin{lemma}\label{lem:perm-limit}
Let $j<\omega$, and let $s_j\geq j$ be a stage with $A_{s_j}\cap\{0,\dots,j\}=A\cap\{0,\dots,j\}$. Then every action at a stage $s>s_j$ is the identity on $x_j$, and on $f_s^{-1}(j)$ if $j\in P'_s$. Consequently, $f=\lim_sf_s$ is an isomorphism of pairs $(P,\chi)\to(P',\chi')$, $f$ and $f^{-1}$ are computable in $A$, and the lift $\Phi:C\to B$ of $f$ is an isomorphism computable in $A$.
\end{lemma}

\begin{proof}
If some requirement acts at a stage $s>s_j$, then $a_s\notin\{0,\dots,j\}$, so $u_s=a_s+1>j+1$, and the action is the identity on $S(e,u_s,s)$, which contains $x_j$ and, if $j\in P'_s$, $f_s^{-1}(j)$. From the expansion step at the beginning of stage $s_j+1$ on, $x_j$ is in the domain, and it is not moved afterwards. Hence $f_s(x_j)=f_{s_j+1}(x_j)$ for all $s>s_j$. Every number is eventually in $P'_s$, as $P$ is infinite; if $t$ is the least stage $t>s_j$ with $j\in P'_t$, then $f_s^{-1}(j)=f_t^{-1}(j)$ for all $s\geq t$. By Lemma \ref{lem:frame-limit}, $f$ is an isomorphism of pairs. Since $A$ is c.e., a stage $s_j$ as above can be found with the oracle $A$, uniformly in $j$; so $f$ and $f^{-1}$ are computable in $A$. By Lemma \ref{lem:pair}(b),(c), relativised to $A$, the lift $\Phi$ is an isomorphism computable in $A$.
\end{proof}

\begin{lemma}\label{lem:perm-met}
No $\varphi_e$ is an isomorphism from $C$ onto $B$.
\end{lemma}

\begin{proof}
Suppose that $\varphi_e$ is an isomorphism from $C$ onto $B$. By Lemma \ref{lem:perm-finite} there is a stage $s^*$ after which no $R_{e'}$ with $e'<e$ acts; then $R_e$ is not initialised after $s^*$.

\emph{Case 1: $R_e$ is satisfied at some stage $s_1\geq s^*$.} Then $\Res(e)$ is defined at all stages $s\geq s_1$, with a constant value $z^*$, which it received when $R_e$ acted for the last time, at a stage $s_0$ say; $R_e$ is not initialised after $s_0$. Let $z$, $y$ and $x\in E$ be as in this action, so that $\varphi_e(x)=(y,0)$, and $y$ was represented by $z$ before the action. After the action $y$ is represented by $z^*$, that is, $f_{s_0}^{-1}(y)=z^*$ (in case (i) $z^*=z$, and in case (ii) $z^*=g(z)$). Every later action is an action of some $R_{e''}$ with $e''>e$, and it is the identity on $z^*$. Hence $f^{-1}(y)=z^*$, and
\[
\Phi^{-1}(\varphi_e(x))=\Phi^{-1}(y,0)=(z^*,0),
\]
which corresponds to the torsion lift $\tilde z^*$ under the isomorphism of Lemma \ref{lem:pair}(a). Now $\Phi^{-1}\circ\varphi_e$ is an automorphism of $C$ which is computable in $A$, by Lemma \ref{lem:perm-limit}. By Lemma \ref{lem:DX}(b) it maps $D^A_p(C)$ onto itself. As $x\in E\subseteq D^A_p(C)$, we get $\tilde z^*\in D^A_p(C)[p]$, so $\lambda(z^*)=0$, which contradicts \eqref{eq:perm-res}.

\emph{Case 2: $R_e$ is not satisfied at any stage $s\geq s^*$.} For $u\geq1$ let $r(u)$ be the least stage $s\geq\max(s^*,u,e+1)$ at which $u$ is ready for $R_e$. It exists, because $\varphi_e$ is total, its restriction to each $E_N$ is injective and additive, and the first coordinates of its values on the finite set $E_N$ are in $P'_s$ from some stage on. The function $r$ is computable, since $s^*$ is a fixed number. We claim that $A_s\cap\{0,\dots,u-1\}=A_{s-1}\cap\{0,\dots,u-1\}$ for every $u\geq1$ and every $s>r(u)$. Otherwise $a_s<u$, so $u_s\leq u$, and $u_s$ is ready for $R_e$ at stage $s$, because $u$ is. As $e<s$ and $R_e$ is not satisfied, $R_e$ is eligible at stage $s$. No $R_{e'}$ with $e'<e$ acts at stage $s>s^*$, so none of them is eligible at stage $s$; hence $R_e$ is the least eligible requirement, and it acts at stage $s$, which is a contradiction. Thus $A\cap\{0,\dots,u-1\}=A_{r(u)}\cap\{0,\dots,u-1\}$ for every $u$, and $A$ is computable. This contradicts the choice of $A$.
\end{proof}

\begin{proof}[Proof of Lemma \ref{lem:permitting}]
By Lemmas \ref{lem:perm-limit} and \ref{lem:perm-met}, $B$ is a computable copy of $C$ which is isomorphic to $C$ by the isomorphism $\Phi$, computable in $A$ and hence in $\emptyset'$, but which is not computably isomorphic to $C$. By Theorem \ref{thm:delta2}, $C$ has computable dimension $\omega$. But $C$ is a computable copy of $G$, so it has finite computable dimension. This contradiction proves the lemma.
\end{proof}

\subsection{Proof of Theorem \ref{thm:towers}}\label{sec:towers-proof}

We use the following theorem of Jockusch and Soare \cite[Theorem 2]{JS72}. A \emph{$\Pi^0_1$ class of functions} is the set $[\mathcal T]$ of infinite paths through a computable tree $\mathcal T\subseteq\omega^{<\omega}$, and it is \emph{special} if it is non-empty and has no computable member. If $[\mathcal T]$ is special, then there is a non-zero c.e.\ degree $\mathbf a$ such that no member of $[\mathcal T]$ has degree at most $\mathbf a$. The trees in \cite{JS72} need not be finitely branching, so the theorem applies to the tree below, which in general is infinitely branching.

Let $d\in D_p(G)$, $d\neq0$ (for $d=0$ the zero homomorphism will do), and let $p^n$ be the order of $d$. If $T_p/D_p$ is bounded, say $p^mT_p\subseteq D_p$, then $D_p=p^mD_p\subseteq p^mT_p$, so $D_p=p^mT_p(G)$ is a c.e.\ subset of $G$. Put $d'_0=d$, and given $d'_i\in D_p$, search for $d'_{i+1}\in p^mT_p(G)$ with $pd'_{i+1}=d'_i$; such an element exists because $D_p$ is divisible. Then $\tau(kp^{-n-i}+\Z)=kd'_i$ is a computable homomorphism with $\tau(p^{-n}+\Z)=d$. If $T_p/D_p$ is unbounded, then by Lemma \ref{lem:primes} either $D_p=0$, which is excluded by $d\neq0$, or $\mathrm{Pr}(G,p)$ holds, and then $D_p$ has infinite $p$-rank. So we may assume that $D_p$ has infinite $p$-rank.

Let $\mathcal T$ be the set of finite sequences $\sigma\in\omega^{<\omega}$ of elements of $G$ such that $\sigma(0)=d$ if $|\sigma|>0$, and $p\sigma(i+1)=\sigma(i)$ whenever $i+1<|\sigma|$. This is a computable tree, and $[\mathcal T]$ is the set of sequences $h$ with $h(0)=d$ and $ph(i+1)=h(i)$ for all $i$. It is non-empty, because $D_p$ is divisible. Every $h\in[\mathcal T]$ satisfies $p^{n+i}h(i)=p^nd=0$, so $\tau_h(kp^{-n-i}+\Z)=kh(i)$ defines a homomorphism $\tau_h:\Zpinf\to G$, computable in $h$, with $\tau_h(p^{-n}+\Z)=d$. So it suffices to show that $[\mathcal T]$ has a computable member.

Suppose not. Then $[\mathcal T]$ is special, and by \cite[Theorem 2]{JS72} there is a c.e.\ set $A$ of non-zero degree that computes no member of $[\mathcal T]$. By Lemma \ref{lem:permitting}, $d\in D^A_p(G)$: there are a homomorphism $\tau:\Zpinf\to G$ computable in $A$ and $x\in\Zpinf$ with $\tau(x)=d$. Write $x=kp^{-j}+\Z$ and put $h(i)=\tau(kp^{-j-i}+\Z)$. Then $h(0)=d$ and $ph(i+1)=h(i)$, so $h\in[\mathcal T]$, and $h$ is computable in $A$. This is a contradiction, and Theorem \ref{thm:towers} is proved.

\subsection{Pure subgroups with divisible quotient}\label{sec:dense}

In this subsection and the next we prove Theorem \ref{thm:dense}. We fix $G$, $\bar b$, $(P,\chi)$, $p$, $K$ and $L$ as in the theorem, and a divisible subgroup $W\leq L\cap K$ of infinite $p$-rank; then $W\subseteq D_K$. Let $\pi:P_p\to P_p/L$ be the quotient map. For a finite subgroup $D\leq P$ we write $D=D_p\oplus D_{p'}$, where $D_p=D\cap P_p$ and $D_{p'}=D\cap P_{p'}$.

\begin{lemma}\label{lem:dense-roots}
\begin{enumerate}
\item Let $H$ be a subgroup with $L\leq H\leq P_p$ which is pure in $P_p$. If $x\in H$, $n\geq1$, and $x=p^ny$ for some $y\in P_p$, then $x=p^nh$ for some $h\in H$ with $\chi(h)=\chi(y)$.
\item For every $v\in(P_p/L)[p]$ and every $n<\omega$ there is $t\in K[p]\cap p^nK$ with $\pi(t)=v$.
\end{enumerate}
\end{lemma}

\begin{proof}
(a) As $H$ is pure, $x=p^nh'$ for some $h'\in H$. Then $y-h'\in P_p[p^n]$, so by (ii) there is $l\in L[p^n]$ with $\chi(l)=\chi(y-h')$, and $h=h'+l$ has the required properties.

(b) Since $P_p/L$ is divisible, there is $w\in P_p/L$ with $p^nw=v$; then $p^{n+1}w=0$. Let $x\in P_p$ with $\pi(x)=w$. Then $p^{n+1}x\in L\cap p^{n+1}P_p=p^{n+1}L$, say $p^{n+1}x=p^{n+1}l$ with $l\in L$, and $x'=x-l$ satisfies $\pi(x')=w$ and $p^{n+1}x'=0$. By (ii) there is $l'\in L[p^{n+1}]$ with $\chi(l')=\chi(x')$, and $x''=x'-l'$ lies in $K[p^{n+1}]$ and satisfies $\pi(x'')=w$. Then $t=p^nx''$ is as required.
\end{proof}

\begin{lemma}\label{lem:dense-split}
$\pi(D_K[p])=(P_p/L)[p]$. Consequently, $P_p=L+D_K$, the subgroup $L\cap D_K$ is divisible, and $P_p=L\oplus D''$ for some divisible subgroup $D''\leq D_K$. Moreover, $(L,\chi|_L)\cong(P_p,\chi_p)$, and $G_L$ is a computable copy of $G$.
\end{lemma}

\begin{proof}
Suppose that some $v\in(P_p/L)[p]$ is not in $\pi(D_K[p])$, and fix $a\in P_p$ with $\pi(a)=v$. We build a computable copy $B$ of $G$ that is $\Delta^0_2$-isomorphic to $G$ but not computably isomorphic to it. Then $G$ has computable dimension $\omega$ by Theorem \ref{thm:delta2}, which is a contradiction. The construction is that of the proof of Lemma \ref{lem:primes}, with a different choice of the swapped element.

As $D_p(G)$ has infinite $p$-rank, $U_p(G)[p]$ is infinite, so $\mathrm{Pr}(G,p)$ holds by Lemma \ref{lem:S12}. Fix a computable injective homomorphism $\varepsilon:\Zpinf^{(\omega)}\to G$, and let $E$ be the set of non-zero elements of $\varepsilon(\Zpinf^{(\omega)})$ of order $p$. This is an infinite c.e.\ subset of $D_p(G)[p]$. We use the notation of Section \ref{sec:frame} with $C=G$, and we meet the requirements
\[
R_e:\quad\varphi_e\text{ is not an isomorphism from }G\text{ onto }B\qquad(e\in\omega).
\]
The restraints $\Res(e)$, the protected subgroups $S(e,s)$ and the initialisation of requirements are defined exactly as in the proof of Lemma \ref{lem:primes}.

\emph{The strategy for $R_e$.} While $R_e$ is not satisfied, it waits for $x\in E$ such that $\varphi_e(x)$ converges to an element $(y,0)$ of $B$ with $y\in P'_s$, $y\neq0$, $py=0$, and $z=f_s^{-1}(y)\notin S(e,s)$. Then $z\in K[p]$, because $f_s$ commutes with the characters and preserves orders. When this happens, let $S=S(e,s)$; then $z+S$ has order $p$ in $D_s/S$. Choose $\psi:D_s/S\to\Q/\Z$ with $\psi(z+S)=1/p+\Z$, let $p^M$ be the order of the image of its $p$-primary part, and search for $t\in K$ with
\[
pt=0,\qquad t\in p^{M-1}K,\qquad t\notin D_s,\qquad z+t-a\in L.
\]
Perform the action given by the swap $g$ of Lemma \ref{lem:swap}, so that $g(z)=z+t$, put $\Res(e)=\{z+t\}$, and declare $R_e$ satisfied.

The search for $t$ terminates. Indeed, $v-\pi(z)\in(P_p/L)[p]$, so by Lemma \ref{lem:dense-roots}(b) there is $t_1\in K[p]\cap p^{M-1}K$ with $\pi(t_1)=v-\pi(z)$. The group $W[p]$ is infinite and $D_s$ is finite, so $t=t_1+w\notin D_s$ for some $w\in W[p]$. Since $W$ is divisible and contained in $K$, we have $t\in p^{M-1}K$; also $pt=0$, and $\pi(t)=\pi(t_1)+\pi(w)=v-\pi(z)$ because $w\in W\subseteq L$, so $\pi(z+t-a)=\pi(z)+v-\pi(z)-v=0$. The four conditions are c.e., as $L$ is c.e.

\emph{Construction.} At stage $s$ we perform the expansion step that adjoins $x_0,\dots,x_s$. Then the least $e<s$ such that $R_e$ is not satisfied and its wait is over (within $s$ steps) acts, if there is such an $e$.

\emph{Verification.} Exactly as in the proof of Lemma \ref{lem:primes}, every $R_e$ is initialised only finitely often and acts only finitely often, $f_s(x_j)$ and $f_s^{-1}(j)$ are eventually constant for every $j$, $f=\lim_sf_s$ is an isomorphism of pairs computable in $\emptyset'$ by Lemma \ref{lem:frame-limit}, and its lift $\Phi:G\to B$ is a $\Delta^0_2$ isomorphism.

Suppose that $\varphi_e$ is an isomorphism of $G$ onto $B$, and consider $R_e$ after its last initialisation. If it acts, at stage $s$ say, with elements $x$, $y$, $z$ and $t$, then no later action moves $z+t$, so $f^{-1}(y)=z+t$. The automorphism $\Phi^{-1}\circ\varphi_e$ of $G$ maps $x\in D_p(G)$ to the torsion lift of $z+t$, and automorphisms preserve $D_p(G)$; so $z+t\in D_K[p]$. But $\pi(z+t)=\pi(a)=v$, as $z+t-a\in L$, and $v\notin\pi(D_K[p])$. If $R_e$ does not act after its last initialisation, let $S(e)=\lim_sS(e,s)$. The isomorphism $\varphi_e$ maps the infinite set $E$ injectively to elements $(y,0)$ of $B$ with $y\neq0$ and $py=0$, and $f^{-1}$ is injective, so there is $x\in E$ with $\varphi_e(x)=(y,0)$ and $f^{-1}(y)\notin S(e)$. At a large stage $s$, $x$ has been enumerated into $E$, $\varphi_e(x)$ has converged, $y\in P'_s$, $f_s^{-1}(y)=f^{-1}(y)$ and $S(e,s)=S(e)$; so the wait of $R_e$ is over, and $R_e$ acts. In both cases we have a contradiction. Thus no $\varphi_e$ is an isomorphism of $G$ onto $B$, and $\pi(D_K[p])=(P_p/L)[p]$.

\emph{Consequences.} We show by induction on $k$ that $\pi(D_K[p^k])=(P_p/L)[p^k]$. Let $v\in(P_p/L)[p^{k+1}]$. Then $pv=\pi(d)$ for some $d\in D_K[p^k]$; choose $d'\in D_K$ with $pd'=d$. Then $d'\in D_K[p^{k+1}]$ and $v-\pi(d')\in(P_p/L)[p]$, so $v-\pi(d')=\pi(d'')$ for some $d''\in D_K[p]$, and $v=\pi(d'+d'')$. As $P_p/L$ is a $p$-group, $\pi(D_K)=P_p/L$, that is, $P_p=L+D_K$.

Let $x\in L\cap D_K$, and choose $y\in D_K$ with $py=x$. Then $\pi(y)\in(P_p/L)[p]$, so $\pi(y)=\pi(d)$ for some $d\in D_K[p]$. The element $y-d$ lies in $L\cap D_K$, and $p(y-d)=x$. Thus $L\cap D_K$ is a $p$-group in which every element is divisible by $p$, so it is divisible. Hence $D_K=(L\cap D_K)\oplus D''$ for some $D''$ \cite[Section 21]{Fuchs}, and $D''$ is divisible. Then $L+D''=L+D_K=P_p$ and $L\cap D''=0$, so $P_p=L\oplus D''$.

Since $W$ is a divisible subgroup of $L$, we have $L=W\oplus L_1$ for some $L_1$, and so $P_p=(W\oplus D'')\oplus L_1$. The groups $W$ and $W\oplus D''$ are divisible $p$-groups of $p$-rank $\aleph_0$, so they are isomorphic \cite[Section 23]{Fuchs}, and $\chi$ vanishes on both, as they are contained in $K$. So an isomorphism $W\oplus D''\to W$, extended by the identity on $L_1$, is an isomorphism of pairs $(P_p,\chi_p)\to(L,\chi|_L)$. Finally, $L\supseteq W$ is infinite, and $G_L$ is a computable group which is a copy of $G$, by property (d) of Section \ref{sec:dimension}, since $\widehat L$ is computably isomorphic to $(L,\chi|_L)\cong(P_p,\chi_p)$.
\end{proof}

\begin{lemma}\label{lem:dense-extension}
\begin{enumerate}
\item Uniformly in a finite subgroup $F\leq P_p$ we can enumerate a subgroup $H(F)$ with $L+F\leq H(F)\leq P_p$ such that $H(F)/L$ is divisible of finite $p$-rank.
\item Let $H$ be a c.e.\ subgroup with $L\leq H\leq P_p$ such that $H/L$ is divisible of finite $p$-rank. Then $H$ is pure in $P_p$, $H=L\oplus D_H$ for some divisible subgroup $D_H\leq D_K$ of finite $p$-rank, $(H,\chi|_H)\cong(P_p,\chi_p)$, and $G_H$ is computably isomorphic to $G_L$.
\end{enumerate}
\end{lemma}

\begin{proof}
(a) Let $y_1,\dots,y_m$ be the elements of $F$. For each $l\leq m$ we compute a sequence $y_{l,0}=y_l,y_{l,1},\dots$ in $P_p$ with $py_{l,j+1}-y_{l,j}\in L$ for all $j$: given $y_{l,j}$, we search for $y\in P_p$ and an element of the enumeration of $L$ that equals $py-y_{l,j}$. The search terminates because $P_p/L$ is divisible. Let $H(F)$ be the subgroup generated by $L$ and all $y_{l,j}$. It is c.e., uniformly in $F$, and it contains $L+F$. For each $l$, if $p^{k_l}$ is the order of $\pi(y_l)$, the elements $\pi(y_{l,j})$ satisfy $p^{k_l+j}\pi(y_{l,j})=0$ and $p\pi(y_{l,j+1})=\pi(y_{l,j})$, so they generate the image of a homomorphism $\Zpinf\to P_p/L$. Hence $H(F)/L$ is a sum of at most $m$ homomorphic images of $\Zpinf$, so it is divisible of $p$-rank at most $m$.

(b) Let $x\in H\cap p^nP_p$. Since $H/L$ is divisible, there is $h\in H$ with $\pi(x)=p^n\pi(h)$. Then $x-p^nh\in L\cap p^nP_p=p^nL$, so $x\in p^nH$. Thus $H$ is pure in $P_p$.

By Lemma \ref{lem:dense-split}, $P_p=L+D_K$, so $H=L+(H\cap D_K)$: if $h=l+d$ with $l\in L$ and $d\in D_K$, then $d=h-l\in H$. Hence $\pi$ maps $H\cap D_K$ onto $H/L$, with kernel $L\cap D_K$, and $(H\cap D_K)/(L\cap D_K)\cong H/L$ is divisible. The group $H\cap D_K$ is divisible: given $x\in H\cap D_K$, there is $y'\in H\cap D_K$ with $x-py'\in L\cap D_K$, and as $L\cap D_K$ is divisible (Lemma \ref{lem:dense-split}), $x-py'=pl$ for some $l\in L\cap D_K$; then $x=p(y'+l)$. So $H\cap D_K=(L\cap D_K)\oplus D_H$ for some divisible $D_H$ \cite[Section 21]{Fuchs}. Then $H=L+(H\cap D_K)=L+D_H$ and $L\cap D_H=L\cap D_K\cap D_H=0$, so $H=L\oplus D_H$, and $D_H\cong H/L$ has finite $p$-rank. As in the proof of Lemma \ref{lem:dense-split}, $W\oplus D_H\cong W$, so $(H,\chi|_H)=(L,\chi|_L)\oplus(D_H,0)\cong(L,\chi|_L)\cong(P_p,\chi_p)$. In particular $G_H$ is a computable copy of $G$.

It remains to show that $G_H\cong_cG_L$. Let $m$ be the $p$-rank of $D_H$; if $m=0$, then $H=L$, and $G_H\cong_cG_L$ because different enumerations of one subgroup give computably isomorphic groups. Otherwise fix a basis $c_1,\dots,c_m$ of $D_H[p]$. By Lemma \ref{lem:pair}(a), the pair of $G_H$ with respect to its rational basis $((0,e_l))_{l\leq r}$ is $(\widehat H\oplus P_{p'},\chi)$, so $T_p(G_H)$ consists of the elements $(x,0)$ with $x\in\widehat H$ and $h_x\in K$, and $D_p(G_H)$ corresponds to the largest divisible subgroup of $H\cap K$, which contains $D_H$. The group $G_H$ is a computable copy of $G$, so Theorem \ref{thm:towers} applies to it. Hence for each $l\leq m$ there is a computable homomorphism $\Zpinf\to G_H$ whose image contains the element of $T_p(G_H)$ that corresponds to $c_l$; composing with the map $(x,0)\mapsto h_x$, we obtain a computable homomorphism $\tau'_l:\Zpinf\to H\cap K$ with $c_l\in\tau'_l(\Zpinf)$. Its image is a c.e.\ divisible subgroup of $H$. So we can choose by search $c_{l,1}=c_l,c_{l,2},\dots$ in $\tau'_l(\Zpinf)$ with $pc_{l,i+1}=c_{l,i}$, and $\tau_l(kp^{-i}+\Z)=kc_{l,i}$ defines a computable homomorphism $\tau_l:\Zpinf\to H\cap K$ with $\tau_l(p^{-1}+\Z)=c_l$. It is injective, since a non-zero kernel would contain $p^{-1}+\Z$.

Define $\xi:L\oplus\Zpinf^m\to H$ by $\xi(x,z_1,\dots,z_m)=x+\sum_l\tau_l(z_l)$. This is a homomorphism, and $\chi(\xi(x,\bar z))=\chi(x)$ because the $\tau_l$ take values in $K$. The composition of $\bar z\mapsto\sum_l\tau_l(z_l)$ with $\pi$ maps the socle of $\Zpinf^m$ injectively, as the elements $\pi(c_l)$ are linearly independent; so it is injective. Its image is a divisible subgroup of $H/L\cong\Zpinf^m$ that contains the socle $(H/L)[p]$, so it is all of $H/L$ \cite[Section 23]{Fuchs}. Hence $\xi$ is injective and onto. Thus $\xi$ is an isomorphism of pairs $(L\oplus\Zpinf^m,\chi\oplus0)\to(H,\chi|_H)$. It is computable, and its inverse is computable by search, as $L$ is c.e. Translating to the presentations $\widehat L$ and $\widehat H$, we obtain a computable isomorphism of pairs $\widehat L\oplus\Zpinf^m\to\widehat H$, and therefore $G[p,\widehat L\oplus\Zpinf^m]\cong_cG_H$. The map $((x+\bar z+y),v)\mapsto((x+y,v),\bar z)$, where $x\in\widehat L$, $\bar z\in\Zpinf^m$ and $y\in P_{p'}$, is a computable isomorphism of $G[p,\widehat L\oplus\Zpinf^m]$ onto $G_L\oplus\Zpinf^m$.

By Lemma \ref{lem:dense-split}, $G_L$ is a computable copy of $G$, so $D_p(G_L)$ has infinite $p$-rank, and by Lemma \ref{lem:split-divisible} there are a computable injective homomorphism $\iota:\Zpinf^{(\omega)}\to G_L$ and a computable homomorphism $\rho:G_L\to\Zpinf^{(\omega)}$ with $\rho\circ\iota=\mathrm{id}$. The kernel of $\rho$ is a computable subgroup of $G_L$, and $g\mapsto(g-\iota(\rho(g)),\rho(g))$ is a computable isomorphism of $G_L$ onto $\ker\rho\oplus\Zpinf^{(\omega)}$, with inverse $(k,z)\mapsto k+\iota(z)$. Moving the $m$ summands of $\Zpinf^m$ to the first $m$ positions and shifting the summands of $\Zpinf^{(\omega)}$ by $m$ gives a computable isomorphism $\Zpinf^{(\omega)}\oplus\Zpinf^m\to\Zpinf^{(\omega)}$. Hence
\[
G_H\cong_cG_L\oplus\Zpinf^m\cong_c\ker\rho\oplus\Zpinf^{(\omega)}\oplus\Zpinf^m\cong_c\ker\rho\oplus\Zpinf^{(\omega)}\cong_cG_L.\qedhere
\]
\end{proof}

\begin{lemma}\label{lem:dense-embed}
Let $H$ be a subgroup with $L\leq H\leq P_p$ which is pure in $P_p$. For every finite subgroup $Q\leq P_p$ and every subgroup $F_0\leq Q\cap H$ there is an injective homomorphism $g:Q\to H$ with $\chi\circ g=\chi|_Q$ which is the identity on $F_0$.
\end{lemma}

\begin{proof}
Write $Q/F_0$ as a direct sum of cyclic groups generated by $q_1+F_0,\dots,q_m+F_0$ of orders $p^{n_1},\dots,p^{n_m}$. Then $p^{n_l}q_l\in F_0\subseteq H$, so by Lemma \ref{lem:dense-roots}(a) there is $h_l\in H$ with $p^{n_l}h_l=p^{n_l}q_l$ and $\chi(h_l)=\chi(q_l)$. The homomorphism $g_0:Q\to H$ that is the identity on $F_0$ and maps $q_l$ to $h_l$ is well defined: an element $x+\sum_lk_lq_l$ ($x\in F_0$) is zero iff $p^{n_l}\mid k_l$ for all $l$ and $x+\sum_l(k_l/p^{n_l})p^{n_l}q_l=0$, and then also $x+\sum_lk_lh_l=0$. Clearly $\chi\circ g_0=\chi|_Q$.

The finite subgroup $g_0(Q)$ meets $W[p]$ in a finite subspace $U_0$, and $W[p]$ is infinite-dimensional, so there are $w_1,\dots,w_m\in W[p]$ such that the span of $U_0,w_1,\dots,w_m$ has dimension $\dim U_0+m$. Let $W_1\leq W$ be a subgroup generated by sequences of successive $p$-th roots of $w_1,\dots,w_m$ in $W$. Then $W_1\cong\Zpinf^m$, $W_1[p]=\langle w_1,\dots,w_m\rangle$, and $W_1\cap g_0(Q)=0$, because a non-zero element of the intersection would yield an element of order $p$ of $W_1[p]\cap U_0=0$. The finite group $Q/F_0$ embeds into $\Zpinf^m$, so there is an injective homomorphism $\delta:Q/F_0\to W_1$. Let $g(x)=g_0(x)+\delta(x+F_0)$. Then $g$ is the identity on $F_0$, $g(Q)\subseteq H$ as $W\subseteq L\subseteq H$, and $\chi\circ g=\chi|_Q$ as $W\subseteq K$. If $g(x)=0$, then $g_0(x)=-\delta(x+F_0)\in g_0(Q)\cap W_1=0$, so $x\in F_0$ and $x=g(x)=0$.
\end{proof}

\subsection{Proof of Theorem \ref{thm:dense}}\label{sec:dense-proof}

By Lemma \ref{lem:dense-split}, $(L,\chi|_L)\cong(P_p,\chi_p)$ and $G_L$ is a computable copy of $G$. Let $C_0,\dots,C_{d-1}$ be a complete list of computable copies of $G$ up to computable isomorphism, and let $I$ be the set of $i<d$ such that $C_i\cong_cG$; we fix $I$ non-uniformly. We build a computable copy $B$ of $G$ with the following property: some requirement $R_k$, $k=\langle i,e\rangle$, acts infinitely often; for the least such $k$, $\varphi_e$ is an isomorphism from $C_i$ onto $B$; and $B\cong_cG$ if $i\notin I$, while $B\cong_cG_H$ for a subgroup $H$ as in Lemma \ref{lem:dense-extension}(b) if $i\in I$. The verification uses the requirement that acts infinitely often, and not only the ones that act finitely often, so we give the construction in full.

We use the notation of Section \ref{sec:frame} with $C=G$. Every action will be of the form $g=g_p\oplus\mathrm{id}_{(D_s)_{p'}}$ with $g_p:(D_s)_p\to P_p$, so no action moves an element of $P_{p'}$. We have the requirements
\[
R_k:\quad\varphi_e\text{ is not an isomorphism from }C_i\text{ onto }B\qquad(k=\langle i,e\rangle,\ i<d,\ e\in\omega),
\]
and $R_k$ is empty if $k$ is not of this form. We write $\ell^*(k,s)=\ell^*(i,e,s)$ for the length function of $\varphi_e$ (Section \ref{sec:frame}), and $\ell^*(k,s)=0$ if $R_k$ is empty.

Each $R_k$ has a restraint $\Res(k)$, which is a finite subgroup of $D_s$; a subgroup $H_k\leq P_p$, which is either undefined or a c.e.\ subgroup with a fixed computable enumeration $h^k_0,h^k_1,\dots$ without repetitions; and a counter $n_k$, the number of actions of $R_k$ since its last initialisation. To \emph{initialise} $R_k$ means to put $\Res(k)=0$, $n_k=0$ and to make $H_k$ undefined. Let
\[
S(k,s)=\Bigl\langle\{x_j:j\leq k\}\cup\{f_s^{-1}(j):j\leq k,\ j\in P'_s\}\cup\textstyle\bigcup_{k'<k}\Res(k')\Bigr\rangle\leq D_s.
\]
We initialise $R_k$ whenever some $R_{k'}$ with $k'<k$ acts, and whenever $S(k,s)$ changes; in the second case the initialisation is carried out as soon as the expansion step or the action (1)--(4) below during which the change occurred is completed, and before anything else is done. (Initialising $R_{k'}$ may change $S(k,s)$ for $k>k'$, so at stage $s$ these initialisations are carried out for $k=0,1,\dots,s-1$ in turn; a requirement $R_k$ with $k\geq s$ has not acted before stage $s$, so it is still in its initial state.) We say that $R_k$ \emph{requires attention} at stage $s$ if $k<s$, $R_k$ is not empty, and $\ell^*(k,s-1)>n_k$.

\emph{Construction.} At stage $s$ we first perform the expansion step that adjoins $x_0,\dots,x_s$. If some $R_k$ requires attention, the least such $R_k$, with $k=\langle i,e\rangle$, \emph{acts} as follows, where $S=S(k,s)$.
\begin{enumerate}[label=(\arabic*)]
\item If $H_k$ is undefined, let $H_k=H(S_p)$ (Lemma \ref{lem:dense-extension}(a)) if $i\in I$, and $H_k=P_p$ if $i\notin I$, with an enumeration without repetitions of $H(S_p)$, obtained from the enumeration of Lemma \ref{lem:dense-extension}(a) by deleting repetitions, or the enumeration of $P_p$ in increasing order, respectively.
\item Search for an injective homomorphism $g_p:(D_s)_p\to H_k$ with $\chi\circ g_p=\chi$ which is the identity on $(S+\Res(k))_p$, and perform the action given by $g=g_p\oplus\mathrm{id}_{(D_s)_{p'}}$.
\item Perform an expansion step that adjoins $h^k_{n_k}$.
\item Put $\Res(k)=D_s$ (the current domain), increase $n_k$ by one, and initialise every $R_{k''}$ with $k''>k$.
\end{enumerate}
The action in (2) is the identity on $S(k,s)\supseteq S(k',s)$ for $k'\leq k$, so it does not change these subgroups. The expansion step in (3) may add a number $j\leq k$ to $P'_s$; then the requirements whose protected subgroups change are initialised after (4), by the rule above.

We check that the search in (2) terminates. We claim that whenever $H_k$ is defined, $S(k,s)_p\subseteq H_k$ and $\Res(k)_p\subseteq H_k$, and every action since the last action of $R_k$ has been the identity on $\Res(k)$. When $H_k$ is defined in (1), it contains $S_p$; and $S(k,s)$ does not change afterwards, since otherwise $R_k$ is initialised at once. After (2) and (3), the domain is $g(D_s)+\langle h^k_{n_k}\rangle$, and its $p$-part $g_p((D_s)_p)+\langle h^k_{n_k}\rangle$ lies in $H_k$; this domain becomes $\Res(k)$. A later action of $R_{k''}$ with $k''>k$ is the identity on $S(k'',s)\supseteq\Res(k)$, and a later action of $R_k$ itself is the identity on $\Res(k)_p$ and on $P_{p'}$, and the new value of $\Res(k)$ contains the old one; an action of $R_{k'}$ with $k'<k$ initialises $R_k$. This proves the claim. Also $S\leq D_s$ and $\Res(k)\leq D_s$, as $x_0,\dots,x_k$ are adjoined at the beginning of stage $s>k$ and, by the claim applied to $R_{k'}$, $\Res(k')\leq D_s$ for $k'\leq k$. Hence $F_0=(S+\Res(k))_p$ is a subgroup of $(D_s)_p\cap H_k$, and $H_k$ is either $P_p$ or a c.e.\ subgroup as in Lemma \ref{lem:dense-extension}(b), which is pure in $P_p$. By Lemma \ref{lem:dense-embed}, a homomorphism $g_p$ as in (2) exists (for $H_k=P_p$ the identity will do), and since $H_k$ is c.e.\ and $(D_s)_p$ is finite, the search finds one. Thus the construction is computable, and so are $(P',\chi')$ and $B$.

\emph{Verification.}

\begin{lemma}\label{lem:dense-finite}
Let $k<\omega$, and suppose that every $R_{k'}$ with $k'<k$ acts only finitely often. Then $R_k$ is initialised only finitely often. If $\ell^*(k,s)$ is bounded, then $R_k$ acts only finitely often; if $\ell^*(k,s)$ is unbounded, then $R_k$ acts infinitely often.
\end{lemma}

\begin{proof}
By induction on $k$; the hypothesis for $k$ implies it for every $k'<k$. Let $s_0$ be a stage after which no $R_{k'}$ with $k'<k$ acts and none of them is initialised. Then $\Res(k')$ is constant after $s_0$ for $k'<k$. Every action after $s_0$ is an action of some $R_{k''}$ with $k''\geq k$, and it is the identity on $S(k'',s)\supseteq S(k,s)$. So after $s_0$ the elements $x_j$, $j\leq k$, do not move, and neither do the elements $f_s^{-1}(j)$, $j\leq k$, once $j\in P'_s$. Thus $S(k,s)$ changes after $s_0$ only when some $j\leq k$ enters $P'_s$, at most $k+1$ times, and $R_k$ is initialised only finitely often. Let $s_1\geq s_0$ be a stage after the last initialisation of $R_k$. After $s_0$ no $R_{k'}$ with $k'<k$ requires attention, since otherwise the least requirement that requires attention would act, and it would be some $R_{k''}$ with $k''<k$. So at every stage $s>\max(s_1,k)$, $R_k$ acts if and only if $\ell^*(k,s-1)>n_k$, and $n_k$ increases by one at each action and is not reset after $s_1$. Hence $R_k$ acts at most $\lim_s\ell^*(k,s)$ times after $s_1$ if $\ell^*(k,s)$ is bounded, and infinitely often if it is unbounded.
\end{proof}

\begin{lemma}\label{lem:dense-some}
Some requirement acts infinitely often.
\end{lemma}

\begin{proof}
Suppose that every $R_k$ acts only finitely often. By Lemma \ref{lem:dense-finite}, every $R_k$ is initialised only finitely often. For every $j$, the elements $x_j$ and $f_s^{-1}(j)$ (once $j\in P'_s$) belong to $S(k'',s)$ for every $k''\geq j$, so they are moved only by actions of the requirements $R_{k'}$ with $k'<j$, and these act only finitely often. By Lemma \ref{lem:frame-limit}, $f=\lim_sf_s$ is an isomorphism of pairs, and $B$ is a computable copy of $G$. So $B\cong_cC_i$ for some $i<d$, say by $\varphi_e:C_i\to B$. Then $\ell^*(\langle i,e\rangle,s)$ is unbounded, and $R_{\langle i,e\rangle}$ acts infinitely often by Lemma \ref{lem:dense-finite}. This is a contradiction.
\end{proof}

\begin{lemma}\label{lem:dense-least}
Let $k=\langle i,e\rangle$ be least such that $R_k$ acts infinitely often. Then $\varphi_e$ is an isomorphism from $C_i$ onto $B$, $H_k$ is eventually constant, with value $H$ say, and $B\cong_cG_H$.
\end{lemma}

\begin{proof}
By Lemma \ref{lem:dense-finite}, $R_k$ is initialised only finitely often; let $s^*$ be a stage after its last initialisation. No $R_{k'}$ with $k'<k$ acts after $s^*$, since such an action would initialise $R_k$. As $R_k$ acts infinitely often after $s^*$, $n_k$ is unbounded, and since $R_k$ acts only when $\ell^*(k,s-1)>n_k$, $\ell^*(k,s)$ is unbounded; so $\varphi_e$ is an isomorphism from $C_i$ onto $B$. The subgroup $H_k$ is defined at the first action of $R_k$ after its last initialisation and does not change afterwards; let $H$ be its value and $h_m=h^k_m$.

Let $s_0<s_1<\cdots$ be the stages after $s^*$ at which $R_k$ acts. At the end of stage $s_n$ we have $\Res(k)=D_{s_n}$, and by the claim above every later action is the identity on $\Res(k)$. Also $D_{s_n}\subseteq H\oplus P_{p'}$. For $y\in P'$ let $n$ be least such that $y\in P'_{s_n}$, and put $\zeta(y)=f_{s_n}^{-1}(y)$. Then $f_s^{-1}(y)=\zeta(y)$ for all $s\geq s_n$. The map $\zeta:P'\to H\oplus P_{p'}$ is computable, as $s^*$ is a fixed number and the stages $s_n$ can be found by running the construction. It is an injective homomorphism with $\chi\circ\zeta=\chi'$, because on any finite subset of $P'$ it agrees with $f_s^{-1}$ for large $s$. It is onto $H\oplus P_{p'}$: every $h_m$ is in $\Res(k)$ from some stage on (it is adjoined at the action of $R_k$ at which $n_k=m$, after the last initialisation of $R_k$), and every $y'\in P_{p'}$ is some $x_j$, which is in $D_s$ for $s\geq j$ and is never moved; so for $h\in H$ and $y'\in P_{p'}$, both are in $D_{s_n}$ for large $n$, and $\zeta(f_{s_n}(h+y'))=h+y'$. The inverse of $\zeta$ is computable by the same argument: given $h_m$ and $y'$, wait for $n$ such that $h_m,y'\in D_{s_n}$, and output $f_{s_n}(h_m+y')$. Composing $\zeta$ with the map $h_m+y'\mapsto(m,y')$, we obtain a computable isomorphism of the computable pairs $(P',\chi')$ and $(\widehat H\oplus P_{p'},\chi)$. By Lemma \ref{lem:pair}(b),(c), $B$ is computably isomorphic to the pullback of the latter pair, which is $G_H$.
\end{proof}

\begin{proof}[Proof of Theorem \ref{thm:dense}]
By Lemmas \ref{lem:dense-some} and \ref{lem:dense-least}, there is $k=\langle i,e\rangle$ such that $\varphi_e$ is an isomorphism from $C_i$ onto $B$ and $B\cong_cG_H$, where $H$ is the final value of $H_k$. If $i\notin I$, then $H=P_p$ and $C_i\cong_cB\cong_cG_{P_p}\cong_cG$, which contradicts $i\notin I$. So $i\in I$, and $H=H(F)$ for a finite subgroup $F\leq P_p$; by Lemma \ref{lem:dense-extension}(a), $H$ is a c.e.\ subgroup with $L\leq H\leq P_p$ such that $H/L$ is divisible of finite $p$-rank. By Lemma \ref{lem:dense-extension}(b),
\[
G\cong_cC_i\cong_cB\cong_cG_H\cong_cG_L.
\]
Together with Lemma \ref{lem:dense-split}, this proves Theorem \ref{thm:dense}.
\end{proof}
\section{Primes of the third kind}\label{sec:long}

In this section we prove Theorem \ref{thm:long}. Throughout, $G$ is a computable group of finite rank $r$ and finite computable dimension, $\bar b$ is a rational basis of $G$, $F=\langle\bar b\rangle$, $(P,\chi)$ is the pair of $(G,\bar b)$, and $p$ is a prime of the third kind: $T_p/D_p$ is unbounded, $D_p$ has infinite $p$-rank, $U_p=D_p$, and $\mathrm{Pr}(G,p)$ holds. We use the notation $P_{p'}$ and $G[p,Q]$ of Section \ref{sec:dimension}.

\medskip \noindent\textbf{Theorem \ref{thm:long}.} \emph{Let $G$ be a computable group of finite rank and finite computable dimension, $\bar b$ a rational basis of $G$, and $p$ a prime of the third kind. Then for every computable $p$-primary pair $(Q,\psi)$ isomorphic to $(P_p,\chi_p)$, the group $G[p,Q]$ is computably isomorphic to $G$.} \medskip

The proof uses Lemmas \ref{lem:fixed-powers} and \ref{lem:late-grades}, Theorem \ref{thm:dense}, Lemmas \ref{lem:primes} and \ref{lem:S12} (through \ref{it:Q3}) and Lemma \ref{lem:deep-module}(a); Lemma \ref{lem:split-divisible} and Theorem \ref{thm:towers} enter only through Theorem \ref{thm:dense}. It has the following plan. Write $(Q_1,\chi_1)=(P_p,\chi_p)$ and $(Q_2,\chi_2)=(Q,\psi)$, and let $G_1=G$ and $G_2=G[p,Q]$. After a change of the rational basis and after splitting off a finite subgroup $E$ of the kernels of the characters, we have $Q_i=E\oplus R_i$ with computable $R_i$ (Sections \ref{sec:long-basis} and \ref{sec:long-prep}). We build a computable $p$-group $C$ with a character, as the union of finite groups $C_s$, together with homomorphisms $f_{1,s}:C_s\to R_1$ and $f_{2,s}:C_s\to R_2$ which commute with the characters but need not be injective, and we let $X=E\oplus C$. The maps $f_{i,s}$ are not constant: to give an element of $C$ a new root we must change one of them on the elements already present. A \emph{move of kind} I changes $f_{2,s}$ and leaves $f_{1,s}$ alone; a \emph{move of kind} II does the opposite. Which kind is used is decided by the computable maps from the finitely many computable copies of $G$ into the group $G[p,X]$ which currently look like isomorphisms. If no such map is an isomorphism, then all moves of kind II are eventually the identity on any given finite set, $\lim_sf_{1,s}$ exists, and $G[p,X]$ is a computable copy of $G$ which is not computably isomorphic to any member of a fixed complete list of the computable copies of $G$ up to computable isomorphism; this is impossible. If the first such isomorphism is one for which we prefer moves of kind I, then $\lim_sf_{1,s}$ is computable, and we obtain a contradiction from Theorem \ref{thm:dense}. In the remaining case $G[p,X]$ is computably isomorphic to $G_1$, and the maps $f_{2,s}$ converge in the following weak sense: for every $n$ their values are eventually constant modulo $p^n(\ker\chi_2\cap R_2)$, with a computable modulus. This is enough to adjoin to $R_2$, in a computable way, the limits of the sequences $f_{2,s}(x)$, and to show by several applications of Theorem \ref{thm:dense} that $G[p,X]$ is computably isomorphic to $G_2$.

The construction does not follow the pattern of Section \ref{sec:frame}, because the maps $f_{i,s}$ are not embeddings. We state the stage rules and carry out all verifications in full, because the verification depends on the exact form of the rules, in particular on which elements each move leaves fixed.

\subsection{\texorpdfstring{Pairs at the prime $p$}{Pairs at the prime p}}\label{sec:long-pairs}

A \emph{$p$-primary pair} is a pair $(X,\chi_X)$ in which $X$ is a countable $p$-group and $\chi_X$ is a homomorphism of $X$ into $(\Z[1/p]/\Z)^r$. As in Section \ref{subsec:paircoord} we identify $(\Z[1/p]/\Z)^r$ with $(\Q_p/\J_p)^r$, so that $\chi_X(x)+\J_p^r$ is a coset of $\J_p^r$ in $\Q_p^r$. For such a pair we write
\[
K_X=\ker\chi_X,\qquad B_m(X)=\chi_X(X[p^m])\quad(m\geq0),\qquad V_n(X)=(p^nX)[p]\quad(n\geq0),
\]
\[
M(X)=\{(x,v)\in X\times\Q_p^r:v\in\chi_X(x)+\J_p^r\},\qquad\pi(x,v)=x,\qquad q_M(x,v)=v.
\]
Each $B_m(X)$ is a finite subgroup of $(p^{-m}\Z/\Z)^r$, and $B_0(X)=0$. The set $M(X)$ is a $\J_p$-submodule of $X\times\Q_p^r$, namely the kernel of the $\J_p$-linear map $(x,v)\mapsto\chi_X(x)-(v+\J_p^r)$ into $(\Q_p/\J_p)^r$ (see~\ref{O:pgroups}); its torsion submodule is $K_X\times\{0\}$, so by Lemma \ref{lem:Mheights}(a)
\begin{equation}\label{eq:long-torsion}
(x,0)\in p^\omega M(X)\iff x\in p^\omega K_X\qquad(x\in K_X).
\end{equation}
We put
\[
\Lambda(X)=q_M(p^\omega M(X)),\qquad\Lambda_0(X)=\{w\in\J_p^r:(0,w)\in p^\omega M(X)\}.
\]
These are $\J_p$-submodules of $\Q_p^r$. For $(X,\chi_X)=(P_p,\chi_p)$ the module $M(X)$ is $M_p(G)$, written as a module of pairs with respect to $\bar b$, by Lemma \ref{lem:Mcoord} and the convention after it. (The module $M_p(G)$ does not depend on the rational basis, but its coordinate map $q_M$ and its description as a module of pairs do; when we say below that $M_p(G)$ is \emph{formed with} a rational basis $\bar c$, we mean that it is written as a module of pairs with respect to $\bar c$.) Moreover, $\Lambda(X)$ and $\Lambda_0(X)$ are the modules $\Lambda$ and $\Lambda_0$ of the proof of Lemma \ref{lem:deep-module}.

If $(X,\chi_X)$ is a computable $p$-primary pair, $G[p,X]$ is the group of Section \ref{sec:dimension}, the pullback of $(X\oplus P_{p'},\chi_X\oplus\chi|_{P_{p'}})$, with its rational basis $\bar\epsilon=((0,e_1),\dots,(0,e_r))$; it has rank $r$, and properties (a)--(d) there apply to it. The map $(y,v)+\langle\bar\epsilon\rangle\mapsto y$ is a computable isomorphism of the pair of $(G[p,X],\bar\epsilon)$ onto $(X\oplus P_{p'},\chi_X\oplus\chi|_{P_{p'}})$, so the $p$-primary pair of $(G[p,X],\bar\epsilon)$ may be identified with $(X,\chi_X)$, and $M_p(G[p,X])=M(X)$ by Lemma \ref{lem:Mcoord}. If $L$ is a c.e.\ subgroup of $X$, we fix a computable $p$-primary pair with a computable isomorphism onto $(L,\chi_X|_L)$ and write $G[p,L]$ for the corresponding group; if $L$ is infinite, then by Lemma \ref{lem:pair}(b),(c) it is computably isomorphic to the group $G_L$ of Theorem \ref{thm:dense}, formed in $(G[p,X],\bar\epsilon)$. In all our applications $L$ is infinite. Up to computable isomorphism, $G[p,L]$ does not depend on the choice of the representing pair (property (b) of Section \ref{sec:dimension} and Lemma \ref{lem:pair}(b),(c)). Moreover, if $(L,\chi_L)$ is a computable $p$-primary pair and $\varepsilon:L\to X$ is a computable embedding which commutes with the characters and has a c.e.\ image, then $G[p,\varepsilon(L)]$ is computably isomorphic to $G[p,L]$, because the inverse of $\varepsilon$ is computable on $\varepsilon(L)$ by search.

\begin{lemma}\label{lem:long-pairs}
Let $(X,\chi_X)$ be a $p$-primary pair and $M=M(X)$.
\begin{enumerate}
\item $\pi(p^\omega M)=p^\omega X$.
\item $\Lambda_0(X)=\{w\in\J_p^r:p^{-m}w+\J_p^r\in B_m(X)\text{ for all }m\geq1\}$, and $\Lambda_0(X)\subseteq\Lambda(X)\subseteq\Q_p\Lambda_0(X)$.
\item For $x\in p^\omega X$ choose $v$ with $(x,v)\in p^\omega M$. Then $x\mapsto v+\Lambda_0(X)$ is a well-defined homomorphism of $p^\omega X$ onto $\Lambda(X)/\Lambda_0(X)$ with kernel $p^\omega K_X$. Moreover, $\chi_X(p^\omega X)=(\Lambda(X)+\J_p^r)/\J_p^r$.
\item If $\Lambda(X)\cap\J_p^r=\Lambda_0(X)$, then $p^\omega X\cap K_X=p^\omega K_X$.
\end{enumerate}
\end{lemma}

\begin{proof}
(a) The proof of Lemma \ref{lem:deep-module}(a) uses only the description of $M$ as a module of pairs (Lemma \ref{lem:Mcoord}), and it applies to $M(X)$ for every $p$-primary pair.

(b) Let $w\in\J_p^r$ and $m\geq1$. We have $(0,w)=p^m(x,u)$ for some $(x,u)\in M$ if and only if there is $x\in X[p^m]$ with $p^{-m}w\in\chi_X(x)+\J_p^r$, that is, if and only if $p^{-m}w+\J_p^r\in B_m(X)$. This gives the description of $\Lambda_0(X)$. Clearly $\Lambda_0(X)\subseteq\Lambda(X)$. If $(x,v)\in p^\omega M$ and $p^kx=0$, then $(0,p^kv)=p^k(x,v)\in p^\omega M$ and $p^kv\in\J_p^r$, so $p^kv\in\Lambda_0(X)$.

(c) By (a), every $x\in p^\omega X$ has such a $v$. If $(x,v)$ and $(x,v')$ lie in $p^\omega M$, then $v-v'\in\J_p^r$ and $(0,v-v')\in p^\omega M$, so $v-v'\in\Lambda_0(X)$. Thus the map is well defined; it is additive, and it is onto by the definition of $\Lambda(X)$. If $x\in p^\omega K_X$, then $(x,0)\in p^\omega M$ by \eqref{eq:long-torsion}, and $x$ is mapped to $0$. Conversely, if $(x,v)\in p^\omega M$ with $v\in\Lambda_0(X)$, then $(x,0)=(x,v)-(0,v)\in p^\omega M$, so $x\in K_X$, and $x\in p^\omega K_X$ by \eqref{eq:long-torsion}. Finally, $\chi_X(x)=v+\J_p^r$ whenever $(x,v)\in M$, which gives the last statement.

(d) Let $x\in p^\omega X\cap K_X$ and $(x,v)\in p^\omega M$. Then $v\in\chi_X(x)+\J_p^r=\J_p^r$, so $v\in\Lambda(X)\cap\J_p^r=\Lambda_0(X)$, and $x\in p^\omega K_X$ by (c).
\end{proof}

We shall also need to know how $\Lambda$ changes under an isomorphism of groups that does not respect the rational bases. For a group $H$ of rank $r$ with a rational basis $\bar c$, we write $q_{\bar c}:H\to\Q^r$ for the rational coordinates with respect to $\bar c$ and $\Lambda(H,\bar c)$ for $\Lambda(X)$, where $(X,\chi_X)$ is the $p$-primary pair of $(H,\bar c)$.

\begin{lemma}\label{lem:long-action}
Let $H$ and $H'$ be groups of rank $r$ with rational bases $\bar c$ and $\bar c'$, let $\varphi:H\to H'$ be an isomorphism, and let $A\in\mathrm{GL}_r(\Q)$ be the matrix with $q_{\bar c'}(\varphi(h))=Aq_{\bar c}(h)$ for all $h\in H$ (it exists because $q_{\bar c}(c_l)=e_l$ and both maps vanish on $T(H)$, and it is invertible by symmetry). Then there is a $\J_p$-linear isomorphism $\varphi_M:M_p(H)\to M_p(H')$ such that $\varphi_M\circ\iota=\iota\circ\varphi$ and $q_M\circ\varphi_M=A\circ q_M$, where the modules are formed with $\bar c$ and $\bar c'$. Consequently $\Lambda(H',\bar c')=A\Lambda(H,\bar c)$.
\end{lemma}

\begin{proof}
By~\ref{M:univ}, $\varphi$ and $\varphi^{-1}$ induce $\J_p$-linear maps between $M_p(H)$ and $M_p(H')$ which commute with the maps $\iota$, and by the uniqueness clause of~\ref{M:univ} these maps are inverse to each other. Let $\varphi_M$ be the map induced by $\varphi$. The maps $q_M\circ\varphi_M$ and $A\circ q_M$ are $\J_p$-linear, and for $h\in H$ we have $q_M(\varphi_M(\iota(h)))=q_M(\iota(\varphi(h)))=q_{\bar c'}(\varphi(h))=Aq_{\bar c}(h)=Aq_M(\iota(h))$. Since $M_p(H)$ is generated over $\J_p$ by $\iota(H)$ (Lemma \ref{lem:scalar}(e); note that $\J_p\langle\bar c\rangle$ is generated by $\iota(\bar c)$), the two maps are equal. As $\varphi_M$ maps $p^\omega M_p(H)$ onto $p^\omega M_p(H')$, we get $\Lambda(H',\bar c')=q_M(\varphi_M(p^\omega M_p(H)))=A\Lambda(H,\bar c)$.
\end{proof}

\subsection{Normalised rational bases}\label{sec:long-basis}

Let $\Lambda=\Lambda(P_p)$ and $\Lambda_0=\Lambda_0(P_p)$, and let
\[
\Sigma=\Q_p\Lambda,\qquad\Delta=\text{the largest $\Q_p$-subspace of $\Q_p^r$ contained in }\Lambda,\qquad\bar\Delta=(\Delta+\J_p^r)/\J_p^r.
\]
The sum of all subspaces contained in the module $\Lambda$ is again contained in $\Lambda$, so $\Delta$ exists; and $\Sigma=\Q_p\Lambda_0$ by Lemma \ref{lem:long-pairs}(b). These objects depend on $\bar b$. By Lemma \ref{lem:long-pairs}(b), $\Lambda_0$ depends only on the groups $B_m(P_p)$.

\begin{lemma}\label{lem:long-finite}
The group $\Lambda/(\Delta+\Lambda_0)$ is finite.
\end{lemma}

\begin{proof}
The module $\Lambda_0$ is a submodule of $\J_p^r$, so it is finitely generated and closed in the $p$-adic topology (see~\ref{O:noeth}), and it is free, being a finitely generated torsion-free module over a principal ideal domain; its rank is $d=\dim_{\Q_p}\Sigma$. Hence $\Sigma/\Lambda_0\cong(\Q_p/\J_p)^d$ is a $p$-group whose socle has $p^d$ elements, and its subgroup $\Lambda/\Lambda_0$ is the direct sum of a divisible group $\Theta/\Lambda_0$ and a finite group, by Lemma \ref{lem:std}(c). It suffices to show that $\Theta\subseteq\Delta+\Lambda_0$. Let $v\in\Theta$. Choose $v_0=v$ and $v_{n+1}\in\Theta$ with $pv_{n+1}-v_n\in\Lambda_0$. Then $p^nv_n=v+c_n$ with $c_n\in\Lambda_0$ and $c_{n+1}-c_n=p^n(pv_{n+1}-v_n)\in p^n\Lambda_0$. So $(c_n)$ converges to some $c\in\Lambda_0$ with $c-c_n\in p^n\Lambda_0$ for all $n$. Let $w=v+c$. Then $p^{-n}w=v_n+p^{-n}(c-c_n)\in\Lambda$ for every $n$, so $\Q_pw\subseteq\Lambda$, and $w\in\Delta$. Thus $v=w-c\in\Delta+\Lambda_0$.
\end{proof}

We say that the rational basis $\bar b$ is \emph{normalised at $p$} if
\begin{equation}\label{eq:long-normal}
\Lambda_0=\J_p^r\cap\Sigma\qquad\text{and}\qquad\Lambda=\Delta+\Lambda_0.
\end{equation}

\begin{lemma}\label{lem:long-normal-use}
Suppose that $\bar b$ is normalised at $p$, and let $K=\ker\chi\cap P_p$.
\begin{enumerate}
\item $p^\omega P_p\cap K=p^\omega K$, $\chi(p^\omega P_p)=\bar\Delta$, and $p^\omega P_p$ is divisible.
\item If $(X,\chi_X)$ is a $p$-primary pair with $B_m(X)=B_m(P_p)$ for all $m$, then $\Lambda_0(X)=\Lambda_0$, $\Lambda(X)\subseteq\Sigma$, and $p^\omega X\cap K_X=p^\omega K_X$.
\end{enumerate}
\end{lemma}

\begin{proof}
(b) By Lemma \ref{lem:long-pairs}(b), $\Lambda_0(X)=\Lambda_0$ and $\Lambda(X)\subseteq\Q_p\Lambda_0=\Sigma$. Hence $\Lambda(X)\cap\J_p^r\subseteq\Sigma\cap\J_p^r=\Lambda_0=\Lambda_0(X)$, and Lemma \ref{lem:long-pairs}(d) applies.

(a) The first statement is a case of (b). By Lemma \ref{lem:long-pairs}(c), $\chi(p^\omega P_p)=(\Delta+\Lambda_0+\J_p^r)/\J_p^r=\bar\Delta$, and $p^\omega P_p/p^\omega K\cong\Lambda/\Lambda_0=(\Delta+\Lambda_0)/\Lambda_0$ is divisible. The torsion lift maps $p^\omega K$ onto $U_p(G)=D_p(G)$, so $p^\omega K$ is divisible. An extension of a divisible group by a divisible group is divisible.
\end{proof}

\begin{lemma}\label{lem:long-normal}
There are a rational basis $\bar b'$ of $G$ and $a<\omega$ such that $\bar b'$ is normalised at $p$, $p^a\langle\bar b\rangle\leq\langle\bar b'\rangle$ and $p^a\langle\bar b'\rangle\leq\langle\bar b\rangle$.
\end{lemma}

\begin{proof}
Let $M=M_p(G)$, formed with $\bar b$. For a rational basis $\bar c$ of $G$ let $F_{\bar c}=\langle\bar c\rangle$, let $\J_pF_{\bar c}$ be the submodule of $M$ generated by $\iota(\bar c)$, and let $A_{\bar c}\in\mathrm{GL}_r(\Q)$ be the matrix with $q_{\bar c}=A_{\bar c}q_{\bar b}$. Apply Lemma \ref{lem:long-action} to the identity map of $G$, with the bases $\bar b$ and $\bar c$: the isomorphism $\varphi_M$ of $M$ onto the module formed with $\bar c$ maps $\J_pF_{\bar c}$ onto $\{0\}\times\J_p^r$ and satisfies $q_M\circ\varphi_M=A_{\bar c}\circ q_M$. Hence the modules $\Lambda$, $\Lambda_0$ and the spaces $\Sigma$, $\Delta$ formed with $\bar c$ are the images under $A_{\bar c}$ of $\Lambda$, of $q_M(p^\omega M\cap\J_pF_{\bar c})$, of $\Sigma$ and of $\Delta$, respectively, and $\J_p^r=A_{\bar c}\,q_M(\J_pF_{\bar c})$. So $\bar c$ is normalised at $p$ if and only if
\begin{equation}\label{eq:long-normal-c}
q_M(p^\omega M\cap\J_pF_{\bar c})=q_M(\J_pF_{\bar c})\cap\Sigma\qquad\text{and}\qquad\Lambda=\Delta+q_M(p^\omega M\cap\J_pF_{\bar c}).
\end{equation}

First let $\bar c=p^N\bar b$, where $N$ is chosen such that $p^N(\J_p^r\cap\Sigma)\subseteq\Lambda_0$; such an $N$ exists, because $\J_p^r\cap\Sigma$ is a finitely generated module (see~\ref{O:noeth}) and every element of $\Sigma=\Q_p\Lambda_0$ has a multiple by a power of $p$ in $\Lambda_0$. Then $\J_pF_{\bar c}=p^N\J_pF$, so $q_M(\J_pF_{\bar c})\cap\Sigma=p^N(\J_p^r\cap\Sigma)\subseteq\Lambda_0\cap p^N\J_p^r=q_M(p^\omega M\cap\J_pF_{\bar c})$, and the reverse inclusion holds because $\Lambda_0\subseteq\Sigma$. Thus the first part of \eqref{eq:long-normal-c} holds for $\bar c$. Replacing $\bar b$ by $p^N\bar b$, we may assume that $\Lambda_0=\J_p^r\cap\Sigma$.

Then $\Lambda\cap\J_p^r\subseteq\Sigma\cap\J_p^r=\Lambda_0$, so $p^\omega P_p\cap K=p^\omega K$ by Lemma \ref{lem:long-pairs}(d). By Lemma \ref{lem:long-pairs}(c) there is a homomorphism $\mu$ of $p^\omega P_p$ onto $\Lambda/\Lambda_0$ with kernel $p^\omega K$, and $p^\omega K$ is divisible because $U_p(G)=D_p(G)$. So $p^\omega P_p=p^\omega K\oplus Y$, where $\mu$ maps $Y$ isomorphically onto $\Lambda/\Lambda_0$. The subgroup $(\Delta+\Lambda_0)/\Lambda_0$ of $\Lambda/\Lambda_0$ is divisible and has finite index by Lemma \ref{lem:long-finite}; so it has a finite complement, and there is a finite subgroup $Y_0\leq Y$ with $\mu(Y_0)+(\Delta+\Lambda_0)/\Lambda_0=\Lambda/\Lambda_0$. Since $Y\cap K\subseteq p^\omega P_p\cap K=p^\omega K$, we have $Y\cap K=0$, and $\chi$ is injective on $Y_0$.

Let $F''$ be the pre-image of $Y_0$ under the natural map $G\to G/F=P$. Then $F\leq F''$ and $F''/F\cong Y_0$ is a finite $p$-group. If $g\in F''$ is a torsion element, then $q_{\bar b}(g)=0$, so $\chi(g+F)=0$; as $g+F\in Y_0$, we get $g\in F$, and $g=0$. So $F''$ is a finitely generated torsion-free group of rank $r$, and it has a basis $\bar b''$, which is a rational basis of $G$. For $g\in F''$ we have $\iota(g)=(g+F,q_{\bar b}(g))$ with $g+F\in Y_0$, and $\{0\}\times\J_p^r\subseteq\J_pF''$; as $\pi$ is $\J_p$-linear with kernel $\{0\}\times\J_p^r$, it follows that $\J_pF''=\pi^{-1}(Y_0)$. We check \eqref{eq:long-normal-c} for $\bar c=\bar b''$. Let $v\in q_M(\J_pF'')\cap\Sigma$, say $(y,v)\in M$ with $y\in Y_0$. As $y\in p^\omega P_p$, there is $v'$ with $(y,v')\in p^\omega M$. Then $v-v'\in\J_p^r\cap\Sigma=\Lambda_0$, so $(y,v)=(y,v')+(0,v-v')\in p^\omega M$. This proves the first part, since the inclusion from left to right is clear. For the second part, let $v\in\Lambda$. By the choice of $Y_0$ there are $y\in Y_0$, $v'$ with $(y,v')\in p^\omega M$, and $w\in\Delta$ with $v-v'-w\in\Lambda_0$. Then $(y,v-w)=(y,v')+(0,v-v'-w)\in p^\omega M\cap\J_pF''$, and $v=w+(v-w)$.

Finally, the subgroups generated by the old basis, by its multiple by $p^N$ and by $\bar b''$ contain each other up to a power of $p$, because $F''/F$ is a finite $p$-group.
\end{proof}

The next lemma shows that it suffices to prove Theorem \ref{thm:long} for a normalised basis.

\begin{lemma}\label{lem:long-basis}
Let $\bar b'$ be a rational basis of $G$ such that $p^a\langle\bar b\rangle\leq\langle\bar b'\rangle$ and $p^a\langle\bar b'\rangle\leq\langle\bar b\rangle$ for some $a<\omega$. If one primary component can be replaced at $p$ in $(G,\bar b')$, then one primary component can be replaced at $p$ in $(G,\bar b)$.
\end{lemma}

\begin{proof}
Let $F'=\langle\bar b'\rangle$ and let $(P',\chi')$ be the pair of $(G,\bar b')$. Let $(Q,\psi)$ be a computable pair and $\alpha:(P_p,\chi_p)\to(Q,\psi)$ an isomorphism. Let $H=G[p,Q]$, formed with $\bar b$, and let $\Phi:G\to H$ be the isomorphism induced by $\alpha$ and the identity of $P_{p'}$; so $\Phi(\bar b)=\bar\epsilon$. Let $\bar c'=\Phi(\bar b')$, and let $(P^H,\chi^H)$ be the pair of $(H,\bar c')$; it is a computable pair, and $\Phi$ induces an isomorphism of pairs $\bar\Phi:(P',\chi')\to(P^H,\chi^H)$. We claim that the restriction of $\bar\Phi$ to $P'_{p'}$ is computable.

Let $F_0=p^aF'$; then $F_0\leq F\cap F'$, and $F/F_0$ and $F'/F_0$ are finite $p$-groups. The natural map $G/F_0\to G/F$ has the kernel $F/F_0$. A homomorphism of torsion groups whose kernel is a $p$-group restricts to an injective map of the subgroups of elements of order prime to $p$, and if the homomorphism is onto, then so is this restriction. So the natural maps $(G/F_0)_{p'}\to P_{p'}$ and $(G/F_0)_{p'}\to P'_{p'}$ are isomorphisms; they are computable, and so are their inverses, which are found by search. The same holds in $H$ for the subgroups $\Phi(F_0)\leq\Phi(F)=\langle\bar\epsilon\rangle$ and $\Phi(F_0)\leq\Phi(F')=\langle\bar c'\rangle$, and the maps induced by $\Phi$ commute with these natural maps. By the definition of $H$, the map of $P_{p'}$ onto $(H/\langle\bar\epsilon\rangle)_{p'}$ induced by $\Phi$ is the computable map $x\mapsto((0,x),v)+\langle\bar\epsilon\rangle$, where $v$ is any vector with $\chi(x)=v+\Z^r$. The restriction of $\bar\Phi$ to $P'_{p'}$ is the composition of this map with the natural isomorphisms and their inverses, so it is computable.

Let $(Q',\psi')$ be the $p$-primary pair of $(H,\bar c')$. It is computable, and $\bar\Phi$ maps $(P'_p,\chi'_p)$ isomorphically onto it. The sum of the identity of $Q'$ and of $\bar\Phi|_{P'_{p'}}$ is a computable isomorphism of the pair $(Q'\oplus P'_{p'},\psi'\oplus\chi'|_{P'_{p'}})$ onto $(P^H,\chi^H)$. By Lemma \ref{lem:pair}, the group $G[p,Q']$, formed with $\bar b'$, is computably isomorphic to the pullback of $(P^H,\chi^H)$, which is computably isomorphic to $H$. By hypothesis, $G[p,Q']$ is computably isomorphic to $G$. Hence $H$ is computably isomorphic to $G$.
\end{proof}

\subsection{A test on rational matrices}\label{sec:long-test}

Consider the following condition on a matrix $A\in\mathrm{GL}_r(\Q)$, acting on $\Q_p^r$:
\begin{equation}\label{eq:long-test}
A\Sigma=\Sigma,\qquad A\Delta=\Delta,\qquad\det\bigl(A\!\upharpoonright\!(\Sigma/\Delta)\bigr)\text{ is a unit of }\J_p.
\end{equation}
If $\Sigma=\Delta$, the last condition is void.

\begin{lemma}\label{lem:long-test}
\begin{enumerate}
\item The set of matrices $A\in\mathrm{GL}_r(\Q)$ that satisfy \eqref{eq:long-test} is computable.
\item Suppose that $\bar b$ is normalised at $p$. Let $H$ be a group with a rational basis $\bar c$, let $\varphi:G\to H$ be an isomorphism, let $A\in\mathrm{GL}_r(\Q)$ be the matrix with $q_{\bar c}(\varphi(g))=Aq_{\bar b}(g)$ for all $g\in G$, and let $(X,\chi_X)$ be the $p$-primary pair of $(H,\bar c)$. If $\Lambda(X)=\Lambda$, then $A$ satisfies \eqref{eq:long-test}. If $A$ satisfies \eqref{eq:long-test} and $B_m(X)=B_m(P_p)$ for all $m$, then $\Lambda(X)=\Lambda$.
\end{enumerate}
\end{lemma}

No uniformity is claimed in (a): the algorithm depends on finitely many parameters determined by $\Sigma$ and $\Delta$, which are subspaces of $\Q_p^r$ and need not be defined over $\Q$.

\begin{proof}
(a) Let $\mathcal A$ be the set of all rational $r\times r$ matrices $A$ with $A\Sigma\subseteq\Sigma$ and $A\Delta\subseteq\Delta$. This is a subalgebra of the algebra of rational matrices, and in particular a vector space over $\Q$ of finite dimension; we fix a basis $A_1,\dots,A_n$ of it. For an invertible matrix, the inclusions $A\Sigma\subseteq\Sigma$ and $A\Delta\subseteq\Delta$ are equalities. So the first two conditions of \eqref{eq:long-test} hold for $A\in\mathrm{GL}_r(\Q)$ if and only if $A$ is a rational linear combination of $A_1,\dots,A_n$, and this is decidable by linear algebra over $\Q$. Let $k=\dim_{\Q_p}(\Sigma/\Delta)$, and for $A\in\mathcal A$ let $\mathrm{tr}_\Sigma(A)\in\Q_p$ be the trace of the endomorphism of $\Sigma/\Delta$ induced by $A$. Let $\tau_i=\mathrm{tr}_\Sigma(A_i)$. The characteristic polynomial of the map induced by $A_i$ on $\Sigma/\Delta$ divides the characteristic polynomial of $A_i$, which has rational coefficients; so $\tau_i$ is a sum of roots of a rational polynomial, and it is algebraic over $\Q$. An element $\alpha$ of $\Q_p$ which is algebraic over $\Q$ is a computable $p$-adic number. Indeed, let $f\in\Z[X]$ be a non-zero integer multiple of its minimal polynomial, of degree $d$, and choose $c\geq0$ with $\beta=p^c\alpha\in\J_p$. Then $\beta$ is a simple root of $g(X)=p^{cd}f(p^{-c}X)\in\Z[X]$, and every $a\in\Z$ with $|a-\beta|_p<|g'(\beta)|_p$ satisfies $|g(a)|_p<|g'(a)|_p^2$. Fixing such an $a$, Hensel's lemma (Newton's iteration starting at $a$) yields approximations to $\beta$, and hence to $\alpha=p^{-c}\beta$, of any prescribed precision. Now let $A\in\mathrm{GL}_r(\Q)\cap\mathcal A$. For $1\leq j\leq k$ we have $A^j\in\mathcal A$, we compute the rational numbers $c_{j,i}$ with $A^j=\sum_ic_{j,i}A_i$, and $\mathrm{tr}_\Sigma(A^j)=\sum_ic_{j,i}\tau_i$. By Newton's identities, the determinant $\delta$ of the map induced by $A$ on $\Sigma/\Delta$ is a polynomial with rational coefficients in $\mathrm{tr}_\Sigma(A),\dots,\mathrm{tr}_\Sigma(A^k)$. So $\delta$ is a computable $p$-adic number, given together with a lower bound on its valuation computed from $A$. Since $A$ induces an automorphism of $\Sigma/\Delta$, we have $\delta\neq0$, and we find the $p$-adic valuation of $\delta$ by computing approximations of increasing precision until one of them determines it.

(b) By Lemma \ref{lem:long-action}, $\Lambda(X)=A\Lambda$. Suppose first that $A\Lambda=\Lambda$. Since $A$ is a $\Q_p$-linear automorphism of $\Q_p^r$, it maps the span $\Sigma$ of $\Lambda$ onto itself, and the largest subspace $\Delta$ contained in $\Lambda$ onto itself. The module $\Lambda/\Delta=(\Delta+\Lambda_0)/\Delta$ is a finitely generated torsion-free $\J_p$-module which spans $\Sigma/\Delta$, so it is free on a basis of the space $\Sigma/\Delta$. The map $\bar A$ induced by $A$ on $\Sigma/\Delta$ maps $\Lambda/\Delta$ onto itself, so the matrices of $\bar A$ and of $\bar A^{-1}$ in this basis have entries in $\J_p$, and $\det\bar A$ is a unit.

Now suppose that $A$ satisfies \eqref{eq:long-test} and that $B_m(X)=B_m(P_p)$ for all $m$. By Lemma \ref{lem:long-normal-use}(b), $\Lambda_0=\Lambda_0(X)\subseteq\Lambda(X)=A\Lambda$. Also $\Delta=A\Delta\subseteq A\Lambda$. Hence $\Lambda=\Delta+\Lambda_0\subseteq A\Lambda$, and $\bar A^{-1}$ maps the free module $\Lambda/\Delta$ into itself. Its matrix in a basis of $\Lambda/\Delta$ has entries in $\J_p$ and its determinant is a unit, so it is invertible over $\J_p$, and $\bar A^{-1}(\Lambda/\Delta)=\Lambda/\Delta$. As $\Delta\subseteq\Lambda\cap A\Lambda$, we conclude that $A\Lambda=\Lambda$.
\end{proof}

\subsection{Preparation}\label{sec:long-prep}

We collect three facts on $p$-groups. Parts (a) and (b) of the next lemma are standard (see \cite{Kap}); we include the short proofs, since we use the statements in exactly this form.

\begin{lemma}\label{lem:long-algebra}
\begin{enumerate}
\item If $N$ is a $p$-group and $N[p]\subseteq p^\omega N$, then $N$ is divisible.
\item Let $S$ be a subgroup of a $p$-group $T$ such that $S[p]\cap p^nT\subseteq p^nS$ for every $n<\omega$. Then $S$ is pure in $T$.
\item Let $\theta:\bar X\to\bar Y$ be a homomorphism of $p$-groups, where $p^\omega\bar X=0$. Suppose that for every $n<\omega$,
\begin{enumerate}[label=\textup{(\roman*)}]
\item if $x\in\bar X[p]\cap p^n\bar X$ and $\theta(x)\in p^{n+1}\bar Y$, then $x\in p^{n+1}\bar X$; and
\item $\bar Y[p]\cap p^n\bar Y\subseteq\theta(\bar X[p]\cap p^n\bar X)+p^{n+1}\bar Y$.
\end{enumerate}
Then $\theta$ is injective, $\theta(\bar X)$ is pure in $\bar Y$, and $\bar Y/\theta(\bar X)$ is divisible.
\end{enumerate}
\end{lemma}

\begin{proof}
(a) We show by induction on the order of $x\in N$ that $x\in p^\omega N$. This holds if $px=0$. Let $x$ have order $p^{k+1}$, $k\geq1$, and let $n<\omega$. By the induction hypothesis $px=p^{n+1}y$ for some $y\in N$. Then $x-p^ny\in N[p]\subseteq p^nN$, so $x\in p^nN$. Hence $N=p^\omega N$, and $N=pN$.

(b) We show by induction on the order of $x$ that $x\in S\cap p^nT$ implies $x\in p^nS$. For $px=0$ this is the hypothesis. Let $x=p^ng$ have order $p^{k+1}$, $k\geq1$. Then $px=p^{n+1}g$ has order $p^k$, so $px=p^{n+1}s$ for some $s\in S$ by the induction hypothesis. Now $x-p^ns=p^n(g-s)$ lies in $S[p]\cap p^nT\subseteq p^nS$, and $x\in p^nS$.

(c) Let $x\in\bar X[p]$, $x\neq0$. Since $p^\omega\bar X=0$, there is $n$ with $x\in p^n\bar X\setminus p^{n+1}\bar X$. Then $\theta(x)\in p^n\bar Y$, and $\theta(x)\notin p^{n+1}\bar Y$ by (i). In particular $\theta(x)\neq0$. So the kernel of $\theta$ has trivial socle, and $\theta$ is injective. Let $S=\theta(\bar X)$. If $\theta(x)\in S[p]\cap p^n\bar Y$ with $x\neq0$, then $x\in\bar X[p]$, and by what we have shown $x\in p^n\bar X$; so $\theta(x)\in p^nS$. By (b), $S$ is pure in $\bar Y$. Finally, let $y+S$ be an element of order $p$ of $\bar Y/S$. Then $py\in S\cap p\bar Y=pS$, say $py=ps$ with $s\in S$, and $y'=y-s\in\bar Y[p]$. By induction on $n$, (ii) gives $\bar Y[p]\subseteq S+(\bar Y[p]\cap p^n\bar Y)$ for every $n$: an element of $\bar Y[p]\cap p^n\bar Y$ is the sum of an element of $S[p]$ and an element of $p^{n+1}\bar Y$, and the latter has order at most $p$. Hence $y+S=y'+S\in p^n(\bar Y/S)$ for every $n$, and $\bar Y/S$ is divisible by (a).
\end{proof}

For a $p$-primary pair $(X,\chi_X)$ consider the property
\begin{equation}\label{eq:long-star}
p^{m-1}k\in p^mX\qquad\text{for every }m\geq1\text{ and every }k\in K_X[p^m].
\end{equation}

\begin{lemma}\label{lem:long-star}
Let $(X,\chi_X)$ be a $p$-primary pair with the property \eqref{eq:long-star}, let $m\geq1$, and let $g\in X[p^m]$ with $\chi_X(g)\in B_{m-1}(X)+pB_{m+1}(X)$. Then $p^{m-1}g\in p^mX$.
\end{lemma}

\begin{proof}
Choose $a_1\in X[p^{m-1}]$ and $a_2\in X[p^{m+1}]$ with $\chi_X(g)=\chi_X(a_1)+p\chi_X(a_2)$, and let $k=g-a_1-pa_2$. Then $k\in K_X[p^m]$ and $p^{m-1}g=p^{m-1}k+p^ma_2\in p^mX$.
\end{proof}

\begin{lemma}\label{lem:long-retract}
Let $Q$ be a computable $p$-group such that $p^aQ$ is a computable subset of $Q$ for every $a\geq1$, and let $E$ be a finite pure subgroup of $Q$. Then there is a computable homomorphism $\rho:Q\to E$ which is the identity on $E$.
\end{lemma}

\begin{proof}
Write $E=\bigoplus_{j\leq l}\langle x_j\rangle$, where $x_j$ has order $p^{a_j}$, and let $c_j:E\to\Z_{p^{a_j}}$ be the $j$-th coordinate. Since $E$ is pure, $E\cap p^{a_j}Q=p^{a_j}E$, and $c_j$ vanishes on this group. We use the following observation. Let $S\leq Q$ be a subgroup, $a\geq1$, and $h:S\to\Z_{p^a}$ a homomorphism that vanishes on $S\cap p^aQ$. Then $h$ extends to a homomorphism $Q\to\Z_{p^a}$. Indeed, $h$ induces a homomorphism of $(S+p^aQ)/p^aQ$ into $\Z_{p^a}\leq\Zpinf$, which extends to a homomorphism of $Q/p^aQ$ into the divisible group $\Zpinf$; its image is killed by $p^a$, so it is contained in $\Z_{p^a}$.

Let $E=S_0\leq S_1\leq\cdots$ be a computable sequence of finite subgroups with union $Q$. For each $j$ let $h_{j,0}=c_j$, and let $h_{j,n+1}$ be the first homomorphism $S_{n+1}\to\Z_{p^{a_j}}$ that extends $h_{j,n}$ and vanishes on $S_{n+1}\cap p^{a_j}Q$. It exists by the observation, applied to $h_{j,n}$, because every homomorphism $Q\to\Z_{p^{a_j}}$ vanishes on $p^{a_j}Q$; and it is found effectively, because $p^{a_j}Q$ is computable. Let $h_j=\bigcup_nh_{j,n}$ and $\rho(x)=\sum_jh_j(x)x_j$.
\end{proof}

By Lemmas \ref{lem:long-normal} and \ref{lem:long-basis} it suffices to prove Theorem \ref{thm:long} for a rational basis that is normalised at $p$. \emph{From now on we assume that $\bar b$ is normalised at $p$}, and we fix a computable pair $(Q,\psi)$ and an isomorphism of pairs $\alpha:(P_p,\chi_p)\to(Q,\psi)$. We write
\[
(Q_1,\chi_1)=(P_p,\chi_p),\qquad(Q_2,\chi_2)=(Q,\psi),\qquad G_1=G,\qquad G_2=G[p,Q_2],\qquad K_i=\ker\chi_i,
\]
and $B_m=B_m(Q_1)=B_m(Q_2)$. The groups $B_m$ are finite, and they are c.e.\ uniformly in $m$. Since $\alpha$ is an isomorphism of pairs, the modules $\Lambda$ and $\Lambda_0$ and the spaces $\Sigma$ and $\Delta$ are the same for $(Q_1,\chi_1)$ and for $(Q_2,\chi_2)$. We record what we know about these pairs.
\begin{enumerate}[label=\textup{(Q\arabic*)}]
\item\label{it:Q1} For $i=1,2$: $p^\omega Q_i$ is divisible, $\chi_i(p^\omega Q_i)=\bar\Delta$, $p^\omega Q_i\cap K_i=p^\omega K_i$, and $p^\omega K_i$ is divisible of infinite $p$-rank. For $i=1$ this holds by Lemma \ref{lem:long-normal-use}(a) and because $K_1\cong T_p(G)$ and $U_p(G)=D_p(G)$; for $i=2$ it follows via $\alpha$.
\item\label{it:Q2} For $i=1,2$ and every $a\geq1$, $p^aQ_i$ is a computable subset of $Q_i$. This is Lemma \ref{lem:fixed-powers}(b), applied to $(G_1,\bar b)$ and to $(G_2,\bar\epsilon)$; recall that $G_2$ is a computable copy of $G$, so it has finite rank and finite computable dimension.
\item\label{it:Q3} Let $(Y,\chi_Y)$ be a computable $p$-primary pair such that $G[p,Y]\cong G$. Then $p$ is a prime of the third kind for $G[p,Y]$, by the remark after the list of the three kinds of primes in Section \ref{sec:dimension} (Lemma \ref{lem:S12} gives $\mathrm{Pr}(G[p,Y],p)$). Hence $p^\omega K_Y$ is divisible of infinite $p$-rank, and $K_Y$ contains a c.e.\ divisible subgroup of infinite $p$-rank: by $\mathrm{Pr}(G[p,Y],p)$ there is a computable injective homomorphism of $\Zpinf^{(\omega)}$ into $G[p,Y]$, its image is contained in the $p$-primary component of the torsion subgroup, and the inverse of the torsion lift maps this component computably and isomorphically onto $K_Y$.
\item\label{it:Q4} For $m\geq1$ let $\mathcal I_m$ be the image of $\{p^{m-1}k:k\in K_1[p^m]\}$ in $V_{m-1}(Q_1)/V_m(Q_1)$. By Lemma \ref{lem:late-grades}, every $\mathcal I_m$ is finite, and there is $m_0$ such that $\mathcal I_m=0$ for all $m>m_0$.
\end{enumerate}

\begin{lemma}\label{lem:long-prep}
There are finite subgroups $E_1\leq K_1$ and $E_2=\alpha(E_1)\leq K_2$ and computable homomorphisms $\rho_i:Q_i\to E_i$ which are the identity on $E_i$, such that for $R_i=\ker\rho_i$ and $T_i=K_i\cap R_i$ the following hold for $i=1,2$.
\begin{enumerate}
\item $Q_i=E_i\oplus R_i$, $K_i=E_i\oplus T_i$, and $B_m(R_i)=B_m$ for all $m$.
\item The pair $(R_i,\chi_i|_{R_i})$ has the property \eqref{eq:long-star}.
\item $p^\omega R_i=p^\omega Q_i$ is divisible, $\chi_i(p^\omega R_i)=\bar\Delta$, and $p^\omega R_i\cap K_i=p^\omega T_i=p^\omega K_i$ is divisible of infinite $p$-rank.
\end{enumerate}
\end{lemma}

\begin{proof}
For $1\leq m\leq m_0$ choose elements $k_{m,1},\dots,k_{m,n_m}\in K_1[p^m]$ such that the classes of the elements $p^{m-1}k_{m,j}$ form a basis of $\mathcal I_m$ over $\F_p$, and let $E_1$ be the subgroup generated by all $k_{m,j}$. We claim that $E_1$ is the direct sum of the groups $\langle k_{m,j}\rangle$, that $k_{m,j}$ has order $p^m$, and that $E_1$ is pure in $Q_1$. Consider an element
\[
t=\sum_{m,j}c_{m,j}\,p^{m-1}k_{m,j}
\]
with integers $c_{m,j}$ not all divisible by $p$, and let $m_1$ be the least $m$ such that $p\nmid c_{m,j}$ for some $j$. The terms with $p\mid c_{m,j}$ vanish, because $p^mk_{m,j}=0$, and the terms with $m>m_1$ lie in $p^{m_1}Q_1$; so $t\in V_{m_1-1}(Q_1)$, and its class in $V_{m_1-1}(Q_1)/V_{m_1}(Q_1)$ is a non-trivial combination of the basis of $\mathcal I_{m_1}$, and
\begin{equation}\label{eq:long-E-height}
t\notin p^{m_1}Q_1.
\end{equation}
In particular $t\neq0$; so $k_{m,j}$ has order $p^m$. Suppose that $\sum_{m,j}a_{m,j}k_{m,j}=0$ and that not all terms $a_{m,j}k_{m,j}$ are zero. Let $p^o$ be the largest order of a term. Multiplying by $p^{o-1}$ we obtain a relation $t=0$ with $t$ as above (the terms of order $p^o$ become $c_{m,j}p^{m-1}k_{m,j}$ with $p\nmid c_{m,j}$, and the others vanish), which contradicts \eqref{eq:long-E-height}. So the sum is direct, and every non-zero element $t$ of $E_1[p]$ has the form above. If such a $t$ lies in $p^nQ_1$, then $n\leq m_1-1$ by \eqref{eq:long-E-height}, and $t\in p^{m_1-1}E_1\subseteq p^nE_1$. By Lemma \ref{lem:long-algebra}(b), $E_1$ is pure in $Q_1$.

Let $E_2=\alpha(E_1)$; it is a finite pure subgroup of $Q_2$ contained in $K_2$. By \ref{it:Q2} and Lemma \ref{lem:long-retract} there are computable homomorphisms $\rho_i:Q_i\to E_i$ which are the identity on $E_i$.

(a) Clearly $Q_i=E_i\oplus R_i$, and $K_i=E_i\oplus T_i$ because $E_i\leq K_i$. Since $Q_i[p^m]=E_i[p^m]\oplus R_i[p^m]$ and $\chi_i$ vanishes on $E_i$, we get $B_m(R_i)=B_m(Q_i)=B_m$.

(b) Let $m\geq1$ and $k\in T_i[p^m]$. The class of $p^{m-1}k$ in $V_{m-1}(Q_i)/V_m(Q_i)$ lies in $\mathcal I_m$ if $i=1$, and in the image of $\mathcal I_m$ under the map induced by $\alpha$ if $i=2$. This group is zero if $m>m_0$, and otherwise it is spanned by the classes of the elements $p^{m-1}k_{m,j}$ or $p^{m-1}\alpha(k_{m,j})$, respectively, which lie in $E_i$. Hence $p^{m-1}k=e+p^mx$ for some $e\in E_i$ and $x\in Q_i$. Applying the projection $\mathrm{id}-\rho_i$ of $Q_i$ onto $R_i$, we get $p^{m-1}k=p^m(x-\rho_i(x))\in p^mR_i$.

(c) Since $E_i$ is finite, $p^\omega Q_i=p^\omega R_i$ and $p^\omega K_i=p^\omega T_i$. The rest is \ref{it:Q1}.
\end{proof}

We identify $E_1$ and $E_2$ with one finite group $E$ via $\alpha$, and regard $E$ as a $p$-primary pair with the character $0$.

We shall apply Theorem \ref{thm:dense} several times, to various computable copies of $G$, in the following form.

\begin{lemma}\label{lem:long-dense}
Let $(Y,\chi_Y)$ be a computable $p$-primary pair such that $G[p,Y]\cong G$ and $B_m(Y)=B_m$ for all $m$. Let $L\leq Y$ be a c.e.\ subgroup such that $L$ is pure in $Y$, $Y/L$ is divisible, $B_m(L)=B_m$ for all $m$, and $L\cap K_Y$ contains a divisible subgroup of infinite $p$-rank. Then $G[p,L]$ is computably isomorphic to $G[p,Y]$. The last hypothesis holds if $G[p,L]\cong G$.
\end{lemma}

\begin{proof}
The group $G[p,Y]$ is a computable copy of $G$, so it has finite rank and finite computable dimension, and $p$ is a prime of the third kind for it, by \ref{it:Q3}. The $p$-primary pair of $(G[p,Y],\bar\epsilon)$ is $(Y,\chi_Y)$, and $\chi_Y(L[p^m])=B_m=\chi_Y(Y[p^m])$ for every $m\geq1$. So the hypotheses of Theorem \ref{thm:dense} hold for the group $G[p,Y]$, its basis $\bar\epsilon$ and the subgroup $L$, and the theorem gives the conclusion. If $G[p,L]\cong G$, then by \ref{it:Q3}, applied to the computable pair that represents $L$, the group $K_L=L\cap K_Y$ contains a divisible subgroup of infinite $p$-rank.
\end{proof}

\subsection{A complement of the first Ulm subgroup}\label{sec:long-complement}

In the last case of the verification we shall need a complement of $p^\omega C$ in the group $C$ that we build, and we need finite approximations to it during the construction, before we know that $p^\omega C$ is divisible. A complement exists because a divisible subgroup is a direct summand; the point of the next lemma is its complexity and the uniformity of the approximations.

\begin{lemma}\label{lem:long-complement}
There is an algorithm that computes, from a number $i$ and the table of a finite $p$-group $Q$ whose domain is an initial segment of $\omega$, an element $\lambda_Q(i)\in Q$, with the following property. Let $C$ be a $p$-group with domain $\omega$ which is the union of a computable sequence $C_0\leq C_1\leq\cdots$ of finite groups whose domains are initial segments of $\omega$, and let $\lambda(i,s)=\lambda_{C_s}(i)$. Then:
\begin{enumerate}
\item $\lambda(i)=\lim_s\lambda(i,s)$ exists for every $i$, and the subgroup $L$ of $C$ generated by $\{\lambda(i):i\in\omega\}$ is c.e.\ in $\emptyset'$.
\item If $p^\omega C$ is divisible, then $C=L\oplus p^\omega C$.
\end{enumerate}
\end{lemma}

\begin{proof}
Let $\mathcal D=\{(x,a):x\in p^aC\}$ and $U=p^\omega C$. We first describe a procedure which enumerates a subset of $C$, using the operation of $C$ and an oracle for $\mathcal D$. It works at levels $k=1,2,\dots$, which are dovetailed, and $L_k$ denotes the subgroup generated by the elements enumerated at the levels $\leq k$.

\emph{Level $1$.} For each $j$ such that $pj=0$ in $C$, let $A_j$ be the finite subgroup generated by the numbers $i<j$ with $pi=0$. The procedure searches for $a$ such that $(j-c,a)\notin\mathcal D$ for all $c\in A_j$. If it finds one, it enumerates $j$.

\emph{Level $k+1$.} The procedure enumerates $L_k$, and it lists the elements $y\in C$ with $p^{k+1}y=0$ such that $py$ has appeared in $L_k$, in the order in which they are found. When a new element $y$ is listed, it is enumerated if $p^ky$ is not in the subgroup generated by the elements $p^ky'$, for the elements $y'$ enumerated earlier at this level.

Suppose that $U$ is divisible. We show that $C[p^k]=L_k\oplus U[p^k]$ for every $k\geq1$; then $L=\bigcup_kL_k$ satisfies $C=L\oplus U$. At level $1$, the number $j$ is enumerated if and only if $j\in C[p]$ and $j\notin A_j+U$: if no $a$ is found, then for every $a$ there is $c\in A_j$ with $j-c\in p^aC$, and since $A_j$ is finite, one $c$ works for infinitely many $a$, so $j-c\in U$; the converse is clear. If a non-trivial combination of enumerated elements lies in $U$, then the largest $j$ that occurs in it lies in $A_j+U$, which is not the case. And every $j\in C[p]$ lies in $L_1+U$: by induction on $j$, either $j$ is enumerated, or $j\in A_j+U\subseteq L_1+U$. So $C[p]=L_1\oplus U[p]$. Now let $C[p^k]=L_k\oplus U[p^k]$, and let $y_1,y_2,\dots$ be the elements enumerated at level $k+1$; so $py_l\in L_k$, the elements $p^ky_l=p^{k-1}(py_l)$ lie in $L_k$, and they are linearly independent over $\F_p$. Let $x=\ell+\sum_la_ly_l\in U$ with $\ell\in L_k$; we may assume that $0\leq a_l<p$. Then $p^kx=\sum_la_lp^ky_l\in L_k\cap U=0$, so all $a_l$ are $0$, and $x=\ell\in L_k\cap U=0$. Thus $L_{k+1}\cap U=0$. Let $x\in C[p^{k+1}]$. Then $px=\ell+u$ with $\ell\in L_k$ and $u\in U[p^k]$, and $u=ph$ for some $h\in U[p^{k+1}]$, because $U$ is divisible. The element $y=x-h$ satisfies $p^{k+1}y=0$ and $py=\ell\in L_k$, so it is listed at level $k+1$, and whether or not it is enumerated, $p^ky=\sum_la_lp^ky_l$ for some integers $a_l$. Then $y-\sum_la_ly_l\in C[p^k]=L_k\oplus U[p^k]$, and $x\in L_{k+1}+U[p^{k+1}]$.

Now fix an oracle machine that carries out this procedure in steps $0,1,2,\dots$, such that at each step it asks at most one question, either about a value of the operation of $C$ or about membership in $\mathcal D$, and enumerates at most one element. For a finite $p$-group $Q$ whose domain is an initial segment of $\omega$, run the machine with the operation of $Q$ and with $\mathcal D_Q=\{(x,a):x\in p^aQ\}$ in place of $\mathcal D$, and stop it as soon as a question mentions an element that is not in $Q$. Let $\lambda_Q(i)$ be the element enumerated at step $i$ of this run, and let $\lambda_Q(i)$ be the zero element of $Q$ if there is none. Let $C$ and $C_s$ be as in the statement. The first $i+1$ steps of the run on $C$ with oracle $\mathcal D$ ask finitely many questions. For all sufficiently large $s$, the numbers involved lie in $C_s$, where the operation is that of $C$, and the answers about $\mathcal D$ are the same for $\mathcal D_{C_s}$: if $x\in p^aC$, then $x\in p^aC_s$ for all large $s$, and if $x\notin p^aC$, then $x\notin p^aC_s$ for all $s$. So for large $s$ the first $i+1$ steps of the run on $C_s$ coincide with those of the run on $C$, and $\lambda(i)=\lim_s\lambda(i,s)$ is the element enumerated at step $i$ of the run on $C$, or $0$. Hence $\{\lambda(i):i\in\omega\}$ is, up to the element $0$, the set enumerated by the procedure; it is c.e.\ in $\mathcal D$, and $\mathcal D$ is computable in $\emptyset'$, as $C$ is a computable group. So this set and the subgroup $L$ that it generates are c.e.\ in $\emptyset'$. This proves (a), and (b) was shown above.
\end{proof}

\subsection{The construction}\label{sec:long-construction}

We keep the notation of Lemma \ref{lem:long-prep}; the characters of $R_1$ and $R_2$ are the restrictions of $\chi_1$ and $\chi_2$. Let $\varkappa$ be the computable dimension of $G$. We fix computable groups $G^1=G,G^2,\dots,G^\varkappa$ such that every computable copy of $G$ is computably isomorphic to exactly one of them, and rational bases $\bar b^i=(b^i_1,\dots,b^i_r)$ of $G^i$, with $\bar b^1=\bar b$. The superscripts distinguish these groups from the groups $G_1=G$ and $G_2=G[p,Q_2]$ of Section \ref{sec:long-prep}: we have $G^1=G_1$, but $G^2$ and $G_2$ are different groups in general.

We build a computable $p$-primary pair $(C,\chi_C)$ with domain $\omega$ as the union of finite groups $C_0\leq C_1\leq\cdots$ whose domains are initial segments of $\omega$; new elements always receive the least unused numbers, and the operation and the character are never changed once they are defined. We let
\[
X=E\oplus C,\qquad\chi_X=0\oplus\chi_C,\qquad X_s=E\oplus C_s,
\]
and we consider the computable group $G[p,X]$ with its rational basis $\bar\epsilon$. At the beginning of stage $s$ we have homomorphisms $f_{1,s}:C_s\to R_1$ and $f_{2,s}:C_s\to R_2$ and elements $h_{j,s}\in C_s$ for $j<s$ such that
\begin{equation}\label{eq:long-inv}
\chi_i\circ f_{i,s}=\chi_C\ (i=1,2),\qquad f_{1,s}(h_{j,s})=y_j,\qquad h_{j,s}\text{ and }y_j\text{ have the same order}\ (j<s),
\end{equation}
where $y_0,y_1,\dots$ is a fixed computable enumeration of $R_1$. We call $h_{j,s}$ the \emph{representative} of $y_j$ at stage $s$. The maps $f_{i,s}$ need not be injective.

\emph{Candidates.} A \emph{candidate} is a triple $(i,e',A)$ with $1\leq i\leq\varkappa$, $e'\in\omega$ and $A\in\mathrm{GL}_r(\Q)$. We fix a computable numbering of the candidates by the natural numbers and identify a candidate with its number. We say that the candidate $e=(i,e',A)$ \emph{is an isomorphism} if $\varphi_{e'}$ is an isomorphism of $G^i$ onto $G[p,X]$ and the rational coordinates of $\varphi_{e'}(b^i_l)$ with respect to $\bar\epsilon$ are $Ae_l$, for $l=1,\dots,r$. The length function $\ell(e,s)$ is defined as in Section \ref{sec:frame}, with $G^i$ in place of $C_i$, with $G[p,X]$ in place of $B$, and with the condition that the component in $X$ of the first coordinate lies in $X_s$ in place of the condition $y\in P'_s$; in addition, $\ell(e,s)=0$ unless $\varphi_{e'}$ converges within $s$ steps on $b^i_1,\dots,b^i_r$ to elements of this kind whose second coordinates are $Ae_1,\dots,Ae_r$. Let $\ell^*(e,s)=\max_{t\leq s}\ell(e,t)$. This is computed from $X_s$, it is non-decreasing in $s$, and, as in Section \ref{sec:frame}, it is unbounded if and only if $e$ is an isomorphism. Indeed, if $\ell^*(e,s)$ is unbounded, then $\varphi_{e'}$ is total, injective, additive and onto, and it converges on $b^i_1,\dots,b^i_r$ to elements with rational coordinates $Ae_1,\dots,Ae_r$; conversely, if $e$ is an isomorphism, then the additional condition holds from some stage on, and $\ell(e,s)$ is unbounded because every element of $X$ lies in $X_s$ for large $s$. The candidate $(i,e',A)$ is \emph{of class} II if $i=1$ and $A$ satisfies \eqref{eq:long-test}, and \emph{of class} I otherwise. By Lemma \ref{lem:long-test}(a), the class of a candidate is computable. For a candidate $e$ of class II let
\[
d_e(s)=\max\bigl(\{e\}\cup\{\ell^*(c,s):c<e,\ c\text{ of class I}\}\bigr).
\]

\emph{Notation.} For a finite group $C'$ of the construction and $j\in\omega$, let $I_j$ be the subgroup of $C'$ generated by its elements $x<j$, and let $I_j^+=I_j+\langle h_l:l<j\rangle$, where $h_l$ is the current representative of $y_l$, if it is defined. Let $\lambda(i,s)=\lambda_{C_s}(i)$ be the function of Lemma \ref{lem:long-complement} for the sequence $(C_s)$.

\emph{Stage $s$.} Let $C_0=0$. Stage $s$ has two steps.

\emph{Step 1} (a representative for $y_s$). If $y_s=0$, let $C'=C_s$ and $h_s=0$. Otherwise let $p^k$ be the order of $y_s$, and let $C'=C_s\oplus\langle h_s\rangle$, where $h_s$ is a new element of order $p^k$. Put $\chi_C(h_s)=\chi_1(y_s)$ and $f_1(h_s)=y_s$, and let $f_2(h_s)$ be the first element $y'\in R_2[p^k]$ with $\chi_2(y')=\chi_1(y_s)$. The maps $f_i$ on $C'$ extend $f_{i,s}$, and the representatives $h_j=h_{j,s}$, $j<s$, are kept.

\emph{Step 2} (a move). A pair $(m,t)$ with $m\geq1$ and $t\in C'$ \emph{requires attention} if $pt=0$, $t\notin p^mC'$, and $t=p^{m-1}g$ for some $g\in C'$ with $\chi_C(g)=0$. If $p^b$ is the exponent of $C'$, then a pair $(m,t)$ requiring attention has $m\leq b$, because $t\neq0$ (as $t\notin p^mC'$) and $t=p^{m-1}g$; so whether some pair requires attention is decided by a finite search. If no pair requires attention, let $C_{s+1}=C'$, $f_{i,s+1}=f_i$ and $h_{j,s+1}=h_j$ for $j\leq s$. Otherwise choose the pair $(m,t)$ with the least code, under a fixed computable coding of pairs of numbers, that requires attention, and the least $g$ as above, and proceed as follows.
\begin{enumerate}[label=\textup{(\alph*)}]
\item\label{it:M1} Let $j_0$ be the least $j$ with $t\in I_j+p^mC'$.
\item\label{it:M2} A candidate $e$ is \emph{eligible} if $e\leq s$, $e$ is of class II,
\begin{equation}\label{eq:long-eligible}
\ell^*(e,s)\geq\max(m,j_0)\qquad\text{and}\qquad t\notin I^+_{d_e(s)}+p^mC'.
\end{equation}
If there is an eligible candidate, let $e$ be the least one; we make a \emph{move of kind} II \emph{with parameter} $d_e(s)$, \emph{chosen by} $e$, and we put $(i,i')=(2,1)$ and $S=I^+_{d_e(s)}$. Otherwise we make a \emph{move of kind} I and put $(i,i')=(1,2)$. In this case, if $j_0>m$, let $S=I_{j_0-1}$; and if $j_0\leq m$, let $S=\langle\lambda(0,s),\dots,\lambda(n-1,s)\rangle$ for the largest $n\leq s$ such that $t\notin\langle\lambda(0,s),\dots,\lambda(n-1,s)\rangle+p^mC'$.
\item\label{it:M3} Let $\psi:C'\to\Z_{p^m}$ be the first homomorphism with $\psi(S)=0$ and $\psi(t)=p^{m-1}+p^m\Z$.
\item\label{it:M4} Let $w_i$ be the first element of $R_i$ with $p^mw_i=f_i(t)$. Let $w_{i'}$ be the first element of $R_{i'}[p^{m+1}]$ with $\chi_{i'}(w_{i'})=\chi_i(w_i)$. Let $a$ be the first element of $R_{i'}[p^{m-1}]$ with $\chi_{i'}(a)=\chi_{i'}(pw_{i'}-f_{i'}(g))$, and let
\[
u=pw_{i'}-f_{i'}(g)-a.
\]
\item\label{it:M5} Let $C''=C'+\langle z\rangle$, where $z$ is a new element with the single new relation $p^mz=t$; so every element of $C''$ is uniquely of the form $x+cz$ with $x\in C'$ and $0\leq c<p^m$. Put $\chi_C(z)=\chi_i(w_i)$. On the side $i$ the map $f_i$ is not changed on $C'$, and $f_i(z)=w_i$. On the side $i'$ the new map is
\begin{equation}\label{eq:long-shear}
x\mapsto f_{i'}(x)+\psi(x)u\quad(x\in C'),\qquad z\mapsto w_{i'}.
\end{equation}
\item\label{it:M6} After a move of kind I, let $C_{s+1}=C''$ and $h_{j,s+1}=h_j$ for $j\leq s$. After a move of kind II, let $C_{s+1}=C''\oplus\langle v\rangle$, where $v$ is a new element of order $p^m$; put $\chi_C(v)=0$, let the new maps send $v$ to $u\in R_1$ and to $0\in R_2$, respectively, and let
\begin{equation}\label{eq:long-newrep}
h_{j,s+1}=h_j-\psi(h_j)v\qquad(j\leq s).
\end{equation}
\end{enumerate}
The maps $f_{1,s+1}$ and $f_{2,s+1}$ are the maps on $C_{s+1}$ just defined. This ends the construction. We say that the move is made \emph{on $(m,t)$}; so a move of kind I changes only $f_2$ on the elements of $C'$, a move of kind II changes only $f_1$ and the representatives, and in both cases the change of the map on $x\in C'$ is $\psi(x)u$.

\subsection{Verification}\label{sec:long-verification}

Lemmas \ref{lem:long-defined}, \ref{lem:long-C} and \ref{lem:long-count} hold without any assumption on the candidates. Lemma \ref{lem:long-first} rules out the first two cases of the plan at the beginning of this section. In both of them the hypothesis of Lemma \ref{lem:long-f1} holds, so the maps $f_{1,s}$ converge pointwise and $G[p,X]$ is a computable copy of $G$. If no candidate is an isomorphism, this copy is computably isomorphic to none of $G^1,\dots,G^\varkappa$, which is impossible. If the least candidate that is an isomorphism is of class I, then the limit of the maps $f_{1,s}$ is computable, Lemma \ref{lem:long-dense} shows that $G[p,X]$ is computably isomorphic to $G^1$, and it follows that this candidate is of class II after all. In the remaining case, where the least such candidate is of class II, the maps $f_{2,s}$ converge on the subgroup $L$ of Lemma \ref{lem:long-complement} (Lemma \ref{lem:long-stable}), and on all of $C$ they converge modulo $p^nT_2$ for every $n$, with a computable modulus (Lemma \ref{lem:long-modulus}). Lemmas \ref{lem:long-approx}--\ref{lem:long-theta} and the argument after them use this to show that $G[p,X]$ is computably isomorphic to $G_2$.

\begin{lemma}\label{lem:long-defined}
All searches of the construction terminate, and \eqref{eq:long-inv} holds at every stage. Moreover, at a move on $(m,t)$ we have $j_0\geq1$, the element $u$ lies in $T_{i'}[p^m]$ and satisfies
\begin{equation}\label{eq:long-u}
p^{m-1}u=p^mw_{i'}-f_{i'}(t),
\end{equation}
and after the move $t\in p^mC_{s+1}$. A move of kind II with parameter $d$ does not change $f_1(x)$ for $x\in I_d$, nor the representatives $h_l$ with $l<d$.
\end{lemma}

\begin{proof}
By induction on $s$. In Step 1, $\chi_1(y_s)\in B_k(R_1)=B_k=B_k(R_2)$ by Lemma \ref{lem:long-prep}(a), so $y'$ exists; the extended maps are homomorphisms, because $y_s$ and $y'$ have order dividing $p^k$, and they commute with the characters.

Consider Step 2, with $(m,t)$ and $g$. Since $t\notin p^mC'$ and $I_0=0$, we have $j_0\geq1$, and $j_0$ exists because $I_j=C'$ for large $j$. In each case of \ref{it:M2} we have $t\notin S+p^mC'$: for $S=I^+_{d_e(s)}$ by \eqref{eq:long-eligible}, for $S=I_{j_0-1}$ by the choice of $j_0$, and in the last case by the choice of $n$, where $n=0$ is possible because $t\notin p^mC'$. Hence $t+(S+p^mC')$ has order $p$ in $C'/(S+p^mC')$. The homomorphism of the subgroup generated by this element into $\Zpinf$ that sends it to $p^{-1}+\Z$ extends to $C'/(S+p^mC')$, and its image is killed by $p^m$; identifying $\Zpinf[p^m]$ with $\Z_{p^m}$ we obtain $\psi$ as in \ref{it:M3}.

For \ref{it:M4}, note that $p^mg=pt=0$ and $\chi_C(g)=0$, so $f_i(g)\in T_i[p^m]$ by \eqref{eq:long-inv}. By Lemma \ref{lem:long-prep}(b), $f_i(t)=p^{m-1}f_i(g)\in p^mR_i$, so $w_i$ exists, and $p^{m+1}w_i=f_i(pt)=0$. Thus $\chi_i(w_i)\in B_{m+1}$, and $w_{i'}$ exists by Lemma \ref{lem:long-prep}(a). The element $pw_i-f_i(g)$ is killed by $p^{m-1}$, since $p^mw_i=f_i(t)=p^{m-1}f_i(g)$; so its character lies in $B_{m-1}$. The element $pw_{i'}-f_{i'}(g)$ of $R_{i'}$ has the same character, namely $p\chi_i(w_i)$, because $\chi_C(g)=0$. Hence $a$ exists. Now $\chi_{i'}(u)=0$, and $p^{m-1}u=p^mw_{i'}-p^{m-1}f_{i'}(g)-p^{m-1}a=p^mw_{i'}-f_{i'}(t)$, which is \eqref{eq:long-u}; and $p^mu=p^{m+1}w_{i'}-f_{i'}(pt)=0$. So $u\in T_{i'}[p^m]$.

In \ref{it:M5}, the group $C''$ is the quotient of $C'\oplus\Z_{p^{m+1}}$ by the subgroup generated by $(-t,p^m)$, which meets $C'$ trivially because $t$ has order $p$; so $C'\leq C''$ and $p^mz=t$. The character is well defined on $C''$, because $p^m\chi_i(w_i)=\chi_i(f_i(t))=\chi_C(t)$. On the side $i$ the new map is a homomorphism, because $p^mw_i=f_i(t)$. On the side $i'$, the map $x\mapsto f_{i'}(x)+\psi(x)u$ is a homomorphism of $C'$, as $p^mu=0$; it sends $t$ to $f_{i'}(t)+p^{m-1}u=p^mw_{i'}$ by \eqref{eq:long-u}, so \eqref{eq:long-shear} defines a homomorphism of $C''$. Both new maps commute with the characters, because $\chi_{i'}(u)=0$ and $\chi_{i'}(w_{i'})=\chi_i(w_i)=\chi_C(z)$. In \ref{it:M6}, the maps are extended to the new direct summand $\langle v\rangle$ by $v\mapsto u$ and $v\mapsto0$; this is possible as $p^mu=0$, and $\chi_1(u)=0=\chi_C(v)$.

It remains to check the representatives. After Step 1 we have $f_1(h_s)=y_s$, and $h_s$ and $y_s$ have the same order. A move of kind I changes neither $f_1$ on $C'$ nor the representatives. After a move of kind II, the new map $f_1'$ satisfies $f_1'(h_j-\psi(h_j)v)=f_1(h_j)+\psi(h_j)u-\psi(h_j)u=y_j$. The order of $\psi(h_j)v$ is the order of $\psi(h_j)$ in $\Z_{p^m}$, which divides the order of $h_j$; so $h_j-\psi(h_j)v$ has the same order as $h_j$, since $C_{s+1}=C''\oplus\langle v\rangle$. This proves \eqref{eq:long-inv} for $s+1$. Finally, in a move of kind II with parameter $d$ the map $\psi$ vanishes on $I_d^+$, which contains $I_d$ and the elements $h_l$, $l<d$.
\end{proof}

\begin{lemma}\label{lem:long-C}
\begin{enumerate}
\item $(C,\chi_C)$ is a computable $p$-primary pair with domain $\omega$, and $G[p,X]$ is a computable group.
\item $B_m(C)=B_m(X)=B_m$ for all $m$. Hence $\Lambda_0(X)=\Lambda_0$, $\Lambda(X)\subseteq\Sigma$ and $p^\omega X\cap K_X=p^\omega K_X$.
\item The pair $(C,\chi_C)$ has the property \eqref{eq:long-star}.
\end{enumerate}
\end{lemma}

\begin{proof}
(a) The group $R_1$ is infinite, because $Q_1$ is infinite ($K_1$ is isomorphic to $T_p(G)$, which contains $D_p(G)$, of infinite $p$-rank) and $E_1$ is finite. So infinitely many stages add a new element in Step 1, and the domain of $C$ is $\omega$. The operation and the character are computable, because they are never changed.

(b) Let $x\in C[p^m]$, say $x\in C_s$. Then $\chi_C(x)=\chi_1(f_{1,s}(x))\in B_m(R_1)=B_m$. Conversely, a non-zero element of $B_m=B_m(R_1)$ is $\chi_1(y_j)$ for some $y_j\in R_1[p^m]$, $y_j\neq0$, and the element $h_j$ adjoined in Step 1 of stage $j$ has the same order as $y_j$ and the character $\chi_1(y_j)$. So $B_m(C)=B_m$, and $B_m(X)=B_m(C)$ because the character of $X$ vanishes on $E$. The rest follows from Lemma \ref{lem:long-normal-use}(b).

(c) Let $m\geq1$ and $k\in K_C[p^m]$, let $t=p^{m-1}k$, and suppose that $t\notin p^mC$. Then $t\neq0$, and the pair $(m,t)$ requires attention at all sufficiently large stages. When a move is made on a pair $(m',t')$, then $t'\in p^{m'}C_{s+1}$ by Lemma \ref{lem:long-defined}, so this pair never requires attention again. Only finitely many pairs have a smaller code than $(m,t)$, so at some stage $(m,t)$ is the pair of least code that requires attention, and the move made on it gives $t\in p^mC$. This is a contradiction.
\end{proof}

\begin{lemma}\label{lem:long-count}
For every $n$, only finitely many moves are made on pairs $(m,t)$ with $\max(m,j_0)\leq n$.
\end{lemma}

\begin{proof}
Let $s_0$ be a stage such that all numbers $x<n$ lie in $C_{s_0}$; from this stage on, $I_n$ is a fixed finite subgroup of $C$. Consider a move at a stage $s\geq s_0$ on a pair $(m,t)$ with $\max(m,j_0)\leq n$. Then $t\in I_{j_0}+p^mC'\subseteq I_n+p^mC'$, say $t=x+p^mc$ with $x\in I_n$ and $c\in C'$. Since $t\notin p^mC'$, we have $x\notin p^mC_s$; and $x\in p^mC_{s+1}$, because $t\in p^mC_{s+1}$. So the set $I_n\cap p^mC_s$ increases properly at this stage. For each $m\leq n$ this happens at most $|I_n|$ times.
\end{proof}

\begin{lemma}\label{lem:long-f1}
Suppose that for every $j$ there is a stage after which every move of kind II has a parameter $\geq j$. Then:
\begin{enumerate}
\item For every $x\in C$ and every $j$ the limits $f(x)=\lim_sf_{1,s}(x)$ and $h_j=\lim_sh_{j,s}$ exist. The map $f:C\to R_1$ is a homomorphism with $\chi_1\circ f=\chi_C$, and $f(C[p^k])=R_1[p^k]$ for every $k$.
\item $N=\ker f$ is a divisible subgroup of $K_C$, and $C=N\oplus C^\circ$ for a subgroup $C^\circ$ which $f$ maps isomorphically onto $R_1$.
\item $(X,\chi_X)\cong(Q_1,\chi_1)$. Hence $G[p,X]\cong G$ and $\Lambda(X)=\Lambda$.
\end{enumerate}
\end{lemma}

\begin{proof}
(a) The value $f_{1,s}(x)$, once defined, and the representative $h_{j,s}$ are changed only by moves of kind II, and by Lemma \ref{lem:long-defined} only by those with a parameter $\leq x$, or $\leq j$, respectively. By hypothesis there are only finitely many such moves. So the limits exist. For $x,x'\in C$, at all large stages $f_{1,s}$ takes its final values on $x$, $x'$ and $x+x'$; so $f$ is a homomorphism, and $\chi_1\circ f=\chi_C$ by \eqref{eq:long-inv}. Also by \eqref{eq:long-inv}, $f(h_j)=y_j$ and $h_j$ has the same order as $y_j$. As every element of $R_1$ is some $y_j$, we get $R_1[p^k]\subseteq f(C[p^k])$, and the other inclusion is clear.

(b) Since $\chi_C=\chi_1\circ f$, we have $N\leq K_C$. We show that $N$ is pure in $C$. Let $x\in C$ with $p^ax\in N$. Then $f(x)\in R_1[p^a]$, so by (a) there is $x'\in C[p^a]$ with $f(x')=f(x)$. Now $x-x'\in N$ and $p^a(x-x')=p^ax$. Next we show that $N[p]\subseteq p^\omega C$. Let $t\in N[p]$, $t\neq0$, and suppose that $t\in p^{m-1}C\setminus p^mC$ for some $m\geq1$, say $t=p^{m-1}g$. Then $g\in C[p^m]$ and $p^{m-1}f(g)=f(t)=0$, so $\chi_C(g)=\chi_1(f(g))\in B_{m-1}(R_1)=B_{m-1}(C)$. By Lemma \ref{lem:long-C}(c) and Lemma \ref{lem:long-star}, $t=p^{m-1}g\in p^mC$, a contradiction. Hence $N[p]\subseteq N\cap p^\omega C=p^\omega N$, by purity, and $N$ is divisible by Lemma \ref{lem:long-algebra}(a). A divisible subgroup is a direct summand, so $C=N\oplus C^\circ$ for some $C^\circ$; the restriction of $f$ to $C^\circ$ is injective, and it is onto $R_1$ because $f(C)=R_1$.

(c) By (b), and since $f$ commutes with the characters, $(X,\chi_X)$ is isomorphic to the direct sum of $(E\oplus R_1,0\oplus\chi_1)=(Q_1,\chi_1)$ and the countable divisible group $N$ with the character $0$. By \ref{it:Q1}, $Q_1=p^\omega K_1\oplus Q'$ for some subgroup $Q'$, where $p^\omega K_1\leq K_1$ is divisible of infinite $p$-rank. As $p^\omega K_1\oplus N\cong p^\omega K_1$, we obtain $(X,\chi_X)\cong(Q_1,\chi_1)$. The last sentence follows from Lemma \ref{lem:pair}(b) and the definition of $\Lambda(X)$.
\end{proof}

\begin{lemma}\label{lem:long-first}
Some candidate is an isomorphism, and the least candidate $e_*$ that is an isomorphism is of class II.
\end{lemma}

\begin{proof}
Every move of kind II chosen by a candidate $e$ has the parameter $d_e(s)\geq e$, and it is made on a pair with $\max(m,j_0)\leq\ell^*(e,s)$, by \eqref{eq:long-eligible}. So, by Lemma \ref{lem:long-count}, a candidate that is not an isomorphism chooses only finitely many moves.

Suppose that no candidate is an isomorphism. Then for every $j$ only finitely many moves of kind II have a parameter less than $j$, since these are chosen by candidates $e<j$. By Lemma \ref{lem:long-f1}, $G[p,X]$ is a computable copy of $G$. So there are $i\leq\varkappa$ and a computable isomorphism $\varphi_{e'}:G^i\to G[p,X]$. Let $A$ be the rational matrix whose columns are the rational coordinates of $\varphi_{e'}(b^i_1),\dots,\varphi_{e'}(b^i_r)$; it is invertible, because these elements form a rational basis of $G[p,X]$. Then the candidate $(i,e',A)$ is an isomorphism, a contradiction.

Now suppose that $e_*=(i,e',A)$ is of class I. Fix a stage $s_0$ after which no move is chosen by a candidate $e<e_*$. Every move of kind II at a stage $s\geq s_0$ is chosen by a candidate $e>e_*$ of class II, and its parameter is $d_e(s)\geq\ell^*(e_*,s)$. Since $\ell^*(e_*,s)$ is unbounded, the hypothesis of Lemma \ref{lem:long-f1} holds; let $f$, $N$ and $C^\circ$ be as there. The map $f$ is computable: given $x\in C$, find a stage $s\geq s_0$ with $x\in C_s$ and $\ell^*(e_*,s)>x$; every move of kind II at a stage $\geq s$ has a parameter greater than $x$, so $f(x)=f_{1,s}(x)$ by Lemma \ref{lem:long-defined}. Hence $N=\ker f$ is a computable subgroup of $C$.

We define a computable homomorphism $\varrho:C\to N$ which is the identity on $N$, as the union of homomorphisms $\varrho_s:C_s\to N$ which are the identity on $C_s\cap N$. Given $\varrho_s$, the map $x+y\mapsto\varrho_s(x)+y$ ($x\in C_s$, $y\in C_{s+1}\cap N$) is a well-defined homomorphism of $C_s+(C_{s+1}\cap N)$ into $N$, because $\varrho_s$ is the identity on $C_s\cap N$. Since $N$ is divisible, it extends to a homomorphism $C_{s+1}\to N$, and we let $\varrho_{s+1}$ be the first such extension, found by search through the homomorphisms of the finite group $C_{s+1}$ into the computable group $N$. Then $C^\bullet=\ker\varrho$ is a computable subgroup of $C$ with $C=N\oplus C^\bullet$, and $f$ restricts to a computable isomorphism of $C^\bullet$ onto $R_1$ which commutes with the characters; its inverse is computable. Let $L=E\oplus C^\bullet\leq X$. Then $X=L\oplus N$, so $L$ is pure in $X$, $X/L$ is divisible, and $B_m(L)=B_m(X)=B_m$ because $N\leq K_X$. The pair $(L,\chi_X|_L)$ is computably isomorphic to $(E\oplus R_1,0\oplus\chi_1)=(Q_1,\chi_1)$, so $G[p,L]$ is computably isomorphic to $G[p,Q_1]$, which is computably isomorphic to $G$ by property (c) in Section \ref{sec:dimension}. By Lemma \ref{lem:long-f1}(c), Lemma \ref{lem:long-C}(b) and Lemma \ref{lem:long-dense} (applied to the pair $X$ and its subgroup $L$; its last hypothesis holds because $G[p,L]\cong G$), $G[p,X]$ is computably isomorphic to $G[p,L]$, hence to $G=G^1$.

Since $\varphi_{e'}$ is a computable isomorphism of $G^i$ onto $G[p,X]$, the groups $G^i$ and $G^1$ are computably isomorphic, and $i=1$. Moreover $\Lambda(X)=\Lambda$ by Lemma \ref{lem:long-f1}(c), so $A$ satisfies \eqref{eq:long-test} by Lemma \ref{lem:long-test}(b), applied to $\varphi_{e'}:G\to G[p,X]$ and the basis $\bar\epsilon$. Thus $e_*$ is of class II, contrary to our assumption.
\end{proof}

By Lemma \ref{lem:long-first}, the least candidate $e_*$ that is an isomorphism exists and is of class II. For the rest of the proof we write $e_*=(1,e',A)$ and $\varphi=\varphi_{e'}$; so $\varphi$ is a computable isomorphism of $G$ onto $G[p,X]$, the rational coordinates of $\varphi(b_l)$ are $Ae_l$, and $A$ satisfies \eqref{eq:long-test}. It remains to show that $G[p,X]$ is computably isomorphic to $G_2$. We identify $C$ with the subgroup $0\oplus C$ of $X$.

\begin{lemma}\label{lem:long-second}
$\Lambda(X)=\Lambda$. The group $p^\omega C=p^\omega X$ is divisible, $\chi_C(p^\omega C)=\bar\Delta$, and $p^\omega C\cap K_C=p^\omega K_C$ is divisible of infinite $p$-rank.
\end{lemma}

\begin{proof}
By Lemma \ref{lem:long-C}(b) and Lemma \ref{lem:long-test}(b), applied to $\varphi$ and the basis $\bar\epsilon$ of $G[p,X]$, we have $\Lambda(X)=\Lambda=\Delta+\Lambda_0$. By Lemma \ref{lem:long-pairs}(c), $\chi_X(p^\omega X)=(\Lambda+\J_p^r)/\J_p^r=\bar\Delta$, which is a divisible group. By Lemma \ref{lem:long-C}(b), the kernel of $\chi_X$ on $p^\omega X$ is $p^\omega K_X$, and this group is divisible of infinite $p$-rank by \ref{it:Q3}, because $G[p,X]\cong G$. So $p^\omega X$ is divisible. Since $E$ is finite, $p^\omega X=p^\omega C$ and $p^\omega K_X=p^\omega K_C$.
\end{proof}

Let $L\leq C$ be the subgroup of Lemma \ref{lem:long-complement} for the sequence $(C_s)$. By Lemma \ref{lem:long-second}, $C=L\oplus p^\omega C$, and $L$ is c.e.\ in $\emptyset'$.

\begin{lemma}\label{lem:long-stable}
For every $x\in L$, the value $f_{2,s}(x)$ is constant from some stage on.
\end{lemma}

\begin{proof}
The maps $f_{2,s}$ are homomorphisms, so it suffices to prove this for the generators $\lambda(i)$ of $L$. Fix $n$, and let $L_0=\langle\lambda(0),\dots,\lambda(n-1)\rangle$. Choose a stage $s_1\geq n$ such that $\lambda(i,s)=\lambda(i)$ for all $i<n$ and $s\geq s_1$, and a number $x_0$ such that every element of $L_0$ is less than $x_0$; so $L_0\leq I_{x_0}$. Since $L_0\cap p^\omega C=0$, the non-zero elements of $L_0$ have finite heights in $C$; let $m_1$ be greater than all of them. A value of $f_2$ on an element of $C'$ is changed only by a move of kind I, on a pair $(m,t)$ say, and it is not changed on the elements of the subgroup $S$ of \ref{it:M2}. By Lemma \ref{lem:long-count}, only finitely many moves have $\max(m,j_0)\leq\max(m_1,x_0)$. Consider a move of kind I at a stage $s\geq s_1$ with $\max(m,j_0)>\max(m_1,x_0)$. If $j_0>m$, then $S=I_{j_0-1}\geq I_{x_0}\geq L_0$. Let $j_0\leq m$; then $m>m_1$. We claim that $t\notin L_0+p^mC'$. Otherwise $t=x+p^mc$ with $x\in L_0$ and $c\in C'$; here $x\neq0$ because $t\notin p^mC'$, and $x=t-p^mc\in p^{m-1}C$ because $t\in p^{m-1}C'$. So the height of $x$ is at least $m-1\geq m_1$, which contradicts the choice of $m_1$. By the claim and since $s\geq s_1\geq n$, the subgroup $S$ chosen in \ref{it:M2} contains $\lambda(0,s),\dots,\lambda(n-1,s)$, that is, $S\geq L_0$. In both cases $f_2$ is not changed on $L_0$. So $f_{2,s}$ is changed on $L_0$ only finitely often.
\end{proof}

We now fix a stage $s_0\geq e_*$ such that no move at a stage $s\geq s_0$ is chosen by a candidate $e<e_*$, and such that $\ell^*(c,s)=\ell^*(c,s_0)$ for all $s\geq s_0$ and all candidates $c<e_*$ of class I. Such a stage exists, because the candidates $e<e_*$ are not isomorphisms: their length functions are bounded, and they choose only finitely many moves, as in the proof of Lemma \ref{lem:long-first}. Let $d=d_{e_*}(s_0)$; then $d_{e_*}(s)=d$ for all $s\geq s_0$. We also assume that $s_0\geq d$ and that all numbers less than $d$ lie in $C_{s_0}$. A move of kind II at a stage $s\geq s_0$ is chosen by some candidate $e\geq e_*$ of class II, and its parameter is $d_e(s)\geq d$, because $e\geq e_*$ and every candidate $c<e_*$ of class I is also less than $e$. By Lemma \ref{lem:long-defined}, the representatives $h_l$, $l<d$, are not changed at any stage $s\geq s_0$. Hence
\[
D=I_d^+=I_d+\langle h_l:l<d\rangle
\]
is the same finite subgroup of $C$ at all stages $s\geq s_0$. For $a\in D$ let $\mathrm{ht}(a)\in\omega\cup\{\infty\}$ be the height of $a$ in $C$.

\begin{lemma}\label{lem:long-modulus}
There is a computable function $\sigma$ such that for all $x\in C$, all $n$ and all stages $s\geq s'\geq\sigma(x,n)$ we have $x\in C_{s'}$ and
\begin{equation}\label{eq:long-modulus}
f_{2,s}(x)-f_{2,s'}(x)\in p^nT_2.
\end{equation}
\end{lemma}

\begin{proof}
Let $p^k$ be the order of $x$, and let $\sigma(x,n)$ be the least stage $\sigma\geq s_0$ such that $x\in C_\sigma$, $\ell^*(e_*,\sigma)\geq\max(x+1,n+k)$, and $a\in p^{\min(\mathrm{ht}(a),n+k)}C_\sigma$ for every $a\in D$. Such a stage exists because $\ell^*(e_*,s)$ is unbounded, and $\sigma$ is computable; the algorithm uses the finitely many parameters $s_0$, $e_*$, $D$ and $\mathrm{ht}(a)$ for $a\in D$.

Consider a stage $s\geq\sigma(x,n)$ at which the value of $f_2$ on $x$ is changed. This is a move of kind I, on a pair $(m,t)$ say, with $\psi(x)\neq0$, and the change is $\psi(x)u$ with $u\in T_2[p^m]$ (Lemma \ref{lem:long-defined}). Since $p^k\psi(x)=0$ in $\Z_{p^m}$, we have $k\geq1$, and if $m\geq n+k$, then $\psi(x)\in p^{m-k}\Z_{p^m}$ and $\psi(x)u\in p^{m-k}T_2\subseteq p^nT_2$. We show that the case $m<n+k$ does not occur; this proves the lemma. Let $m<n+k$. If $j_0>m$, then $S=I_{j_0-1}$, and $\psi(x)\neq0$ gives $x\notin I_{j_0-1}$, so $j_0\leq x+1$. Hence in any case $\max(m,j_0)\leq\max(x+1,n+k)\leq\ell^*(e_*,s)$. As $e_*\leq s$ is of class II and the move is of kind I, $e_*$ is not eligible at stage $s$; so by \eqref{eq:long-eligible}, $t\in I^+_d+p^mC'=D+p^mC'$. Write $t=a+p^mc$ with $a\in D$ and $c\in C'$. Then $a\notin p^mC'$, because $t\notin p^mC'$, and $a\in p^mC_{s+1}$, because $t\in p^mC_{s+1}$. Thus $\mathrm{ht}(a)\geq m$, and $\min(\mathrm{ht}(a),n+k)\geq m$. By the choice of $\sigma(x,n)$, $a\in p^mC_{\sigma(x,n)}\subseteq p^mC'$, a contradiction.
\end{proof}

\begin{lemma}\label{lem:long-approx}
For every $y\in C$ there is $b_y\in R_2$ with $\chi_2(b_y)=\chi_C(y)$ such that for every $a<\omega$ we have $f_{2,s}(y)-b_y\in p^aR_2$ for all sufficiently large $s$.
\end{lemma}

\begin{proof}
Write $y=x+h$ with $x\in L$ and $h\in p^\omega C$. By Lemma \ref{lem:long-stable}, $f_{2,s}(x)$ has a limit $b\in R_2$, and $\chi_2(b)=\chi_C(x)$. By Lemma \ref{lem:long-second} and Lemma \ref{lem:long-prep}(c), $\chi_C(h)\in\bar\Delta=\chi_2(p^\omega R_2)$; choose $h'\in p^\omega R_2$ with $\chi_2(h')=\chi_C(h)$, and let $b_y=b+h'$. Given $a$, choose $c\in C$ with $p^ac=h$. At every stage $s$ with $c\in C_s$ we have $f_{2,s}(h)=p^af_{2,s}(c)\in p^aR_2$. So for all large $s$, $f_{2,s}(y)-b_y=f_{2,s}(h)-h'\in p^aR_2$.
\end{proof}

\emph{The limits of the sequences $f_{2,s}(x)$.} We now extend $R_2$ to a computable $p$-primary pair $H$ which contains, for every $x\in C$, an element $\eta_x$ that plays the role of $\lim_sf_{2,s}(x)$. Let $x\in C$, $x\neq0$, have order $p^k$. With the oracle $\emptyset'$ we define a sequence $c_{x,0},c_{x,1},\dots$ in $C$: let $c_{x,0}=x$, and let $c_{x,j+1}$ be the first element of $C[p^{k+j+1}]$ that is found with $pc_{x,j+1}-c_{x,j}\in L$. It exists: if $c_{x,j}=x'+h$ with $x'\in L$ and $h\in p^\omega C$, then $p^{k+j}h=0$, and as $p^\omega C$ is divisible there is $h'\in p^\omega C$ with $ph'=h$; then $h'\in C[p^{k+j+1}]$ and $ph'-c_{x,j}=-x'\in L$. Since $L$ is c.e.\ in $\emptyset'$, the sequence is computable in $\emptyset'$, uniformly in $x$. So there are elements $c_{x,j}[n]\in C[p^{k+j}]$, computable from $x$, $j$ and $n$, with $c_{x,0}[n]=x$ and $\lim_nc_{x,j}[n]=c_{x,j}$. We compute stages $s_{x,0}<s_{x,1}<\cdots$ such that
\[
s_{x,n}\geq\sigma(c_{x,j}[n],n)\qquad\text{for all }j\leq n,
\]
where $\sigma$ is the function of Lemma \ref{lem:long-modulus}, and we put
\[
v_{x,n}=f_{2,s_{x,n}}(x),\qquad\delta_{x,j,n}=f_{2,s_{x,n+1}}(c_{x,j}[n])-f_{2,s_{x,n}}(c_{x,j}[n])\quad(j\leq n).
\]
Note that the same approximation $c_{x,j}[n]$ is used at both stages. By \eqref{eq:long-modulus}, $\delta_{x,j,n}\in p^nT_2$. Let $q_{x,n}$ be the largest $q\leq n$ such that $p\delta_{x,j+1,n}=\delta_{x,j,n}$ for all $j<q$, and let $u_{x,n}$ be the first element of $T_2$ with
\[
p^{n-q}u_{x,n}=\delta_{x,q,n},\qquad q=q_{x,n}.
\]
It exists because $\delta_{x,q,n}\in p^nT_2$. All these objects are computable, uniformly in $x$ and $n$.

\begin{lemma}\label{lem:long-u}
Let $x\in C$, $x\neq0$, have order $p^k$.
\begin{enumerate}
\item $p^nu_{x,n}=v_{x,n+1}-v_{x,n}$ and $p^{n+k}u_{x,n}=0$ for every $n$.
\item For every $j$ and all sufficiently large $n$, $p^{n-j}u_{x,n}=f_{2,s_{x,n+1}}(c_{x,j})-f_{2,s_{x,n}}(c_{x,j})$.
\end{enumerate}
\end{lemma}

\begin{proof}
(a) By the choice of $q=q_{x,n}$ we have $p^nu_{x,n}=p^q\delta_{x,q,n}=\delta_{x,0,n}=v_{x,n+1}-v_{x,n}$, since $c_{x,0}[n]=x$. As $p^kx=0$, the elements $v_{x,n}$ are killed by $p^k$.

(b) Fix $j$. For all large $n$ we have $n\geq j$ and $c_{x,i}[n]=c_{x,i}$ for all $i\leq j$. For $i<j$ the element $pc_{x,i+1}-c_{x,i}$ lies in $L$, so by Lemma \ref{lem:long-stable} the map $f_{2,s}$ takes the same value on it at the stages $s_{x,n}$ and $s_{x,n+1}$, if $n$ is large; that is, $p\delta_{x,i+1,n}=\delta_{x,i,n}$. Hence $q_{x,n}\geq j$ for all large $n$, and then $p^{n-j}u_{x,n}=p^{q-j}\delta_{x,q,n}=\delta_{x,j,n}$ with $q=q_{x,n}$.
\end{proof}

For $N<\omega$ let
\[
H_N=R_2\oplus\bigoplus_{x\in C\setminus\{0\}}\langle z_{x,N}\rangle,
\]
where $z_{x,N}$ is an element of order $p^{k+N}$ if $x$ has order $p^k$. Let $H_N\to H_{N+1}$ be the homomorphism that is the identity on $R_2$ and maps $z_{x,N}$ to $u_{x,N}+pz_{x,N+1}$. By Lemma \ref{lem:long-u}(a), $p^{k+N}(u_{x,N}+pz_{x,N+1})=0$, so the map is well defined. It is injective: if $y+\sum_xa_x(u_{x,N}+pz_{x,N+1})=0$ with $y\in R_2$, then $a_xpz_{x,N+1}=0$ for every $x$, so $p^{k+N}$ divides $a_x$ and $a_xz_{x,N}=0$, and then $y=0$. Let $H$ be the union of the groups $H_N$ along these embeddings, with the character $\chi_H$ which is $\chi_2$ on $R_2$ and $0$ on the elements $z_{x,N}$ (this is compatible with the embeddings, because $u_{x,N}\in T_2$). We regard every $H_N$ as a subgroup of $H$. Thus in $H$
\begin{equation}\label{eq:long-z}
z_{x,n}=u_{x,n}+pz_{x,n+1},\qquad\text{and so}\qquad z_{x,j}=\sum_{i=j}^{n-1}p^{i-j}u_{x,i}+p^{n-j}z_{x,n}\quad(j\leq n).
\end{equation}
Let $Y=E\oplus H$, with the character $0\oplus\chi_H$, and for $x\in C$ let
\[
\eta_x=v_{x,0}+z_{x,0}\quad(x\neq0),\qquad\eta_0=0.
\]

\begin{lemma}\label{lem:long-H}
\begin{enumerate}
\item $(H,\chi_H)$ is a computable $p$-primary pair, $R_2$ is a computable subgroup of $H$ which is pure in $H$, $H/R_2$ is divisible, and $B_m(H)=B_m$ for all $m$.
\item $H=R_2\oplus D'$ for some divisible subgroup $D'\leq K_H$. Consequently $p^\omega H$ is divisible, $(H,\chi_H)$ has the property \eqref{eq:long-star}, $(Y,\chi_Y)\cong(Q_2,\chi_2)$, and $G[p,Y]$ is computably isomorphic to $G_2$.
\item The map $x\mapsto\eta_x$ is computable, $\chi_H(\eta_x)=\chi_C(x)$, and the order of $\eta_x$ divides the order of $x$. If $x_1,\dots,x_l\in C$ and $a_1,\dots,a_l\in\Z$ satisfy $\sum_ia_ix_i=0$, then $\sum_ia_i\eta_{x_i}\in p^\omega H$.
\end{enumerate}
\end{lemma}

\begin{proof}
(a) The groups $H_N$ and the embeddings are computable uniformly in $N$, so $H$ has a computable presentation. In it $R_2$ is a computable subgroup: an element of $H_N$ lies in $R_2$ if and only if its components in the groups $\langle z_{x,N}\rangle$ are zero. Since $R_2$ is a direct summand of every $H_N$, it is pure in $H$. The group $H/R_2$ is generated by the images of the elements $z_{x,n}$, and $z_{x,n}\in pz_{x,n+1}+R_2$; so $H/R_2$ is divisible. If $y\in H_N[p^m]$, then the component $y'$ of $y$ in $R_2$ lies in $R_2[p^m]$ and $\chi_H(y)=\chi_2(y')$. So $B_m(H)=B_m(R_2)=B_m$.

(b) By (a) and Lemma \ref{lem:long-normal-use}(b), $p^\omega H\cap K_H=p^\omega K_H$. We claim that $H=R_2+p^\omega K_H$. It suffices to show that $z_{x,j}\in R_2+p^\omega K_H$ for all $x\neq0$ and all $j$. Fix $x$ and $j$, and choose $n_0\geq j$ such that the equation of Lemma \ref{lem:long-u}(b) holds for all $n\geq n_0$. By \eqref{eq:long-z}, for every $n\geq n_0$,
\[
z_{x,j}=\sum_{i=j}^{n_0-1}p^{i-j}u_{x,i}+\sum_{i=n_0}^{n-1}\bigl(f_{2,s_{x,i+1}}(c_{x,j})-f_{2,s_{x,i}}(c_{x,j})\bigr)+p^{n-j}z_{x,n}=a'+f_{2,s_{x,n}}(c_{x,j})+p^{n-j}z_{x,n},
\]
where $a'=\sum_{i=j}^{n_0-1}p^{i-j}u_{x,i}-f_{2,s_{x,n_0}}(c_{x,j})\in R_2$ does not depend on $n$. Let $b=b_{c_{x,j}}$ be the element of Lemma \ref{lem:long-approx}. For every $a<\omega$ and all sufficiently large $n$ we have $f_{2,s_{x,n}}(c_{x,j})-b\in p^aR_2$ and $n-j\geq a$, so $z_{x,j}-a'-b\in p^aH$. Hence $z_{x,j}-a'-b\in p^\omega H$. Its character is $\chi_C(c_{x,j})-\chi_2(b)=0$, because $\chi_2(a')=-\chi_C(c_{x,j})$. Thus $z_{x,j}-a'-b\in p^\omega H\cap K_H=p^\omega K_H$, which proves the claim.

Since $R_2$ is pure in $H$, we have $p^\omega K_H\cap R_2\subseteq p^\omega R_2\cap K_2=p^\omega T_2$ by Lemma \ref{lem:long-prep}(c); and $p^\omega T_2\leq p^\omega K_H$. So $p^\omega K_H\cap R_2=p^\omega T_2$, and by the claim $p^\omega K_H/p^\omega T_2\cong H/R_2$ is divisible. As $p^\omega T_2$ is divisible, $p^\omega K_H=p^\omega T_2\oplus D'$ for some subgroup $D'$, which is divisible. Then $H=R_2+D'$ and $R_2\cap D'\leq p^\omega T_2\cap D'=0$.

The consequences follow. First, $p^\omega H=p^\omega R_2\oplus D'$ is divisible by Lemma \ref{lem:long-prep}(c). If $k\in K_H[p^m]$, then $k=k'+k''$ with $k'\in T_2[p^m]$ and $k''\in D'$, and $p^{m-1}k'\in p^mR_2$ by Lemma \ref{lem:long-prep}(b), so $p^{m-1}k\in p^mH$. Next, $Y=(E\oplus R_2)\oplus D'=Q_2\oplus D'$, where $D'$ lies in the kernel of the character; as in the proof of Lemma \ref{lem:long-f1}(c), using \ref{it:Q1} for $i=2$, we get $(Y,\chi_Y)\cong(Q_2,\chi_2)$. So $G[p,Y]\cong G$. Finally, $Q_2=E\oplus R_2$ is a computable subgroup of $Y$ which is pure in $Y$, $Y/Q_2\cong D'$ is divisible, $B_m(Q_2)=B_m=B_m(Y)$, and $G[p,Q_2]=G_2\cong G$. By Lemma \ref{lem:long-dense}, applied to the pair $Y$ and its subgroup $Q_2$, $G[p,Y]$ is computably isomorphic to $G_2$.

(c) The map is computable because the objects $s_{x,n}$, $v_{x,n}$, $u_{x,n}$ are. We have $\chi_H(\eta_x)=\chi_2(f_{2,s_{x,0}}(x))=\chi_C(x)$. If $x$ has order $p^k$, then $p^kv_{x,0}=0$ and $p^kz_{x,0}=0$. By \eqref{eq:long-z} and Lemma \ref{lem:long-u}(a),
\begin{equation}\label{eq:long-eta}
\eta_x=v_{x,0}+\sum_{i<n}p^iu_{x,i}+p^nz_{x,n}=v_{x,n}+p^nz_{x,n}\qquad\text{for every }n.
\end{equation}
Let $\sum_ia_ix_i=0$; we may assume that all $x_i$ are non-zero. Fix $n$, and let $s$ be a stage with $s\geq s_{x_i,n}$ for all $i$. Since $s_{x_i,n}\geq\sigma(x_i,n)$, Lemma \ref{lem:long-modulus} gives $f_{2,s}(x_i)-v_{x_i,n}\in p^nT_2$. With \eqref{eq:long-eta} we get
\[
\sum_ia_i\eta_{x_i}\in\sum_ia_if_{2,s}(x_i)+p^nH=f_{2,s}\Bigl(\sum_ia_ix_i\Bigr)+p^nH=p^nH.
\]
As $n$ was arbitrary, $\sum_ia_i\eta_{x_i}\in p^\omega H$.
\end{proof}

Let $\bar X=X/p^\omega X$ and $\bar Y=Y/p^\omega Y$.

\begin{lemma}\label{lem:long-theta}
The map $\theta:\bar X\to\bar Y$, $\theta((e,x)+p^\omega X)=(e,\eta_x)+p^\omega Y$, is a well-defined injective homomorphism, $\theta(\bar X)$ is pure in $\bar Y$, and $\bar Y/\theta(\bar X)$ is divisible.
\end{lemma}

\begin{proof}
By Lemma \ref{lem:long-H}(c), $(e,x)\mapsto(e,\eta_x)+p^\omega Y$ is a homomorphism $X\to\bar Y$. It maps $p^\omega X$ into $p^\omega\bar Y$, and $p^\omega\bar Y=0$: if $y+p^\omega Y\in p^n\bar Y$ for all $n$, then $y\in p^nY+p^\omega Y=p^nY$ for all $n$. So $\theta$ is a well-defined homomorphism, and likewise $p^\omega\bar X=0$. We verify the hypotheses (i) and (ii) of Lemma \ref{lem:long-algebra}(c). We use that $p^\omega X$ and $p^\omega Y$ are divisible (Lemmas \ref{lem:long-second} and \ref{lem:long-H}(b)). It follows that every element of $\bar X[p]\cap p^n\bar X$ has the form $p^nb+p^\omega X$ with $b\in X[p^{n+1}]$: if $p^{n+1}b'\in p^\omega X$, choose $w\in p^\omega X$ with $p^{n+1}w=p^{n+1}b'$ and let $b=b'-w$. The same holds for $Y$.

(i) Let $b=(e,x)\in X[p^{n+1}]$ and suppose that $\theta(p^nb+p^\omega X)\in p^{n+1}\bar Y$. Then $p^n(e,\eta_x)\in p^{n+1}Y$, say $p^ne=p^{n+1}e''$ and $p^n\eta_x=p^{n+1}y''$ with $e''\in E$ and $y''\in H$. Let $y=\eta_x-py''$. Then $p^ny=0$, and $p^{n+2}y''=p^{n+1}\eta_x=0$ by Lemma \ref{lem:long-H}(c). Hence
\[
\chi_C(x)=\chi_H(\eta_x)=\chi_H(y)+p\chi_H(y'')\in B_n(H)+pB_{n+2}(H)=B_n(C)+pB_{n+2}(C),
\]
by Lemmas \ref{lem:long-H}(a) and \ref{lem:long-C}(b). By Lemma \ref{lem:long-C}(c) and Lemma \ref{lem:long-star}, with $m=n+1$, we get $p^nx\in p^{n+1}C$. So $p^nb\in p^{n+1}X$.

(ii) Let $c=(e,y)\in Y[p^{n+1}]$. Then $\chi_H(y)\in B_{n+1}(H)=B_{n+1}(C)$, so there is $x\in C[p^{n+1}]$ with $\chi_C(x)=\chi_H(y)$. The element $k=y-\eta_x$ lies in $K_H[p^{n+1}]$, and $p^nk\in p^{n+1}H$ because $H$ has the property \eqref{eq:long-star}. Hence $p^nc=p^n(e,\eta_x)+(0,p^nk)\in p^n(e,\eta_x)+p^{n+1}Y$, and $p^nc+p^\omega Y\in\theta(p^n(e,x)+p^\omega X)+p^{n+1}\bar Y$, where $p^n(e,x)+p^\omega X\in\bar X[p]\cap p^n\bar X$.
\end{proof}

\begin{proof}[Proof of Theorem \ref{thm:long}]
By Lemma \ref{lem:long-first} and the choice of $\varphi$, the group $G[p,X]$ is computably isomorphic to $G_1=G$, and by Lemma \ref{lem:long-H}(b), $G[p,Y]$ is computably isomorphic to $G_2$. We show that $G[p,X]$ and $G[p,Y]$ are computably isomorphic.

Let $\mathcal G$ be the subgroup of $X\oplus Y$ generated by the pairs $((e,x),(e,\eta_x))$ with $e\in E$ and $x\in C$. It is c.e., it is the union of a computable sequence of finite subgroups $\mathcal G_0=0\leq\mathcal G_1\leq\cdots$, and for every $(b,c)\in\mathcal G$,
\begin{equation}\label{eq:long-graph}
\chi_X(b)=\chi_Y(c)\qquad\text{and}\qquad c+p^\omega Y=\theta(b+p^\omega X),
\end{equation}
because this holds for the generators. Since $\theta$ is injective, and by Lemmas \ref{lem:long-C}(b), \ref{lem:long-H}(a) and \ref{lem:long-normal-use}(b),
\begin{equation}\label{eq:long-kernels}
(b,0)\in\mathcal G\ \Rightarrow\ b\in p^\omega X\cap K_X=p^\omega K_X,\qquad(0,c)\in\mathcal G\ \Rightarrow\ c\in p^\omega Y\cap K_Y=p^\omega K_Y.
\end{equation}

Let $Z=\Zpinf^{(\omega)}$ with its standard computable presentation, and let $Z_n$ be the sum of the first $n$ summands. We define an injective homomorphism $\jmath:\mathcal G\to Z$ as the union of injective homomorphisms $\jmath_s:\mathcal G_s\to Z_{n_s}$, where $n_0<n_1<\cdots$. Given $\jmath_s$, we extend it to a homomorphism $\jmath':\mathcal G_{s+1}\to Z_{n_s}$, which is possible because $Z_{n_s}$ is divisible (if $n_s=0$, then $\mathcal G_s=0$ and $\jmath'=0$); we choose $n_{s+1}>n_s$ and an injective homomorphism $\varepsilon$ of the finite $p$-group $\mathcal G_{s+1}/\mathcal G_s$ into the sum of the summands of $Z$ with indices in $[n_s,n_{s+1})$; and we let $\jmath_{s+1}(g)=\jmath'(g)+\varepsilon(g+\mathcal G_s)$. Then $\jmath_{s+1}$ is injective, and $\jmath_{s+1}(g)\in Z_{n_s}$ only if $g\in\mathcal G_s$. Hence $\jmath$ is computable and injective, its range is computable (an element of $Z_{n_s}$ lies in the range if and only if it lies in $\jmath_s(\mathcal G_s)$), and so is its inverse.

Let $\mathcal N=\{(b,-c,\jmath(b,c)):(b,c)\in\mathcal G\}\leq X\oplus Y\oplus Z$. This subgroup is computable: $(b,c,\zeta)\in\mathcal N$ if and only if $\zeta$ lies in the range of $\jmath$ and $\jmath^{-1}(\zeta)=(b,-c)$. Let
\[
\mathcal B=(X\oplus Y\oplus Z)/\mathcal N,\qquad\chi_{\mathcal B}\bigl((b,c,\zeta)+\mathcal N\bigr)=\chi_X(b)+\chi_Y(c).
\]
The character is well defined by \eqref{eq:long-graph}, and $(\mathcal B,\chi_{\mathcal B})$ is a computable $p$-primary pair. The natural maps of $X$, $Y$ and $Z$ into $\mathcal B$ are injective, because $\jmath$ is injective, and they commute with the characters, where $Z$ has the character $0$; we identify $X$, $Y$ and $Z$ with their images, which are c.e.\ subgroups of $\mathcal B$. For $(b,c)\in\mathcal G$ we have
\begin{equation}\label{eq:long-amalgam}
b=c-\jmath(b,c)\qquad\text{in }\mathcal B.
\end{equation}
Since every $b\in X$ is the first coordinate of an element of $\mathcal G$, we get $X\leq Y+Z$ and $\mathcal B=Y+Z$. Let $X^+=X+Z\leq\mathcal B$. If $b\in X$ and $\zeta\in Z$ are equal in $\mathcal B$, then $(b,0,-\zeta)\in\mathcal N$, so $(b,0)\in\mathcal G$ and $b\in p^\omega K_X$ by \eqref{eq:long-kernels}. Thus $X\cap Z\leq p^\omega K_X$, and in the same way $Y\cap Z\leq p^\omega K_Y$.

We use the following observation twice. Let $(W,\chi_W)$ be a $p$-primary pair with subgroups $W_0$ and $Z_0$ such that $W=W_0+Z_0$, the group $Z_0\leq K_W$ is divisible, $p^\omega K_{W_0}$ is divisible, and $W_0\cap Z_0\leq p^\omega K_{W_0}$, where $K_{W_0}=K_W\cap W_0$. Then there is a divisible subgroup $D''\leq K_W$ with
\[
W=W_0\oplus D'',\qquad p^\omega W=p^\omega W_0+Z_0,
\]
and the inclusion induces an isomorphism of $W_0/p^\omega W_0$ onto $W/p^\omega W$. Indeed, the group $p^\omega K_{W_0}+Z_0$ is divisible, so $p^\omega K_{W_0}+Z_0=p^\omega K_{W_0}\oplus D''$ for some divisible $D''\leq K_W$. Then $W_0\cap(p^\omega K_{W_0}+Z_0)=p^\omega K_{W_0}+(W_0\cap Z_0)=p^\omega K_{W_0}$, so $W_0\cap D''=0$, and $W_0+D''=W_0+Z_0=W$. Hence $p^\omega W=p^\omega W_0\oplus D''=p^\omega W_0+p^\omega K_{W_0}+D''=p^\omega W_0+Z_0$, and the last statement follows from $W=W_0\oplus D''$ and $D''\leq p^\omega W$.

The groups $p^\omega K_X$ and $p^\omega K_Y$ are divisible, by Lemma \ref{lem:long-second} and by \ref{it:Q3} for $Y$. So the observation applies to $(W,W_0,Z_0)=(\mathcal B,Y,Z)$ and to $(X^+,X,Z)$. From the first application, $\mathcal B=Y\oplus D''$ with $D''\leq K_{\mathcal B}$ divisible. As in the proof of Lemma \ref{lem:long-f1}(c), $(\mathcal B,\chi_{\mathcal B})\cong(Y,\chi_Y)\cong(Q_2,\chi_2)$, because $Q_2$ has a direct summand that is divisible of infinite $p$-rank and lies in $K_2$. So $G[p,\mathcal B]\cong G$, and $B_m(\mathcal B)=B_m(Y)=B_m$. The subgroup $Y$ is c.e., it is pure in $\mathcal B$, $\mathcal B/Y\cong D''$ is divisible, and $G[p,Y]\cong G$. By Lemma \ref{lem:long-dense}, applied to the pair $\mathcal B$ and its subgroup $Y$,
\begin{equation}\label{eq:long-chain1}
G[p,Y]\text{ is computably isomorphic to }G[p,\mathcal B].
\end{equation}

Next we show that $X^+$ is pure in $\mathcal B$ and that $\mathcal B/X^+$ is divisible. By the observation, $p^\omega X^+=p^\omega X+Z$ and $p^\omega\mathcal B=p^\omega Y+Z$, and the inclusions induce isomorphisms $\bar X\to X^+/p^\omega X^+$ and $\bar Y\to\mathcal B/p^\omega\mathcal B$. Let $\theta^+:X^+/p^\omega X^+\to\mathcal B/p^\omega\mathcal B$ be the map induced by the inclusion $X^+\leq\mathcal B$. For $b\in X$ choose $c$ with $(b,c)\in\mathcal G$; by \eqref{eq:long-amalgam}, $b\in c+Z\subseteq c+p^\omega\mathcal B$, and $c+p^\omega Y=\theta(b+p^\omega X)$ by \eqref{eq:long-graph}. So $\theta^+$ corresponds to $\theta$ under these isomorphisms, and by Lemma \ref{lem:long-theta} it is injective, its image is pure, and its cokernel is divisible. Injectivity means that $X^+\cap p^\omega\mathcal B=p^\omega X^+$. If $x\in X^+\cap p^n\mathcal B$, then by the purity of the image there is $x'\in X^+$ with $x-p^nx'\in X^+\cap p^\omega\mathcal B=p^\omega X^+\leq p^nX^+$; so $x\in p^nX^+$, and $X^+$ is pure in $\mathcal B$. The group $\mathcal B/(X^++p^\omega\mathcal B)$ is the cokernel of $\theta^+$, and $(X^++p^\omega\mathcal B)/X^+$ is a quotient of $p^\omega\mathcal B=p^\omega Y\oplus D''$, which is divisible by Lemma \ref{lem:long-H}(b). So $\mathcal B/X^+$ is an extension of a divisible group by a divisible group, and it is divisible.

The subgroup $X^+$ of $\mathcal B$ is c.e., and $B_m(X^+)=B_m$, because $B_m=B_m(X)\subseteq B_m(X^+)\subseteq B_m(\mathcal B)$. The group $X^+\cap K_{\mathcal B}$ contains $Z$, which is a c.e.\ divisible subgroup of infinite $p$-rank. By Lemma \ref{lem:long-dense}, applied to the pair $\mathcal B$ and its subgroup $X^+$,
\begin{equation}\label{eq:long-chain2}
G[p,X^+]\text{ is computably isomorphic to }G[p,\mathcal B].
\end{equation}
In particular $G[p,X^+]\cong G$. Finally, let $(\hat X,\chi_{\hat X})$ be the computable $p$-primary pair that represents $X^+$ in the definition of $G[p,X^+]$; so $G[p,\hat X]\cong G$ and $B_m(\hat X)=B_m$. The subgroup of $\hat X$ that corresponds to $X$ is c.e., and by the second application of the observation it is a direct summand of $\hat X$ whose complement is divisible and lies in the kernel of the character. So it is pure, the quotient is divisible, and $B_m(X)=B_m$; moreover $G[p,X]\cong G$. By Lemma \ref{lem:long-dense}, applied to the pair $\hat X$ and its subgroup that corresponds to $X$, $G[p,X]$ is computably isomorphic to $G[p,X^+]$. Together with \eqref{eq:long-chain1} and \eqref{eq:long-chain2} this shows that $G[p,X]$ is computably isomorphic to $G[p,Y]$. Hence $G=G_1$ is computably isomorphic to $G_2=G[p,Q]$, which proves Theorem \ref{thm:long} for the normalised basis $\bar b$, and by Lemmas \ref{lem:long-normal} and \ref{lem:long-basis} for every rational basis.
\end{proof}

\section{Non-universality}\label{sec:nonuniv}

In this section we prove Theorem~F. We quote the following results.

\begin{theorem}\label{thm:tur}
\begin{enumerate}[label=\textup{(\alph*)}]
\item \textup{(Turetsky \cite[Theorem~2]{Tur})} There is a computably categorical structure $\mathcal S$ whose Scott rank is not a computable ordinal.
\item \textup{(\cite[Proposition~1]{Tur}, which collects published results and folklore)} For a computable structure $\mathcal A$ the following are equivalent: $\mathcal A$ is relatively $\Delta^1_1$-categorical; $\mathcal A$ is relatively $\Delta^0_\alpha$-categorical for some computable ordinal $\alpha$; the Scott rank of $\mathcal A$ is a computable ordinal.
\item \textup{(Turetsky \cite[Corollary~3]{Tur}; see also \cite{CR})} There is a computable structure $\mathcal S_2$ of computable dimension $2$ with no hyperarithmetical isomorphism between its two computable copies.
\end{enumerate}
\end{theorem}
\noindent Thus, $\mathcal S$ is computably categorical but not relatively $\Delta^0_\alpha$-categorical for any computable $\alpha$. Similarly, $\mathcal S_2$ has computable dimension $2$ and is not relatively $\Delta^0_\alpha$-categorical for any computable $\alpha$, because relative $\Delta^0_\alpha$-categoricity yields a $\Delta^0_\alpha$ isomorphism between any two computable copies.

\begin{proof}[Proof of Theorem F]
(a) Suppose that $\Phi$ satisfies (i)--(iii) and is defined at $\mathcal S$. By (ii), $\Phi(\mathcal S)$ is computably categorical; in particular, it has finite computable dimension. By (i), $\Phi(\mathcal S)$ is of the form $(G,\bar c)$ for a computable abelian group $G$ and a finite (possibly empty) tuple $\bar c$ of $G$. By Corollary~\ref{cor:relative-constants}, $\Phi(\mathcal S)$ is relatively $\Delta^0_3$-categorical. By (iii), $\mathcal S$ is relatively $\Delta^0_\beta$-categorical for some computable ordinal $\beta$, which contradicts Theorem~\ref{thm:tur}(a),(b). The variant of (ii) for finite computable dimension is proved in the same way, since $\mathcal S$ has computable dimension $1$. (If $\Phi$ is defined at $\mathcal S_2$, then we can use $\mathcal S_2$ instead of $\mathcal S$ in this variant; the argument then uses only that $\mathcal S_2$ has finite computable dimension and is not relatively $\Delta^0_\alpha$-categorical for any computable $\alpha$.)

(b) By Theorem~A, the computable dimension of the computable abelian group $\Phi(\mathcal B)$ is $1$ or $\omega$, and therefore it is not equal to the computable dimension of $\mathcal B$.
\end{proof}

\begin{corollary}\label{cor:biconst}
Turetsky's structure $\mathcal S$ is not effectively bi-interpretable with $(A,\bar c)$ for any abelian group $A$ and any finite tuple $\bar c$ of $A$.
\end{corollary}
\begin{proof}
Effective bi-interpretability preserves computable categoricity and the Scott rank \cite[Lemma~5.3]{Mon}, \cite{HTMM}. Thus, $(A,\bar c)$ would have a computable copy that is \cc\ and whose Scott rank is not a computable ordinal. This contradicts Corollary~\ref{cor:relative-constants} and Theorem~\ref{thm:tur}(b).
\end{proof}

\begin{remark}\label{rem:nonuniv}
Theorem~F is deliberately stated without reference to a particular formalism. Part~(a) covers every notion of coding under which computable categoricity (or finite computable dimension) is preserved and relative hyperarithmetical categoricity is reflected; Corollary~\ref{cor:biconst} is the instance for effective bi-interpretability with constants. Part~(b) covers every notion of coding under which computable dimension is preserved. In part~(b) we do not allow named constants, because Theorem~A is proved for groups without constants (see Question~\ref{q:constants}).

Theorem~F does not rule out a transformation that preserves and reflects computable categoricity alone. However, Theorem~E shows that such a transformation into computable abelian groups without named constants cannot be given by a hyperarithmetical map of indices. Indeed, the index set of the computably categorical structures is $\Pi^1_1$-complete \cite{DKLLMT}, while the index set $I_1$ of the computably categorical abelian groups is arithmetical. If $f$ were a hyperarithmetical function such that, for every index $e$ of a computable structure $\mathcal A_e$, the structure $\mathcal A_e$ is computably categorical if and only if $f(e)\in I_1$, then the index set of the computably categorical structures, which is the intersection of $f^{-1}(I_1)$ with the arithmetical set of indices of computable structures, would be hyperarithmetical, which is not the case.
\end{remark}

\section{Examples: primary components of computably categorical mixed groups}\label{sec:examples}

Recall that, by the Goncharov--Smith classification \cite[Theorem~3]{Gon80}, \cite{Smi81}, a computable abelian $p$-group is \cc\ iff it is isomorphic to $\Zp^{\,l}\oplus E$ with $l\le\omega$ and $E$ finite, or to $\Zp^{\,n}\oplus E\oplus(\Z_{p^k})^{(\omega)}$ with $n,k<\omega$ and $E$ finite. In particular, the reduced part of a \cc\ $p$-group is bounded. One might expect that the primary components of a \cc\ mixed group are restricted in a similar way. The two examples below, which are taken from \cite[Section~7]{Mel26}, show that this is not the case, already in rank one. By Theorem~B, the first Ulm subgroup of the reduced part of a primary component of a \cc\ group must be finite; the second example shows that it need not be zero. A third example, of a different nature, is the group of Theorem~D (Section~\ref{sec:sharp}).

\subsection{Unbounded torsion that does not split: the group \texorpdfstring{$W$}{W}}
\begin{theorem}\label{thm:W}
Let $p$ be a prime and
\[
W=\langle b,y_1,y_2,\dots\mid p^{2i}y_i=p^ib\ \ (i\ge1)\rangle .
\]
\begin{enumerate}[label=\textup{(\alph*)}]
\item $W$ is a computable group of rank one and $W/T(W)\cong\Z[1/p]$.
\item $T(W)\cong\bigoplus_{i\ge1}\Z_{p^{2i-1}}$; it is reduced and unbounded.
\item $h_p(p^jb)=2j$ for all $j$; hence $T(W)$ is not a direct summand of $W$.
\item $W$ is relatively computably categorical, with $b$ as the only parameter.
\end{enumerate}
\end{theorem}
\begin{proof}
\emph{The group.} The assignment $b\mapsto1$, $y_i\mapsto p^{-i}$ respects the defining relations, so it defines a homomorphism $q\colon W\to\Q$ with image $\Z[1/p]$. In particular, $b$ has infinite order. Let $P=W/\gen b$, and write $\bar y_i$ for the image of $y_i$. Killing $b$ in the presentation, we see that $P=\bigoplus_{i\ge1}\Z_{p^{2i}}\,\bar y_i$. Since $P$ is a torsion group, $b$ is a rational basis of $W$, and $q$ is the coordinate map of $(W,b)$ (Section~\ref{subsec:coord}); thus $\ker q=T(W)$. Every element of $W$ has a unique normal form $kb+\sum_ic_iy_i$ with $k\in\Z$ and $0\le c_i<p^{2i}$, and thus $W$ is computable. Let $\chi\colon P\to\Q/\Z$ be the homomorphism induced by $q$, so that $\chi(\bar y_i)=p^{-i}+\Z$. We shall use two observations.
\begin{enumerate}[label=\textup{(\roman*)}]
\item Since $T(W)\cap\gen b=0$, the quotient map $W\to P$ is injective on $T(W)$, and the image of $T(W)$ is $\ker\chi$. (If $\chi(x+\gen b)=0$, then $q(x)=k\in\Z$ and $x-kb\in T(W)$.)
\item For $w\in W$ and $n,j\ge0$ we have $p^nw=p^jb$ iff $p^n(w+\gen b)=0$ and $q(w)=p^{j-n}$. (If the latter holds, then $p^nw\in\gen b$ and $q(p^nw)=p^j$.) Consequently, $p^jb\in p^nW$ iff $p^{j-n}+\Z\in\chi(P[p^n])$; for the implication from right to left, note that a representative $w$ of a coset in $P$ can be changed by a multiple of $b$.
\end{enumerate}

(a) The map $q$ is a homomorphism of $W$ onto $\Z[1/p]$ with kernel $T(W)$.

(b) Let $k_0=p\bar y_1$ and $k_i=\bar y_i-p\bar y_{i+1}$ for $i\ge1$. Then $\chi(k_i)=0$, the element $k_0$ has order $p$, and $k_i$ has order $p^{2i+1}$. We check that these elements are independent. In a relation $\sum_{i\le N}c_ik_i=0$ the $\bar y_{N+1}$-coordinate is $-pc_N$; so $c_Nk_N=0$, and we proceed by induction. We now check that they generate $\ker\chi$. The factor-group $P/\gen{k_i:i\ge0}$ is generated by the $\bar y_i$ with the relations $p\bar y_1=0$ and $p\bar y_{i+1}=\bar y_i$, so it is $\Zp$, and $\chi$ induces an isomorphism of it onto $\Zp$. Thus $\ker\chi=\bigoplus_{i\ge0}\gen{k_i}$, and (b) follows by (i).

(c) By (ii), $p^jb\in p^nW$ iff $p^{j-n}+\Z\in\chi(P[p^n])$. Now $\chi(P[p^n])$ is the subgroup of $\Zp$ of order $p^{\lfloor n/2\rfloor}$. Indeed, it is generated by $\chi(\bar y_i)=p^{-i}$ for $2i\le n$ and by $\chi(p^{2i-n}\bar y_i)=p^{i-n}$ for $2i>n$, where the latter has order $p^{\max(0,n-i)}\le p^{\lfloor n/2\rfloor}$. Thus, $p^jb\in p^nW$ iff $n\le j$ or $n-j\le\lfloor n/2\rfloor$, i.e., iff $n\le2j$. Now suppose that $W=T(W)\oplus C$. Then $C\cong\Z[1/p]$ is $p$-divisible. Write $b=t+c$ with $p^Nt=0$. Then $p^Nb=p^Nc$ has infinite height, a contradiction.

(d) We say that $w\in W$ is \emph{admissible of index $j$} if $p^{2j}w=p^jb$. For instance, $y_j$ is admissible of index $j$. By (ii), $w$ is admissible of index $j$ iff $q(w)=p^{-j}$ and the image $x$ of $w$ in $P$ satisfies $p^{2j}x=0$; note that then $\chi(x)=p^{-j}+\Z$.

\emph{Rigidity.} We claim that if $x=\sum_l\lambda_l\bar y_l\in P$ satisfies $p^{2j}x=0$ and $\chi(x)=p^{-j}+\Z$, then $\lambda_j\equiv1\pmod p$ and $p^{2(l-j)}\mid\lambda_l$ for $l>j$. Indeed, $p^{2j}x=0$ gives the divisibility. Write $\lambda_l=p^{2(l-j)}\mu_l$ for $l>j$. Then $\chi(x)=\sum_{l<j}\lambda_lp^{-l}+\lambda_jp^{-j}+\sum_{l>j}\mu_lp^{l-2j}+\Z$, and every term with $l\ne j$ has order at most $p^{j-1}$. Thus, $\chi(x)=p^{-j}+\Z$ forces $\lambda_j\equiv1\pmod p$.

\emph{Extension.} Suppose that $w_i\in W$ is admissible of index $i$ for each $i\le j$. We claim that $b\mapsto b$, $y_i\mapsto w_i$ ($i\le j$), $y_l\mapsto y_l$ ($l>j$) defines an automorphism $\theta$ of $W$. This assignment respects the defining relations of $W$, so $\theta$ is a well-defined endomorphism. Let $\bar\theta$ be the endomorphism of $P=W/\gen b$ induced by $\theta$. Write $P=P_{\le j}\oplus P_{>j}$. Then $\bar\theta$ is the identity on $P_{>j}$, and on $P_{\le j}$ it has the form $u\mapsto A(u)+\tau(u)$, where $A$ is an endomorphism of the finite $p$-group $P_{\le j}$ and $\tau(u)\in P_{>j}$. By rigidity, applied to the images of the elements $w_i$, the matrix of $A$ modulo $p$ is unitriangular. Thus $A$ is onto modulo $p$, hence onto, hence bijective. It follows that $\bar\theta$ is bijective. Finally, $\theta$ is bijective, because it fixes $b$ and induces a bijection of $W/\gen b$. Indeed, if $\theta(x)=0$, then $x\in\gen b$, and so $x=\theta(x)=0$; and $\theta(W)+\gen b=W$, while $\gen b\subseteq\theta(W)$.

\emph{The algorithm.} Let $W'$ be a copy of $W$, let $X=D(W')$, and let $b'$ be the image of $b$ under some isomorphism. An element $w'\in W'$ is admissible of index $i$ if $p^{2i}w'=p^ib'$; this is decidable in $X$. Fix an enumeration $W'=\{x_0,x_1,\dots\}$. At stage $s$ we have admissible elements $w'_1,\dots,w'_j$ of $W'$ (of indices $1,\dots,j$) such that some isomorphism $\eta\colon W\to W'$ with $\eta(b)=b'$ has $\eta(y_i)=w'_i$ for $i\le j$. We search for $N\ge j$, admissible $w'_{j+1},\dots,w'_N$ and integers $k,c_i$ with $x_s=kb'+\sum_{i\le N}c_iw'_i$. The search is $X$-effective, and it halts because $w'_i=\eta(y_i)$ is a solution. For any solution, the elements $\eta^{-1}(w'_i)$, $i\le N$, are admissible in $W$. By the extension property, there is an automorphism $\theta$ of $W$ with $\theta(b)=b$ and $\eta\theta(y_i)=w'_i$ for $i\le N$; that is, the invariant is preserved. Note that $N$ tends to infinity with $s$, because $W'$ is not finitely generated. In the limit, $b\mapsto b'$, $y_i\mapsto w'_i$ respects the defining relations of $W$, so it defines a homomorphism $W\to W'$. It is injective, because on each subgroup $\gen{b,y_1,\dots,y_N}$ it agrees with an isomorphism, and it is onto, because every $x_s$ is in its range. It is $X$-computable, since the elements of $W$ are given by their normal forms.
\end{proof}

\begin{corollary}\label{cor:Wcons}
\begin{enumerate}[label=\textup{(\alph*)}]
\item A primary component of a computably categorical group of finite rank need not be computably categorical, and its reduced part need not be bounded: $T_p(W)=T(W)\cong\bigoplus_i\Z_{p^{2i-1}}$ is not \cc, while $W$ is.
\item Computable categoricity of $G$ is not determined by the pair $(T(G),G/T(G))$: the group $T(W)\oplus\Z[1/p]$ has the same torsion subgroup and the same torsion-free quotient as $W$, and it is not \cc\ (Theorem~\ref{thm:split}).
\end{enumerate}
\end{corollary}
\noindent The mechanism is as follows. Every element of the socle of $T(W)$ is tied to $b$: an element of the socle of height $2i$ is congruent to a unit multiple of $p^ib$ modulo $p^{2i+1}W$. If we gave it a further $p$-th root, as one does to diagonalise in $\bigoplus_i\Z_{p^{2i-1}}$, then this would raise $h_p(p^ib)$, which is an invariant of $(W,b)$.

\subsection{Torsion with elements of infinite height: the group \texorpdfstring{$G_\omega$}{G-omega}}
\begin{theorem}\label{thm:Gomega}
Let
\[
G_\omega=\langle b,a,y_1,y_2,\dots\mid pa=0,\ \ p^{2i}y_i=p^ib+a\ \ (i\ge1)\rangle .
\]
Then $G_\omega$ is a computable group of rank one; its torsion subgroup $T$ is a reduced $p$-group with $p^\omega T=\gen a\cong\Z_p$ and $T/\gen a\cong\bigoplus_{i\ge1}\Z_{p^{2i-1}}$, so $T$ has length $\omega+1$ and is not a direct sum of cyclic groups; and $G_\omega$ is relatively computably categorical, with parameters $b$ and $a$.
\end{theorem}
\begin{proof}
The assignment $b\mapsto1$, $a\mapsto0$, $y_i\mapsto p^{-i}$ respects the relations, so it defines a homomorphism $q\colon G_\omega\to\Q$. Thus $b$ has infinite order. As for $W$, let
\[
P=G_\omega/\gen b=\langle a,\bar y_i\mid pa=0,\ p^{2i}\bar y_i=a\rangle,
\]
and let $\chi\colon P\to\Q/\Z$ be the homomorphism induced by $q$, so that $\chi(\bar y_i)=p^{-i}+\Z$ and $\chi(a)=0$. Since $P$ is a torsion group, the rank is one and $q$ is the coordinate map of $(G_\omega,b)$; and, as in observation (i) of the proof of Theorem~\ref{thm:W}, the quotient map $G_\omega\to P$ maps $T$ isomorphically onto $\ker\chi$. Eliminating $a=p^2\bar y_1$, we see that $P\cong\bigl(\bigoplus_{i\ge1}\Z_{p^{2i+1}}\,u_i\bigr)/N$, where $N$ is spanned by the elements $p^{2i}u_i-p^2u_1$ of the socle, and $a$ is the class of $p^2u_1$. The functional ``sum of the coefficients'' on the socle $\bigoplus_i\Fp\,p^{2i}u_i$ vanishes on $N$ but not on $p^2u_1$, and therefore $a\ne0$. Consequently, every element of $G_\omega$ has a unique normal form $kb+\varepsilon a+\sum_ic_iy_i$ with $k\in\Z$, $0\le\varepsilon<p$ and $0\le c_i<p^{2i}$. Indeed, the relations $pa=0$ and $p^{2i}y_i=p^ib+a$ allow us to reduce the coefficients; and the image in $G_\omega/\gen{b,a}=\bigoplus_i\Z_{p^{2i}}\bar y_i$ determines the $c_i$, then $\varepsilon$ is determined because $a\ne0$ in $P$, and $k$ is determined because $b$ has infinite order. Thus $G_\omega$ is a computable group.

The factor-group $P/\gen a=\bigoplus_i\Z_{p^{2i}}\,\bar y_i$ is the group $P$ of $W$, and $\chi$ induces on it the homomorphism $\chi$ of the proof of Theorem~\ref{thm:W}. Elements of infinite height in $P$ map to $0$ in this direct sum of cyclic groups, so $p^\omega P\subseteq\gen a$; and $a=p^{2i}\bar y_i$ for all $i$. Thus $p^\omega P=\gen a$, and $P$ is reduced. Recall that $T\cong K=\ker\chi$. The elements $k_i=y_i-py_{i+1}$ of $G_\omega$ are torsion, since $q(k_i)=0$, and
\[
p^{2i+1}k_i=p(p^ib+a)-(p^{i+1}b+a)=-a .
\]
Hence $a\in p^\omega T$, and $\gen a\subseteq p^\omega K\subseteq p^\omega P=\gen a$. Moreover, $K/\gen a$ is the kernel of the homomorphism induced by $\chi$ on $P/\gen a$, that is, $T(W)\cong\bigoplus_i\Z_{p^{2i-1}}$ (Theorem~\ref{thm:W}(b)).

For relative computable categoricity, we say that $w\in G_\omega$ is admissible of index $i$ if $p^{2i}w=p^ib+a$. For admissible $w_1,\dots,w_j$, the assignment $b\mapsto b$, $a\mapsto a$, $y_i\mapsto w_i$ ($i\le j$), $y_l\mapsto y_l$ ($l>j$) respects the defining relations of $G_\omega$, and so it defines an endomorphism $\theta$. It is the identity on $\gen{b,a}$. The factor-group $G_\omega/\gen{b,a}=P/\gen a$ is the group $P$ of $W$, and the image $x$ of an admissible element $w$ of index $i$ satisfies $p^{2i}x=0$ and $\chi(x)=p^{-i}+\Z$, because $q(w)=p^{-i}$. Hence $\theta$ induces on $G_\omega/\gen{b,a}$ a map of the kind that was shown to be bijective in the proof of Theorem~\ref{thm:W}(d). We claim that $\theta$ is an automorphism. If $\theta(x)=0$, then $x\in\gen{b,a}$ because the induced map is injective, and so $x=\theta(x)=0$. Also, $\theta(G_\omega)+\gen{b,a}=G_\omega$ because the induced map is onto, while $\gen{b,a}\subseteq\theta(G_\omega)$. This proves the claim. Now the algorithm of Theorem~\ref{thm:W}(d) applies verbatim in a copy in which the images $b',a'$ of $b,a$ are named, with the condition ``$p^{2i}w'=p^ib'+a'$'' in place of ``$p^{2i}w'=p^ib'$''. (Note that $a=p^2y_1-pb$, so $G_\omega$ is generated by $b$ and the $y_i$.)
\end{proof}

\begin{remark}\label{rem:Gomegak}
Replacing the relation $pa=0$ by $p^ka=0$ gives a relatively \cc\ group of rank one with $p^\omega T=\gen a\cong\Z_{p^k}$. The proof is the same, with two changes. First, $p^{2i+1}k_i=(p-1)a$, and $p-1$ is a unit modulo $p^k$, so again $a\in p^\omega T$. Second, to see that $a$ has order exactly $p^k$, note that $a\mapsto p^{-k}+\Z$, $\bar y_i\mapsto p^{-(2i+k)}+\Z$ respects the defining relations $p^ka=0$, $p^{2i}\bar y_i=a$ of $P=G/\gen b$; in the normal form we now have $0\le\varepsilon<p^k$, and $T$ has length $\omega+k$. Since $T$ is reduced, $T=T_p/D_p$ here. So, even for a \cc\ group of rank one, the first Ulm subgroup $p^\omega(T_p/D_p)$ of the reduced primary part can be any finite cyclic $p$-group; by Theorem~B it is always finite. The group $p^\omega T_p$ itself need not be finite: in the group $\Z\oplus\Zp$ it is $\Zp$. This group is \cc: in a computable copy $H$, let $b'$ be the image of $(1,0)$; then $T(H)$ is decidable, $H=T(H)\oplus\gen{b'}$, and $T(H)$ is a computable copy of the \cc\ group $\Zp$.
\end{remark}

\section{The case of split primary components}\label{sec:split}

In this section we consider the computably categorical groups in which the primary components detach as direct summands. In contrast with the examples of the previous section, in this case the reduction to the primary components works.

\begin{theorem}\label{thm:split}
Let $G$ be a computable, computably categorical abelian group of finite rank such that every primary component $T_p$ is a direct summand of $G$ (for instance, $T(G)$ is a direct summand, or $G/T(G)$ is finitely generated). Then every $T_p$ is computably categorical, and every $T_p/D_p$ is bounded.
\end{theorem}
\begin{proof}
Fix $p$ and a rational basis. We may assume that $T_p$ is infinite, because a finite group is computably categorical and bounded. Note that $T_p$ is a decidable subgroup of $G$ (to decide whether $g\in T_p$, compute $q(g)$ and the order of $g$). Thus $G/T_p$ has a computable copy $Q$, and $Q$ has no $p$-torsion. Let $A_1,A_2$ be computable copies of $T_p$. Since $T_p$ is a direct summand, $A_1\oplus Q$ and $A_2\oplus Q$ are computable copies of $G$. Computable isomorphisms from $G$ onto them restrict to computable isomorphisms from $T_p(G)$ onto $A_1$ and onto $A_2$. Thus $T_p$ is \cc, and by the Goncharov--Smith classification its reduced part is bounded.
\end{proof}

\begin{remark}\label{rem:split}
The same argument shows: if $G$ has finite computable dimension and every $T_p$ is a direct summand (then $G$ has finite rank by Theorem~\ref{thm:infrank}), then every $T_p$ has finite computable dimension, hence is \cc\ by \cite[Corollary~1 to Theorem~3]{Gon80} (for torsion groups in general see \cite[Theorem~1.5]{MN}). By Corollary~\ref{cor:Wcons}, the hypothesis that the components split cannot be dropped from Theorem~\ref{thm:split}. In \cite{Mel26}, Theorem~\ref{thm:split} was stated with the additional conclusion that $G$ is relatively $\Delta^0_3$-categorical, which was derived from the boundedness of the groups $T_p/D_p$ (see Corollary~\ref{cor:bounded}). By Theorem~C, this conclusion holds for all computably categorical abelian groups.
\end{remark}

\section{Open questions}\label{sec:questions}

We finish the paper with several open questions. We begin with the classical problem that motivated this work.

\begin{question}[Mal'cev]\label{q:malcev}
Describe the computably categorical abelian groups.
\end{question}

\noindent The problem goes back to Mal'cev \cite{Mal61,Mal62}. It is often attributed to Goncharov, who was perhaps the first to advertise it outside the USSR; see \cite[Section~1]{MN} and \cite[Section~9.3.2]{DM25}. Purely algebraic descriptions are known for torsion-free groups \cite{Nur74} and for $p$-groups \cite{Gon80,Smi81}, but already for torsion groups the index set of the computably categorical groups is $\Pi^0_4$-complete \cite{MN}. By Theorem~\ref{thm:infrank} it suffices to consider groups of finite rank. By Theorems~B and~C, in a computably categorical group every $p^\omega(T_p/D_p)$ is finite, and the group is relatively $\Delta^0_3$-categorical; by Theorem~E, the index set of the computably categorical abelian groups belongs to $\Pi^0_5$. On the other hand, one cannot argue prime by prime: the primary components of a computably categorical group of rank one need not be computably categorical, and computable categoricity is not determined by the torsion subgroup and the torsion-free quotient (Corollary~\ref{cor:Wcons}). Moreover, a computably categorical group of rank one need not be relatively $\Delta^0_2$-categorical (Theorem~D). The questions \cite[Questions~9.2--9.5]{Mel26} are answered by Theorems~A--E. The next questions isolate more specific problems suggested by our results.

\begin{question}\label{q:pi4}
Is the index set of the computably categorical abelian groups $\Pi^0_4$-complete?
\end{question}

\noindent By Theorem~E it is $\Pi^0_4$-hard and belongs to $\Pi^0_5$, and it is $\Pi^0_4$-complete within the class of groups whose reduced primary parts are all bounded.

\begin{question}\label{q:constants}
Let $G$ be a computably categorical abelian group and $\bar c$ a finite tuple of $G$. Is $(G,\bar c)$ computably categorical? Is the computable dimension of $(G,\bar c)$ either $1$ or $\omega$ for every computable abelian group $G$ and every finite tuple $\bar c$ of $G$?
\end{question}

\noindent For groups of infinite rank the answer to the second question is positive (Theorem~\ref{thm:infrank}). If $(G,\bar c)$ has finite computable dimension, then $G$ is computably categorical and $(G,\bar c)$ is relatively $\Delta^0_3$-categorical (Theorems~A and~C); hence a positive answer to the first question implies a positive answer to the second. The first question is thus whether, in a computably categorical group of finite rank, any two tuples that are conjugate under an automorphism are conjugate under a computable automorphism. For arbitrary structures, computable categoricity is not preserved under naming constants \cite{CGKS99}; the expansion of a computably categorical structure by a single constant can even have computable dimension $\omega$ \cite{HKS03}. A positive answer would extend Theorem~F(b) to codings that use parameters.

\begin{question}\label{q:aut}
Which groups are of the form $\Aut(A,\bar c)$ for an abelian group $A$ and a finite tuple $\bar c$?
\end{question}

\noindent A natural structure not bi-interpretable with any $(A,\bar c)$ would extend Proposition~\ref{prop:C3} to codings with parameters without appeal to Theorem~C.

\appendix

\section{Proofs for the preliminaries}\label{app:prelim}

In this appendix we give the proofs that were deferred in Section~\ref{sec:prelim}.

\subsection{The standard facts}\label{app:std}
\begin{proof}[Proof of Lemma~\ref{lem:std}\textup{(a)--(c)}]
\ref{std:iso} The inclusion $p^\xi T_p\subseteq p^\xi G\cap T_p$ is clear. We prove the other inclusion by induction on $\xi$. At limit stages we take intersections, so there is nothing to prove. For the successor step, suppose $x=py\in T_p$, where $y\in p^\xi G$. Then $y\in T_p$ as well, because $p^nx=0$ implies $p^{n+1}y=0$. By the inductive hypothesis, $y\in p^\xi G\cap T_p=p^\xi T_p$, and thus $x\in p^{\xi+1}T_p$.

\ref{std:fq} Again, we use induction on $\xi$. For the successor step, note that $p\bigl((p^\xi G+A)/A\bigr)=(p^{\xi+1}G+pA+A)/A=(p^{\xi+1}G+A)/A$. Now let $\lambda$ be a limit ordinal, and suppose that for every $\xi<\lambda$ there is $a_\xi\in A$ such that $x-a_\xi\in p^\xi G$. Since $A$ is finite, some $a\in A$ serves as $a_\xi$ for cofinally many $\xi<\lambda$ and, hence, for all $\xi<\lambda$. It follows that $x-a\in p^\lambda G$. The case $\xi=\infty$ is the case of a sufficiently large ordinal. The last statement of (b) follows, since a $p$-group $R$ is reduced iff $p^\infty R=0$.

\ref{std:socle} Let $R$ be a reduced $p$-group with $R[p]$ finite. The groups $(p^nR)[p]$ form a decreasing sequence of finite groups, so there is $n_0$ such that $(p^nR)[p]=(p^{n_0}R)[p]$ for all $n\ge n_0$. We claim that $(p^{n_0}R)[p]=0$. Let $x\in(p^{n_0}R)[p]$, and consider the tree of all finite sequences $(x_0,\dots,x_k)$ with $x_0=x$ and $px_{i+1}=x_i$. The tree is finitely branching, because the solutions of $py=x_i$ form a coset of $R[p]$. It has nodes of every finite length, because $x\in p^nR$ for every $n$. By K\"onig's Lemma, the tree has an infinite path. The elements of this path generate a divisible subgroup of $R$; since $R$ is reduced, we must have $x=0$. This proves the claim. It follows that $p^{n_0}R=0$, and a bounded group with a finite socle is finite. The second statement follows by splitting off the divisible part.
\end{proof}

\subsection{Groups of infinite rank}\label{app:infrank}
We give two proofs of Theorem~\ref{thm:infrank}.

\paragraph{Goncharov's proof sketch.} In \cite[Section~1]{Gon80} a computable structure is called \emph{unbounded} relative to a computable family $\psi=\{\psi_{ij}\}$ of quantifier-free formulae if it has a computable copy, presented as a computable union of finite partial substructures $M_0\subseteq M_1\subseteq\cdots$, with the following property: for every $t_0$ and every unbounded non-decreasing computable function $g$ there are $t\ge t_0$ and an embedding of $M_t$ into $M_{t+1}$ which is the identity on $M_{t_0}$ and which sends some tuple of elements below $g(t)$ that satisfies $\bigwedge_{j\le t+1}\psi_{ij}$ in $M_{t+1}$, for some $i\le t$, to a tuple that does not. (Here the $M_t$ are finite subsets with the restriction of the atomic diagram; for a group with an element of infinite order they are not subgroups.) The Proposition of that section shows, by a finite injury construction, that an unbounded structure has a computable sequence of computable copies such that for $i\ne j$ no computable map from the $i$-th copy to the $j$-th is a homomorphism preserving the truth and the falsity of the formulae of $\psi$. Moreover, given any computable class of computable structures, one can construct a copy with no such computable map into any member of the class. Theorem~1 of \cite{Gon80} states that every computable abelian group of infinite rank is unbounded, for formulae $\psi_{ij}$ saying that a tuple satisfies no non-trivial linear relation with coefficients bounded by $j$. Its proof is written for arbitrary abelian groups, not only for torsion-free ones: it fixes an element of infinite order and, in a finitely generated subgroup, splits off a pure subgroup containing the elements already present, and then the torsion part of a complement. (Only the torsion-free case is recorded there as a corollary, with a reference to Nurtazin.) Since a computable isomorphism preserves all formulae, the copies obtained in this way are pairwise not computably isomorphic as groups. This gives the theorem for $G$. For $(G,\bar c)$, we name the images of $\bar c$ in each copy.

\paragraph{A second proof, by the metatheorem.} We first recall the setting of \cite{HTM}. A \emph{pregeometry} on a set $X$ is an operator $\mathrm{cl}$ on the subsets of $X$ such that (1)~$A\subseteq\mathrm{cl}(A)$ and $\mathrm{cl}(\mathrm{cl}(A))=\mathrm{cl}(A)$; (2)~$A\subseteq B$ implies $\mathrm{cl}(A)\subseteq\mathrm{cl}(B)$; (3)~(finite character) $\mathrm{cl}(A)$ is the union of the sets $\mathrm{cl}(B)$ with $B\subseteq A$ finite; and (4)~(exchange) if $a\in\mathrm{cl}(A\cup\{b\})$ and $a\notin\mathrm{cl}(A)$, then $b\in\mathrm{cl}(A\cup\{a\})$. One should think of $\mathrm{cl}(A)$ as the ``span'' of $A$; the model example is the linear span in a vector space. A set is \emph{independent} if none of its elements lies in the closure of the others, a \emph{basis} is a maximal independent set, and all bases have the same cardinality, the \emph{dimension}. A pregeometry on a structure $M$ is \emph{relatively intrinsically c.e.}\ if in every copy of $M$ the relations $x\in\mathrm{cl}(y_1,\dots,y_n)$ are c.e.\ relative to the atomic diagram of the copy, uniformly in $n$ \cite[Definition~2.1]{HTM}. This is the case when these relations are defined in $M$, uniformly in $n$, by computable infinitary existential formulae.

For an abelian group $G$ and $A\subseteq G$ let
\[
\mathrm{cl}(A)=\{x\in G:\ nx\in\gen A\ \text{for some integer }n\ne0\}.
\]
Thus $x\in\mathrm{cl}(A)$ iff the image of $x$ in the torsion-free group $G/T(G)$ depends linearly on the image of $A$ (in the divisible hull of $G/T(G)$, which is a vector space over $\Q$). So $\mathrm{cl}$ is a pregeometry on $G$; this is, of course, linear (Pr\"ufer) independence over $\Z$. Here $\mathrm{cl}(\emptyset)=T(G)$, the dimension is the rank of $G$, and a \emph{basis} is a maximal $\Z$-independent set. A tuple $\bar u$ is \emph{independent over} $\bar c$ if $\sum_in_iu_i\in\mathrm{cl}(\bar c)$ only when all $n_i=0$. The relations $x\in\mathrm{cl}(y_1,\dots,y_n)$ are defined by computable infinitary existential formulae (effective disjunctions of the equations $kx=\sum_im_iy_i$ with $k\ne0$), so $\mathrm{cl}$ is relatively intrinsically c.e. The two conditions of \cite{HTM} read as follows for a computable structure $M$ with such a pregeometry.
\begin{description}[leftmargin=1.6cm,style=nextline]
\item[Condition G] (i) Independent tuples are \emph{locally indistinguishable}: for every tuple $\bar c$, all tuples $\bar u,\bar v$ of the same length that are independent over $\bar c$, and every existential formula $\varphi$ with $M\models\varphi(\bar c,\bar u)$, there is $\bar w$ independent over $\bar c$ with $M\models\varphi(\bar c,\bar w)$ and $w_i\in\mathrm{cl}(\bar c,v_1,\dots,v_i)$ for all $i$. (ii) The set of existential formulae $\varphi(\bar c,\bar x)$ that are satisfied by some tuple independent over $\bar c$ is c.e., uniformly in $\bar c$.
\item[Condition B] Dependent elements are dense: there is $m$ such that whenever $\bar c$ contains at least $m$ independent elements, $\psi$ is quantifier-free, $a\in M$ and $M\models\exists\bar y\,\psi(\bar c,\bar y,a)$, there is $b\in\mathrm{cl}(\bar c)$ with $M\models\exists\bar y\,\psi(\bar c,\bar y,b)$.
\end{description}
\noindent Let us explain the intuition behind the two conditions. Condition~G says that independent tuples cannot be told apart by existential formulae: whatever such a formula says about one independent tuple is also true of independent witnesses that can be found inside the closure of any other independent tuple. This is what allows us to build a copy while keeping a basis under control. Condition~B says that no existential formula can force an element to be independent of $\bar c$. So a construction can always replace an element that was meant to be independent by a dependent one, and this is how one builds a copy without a computable basis. In the terminology of \cite{HTM}, the conclusion of the next theorem says that $M$ has the \emph{Mal'cev property}.

\begin{theorem}[metatheorem; {\cite[Theorem~1.2, Propositions~3.1 and~3.4]{HTM}}]\label{thm:meta}
Let $M$ be a computable structure with a relatively intrinsically c.e.\ pregeometry of infinite dimension. If $M$ satisfies Conditions~G and~B, then $M$ has a computable copy $\mathcal G$ with a computable basis and a computable copy $\mathcal B$ with no computable basis, and there is a $\Delta^0_2$ isomorphism $\mathcal G\to\mathcal B$.
\end{theorem}

\noindent We remark that Condition~G is a property of the given computable presentation of $M$, and not only of its isomorphism type \cite[Remark~3.3]{HTM}. This causes no difficulty below, because Proposition~\ref{prop:condG} holds for every computable presentation. The copy $\mathcal B$ is obtained in \cite[Proposition~3.4]{HTM} from a copy with a computable basis by a finite injury construction, which is only sketched there.

\begin{proposition}\label{prop:condG}
Every computable abelian group of infinite rank, torsion-free or not, satisfies Condition~G.
\end{proposition}
\noindent This is stated in \cite[Lemmas~3.11 and~3.12]{Mel}. We include a short proof; it uses only the splitting of a finitely generated subgroup over the closure of the parameters, which is also used in the proof of Lemma~\ref{lem:condB} below.

\begin{proof}
Let $G$ be a computable abelian group of infinite rank. We use the following observation. Let $\bar c$ be a tuple of $G$, let $X\le G$ be a finitely generated subgroup that contains $\bar c$, and let $C=X\cap\mathrm{cl}(\bar c)$. Then $X/C$ is finitely generated and torsion-free, hence free, and so $X=C\oplus F$ for a free subgroup $F$ of finite rank. If $\theta\colon F\to G$ is a homomorphism that maps a basis of $F$ to elements $g_1,\dots,g_m$ that are independent over $\bar c$, then the homomorphism $\tau\colon X\to G$ which is the identity on $C$ and equal to $\theta$ on $F$ is injective. Indeed, if $c+\sum_jk_jg_j=0$ with $c\in C$, then $\sum_jk_jg_j\in\mathrm{cl}(\bar c)$, so all $k_j=0$, and then $c=0$.

(i) Let $\bar u,\bar v$ be tuples of length $n$ that are independent over $\bar c$, and let $\varphi(\bar c,\bar x)=\exists\bar y\,\psi(\bar c,\bar x,\bar y)$ with $\psi$ quantifier-free and $G\models\psi(\bar c,\bar u,\bar y)$. Let $X=\gen{\bar c,\bar u,\bar y}=C\oplus F$ as in the observation, and let $u^*_j$ be the component of $u_j$ in $F$. The elements $u^*_1,\dots,u^*_n$ are independent: if $\sum_jn_ju^*_j=0$, then $\sum_jn_ju_j\in C\subseteq\mathrm{cl}(\bar c)$, so all $n_j=0$. For $j\le n$ let $F_j=\{f\in F:kf\in\gen{u^*_1,\dots,u^*_j}\text{ for some integer }k\ne0\}$. The subgroups $0=F_0\le F_1\le\cdots\le F_n$ are pure in $F$, each quotient $F_j/F_{j-1}$ is finitely generated, torsion-free and of rank one, hence infinite cyclic, and $F/F_n$ is free. So $F$ has a basis $f_1,\dots,f_m$ such that $f_1,\dots,f_j$ is a basis of $F_j$ for every $j\le n$. Since $G$ has infinite rank, there are $g_{n+1},\dots,g_m\in G$ such that $v_1,\dots,v_n,g_{n+1},\dots,g_m$ are independent over $\bar c$. Let $\tau\colon X\to G$ be the identity on $C$, with $\tau(f_j)=v_j$ for $j\le n$ and $\tau(f_j)=g_j$ for $j>n$. By the observation, $\tau$ is an embedding which fixes $\bar c$, so it preserves the quantifier-free formula $\psi$, and $G\models\varphi(\bar c,\bar w)$ for $\bar w=\tau(\bar u)$. Write $u_j=c_j+u^*_j$ with $c_j\in C$ and $u^*_j=\sum_{i\le j}a_{ij}f_i$ with integers $a_{ij}$. Then $a_{jj}\ne0$, since otherwise $u^*_j\in F_{j-1}$, which has rank $j-1$ and contains $u^*_1,\dots,u^*_{j-1}$. Now $w_j=c_j+\sum_{i\le j}a_{ij}v_i\in\mathrm{cl}(\bar c,v_1,\dots,v_j)$. If $\sum_jn_jw_j\in\mathrm{cl}(\bar c)$, then $\sum_i\bigl(\sum_{j\ge i}n_ja_{ij}\bigr)v_i\in\mathrm{cl}(\bar c)$, so $\sum_{j\ge i}n_ja_{ij}=0$ for every $i$, and $n_j=0$ for all $j$ because the matrix $(a_{ij})$ is triangular with non-zero diagonal. Thus $\bar w$ is independent over $\bar c$.

(ii) Uniformly in $\bar c$, we enumerate the formulae $\varphi(\bar c,\bar x)=\exists\bar y\,\psi(\bar c,\bar x,\bar y)$ for which there are $k<\omega$ and tuples $\bar u,\bar y$ in the computable group $G\oplus\Z^k$ such that $G\oplus\Z^k\models\psi((\bar c,0),\bar u,\bar y)$ and the projections of $u_1,\dots,u_n$ to $\Z^k$ are linearly independent. For given $k$, $\bar u$ and $\bar y$ both conditions are decidable. We show that these are exactly the formulae in (ii). Suppose that $G\models\psi(\bar c,\bar u,\bar y)$ with $\bar u$ independent over $\bar c$, and let $X=C\oplus F$ be as in (i). The embedding of $X$ into $G\oplus\Z^k$, where $k$ is the rank of $F$, which is the inclusion on $C$ and an isomorphism of $F$ onto $\Z^k$, maps $\bar c$ to $(\bar c,0)$ and preserves $\psi$, and the projections of the images of the $u_j$ to $\Z^k$ are the images of the $u^*_j$, which are independent. Conversely, suppose that $G\oplus\Z^k\models\psi((\bar c,0),\bar u,\bar y)$ with independent projections $z_1,\dots,z_n\in\Z^k$ of $\bar u$. Let $X_0\le G$ be generated by the first coordinates of $\bar c,\bar u,\bar y$, and choose $g_1,\dots,g_k\in G$ that are independent over a finite generating tuple of $X_0$. As in the observation, $\sigma(x,z)=x+\sum_iz_ig_i$ defines an embedding $\sigma$ of $X_0\oplus\Z^k$ into $G$; it maps $(\bar c,0)$ to $\bar c$ and preserves $\psi$. If $\sum_jn_j\sigma(u_j)\in\mathrm{cl}(\bar c)\subseteq\mathrm{cl}(X_0)$, then $\sum_jn_jz_j=0$, and so all $n_j=0$. So $\bar w=\sigma(\bar u)$ is independent over $\bar c$, and $G\models\varphi(\bar c,\bar w)$.
\end{proof}
\noindent For torsion-free groups both conditions are verified in \cite[Section~4.4]{HTM}. The existence of $\mathcal G$ is Dobritsa's Theorem \cite{Dob83}; see \cite[Proposition~3.10]{Mel}. Condition~B for arbitrary abelian groups is not stated in these sources, so we verify it.

\begin{lemma}\label{lem:condB}
Every abelian group $G$ satisfies Condition~B with $m=1$.
\end{lemma}
\begin{proof}
Suppose $\bar c$ contains an element $u$ of infinite order, and suppose $G\models\psi(\bar c,\bar w,a)$, where $\psi$ is quantifier-free. Replacing $\psi$ by a true disjunct of its disjunctive normal form, we may assume that $\psi$ is a conjunction of equations $t_i(\bar c,\bar w,a)=0$ and inequations $s_j(\bar c,\bar w,a)\ne0$, where the $t_i,s_j$ are $\Z$-linear terms. We need to find $b\in\mathrm{cl}(\bar c)$ and $\bar w'$ such that $G\models\psi(\bar c,\bar w',b)$.

Let $X$ be the subgroup generated by $\bar c,\bar w,a$, and let $C=X\cap\mathrm{cl}(\bar c)$. Then $X/C$ is finitely generated and torsion-free, hence free. Therefore $X=C\oplus W$, where $W$ is free on some $h_1,\dots,h_k$. The idea is to map the generators $h_l$ into $C$ without destroying the inequations. More formally, we define a homomorphism $\tau\colon X\to C$ that is the identity on $C$ and has $\tau(h_l)=m_lu$ for suitable integers $m_l$, so that $\tau(x_j)\ne0$ for each of the finitely many non-zero elements $x_j=s_j(\bar c,\bar w,a)$.

The integers $m_l$ are chosen for $l=k,k-1,\dots,1$ in turn. Suppose we replace $h_k$ by $m_ku$ and keep the other generators. An element $x=g+\sum_{l\le k}n_lh_l\ne0$, where $g\in C$, is sent to $(g+n_km_ku)+\sum_{l<k}n_lh_l$. The latter can be zero only if $n_l=0$ for all $l<k$, $n_k\ne0$ and $n_km_ku=-g$. Since $u$ has infinite order, this excludes at most one value of $m_k$ for each $x_j$. Choose $m_k$ that avoids these finitely many values. Then continue in the same way with $h_{k-1}$ and the images of the $x_j$, and so on.

Now put $b=\tau(a)$ and $\bar w'=\tau(\bar w)$. Since $\tau$ is a homomorphism that fixes $\bar c$, the equations $t_i(\bar c,\bar w',b)=\tau(t_i(\bar c,\bar w,a))=0$ hold, and the inequations hold by the choice of $\tau$. Thus $G\models\psi(\bar c,\bar w',b)$, and $b\in C\subseteq\mathrm{cl}(\bar c)$.
\end{proof}

\begin{proposition}\label{prop:malcev}
Let $G$ be a computable abelian group of infinite rank. Then $G$ has a computable copy $\mathcal G$ with a computable basis and a computable copy $\mathcal B$ with no computable basis, and there is a $\Delta^0_2$ isomorphism $\mathcal G\to\mathcal B$.
\end{proposition}
\begin{proof}
This follows from Theorem~\ref{thm:meta}, Proposition~\ref{prop:condG} and Lemma~\ref{lem:condB}.
\end{proof}

\begin{proof}[Second proof of Theorem~\ref{thm:infrank}]
Let $\mathcal G,\mathcal B$ be as in Proposition~\ref{prop:malcev}, and let $\tau\colon\mathcal G\to\mathcal B$ be a $\Delta^0_2$ isomorphism. Let $\bar c_{\mathcal G}$ be the image of $\bar c$ under some isomorphism $G\to\mathcal G$. Then $(\mathcal G,\bar c_{\mathcal G})$ and $(\mathcal B,\tau(\bar c_{\mathcal G}))$ are computable copies of $(G,\bar c)$ that are $\Delta^0_2$-isomorphic. We claim that they are not computably isomorphic. Indeed, a computable group isomorphism $\mathcal G\to\mathcal B$ would carry the computable basis of $\mathcal G$ to a computable basis of $\mathcal B$, which is impossible. It remains to apply Theorem~\ref{thm:delta2}.
\end{proof}

\section{Lists of elements of infinite height: proof of Lemma \ref{lem:lists}}\label{sec:lists}

Throughout this appendix $G$ is a computable group of finite rank $r$, $\bar b$ is a rational basis of $G$ with $F=\langle\bar b\rangle$ and pair $(P,\chi)$, $p$ is a prime, $K=\ker\chi\cap P_p$, and $M=M_p(G)$. We write $\pi:M\to P_p$ for the projection $(x,v)\mapsto x$; its kernel is $\J_pF$. On $\Q_p^r$ we use the norm $\|v\|=\max_l|v_l|_p$, where $|p|_p=p^{-1}$; so $\J_p^r=\{v:\|v\|\leq1\}$ and $p^j\J_p^r=\{v:\|v\|\leq p^{-j}\}$.

The proof follows the pattern of Theorem \ref{thm:delta2}, as in the proof of Lemma \ref{lem:primes} (compare \cite[Sections 4.3--4.4]{Mel26}): we build a computable copy $B$ of $G$ which is $\Delta^0_2$-isomorphic to $G$ unless some $\varphi_e$ is a computable isomorphism of $G$ onto $B$. Under finite computable dimension there is such an isomorphism, and the construction forces it to induce a map $\Gamma:M\to M$ which moves the elements of $P_p$, listed in a fixed order, strictly forward. This bounds the elements of $p^\omega P_p$ of bounded order.

\subsection{Elements of infinite height in $M$}\label{sec:lists-deep}

\begin{lemma}\label{lem:deep-module}
\begin{enumerate}
\item The projection $\pi$ maps $p^\omega M$ onto $p^\omega P_p$.
\item Suppose that $U_p(G)$ is finite. Then for every $a<\omega$ the set of $x\in P_p$ such that $(x,v)\in p^\omega M$ for some $v\in p^{-a}\J_p^r$ is finite. In particular, $(p^\omega P_p)[p^k]$ is finite for every $k$.
\end{enumerate}
\end{lemma}

\begin{proof}
(a) Clearly $\pi(p^\omega M)\subseteq p^\omega P_p$. Let $x\in p^\omega P_p$, and for $n<\omega$ let $C_n=\{v\in\chi(x)+\J_p^r:(x,v)\in p^nM\}$. If $x=p^nz$ with $z\in P_p$, and $w\in\chi(z)+\J_p^r$, then $(x,p^nw)=p^n(z,w)$, so $C_n\neq\emptyset$. If $v\in C_n$ and $v'-v\in p^n\J_p^r$, then $(x,v')=(x,v)+p^n(0,p^{-n}(v'-v))\in p^nM$. So $C_n$ is a union of cosets of $p^n\J_p^r$, hence closed in the compact set $\chi(x)+\J_p^r$ (see~\ref{O:compact}). The sets $C_n$ decrease, so they have a common element $v$, and $(x,v)\in p^\omega M$.

(b) Let $\Lambda=q_M(p^\omega M)$ and $\Lambda_0=\{w\in\J_p^r:(0,w)\in p^\omega M\}$; these are $\J_p$-submodules of $\Q_p^r$, and $\Lambda_0\subseteq\Lambda\cap p^{-a}\J_p^r$. Every $v\in\Lambda$ has $p^kv\in \Lambda_0$ for some $k$: if $(x,v)\in p^\omega M$ and $p^kx=0$, then $(0,p^kv)=p^k(x,v)\in p^\omega M$. The module $\Lambda\cap p^{-a}\J_p^r$ is finitely generated (see~\ref{O:noeth}), so $(\Lambda\cap p^{-a}\J_p^r)/\Lambda_0$ is a finitely generated torsion $\J_p$-module, and therefore finite. If $(x,v),(x',v')\in p^\omega M$ and $v-v'\in \Lambda_0$, then $(x-x',0)=(x,v)-(x',v')-(0,v-v')\in p^\omega M\cap T(M)$, and by Lemma \ref{lem:scalar}(b) and Lemma \ref{lem:Mheights}(a) the torsion lift maps $x-x'$ into $p^\omega T_p(G)=U_p(G)$. So the number of such $x$ is at most $|(\Lambda\cap p^{-a}\J_p^r)/\Lambda_0|\cdot|U_p(G)|$. For the last claim, let $x\in(p^\omega P_p)[p^k]$; by (a) there is $v$ with $(x,v)\in p^\omega M$, and $p^kv\in\J_p^r$ because $(0,p^kv)=p^k(x,v)\in M$.
\end{proof}

\subsection{The construction}\label{sec:lists-construction}

We use the notation of Section \ref{sec:frame} with $C=G$. Fix an enumeration $w_0,w_1,\dots$ of $P_p$ without repetitions and elements $a_i\in G$ with $a_i+F=w_i$, both computable. (If $P_p$ is finite the enumeration is finite; this does not happen under the hypotheses of Lemma \ref{lem:lists}.) Let $W_i=\langle w_0,\dots,w_i\rangle$ and $W_{-1}=0$, and for $x\in P_p$ let $\nu(x)$ be the least $i$ with $x\in W_i$. For an element $y$ of $B$ we write $y_p$ for the $p$-component of its first coordinate, and $\epsilon_l=(0,e_l)\in B$. We write $\ell^*(e,s)$ for the length function $\ell^*(0,e,s)$ of Section \ref{sec:frame} for the map $\varphi_e:G\to B$, where $C_0=G$.

The construction has requirements $R_i$, $i\in\omega$, one for each element $w_i$. At stage $s$, the requirement $R_i$ is \emph{controlled} by the least $e\leq i$ with $\ell^*(e,s)>i$, if there is one. It is \emph{eligible} at stage $s$ if it is controlled by some $e$, and $\varphi_e$ converges within $s$ steps on $b_1,\dots,b_r,a_0,\dots,a_i$ to elements of $B$ whose first coordinates lie in $P'_s$. For an eligible requirement $R_i$ controlled by $e$ we put
\[
c_l(i,s)=f_s^{-1}(\varphi_e(b_l)_p)\quad(l\leq r),\qquad d_j(i,s)=f_s^{-1}(\varphi_e(a_j)_p)\quad(j\leq i).
\]

\emph{Construction.} At stage $s$ we perform the expansion step that adjoins $x_0,\dots,x_s$. Then we scan the requirements $R_0,\dots,R_s$ in turn, skipping those that are not eligible. When we reach an eligible requirement $R_i$ controlled by $e$, let $Q=Q_i(s)$ be the subgroup of $D_s$ generated by
\begin{itemize}
\item $Q_{i'}(s)$ and $d_{i'}(i',s)$, for every eligible $R_{i'}$ with $i'<i$;
\item $x_j$ and $f_s^{-1}(j)$, for every $j\leq e$ (with $j\in P'_s$);
\item $c_l(i,s)$ for $l\leq r$, and $d_j(i,s)$ for $j<i$;
\end{itemize}
and let $d=d_i(i,s)$. If
\begin{equation}\label{eq:slot-condition}
(Q+\langle d\rangle)\cap(Q+W_i)=Q,
\end{equation}
we go on to the next requirement. Otherwise $R_i$ \emph{acts}: then $d\notin Q$; let $p^l$ be the order of $d+Q$ in $D_s/Q$ and $z=p^{l-1}d$, choose $\psi:D_s/Q\to\Q/\Z$ with $\psi(z+Q)=1/p+\Z$, let $p^{m_\psi}$ be the order of the image of $\psi_p$, and search for $t\in K$ with $pt=0$, $t\in p^{m_\psi-1}K$ and $t\notin D_s+W_i$. We act with the swap $g$ of Lemma \ref{lem:swap} (for $S=Q$ and $D=D_s$), and end the stage.

If $V_j(G)$ is infinite for every $j$, the search for $t$ terminates, because $(p^{m_\psi-1}K)[p]$ is then infinite and $D_s+W_i$ is finite. Otherwise the construction may stop, for instance here or, if $P_p$ is finite, while it waits for some $w_i$; this does not affect the uniformity of Lemma \ref{lem:lists}, whose conclusion is only claimed under this hypothesis. If the construction stops, there are only finitely many completed stages. In the searches below, the stage $s$ is always a completed stage, at which the relevant values are recorded, and statements about all stages $t\geq s$ refer to the completed stages; so whether such a statement fails, that is, whether some later completed stage disagrees with the recorded values, is a $\Sigma^0_1$ question. We also write $Q_i(t)$, $c_l(i,t)$ and $d_j(i,t)$ for the subgroup of $P$ and the elements computed by the formulas above from $D_t$ and $f_t$ at the end of each completed stage $t$ at which $R_i$ is eligible, also when the scan of stage $t$ does not reach $R_i$. After the action, \eqref{eq:slot-condition} holds for the new values: $Q$ is fixed, $d$ is replaced by $g(d)$, and $p^{l-1}g(d)=g(z)=z+t\notin Q$ (as $g$ is injective and $g(Q)=Q$), so $(Q+\langle g(d)\rangle)/Q$ is cyclic of order $p^l$, and each of its non-zero subgroups contains $z+t+Q$. If \eqref{eq:slot-condition} failed, then $z+t\in Q+W_i$, and $t\in D_s+W_i$, which is not the case.

\begin{lemma}\label{lem:slot-settle}
Suppose that $V_j(G)$ is infinite for every $j$. Then for every $i$, the index controlling $R_i$ and the eligibility of $R_i$ change only finitely often, $R_i$ acts only finitely often, and if $R_i$ is eventually eligible, then $Q_i(s)$, $c_l(i,s)$ and $d_j(i,s)$ ($l\leq r$, $j\leq i$) are eventually constant. Moreover, after some stage every scan reaches $R_i$.
\end{lemma}

\begin{proof}
By induction on $i$. Since $\ell^*(e,s)$ is non-decreasing in $s$, the index controlling $R_i$ can change only from none to some $e\leq i$ and then to smaller values, so at most $i+1$ times; and once $R_i$ is eligible and controlled by a fixed index, it remains eligible. Let $s_0$ be a stage after which the requirements $R_{i'}$ with $i'<i$ do not act and their controlling indices, eligibility and data are constant, and the controlling index and eligibility of $R_i$ are constant. After $s_0$, the scan reaches $R_i$ at every stage. An action of $R_{i''}$ with $i''>i$ is the identity on $Q_{i''}(s)$, which contains $Q_i(s)$ and $d_i(i,s)$ when $R_i$ is eligible; and an action of $R_i$ is the identity on $Q_i(s)$. Since an action changes $f_s^{-1}(y)$ only if it moves $f_s^{-1}(y)$, the generators of $Q_i(s)$ do not change after $s_0$, except that the finitely many $f_s^{-1}(j)$ with $j\leq e$ appear when $j$ enters $P'_s$. So $Q_i(s)$ and the $c_l(i,s)$, $d_j(i,s)$ with $j<i$ are constant after some $s_1\geq s_0$. After $s_1$, the value $d_i(i,s)$ is moved only by actions of $R_i$. If $R_i$ acts at some stage after $s_1$, then afterwards \eqref{eq:slot-condition} holds for $R_i$, and it continues to hold, because $Q_i(s)$, $d_i(i,s)$ and $W_i$ do not change any more; so $R_i$ acts at most once after $s_1$.
\end{proof}

\begin{lemma}\label{lem:no-iso}
Suppose that $V_j(G)$ is infinite for every $j$ and that no $\varphi_e$ is an isomorphism of $G$ onto $B$. Then $f=\lim_sf_s$ exists and is an isomorphism of pairs computable in $\emptyset'$. Hence $G$ and $B$ are $\Delta^0_2$-isomorphic but not computably isomorphic.
\end{lemma}

\begin{proof}
For every $e$, $\ell^*(e,s)$ is bounded, say by $\ell^*(e)$, and $e$ controls $R_i$ at some stage only if $i<\ell^*(e)$. Fix $j$. If $R_i$ is controlled by some $e\geq j$, then $Q_i(s)$ contains $x_j$ and $f_s^{-1}(j)$ (if $j\in P'_s$), and an action of $R_i$ is the identity on them. So $x_j$ and $f_s^{-1}(j)$ are moved only by actions of requirements $R_i$ with $i<\max_{e<j}\ell^*(e)$ (read as $0$ when $j=0$), and by Lemma \ref{lem:slot-settle} each of these finitely many requirements acts only finitely often. Hence $f_s(x_j)$ and $f_s^{-1}(j)$ are eventually constant, and by Lemma \ref{lem:frame-limit}, $f=\lim_sf_s$ is an isomorphism of pairs computable in $\emptyset'$, which lifts to a $\Delta^0_2$ isomorphism of $G$ onto $B$.
\end{proof}

\subsection{A computable isomorphism}\label{sec:lists-iso}

In this subsection and the next we assume that $V_j(G)$ is infinite for every $j$ and that $G$ has finite computable dimension. By Lemma \ref{lem:no-iso} and Theorem \ref{thm:delta2}, some $\varphi_e$ is an isomorphism of $G$ onto $B$. Let $e_*$ be the least such $e$, let $h=\varphi_{e_*}$, and choose $n_0>e_*$ with $\ell^*(e,s)<n_0$ for all $e<e_*$ and all $s$. For $i\geq n_0$, the requirement $R_i$ is eventually controlled by $e_*$ and eventually eligible. By Lemma \ref{lem:slot-settle}, every requirement has a final controlling index (possibly none) and a final eligibility. Let $n\leq n_0$ be least such that every $R_i$ with $i\geq n$ is finally controlled by $e_*$; then every such requirement is eventually eligible, as $h$ is total. We write $Q_i$ for the final value of $Q_i(s)$ ($i\geq n$), and
\[
c_l=\lim_sf_s^{-1}(h(b_l)_p),\qquad d_j=\lim_sf_s^{-1}(h(a_j)_p).
\]
These limits exist by Lemma \ref{lem:slot-settle}: for $j<n$, the elements $c_l(n,s)$ and $d_j(n,s)$ are among the recorded generators of $Q_n(s)$, which settle, and for $j\geq n$, $d_j(j,s)$ is eventually constant.

\begin{lemma}\label{lem:iso-limit}
\begin{enumerate}
\item For every $y\in P'_p$, $f_s^{-1}(y)$ is eventually constant, and $\phi=\lim_sf_s^{-1}$ is an injective homomorphism of $P'_p$ into $P_p$ with $\chi\circ\phi=\chi'$. We have $\phi(h(b_l)_p)=c_l$ and $\phi(h(a_j)_p)=d_j$.
\item The group $Q_n$ contains $c_1,\dots,c_r$ and the $d_j$ with $j<n$, and for all $i\geq n$,
\begin{equation}\label{eq:slot-chain}
Q_i=Q_n+\langle d_j:n\leq j<i\rangle\qquad\text{and}\qquad(Q_i+\langle d_i\rangle)\cap(Q_i+W_i)=Q_i.
\end{equation}
\end{enumerate}
\end{lemma}

\begin{proof}
(a) We first show that $P'_p$ is generated by the elements $h(b_l)_p$ and $h(a_j)_p$. Let $y\in P'_p$, let $y^*\in B$ have first coordinate $y$, and $g=h^{-1}(y^*)$. Then $(g+F)_p=w_i$ for some $i$, so $g-a_i+F$ has trivial $p$-component, and $m(g-a_i)=\sum_ln_lb_l$ for some integer $m$ coprime to $p$ and integers $n_l$. Applying $h$ and taking $p$-components of first coordinates, $m(y-h(a_i)_p)=\sum_ln_lh(b_l)_p$, and $m$ is invertible on $P'_p$. Since $f_s^{-1}$ is a homomorphism on $P'_s$, and $f_s^{-1}$ of each generator is eventually constant, so is $f_s^{-1}(y)$. The limit $\phi$ is then an injective homomorphism with $\chi\circ\phi=\chi'$, because every $f_s^{-1}$ is.

(b) The first claim holds because $R_n$ is controlled by $e_*$. Let $i>n$. The requirements $R_{i-1}$ and $R_i$ are both controlled by $e_*$ and eligible, so, comparing the generators in the construction, $Q_i(s)=Q_{i-1}(s)+\langle d_{i-1}(i-1,s)\rangle$ at all late stages. This gives the first part of \eqref{eq:slot-chain}. By Lemma \ref{lem:slot-settle}, at late stages every scan reaches $R_i$ and $R_i$ does not act, so \eqref{eq:slot-condition} holds for the final values.
\end{proof}

By \eqref{eq:induced}, $h$ induces a $\J_p$-linear isomorphism $h_M:M\to M_p(B)$ with $h_M\circ\iota=\iota\circ h$, where the elements of $M_p(B)$ are written as pairs with respect to the rational basis $\bar\epsilon$ (Lemma \ref{lem:Mcoord}). Let $A\in\mathrm{GL}_r(\Q)$ be the rational matrix of $h$, so that $q_B(h(g))=Aq(g)$, where $q_B$ is the coordinate map of $(B,\bar\epsilon)$; then $q_{M_p(B)}\circ h_M=A\circ q_M$, as both sides are $\J_p$-linear and agree on $\iota(G)$. The map $(y,v)\mapsto(\phi(y),v)$ is a $\J_p$-linear injection $\phi_M:M_p(B)\to M$, by~\ref{O:pgroups}. Let
\[
\Gamma=\phi_M\circ h_M:M\to M,\qquad\Gamma(y)=\bigl(\Gamma_1(y),Aq_M(y)\bigr).
\]
Thus $\Gamma_1=\pi\circ\Gamma$: the element $\Gamma_1(y)$ is the first coordinate of $\Gamma(y)$, not of $y$. Then $\Gamma$ is an injective $\J_p$-linear map, $\Gamma(p^\xi M)\subseteq p^\xi M$ for every $\xi$ (as $h_M$ preserves heights and homomorphisms do not decrease heights), and $\Gamma(\iota(g))=(\phi(h(g)_p),Aq(g))$ for $g\in G$. In particular $\Gamma(b_l)=(c_l,Ae_l)$ and $\Gamma(\iota(a_j))=(d_j,Aq(a_j))$.

\begin{lemma}\label{lem:increase}
Let $i_0\geq n$ be such that $W_{i_0}$ contains $(h^{-1}(\epsilon_l)+F)_p$ for $l\leq r$, and $(h^{-1}(y^*)+F)_p$ for every $y\in P'_p$ with $\phi(y)\in Q_n$, where $y^*\in B$ is an element with first coordinate $y$. Then for all $(x,v)\in M$,
\begin{equation}\label{eq:increase}
\nu(x)>i_0\implies\nu(\Gamma_1(x,v))>\nu(x).
\end{equation}
\end{lemma}

There are only finitely many $y$ with $\phi(y)\in Q_n$, because $\phi$ is injective; so $i_0$ exists.

\begin{proof}
Let $L$ be the set of $x\in P_p$ such that $\Gamma_1(x,v)\in Q_n$ for some $v$ with $(x,v)\in M$. We claim that $L\subseteq W_{i_0}$. Let $x\in L$, with $v$ as stated. Since $\Gamma_1(x,v)$ lies in the image of $\phi$, we have $\Gamma_1(x,v)=\phi(y)$ for some $y\in P'_p$ with $\phi(y)\in Q_n$. Let $g=h^{-1}(y^*)$. Then $\Gamma_1(\iota(g))=\phi(y^*_p)=\phi(y)$, so $\Gamma((x,v)-\iota(g))$ has first coordinate $0$. Since $\phi$ is injective, $h_M((x,v)-\iota(g))=(0,w)$ for some $w\in\J_p^r$, and $(x,v)-\iota(g)=\sum_lw_l\,\iota(h^{-1}(\epsilon_l))$. Taking first coordinates, $x-(g+F)_p$ lies in the subgroup generated by the elements $(h^{-1}(\epsilon_l)+F)_p$, by~\ref{O:pgroups}. So $x\in W_{i_0}$.

Now let $(x,v)\in M$ with $i=\nu(x)>i_0$. Write $x=mw_i+\sum_{j<i}m_jw_j$ with integers $m,m_j$. Then $(x,v)=m\,\iota(a_i)+\sum_{j<i}m_j\iota(a_j)+\sum_lu_lb_l$ with $u\in\J_p^r$, and
\[
\Gamma_1(x,v)=md_i+\sum_{j<i}m_jd_j+\sum_lu_lc_l\in Q_i+\langle d_i\rangle,
\]
by Lemma \ref{lem:iso-limit}(b). Suppose that $\Gamma_1(x,v)\in Q_i$. By \eqref{eq:slot-chain}, $\Gamma_1(x,v)=q_0+\sum_{n\leq j<i}m'_jd_j$ with $q_0\in Q_n$ and integers $m'_j$. Then $x''=x-\sum_{n\leq j<i}m'_jw_j$ satisfies $\Gamma_1(x'',v'')=q_0\in Q_n$, where $v''=v-\sum_{n\leq j<i}m'_jq(a_j)$; so $x''\in L\subseteq W_{i_0}\subseteq W_{i-1}$, and $x\in W_{i-1}$, which contradicts $\nu(x)=i$. Hence $\Gamma_1(x,v)\in(Q_i+\langle d_i\rangle)\setminus Q_i$, and by the second part of \eqref{eq:slot-chain}, $\Gamma_1(x,v)\notin Q_i+W_i$. In particular $\Gamma_1(x,v)\notin W_i$, that is, $\nu(\Gamma_1(x,v))>i$.
\end{proof}

\begin{lemma}\label{lem:bounded-orbit}
Suppose, in addition, that $U_p(G)$ is finite, and let $i_0$ be as in Lemma \ref{lem:increase}. If $(x,v)\in p^\omega M$ and the vectors $A^mv$, $m<\omega$, lie in $p^{-a}\J_p^r$ for some $a$, then $x\in W_{i_0}$.
\end{lemma}

\begin{proof}
Let $\Gamma^m(x,v)=(x_m,A^mv)$; these elements lie in $p^\omega M$, so by Lemma \ref{lem:deep-module}(b) the $x_m$ range over a finite set. If $\nu(x)>i_0$, then $\nu(x_0)<\nu(x_1)<\cdots$ by \eqref{eq:increase}, and the $x_m$ are pairwise distinct, a contradiction.
\end{proof}

\subsection{Expanding coordinates}\label{sec:lists-padic}

Lemma \ref{lem:bounded-orbit} covers the elements of $p^\omega M$ whose coordinates have bounded forward orbits under $A$. The remaining coordinates are expanded by $A$, and so they are contracted by $A^{-1}$; this allows us to pull them back along $\Gamma$. We need explicit bounds to make the argument effective. For a matrix $Z$ over $\Q_p$ we have $\|Zv\|\leq\|Z\|\,\|v\|$, where $\|Z\|$ is the largest norm of an entry of $Z$.

\begin{lemma}\label{lem:padic}
Let $r\geq1$ and $A\in\mathrm{GL}_r(\Q)$, let $\kappa\geq0$ be an integer such that $\|A\|,\|A^{-1}\|\leq p^\kappa$, and put $\tau=(r^2+2r)\kappa$. Then $\Q_p^r=E_-\oplus E_+$ for $A$-invariant subspaces $E_\pm$, and the projections $\Pi_\pm$ onto $E_\pm$ satisfy:
\begin{enumerate}
\item $\|\Pi_\pm v\|\leq p^\tau \|v\|$ for all $v$;
\item $\|A^mv\|\leq p^{(r-1)\kappa}\|v\|$ for $v\in E_+$ and $m\geq0$;
\item $\|A^{-m}v\|\leq p^{(r-1)\kappa-\lfloor m/r\rfloor}\|v\|$ for $v\in E_-$ and $m\geq0$;
\item for $n'>(r-1)\kappa$ the matrix $I+\Omega_{n'}$, where $\Omega_{n'}=p^{n'}A^{2rn'}$, is invertible, and $\Pi^{(n')}=\Omega_{n'}(I+\Omega_{n'})^{-1}$ is a rational matrix with $\|(\Pi^{(n')}-\Pi_-)v\|\leq p^{\tau+(r-1)\kappa-n'}\|v\|$ for all $v$.
\end{enumerate}
\end{lemma}

\begin{proof}
Every eigenvalue $\lambda$ of $A$ (in an algebraic closure of $\Q_p$, with the unique extension of $|\cdot|_p$) satisfies $p^{-\kappa}\leq|\lambda|\leq p^\kappa$. Let $\Phi_-$ and $\Phi_+$ be the monic polynomials whose roots are the roots of the characteristic polynomial of $A$, with multiplicity, of absolute value $>1$ and $\leq1$, respectively. They are invariant under the Galois group, so $\Phi_\pm\in\Q_p[X]$, and their coefficients, being elementary symmetric functions of at most $r$ roots, have norm at most $p^{r\kappa}$. Let $E_\pm=\ker \Phi_\pm(A)$; as $\Phi_-$ and $\Phi_+$ are coprime, $\Q_p^r=E_-\oplus E_+$.

(a) Since $|\lambda-\mu|=|\lambda|>1$ when $|\lambda|>1\geq|\mu|$, the resultant of $\Phi_-$ and $\Phi_+$ has norm at least $1$. By Cramer's rule applied to the Sylvester matrix, which has size at most $r$ and entries of norm at most $p^{r\kappa}$, there are $\Xi_-,\Xi_+\in\Q_p[X]$ with $\Xi_-\Phi_-+\Xi_+\Phi_+=1$ whose coefficients have norm at most $p^{r(r-1)\kappa}$. Then $\Pi_-=(\Xi_+\Phi_+)(A)$, where $\Xi_+\Phi_+$ has degree less than $r$ and coefficients of norm at most $p^{r^2\kappa+r\kappa}$; since $\|A^i\|\leq p^{(r-1)\kappa}$ for $i<r$, we get $\|\Pi_-\|\leq p^\tau$, and $\|\Pi_+\|=\|I-\Pi_-\|\leq p^\tau$. (If $\Phi_-$ or $\Phi_+$ is $1$, then $\Pi_-$ is $0$ or $I$.)

(b) Let $\delta=\deg \Phi_+$ and $u_m=A^mv$. Since the coefficients of $\Phi_+$ have norm at most $1$, $\Phi_+(A)u_m=0$ gives $\|u_{m+\delta}\|\leq\max_{i<\delta}\|u_{m+i}\|$, and $\|u_i\|\leq p^{i\kappa}\|v\|$ for $i<\delta$.

(c) If $E_-=0$ there is nothing to prove. Otherwise the characteristic polynomial of $A^{-1}$ on $E_-$ is monic of degree $\delta'=\deg\Phi_-\leq r$, and its roots have absolute value $<1$; so its other coefficients lie in $\Q_p$ and have norm $<1$, hence at most $p^{-1}$. For $u_m=A^{-m}v$ this gives $\|u_{m+\delta'}\|\leq p^{-1}\max_{i<\delta'}\|u_{m+i}\|$. By induction on $m$ within the block, every $u_m$ with $(k+1)\delta'\leq m<(k+2)\delta'$ has norm at most $p^{-1}\max\{\|u_{m'}\|:k\delta'\leq m'<(k+1)\delta'\}$. Hence the maximum of $\|u_m\|$ over $k\delta'\leq m<(k+1)\delta'$ decreases by a factor $p$ from each block to the next, and $\|u_m\|\leq p^{(\delta'-1)\kappa-\lfloor m/\delta' \rfloor}\|v\|\leq p^{(r-1)\kappa-\lfloor m/r\rfloor}\|v\|$.

(d) Put $\varepsilon=p^{(r-1)\kappa-n'}<1$. The matrix $\Omega_{n'}$ preserves $E_\pm$. On $E_+$, $\|\Omega_{n'}v\|\leq\varepsilon\|v\|$ by (b), so $I+\Omega_{n'}$ is invertible on $E_+$, its inverse has norm at most $1$ by the geometric series, and $\|\Pi^{(n')}v\|\leq\varepsilon\|v\|$. On $E_-$, $\Omega_{n'}$ is invertible and $\|\Omega_{n'}^{-1}v\|=p^{n'}\|A^{-2rn'}v\|\leq\varepsilon\|v\|$ by (c); so $I+\Omega_{n'}=\Omega_{n'}(I+\Omega_{n'}^{-1})$ is invertible on $E_-$, and $\|(\Pi^{(n')}-I)v\|=\|(I+\Omega_{n'}^{-1})^{-1}\Omega_{n'}^{-1}v\|\leq\varepsilon\|v\|$. Thus $I+\Omega_{n'}$ is invertible, its inverse is rational because its entries are, and $\|(\Pi^{(n')}-\Pi_-)v\|=\|\Pi^{(n')}\Pi_+v+(\Pi^{(n')}-I)\Pi_-v\|\leq\varepsilon p^\tau \|v\|$ by (a).
\end{proof}

\begin{lemma}\label{lem:cover}
Assume the hypotheses of Lemma \ref{lem:bounded-orbit}, let $i_0$ be as in Lemma \ref{lem:increase}, and let $k\geq1$. If $r=0$, then $(p^\omega P_p)[p^k]\subseteq W_{i_0}$. Let $r\geq1$, let $p^{h_0}$ be the exponent of $\langle c_1,\dots,c_r\rangle$, let $\kappa$ and $\tau$ be as in Lemma \ref{lem:padic} for the matrix $A$, and put $N=r(k+\tau+(r-1)\kappa+h_0)$. Then
\begin{equation}\label{eq:cover}
(p^\omega P_p)[p^k]\subseteq W_{i_0}+\bigl\langle\pi(\Gamma^N(b_l)):l\leq r\bigr\rangle.
\end{equation}
Moreover, the vectors $u_{k,l}=A^{-N}p^{-k}\Pi_-e_l$ ($l\leq r$) lie in $p^{h_0}\J_p^r$, the elements $z_{k,l}=\Gamma^N(0,u_{k,l})$ lie in $p^\omega M$, and
\begin{equation}\label{eq:cover-exact}
(p^\omega P_p)[p^k]=\Bigl(\bigl(W_{i_0}\cap p^\omega P_p\bigr)+\bigl\langle\pi(z_{k,l}):l\leq r\bigr\rangle\Bigr)[p^k].
\end{equation}
\end{lemma}

\begin{proof}
Let $x\in(p^\omega P_p)[p^k]$. By Lemma \ref{lem:deep-module}(a) there is $v$ with $(x,v)\in p^\omega M$, and $v\in p^{-k}\J_p^r$, as $p^k(x,v)\in M$. If $r=0$, then $x\in W_{i_0}$ by Lemma \ref{lem:bounded-orbit}. Let $r\geq1$.

We first note a general fact. Let $w\in E_-$ with $\|w\|\leq p^{k+\tau}$, and $u_m=A^{-m}w$. For $m\geq N$ we have $\lfloor m/r\rfloor\geq k+\tau+(r-1)\kappa+h_0$, so $\|u_m\|\leq p^{-h_0}$ by Lemma \ref{lem:padic}(c); that is, $u_m\in p^{h_0}\J_p^r$. For $u\in p^{h_0}\J_p^r$ we have $\Gamma(0,u)=\sum_lu_l\Gamma(b_l)=(\sum_lu_lc_l,Au)=(0,Au)$, because $p^{h_0}$ kills every $c_l$. Hence $\Gamma(0,u_{m+1})=(0,u_m)$ for $m\geq N$. Given $i<\omega$, choose $m\geq N$ with $u_m\in p^i\J_p^r$; then $(0,u_m)\in p^iM$, and $(0,u_N)=\Gamma^{m-N}(0,u_m)\in p^iM$. So $(0,u_N)\in p^\omega M$, and $\Gamma^N(0,u_N)\in p^\omega M$ has coordinates $A^Nu_N=w$.

Apply this to $w=\Pi_-v$, for which $\|w\|\leq p^{k+\tau}$ by Lemma \ref{lem:padic}(a). The element $z'=\Gamma^N(0,u_N)=\sum_l(u_N)_l\Gamma^N(b_l)$ lies in $p^\omega M$, $q_M(z')=\Pi_-v$, and $\pi(z')=\sum_l(u_N)_l\,\pi(\Gamma^N(b_l))\in\langle\pi(\Gamma^N(b_l)):l\leq r\rangle$, as $\pi$ is $\J_p$-linear and $P_p$ is a $p$-group. The element $(x,v)-z'$ lies in $p^\omega M$, its first coordinate is $x-\pi(z')$, and its coordinates $\Pi_+v$ have a bounded forward orbit by Lemma \ref{lem:padic}(b). By Lemma \ref{lem:bounded-orbit}, $x-\pi(z')\in W_{i_0}$. This proves \eqref{eq:cover}.

For the last part, apply the general fact to $w=p^{-k}\Pi_-e_l$; so $u_{k,l}\in p^{h_0}\J_p^r$ and $z_{k,l}\in p^\omega M$, with $q_M(z_{k,l})=p^{-k}\Pi_-e_l$. Given $x$ and $v$ as above, write $v=\sum_lv_le_l$; then $p^kv_l\in\J_p$, and $z''=\sum_l(p^kv_l)z_{k,l}\in p^\omega M$ has $q_M(z'')=\Pi_-v$ and $\pi(z'')\in\langle\pi(z_{k,l}):l\leq r\rangle$. The element $(x,v)-z''$ lies in $p^\omega M$, its first coordinate is $x-\pi(z'')$, and its coordinates $\Pi_+v$ have a bounded forward orbit. So $x-\pi(z'')\in W_{i_0}$ by Lemma \ref{lem:bounded-orbit}, and $x-\pi(z'')\in\pi(p^\omega M)=p^\omega P_p$ by Lemma \ref{lem:deep-module}(a). This proves the inclusion from left to right in \eqref{eq:cover-exact}; the other inclusion holds because every $\pi(z_{k,l})$ lies in $\pi(p^\omega M)=p^\omega P_p$.
\end{proof}

\subsection{Proof of Lemma \ref{lem:lists}}\label{sec:lists-proof}

The set $\mathcal L(G,\bar b,p,k)$ is enumerated with $\emptyset'$ as follows. We run the construction of Section \ref{sec:lists-construction} for $G$, $\bar b$ and $p$, and go through the requirements $R_0,R_1,\dots$ in turn. For $R_i$, we search with $\emptyset'$ for a completed stage after which the index controlling $R_i$ and the eligibility of $R_i$ do not change, and if $R_i$ is then eligible, after which $Q_i(s)$, $c_l(i,s)$ and $d_j(i,s)$ ($l\leq r$, $j\leq i$) do not change either; whether such a change occurs after a given stage is a $\Sigma^0_1$ question. We call the resulting values the \emph{limit values} for $R_i$. (If the search does not terminate, later requirements are not considered.) We call $i$ \emph{initial} if, according to its limit values, $R_i$ is eligible and controlled by some $e$, and either $i=0$ or $R_{i-1}$ is not finally controlled by $e$ or is not finally eligible. For every initial $i$, with $R_i$ finally controlled by $e$, we run the following searches with $\emptyset'$, dovetailed with everything else; for every search we use only the first answer found.
\begin{enumerate}[label=(\arabic*)]
\item For every $q\in Q_i\cap P_p$ (from the limit values) we search for a completed stage $s$ and $y\in P'_s\cap P'_p$ with $f_s^{-1}(y)=q$ such that $f_t^{-1}(y)=q$ for all completed stages $t\geq s$. For every $y$ found we fix $y^*\in B$ with first coordinate $y$, and search for $g\in G$ with $\varphi_e(g)=y^*$; we also search for $g_l\in G$ with $\varphi_e(g_l)=\epsilon_l$. Let $i_0(i)$ be the largest of $i$ and the numbers $\nu((g+F)_p)$ for all elements $g$ and $g_l$ found so far.
\item If $r=0$, this search is omitted, and $Z(i)=0$. Let $r\geq1$. We wait for $\varphi_e(b_1),\dots,\varphi_e(b_r)$ to converge, and compute the rational matrix $A$ of their coordinates; if it is not invertible, this search stops. We compute $h_0$ such that $p^{h_0}$ is the exponent of $\langle c_1,\dots,c_r\rangle$ (the $c_l=c_l(i)$ are among the limit values), the numbers $\kappa$ and $\tau$ of Lemma \ref{lem:padic}, and $N$ as in Lemma \ref{lem:cover}. We then compute the elements $\Gamma^N(b_l)$, $l\leq r$, by $N$ applications of $\Gamma$, and their first coordinates $\pi(\Gamma^N(b_l))$, using $\varphi_e$ in place of $h$, as follows. An element of $G_{(p)}\subseteq M$ is given as $(x,v)$ with $v\in\Q^r$; we find $g\in G$ with $g+F=x$ and put $w=v-q(g)$. If $w\notin\Z_{(p)}^r$, this search stops (this does not happen for $e=e_*$ of Section \ref{sec:lists-iso}: there the formula computes $\Gamma$, as shown at the end of this proof, and $\Gamma$ maps $G_{(p)}$ into $G_{(p)}$ by Lemma \ref{lem:scalar}(d), since $q_M\circ\Gamma=A\circ q_M$). Otherwise we let
\[
\Gamma(x,v)=\Bigl(\phi\bigl(\varphi_e(g)_p\bigr)+\sum_lw_lc_l,\ Av\Bigr),
\]
where the value $\phi(\varphi_e(g)_p)=\lim_sf_s^{-1}(\varphi_e(g)_p)$ is found with $\emptyset'$ as in (1): we take the first completed stage $s$ found such that $\varphi_e(g)_p\in P'_s$ and, for $q=f_s^{-1}(\varphi_e(g)_p)$, we have $f_t^{-1}(\varphi_e(g)_p)=q$ for all completed stages $t\geq s$ (if there is one), and $w_lc_l$ is computed with an integer congruent to $w_l$ modulo $p^{h_0}$. Let $Z(i)$ be the subgroup generated by the elements $\pi(\Gamma^N(b_l))$ once they are computed, and $Z(i)=0$ before that.
\end{enumerate}
We enumerate into $\mathcal L(G,\bar b,p,k)$ all elements of order dividing $p^k$ of the finite groups $W_{i_0(i)}+Z(i)$, for all initial $i$ and all values that $i_0(i)$ and $Z(i)$ take during the procedure. This is uniform in $G$, $\bar b$, $p$ and $k$.

Suppose that $G$ has finite computable dimension and $V_j(G)$ is infinite for every $j$, and let $e_*$, $h$, $n$ be as in Section \ref{sec:lists-iso}. By Lemma \ref{lem:slot-settle}, the limit values exist for every requirement. Every $R_i$ with $i\geq n$ is finally controlled by $e_*$, so there are only finitely many initial indices, and $n$ is one of them. For each initial index, only finitely many searches are run, each contributes at most one answer, $i_0(i)$ takes finitely many values and $Z(i)$ at most two. So $\mathcal L(G,\bar b,p,k)$ is finite. Consider the initial index $n$, with $R_n$ controlled by $e_*$, and suppose that $U_p(G)$ is finite. The searches for $n$ that matter terminate: in (1), for every $q\in Q_n\cap\phi(P'_p)$ there is exactly one $y$ with $\phi(y)=q$, and $h$ is onto (the searches for $q\notin\phi(P'_p)$ do not terminate and contribute nothing); in (2), if $r\geq1$, $\phi$ is defined on all of $P'_p$ (Lemma \ref{lem:iso-limit}(a)), and the formula gives $\Gamma$, because $(x,v)=\iota(g)+\sum_lw_lb_l$. Since $i_0(n)$ changes only finitely often, it has a final value, and this value satisfies the hypothesis of Lemma \ref{lem:increase}, and by Lemma \ref{lem:cover} the final values of $W_{i_0(n)}$ and $Z(n)$ satisfy $(p^\omega P_p)[p^k]\subseteq W_{i_0(n)}+Z(n)$. Hence $(p^\omega P_p)[p^k]\subseteq\mathcal L(G,\bar b,p,k)$. This proves Lemma \ref{lem:lists}.

\subsection{A fixed prime}\label{sec:fixed-prime}

At a single prime, finite information allows us to compute the map $\Gamma$ without an oracle, and then \eqref{eq:cover-exact} computes $p^\omega P_p$. This is used in the proof of Lemma \ref{lem:high-finite}.

\begin{lemma}\label{lem:fixed-prime}
Let $G$ be a computable group of finite rank and finite computable dimension, $\bar b$ a rational basis of $G$, and $p$ a prime such that $V_j(G)$ is infinite for every $j$ and $U_p(G)$ is finite. Then $p^\omega P_p$ is a computable subset of $P_p$.
\end{lemma}

\begin{proof}
We run the construction of Section \ref{sec:lists-construction} and use the notation of Section \ref{sec:lists-iso}. As finite information we fix $e_*$, $n$, a number $i_0$ as in Lemma \ref{lem:increase}, the finite set $W_{i_0}\cap p^\omega P_p$, the elements $c_l$ ($l\leq r$) and $d_j$ ($j<n$), and a stage $s_0$ after which the requirements $R_i$ with $i<n$ neither act nor change their controlling indices, eligibility and data, $\ell^*(e,s)$ has reached its final value for every $e<e_*$, and every $j\leq e_*$ lies in $P'_s$.

We first show that $\phi$ is computable. Let $i\geq n$. We search for a stage $s\geq s_0$ at which the scan passes through $R_n,\dots,R_i$, each of them eligible and controlled by $e_*$, without an action. Such a stage exists by Lemma \ref{lem:slot-settle}. At every later stage each $R_j$ with $j\in[n,i]$ is still controlled by $e_*$, since no $e<e_*$ reaches $\ell^*(e,s)>j$ after $s_0$, and by induction on the stages no $R_j$ with $j\leq i$ acts: the requirements $R_j$ with $j<n$ do not act after $s_0$, and the data of $R_n,\dots,R_i$ are not changed by actions of requirements $R_{i''}$ with $i''>i$, so \eqref{eq:slot-condition} continues to hold for them. Hence $d_j=d_j(j,s)$ for $n\leq j\leq i$. Now let $y\in P'_p$. As in the proof of Lemma \ref{lem:iso-limit}(a), we find by search $i$, an integer $m$ coprime to $p$ and integers $n_l$ with $m(y-h(a_i)_p)=\sum_ln_lh(b_l)_p$, and then $\phi(y)=d_i+m^{-1}\sum_ln_lc_l$, where $m^{-1}$ is computed modulo the order of the element. So $\phi$ is computable, and so is $\Gamma$ on $G_{(p)}$, by the formula in Section \ref{sec:lists-proof}.

If $r=0$, then $p^\omega P_p\subseteq W_{i_0}$ by Lemma \ref{lem:cover}, and we are done. Let $r\geq1$, and let $h_0$, $\kappa$, $\tau$ be as in Lemma \ref{lem:cover}. Given $k$, we compute $N$ and the elements $\pi(\Gamma^N(b_m))$, $m\leq r$, together with $m_0$ such that $p^{m_0}$ kills all of them. Since $\Gamma$ and $\pi$ are $\J_p$-linear, $\pi(z_{k,l})=\sum_m(u_{k,l})_m\,\pi(\Gamma^N(b_m))$, and this depends only on $u_{k,l}$ modulo $p^{m_0}\J_p^r$. Let $n'=\kappa N+k+\tau+(r-1)\kappa+m_0+1$ and $u'=A^{-N}p^{-k}\Pi^{(n')}e_l$, a rational vector. By Lemma \ref{lem:padic}(d), $\|u'-u_{k,l}\|\leq p^{\kappa N}p^kp^{\tau+(r-1)\kappa-n'}<p^{-m_0}$. As $u_{k,l}\in\J_p^r$, it follows that $u'\in\J_p^r\cap\Q^r=\Z_{(p)}^r$ and $u'\equiv u_{k,l}$ modulo $p^{m_0}\J_p^r$. So $\pi(z_{k,l})=\sum_mu'_m\,\pi(\Gamma^N(b_m))$ is computable, uniformly in $k$ and $l$. By \eqref{eq:cover-exact}, the finite group $(p^\omega P_p)[p^k]$ is computable from $k$. To decide whether $x\in P_p$ lies in $p^\omega P_p$, we answer yes if $x=0$; otherwise we compute its order $p^k$, with $k\geq1$, and check whether $x\in(p^\omega P_p)[p^k]$.
\end{proof}

\end{document}